\documentclass[a4paper,11pt,oneside]{article}

\usepackage{amsmath,amssymb,amsthm}
\usepackage[frame,cmtip,curve,arrow,matrix,line,graph]{xy}
\usepackage{graphicx}
\graphicspath{{fig/}}
\usepackage{ytableau}
\usepackage{pst-all}
\usepackage{comment, version}

\excludeversion{NB}

\usepackage{mathtools}
\usepackage{multirow}

\newtheorem{thm}{Theorem}[section]

\newtheorem{cor}[thm]{Corollary}
\newtheorem{prop}[thm]{Proposition}
\newtheorem{defn}[thm]{Definition}
\newtheorem{lem}[thm]{Lemma}
\newtheorem{rem}[thm]{Remark}
\newtheorem{exam}[thm]{Example}

\newtheorem{con}[thm]{Conjecture}

\newtheorem*{ack}{Acknowledgements}

\def\End{\mathop{\mathrm{End}}\nolimits}

\def\Ext{\text{Ext}}

\def\C{\mathbb{C}}
\def\R{\mathbb{R}}

\newcommand{\mk}{\mathfrak}
\newcommand{\mc}{\mathcal}
\newcommand{\mb}{\mathbb}

\def\min{\mathop{\mathrm{min}}\nolimits}
\def\max{\mathop{\mathrm{max}}\nolimits}

\def\Hom{\mathop{\mathrm{Hom}}\nolimits}

\newcommand{\mo}{\mathcal{O}}

\newcommand{\PP}{\mathbb{P}}

\newcommand{\Z}{\mathbb{Z}}

\newcommand{\GL}{\operatorname{GL}}

\def\im{\mathop{\mathrm{im}}\nolimits}

\def\dim{\mathop{\mathrm{dim}}\nolimits}

\def\deg{\mathop{\mathrm{deg}}\nolimits}
\def\rank{\mathop{\mathrm{rank}}\nolimits}

\def\ch{\mathop{\mathsf{ch}}\nolimits}

\def\id{\mathop{\mathrm{id}}\nolimits}
\def\Ext{\mathop{\mathrm{Ext}}\nolimits}

\def\Q{\mathbb{Q}}

\def\exp{\mathop{\mathrm{exp}}\nolimits}

\def\Rem{\mathop{\mathrm{Rem}}\nolimits}
\def\Add{\mathop{\mathrm{Add}}\nolimits}
\def\Gr{\mathop{\mathrm{Gr}}\nolimits}

\newcommand{\Mh}[1]{\widehat{M}^{#1}}

\newcommand{\bx}{\rule{2.2mm}{2.2mm}}
\def\Fl{\mathrm{Fl}}

\newcommand{\beq}{\begin{equation}}
\newcommand{\eeq}{\end{equation}}
\newcommand{\beqa}{\begin{eqnarray}}
\newcommand{\eeqa}{\end{eqnarray}}
\newcommand{\CR}{\nonumber \\}

\newcommand{\barsigma}{\overline{\sigma}}
\numberwithin{equation}{section}

\newcommand{\Ker}{\operatorname{Ker}}
\newcommand{\Img}{\operatorname{Im}}
\newcommand{\Coker}{\operatorname{Coker}}
{\draw[->,very thick](0,0)--(\ydW,0);\draw[->,very thick](0,0)--(0,\ydH);\end{tikzpicture}}

{\begin{pgfonlayer}{background}\begin{scope}[rotate=90]
\draw[->,very thick] (0,0) -- ($(current bounding box.south -| 0,0)+(0,-0.45)$);
\draw[->,very thick] (0,0) -- ($(current bounding box.east |- 0,0)+(0.45,0)$);
\end{scope}\end{pgfonlayer}\end{tikzpicture}}
\ytableausetup{aligntableaux=top,mathmode,boxsize=0.8em}

\date{}
\begin{document}
%

\begin{center}
\Large{\bf Stable perverse coherent sheaves on the blow-up, \\ 
quantum toroidal $\mk{gl}_{1|1}$ algebra and
$\mathcal{O}(-mC)$-twist}
\end{center}

\begin{center}
\large 
Hiroaki Kanno$^{a,}$\footnote{kanno@math.nagoya-u.ac.jp}, 
Ryo Ohkawa$^{b,}$\footnote{{ohkawa@people.kobe-u.ac.jp}}, and
Jun'ichi Shiraishi$^{c,}$\footnote{shiraish@ms.u-tokyo.ac.jp} \\

\bigskip

$^a${\small {\it Graduate School of Mathematics, Nagoya University,
Nagoya 464-8602, Japan}}\\
$^b${\small {\it {Center for Mathematical and Data Sciences, Kobe University,
Kobe 657-8501, Japan}}} \\
$^c${\small {\it Graduate School of Mathematical Sciences, University of Tokyo, Komaba, Tokyo 153-8914, Japan}}
\end{center}

\begin{abstract}
We employ the quiver description of the moduli space of the perverse coherent sheaves $E$ on the blow-up $\widehat{\mathbb{P}}^2$
to construct a representation of the {shifted} quantum toroidal algebra 
$\mathcal{U}_{q,t}(\widehat{\widehat{\mathfrak{gl}}}_{1|1})$ by the correspondence.
In the quiver description the space of stability parameters is decomposed into the chambers $\mathcal{C}_{m}$. 
The algebra $\mathcal{U}_{q,t}(\widehat{\widehat{\mathfrak{gl}}}_{1|1})$ acts on the equivariant $K$-theory group 
of the moduli space in the zero-chamber $\mathcal{C}_{0}$,
where the fixed points of the torus action are labeled by the super partitions. 

In the general chamber $\mathcal{C}_{m}$, the fixed points are mapped to the super partitions by the twist operation
{$E \to E \otimes \mathcal{O}(-mC)$, where $C$ is the exceptional divisor}.
The twist operation gives isomorphisms among the moduli spaces in the different chambers.
We derive the transformation law of the equivariant characters of the quiver data under the twist 
and describe the fixed points in terms of the weighted bipartite tree graphs
which allow the core-chain decomposition.
\end{abstract}

\setcounter{tocdepth}{2}
\tableofcontents

\section{Introduction}
\label{sec:intro}

\subsection{Backgrounds: instanton counting and quantum toroidal algebra} 

In a series of papers \cite{NY1, NY2, NY3}, Nakajima and Yoshioka investigated the moduli space of 
the perverse coherent sheaves $E$ on the blow-up $\widehat{\mathbb{P}}^2$ of the projective plane $\mathbb{P}^2$.
In \cite{NY1} introducing the stability parameters $(\zeta_0, \zeta_1) \in \mathbb{R}^2$, 
they defined the $\zeta$-stability for a quiver description of the moduli space and worked out 
the chamber structure on the domain $\zeta_0 < 0, \zeta_0+\zeta_1 <0$ (see Section \ref{sec:quiver} for more precise information). 
A natural $(\C^{\ast})^{2}$-action on $\widehat{\PP}^{2}$ induces a torus action on the moduli space. 
In \cite{NY2} it was shown that when the rank of $E$ is $r$, the fixed points of the torus action 
in the $0$-chamber $\mathcal{C}_{0} := \{ \zeta_0<0, \zeta_1<0 \}$, 
are in one to one correspondence with $r$-tuples of the super partitions
(Young diagrams) $(Y_\alpha,S_\alpha)_{\alpha=1}^r$, 
where $S_\alpha$ is a subset of the removable boxes in a Young diagram $Y_\alpha$
(see Section \ref{sec:superpartition} for further details).

The representation theory of the quantum toroidal algebra $\mathcal{U}$ of type $\mathfrak{gl}_1$ plays 
a significant role in the instanton counting on the blow-down $\mathbb{P}^2$ (or $\mathbb{C}^2$). 
We have a representation of the algebra $\mathcal{U}$ on the space of the Macdonald symmetric polynomials,
which are simultaneous eigenstates for all the Cartan modes of $\mathcal{U}$.  
Combining it with a vertex operator (free field) representation, we can define a pair of
the intertwining operators \cite{AFS}. The matrix elements of the intertwiners give the Nekrasov 
(instanton) partition function, which are the generating functions of the \lq\lq equivariant volume\rq\rq\ of the moduli spaces
of {framed} torsion free sheaves labeled by the second Chern class $n \in \mathbb{Z}_{\geq 0}$. 
In \cite{FT} by the geometric correspondence, 
a representation of the quantum toroidal $\mathfrak{gl}_1$ algebra $\mathcal{U}$ is 
constructed on the equivariant $K$-theory of the moduli space of framed torsion free sheaves on $\mathbb{P}^2$.
In the rank one case the representation space is spanned by the fixed points of the torus action 
on the moduli space (Hilbert schemes $(\mathbb{C}^2)^{[n]}$),
which are labelled by monomial ideals or {ordinary} Young diagrams. 

\subsection{Geometric construction of representation}

In the first part {(Sections \ref{sec:corresp} and \ref{sec:matching})} of the paper 
we generalize the above story of geometric construction of representation to the case of
the instanton counting on the blow-up $\widehat{\mathbb{P}}^2$. The algebra of our concern is the quantum toroidal algebra 
$\mathcal{U}_{q,t}(\widehat{\widehat{\mathfrak{gl}}}_{1|1})$ of type $\mathfrak{gl}_{1|1}$. 
The theory of a supersymmetric generalization of the Macdonald polynomials was developed
{by the Canadian school} \cite{Alarie-Vezina:2019ohz}
(and references therein). The super Macdonald polynomials $\mathcal{M}_{\Lambda}(x, \theta; q,t)$ are 
symmetric polynomials in the bosonic variables $x_i$ and the Grassmann (fermionic) variables $\theta_i$
and the coefficient field is the space of rational functions in $(q,t)$, {which} is the same as the (ordinary) Macdonald 
polynomials. They are labeled by the super partitions $\Lambda = (Y,S)$. 
Recently it has been shown {that} the super Macdonald polynomials are characterized by the representation 
theory of the quantum toroidal algebra of type $\mathfrak{gl}_{1|1}$ \cite{Galakhov:2024cry, Galakhov:2024zqn}. 
The super Macdonald polynomials $\mathcal{M}_{\Lambda}(x, \theta; q,t)$
are simultaneous eigenstates for all the Cartan modes of $\mathcal{U}_{q,t}(\widehat{\widehat{\mathfrak{gl}}}_{1|1})$.  
{Using the localization of the equivariant $K$-group of the moduli space (see Subsection \ref{subsubsec:Kloc}),} 
we can introduce the Nekrasov-type factor for a pair of fixed points {which are also labeled by super partitions.} 
In \cite{KOS} we investigated the relation between the super Macdonald polynomials and 
the Nekrasov-type factors arising from the moduli space of framed perverse coherent 
sheaves on the blow-up.\footnote{See \cite{FHK} for a recent development 
on the relation of the wall-crossing formula of instanton counting on the blow-up and the combinatorics of the super partitions.}
One of the main results in \cite{KOS} is that the change of the Nekrasov-type factor 
under the addition or removal of a triangle in the super Young diagram is related {to} the Pieri rule of the super Macdonald polynomials.

The main results of the first part are as follows.
On the moduli spaces $M^{0}(v)$ (see \eqref{Mmdef}) in the $0$-chamber $\mathcal{C}_{0}$ with $v = (\dim V_{0}, \dim V_{1})$, we have two correspondences $\mk Z_{0}(v)$ and $\mk Z_{1}(v)$ (see Subsection \ref{subsec:corrdiagram}),
which increase $\dim V_{0}$ and $\dim V_{1}$ by one, respectively; at the fixed points both of them add a triangle to the super Young diagram.
Together with the tautological line bundles {$L_{i}$} on $\mk Z_i$, they define the currents $e_{i}(z), f_{i}(z)$ $(i = 0, 1)$ {in \eqref{currents}} on
$\bigoplus_{v} K_{\mathrm{loc}}(M^{0}(v))$, and the tautological bundles $\mc V_{0}, \mc V_{1}$ (see Subsection \ref{subsec:tangentchar}) define the classes $\Psi_{i}(z)$ {(Definition \ref{defn:cartan})}.
Multiplying these operators by the square roots of the determinants of the tangent bundles {\eqref{efdet}},
we obtain the currents $E_{i}(z), F_{i}(z), K_{i}^{\pm}(z)$ $(i = 1, 2)$ {in \eqref{EFmodes} and \eqref{Kexp} on $\bigoplus_{v} K_{\mathrm{loc}}(M^{0}(v))$}.
\begin{thm}[Theorem \ref{thm:sinh}]
The currents $E_{i}(z), F_{i}(z), K_{i}^{\pm}(z)$ $(i = 1, 2)$ satisfy the defining relations
of the shifted quantum toroidal algebra $\mathcal{U}_{q,t}(\widehat{\widehat{\mathfrak{gl}}}_{1|1})$ in \eqref{K-zero-mode}-\eqref{FF-com} with
\[
C = 1,
\qquad
(q_{1}, q_{2}) = \big( (t_{1}t_{2})^{1/2}, (t_{2}/t_{1})^{1/2} \big),
\qquad
(r_{1}, r_{2}) = (-1, 1).
\]
\end{thm}
In Theorem \ref{thm:fock}, we show that this representation is isomorphic to the super Fock module of \cite{KOS2}, up to signs of the currents.
As a vector space, the super Fock module is identified with the tensor product of the Fock spaces of a free boson and a free fermion \cite[\S 1]{KOS2}.
The proof of Theorem \ref{thm:sinh} is based on Theorem \ref{thm:raw}, which gives
the quadratic relations among the currents $e_{i}(z), f_{i}(z)$ and the currents $\psi_{i}^{\pm}(z)$,
the expansions of $\Psi_{i}(z)$, and on the computations in its proof.

Finally, in Theorem \ref{thm:composite}, we show that on the part $\dim V_{0} = \dim V_{1} = n$, where the moduli space is the Hilbert scheme $(\C^{2})^{[n]}$,
the composites $e_{1}(w)e_{0}(z)$ and $f_{0}(w)f_{1}(z)$ are supported on $z = w$ and coincide with the currents of \cite{FT},
and {that} $\Psi_{1}(z)\Psi_{0}(z)$ is their Cartan current up to a monomial.
Hence the representation of the quantum toroidal $\mathfrak{gl}_{1}$ algebra on the Hilbert schemes is recovered from our construction.

\subsection{Fixed points of the torus action in general chamber}

In the second part (Sections \ref{sec:wall01}, \ref{sec:twist} and \ref{sec:bipartite})
of the paper we explore the wall crossing phenomena in terms of the quiver description.
One of the advantages of the quiver description is that abstract arguments for the perverse coherent sheaves 
are translated into rather explicit ones in the language of linear algebra. 
The moduli spaces of framed torsion free sheaves on the blow-up $\widehat{\mathbb{P}}^2$ with the exceptional curve $C$
can be identified with the moduli spaces of $\zeta$-stable sheaves in \lq\lq the $\infty$-chamber\rq\rq, or in the $m$-chamber
for sufficiently large $m$ \cite{King}, \cite{NY1}.\footnote{The torsion of stable perverse coherent sheaves 
on the blow-up only appears on the exceptional divisor $C$. Roughly speaking, by taking $m$ sufficiently large, 
the torsion on $C$ can be eliminated.}
{As we prove in the first part of the paper, 
the quantum toroidal $\mathfrak{gl}_{1|1}$ algebra acts on the moduli space in the $0$-chamber.}
{The} $0$-chamber and the $\infty$-chamber are related by the wall crossing, which attracts much attention due to the intriguing 
relations between the geometry of the moduli space and the representation of quantum algebras. 
The wall crossing formula of the generating function of the Poincar\'e polynomials of the moduli spaces was
derived in \cite{NY2} (see Appendix \ref{PP-wallcrossing} to the present paper). Furthermore in \cite{NY3} 
the blow-up formula was derived from the wall crossing.

On the other hand, there is an isomorphism between the moduli spaces of the adjacent chambers given by the twist 
$\mathsf{T} : E \to E \otimes \mo(-C)$ of the perverse coherent sheaves $E$ by $\mo(-C)$ {(see Subsection \ref{subsubsec:twist})}. 
The quiver description of the moduli space allows us to obtain
a quite explicit formula of the twist on the fixed points of the torus action.
In the general chamber the fixed points of the torus action in the $m$-chamber 
are mapped to fixed points in the $0$-chamber (super partitions) 
by the twist operation $\mathsf{T}^m : E \longrightarrow E \otimes \mo(-mC)$. 
In terms of the quiver data of the perverse coherent sheaves $E$,
we can describe the twist operation quite explicitly.
In particular, it turns out that the twist of the fixed points is combinatorial,
as it is described by the operation for the removable and the addable boxes of the super partitions.
At a fixed point of the action of the torus $\mathbb{T}$, 
two nodes of the quiver, $V_0$ and $V_1$ become $\mathbb{T}$-modules. 
Based on the description of the twist by the quiver data, 
we derive the following transformation law of the equivariant characters of $V_0$ and $V_1$ at a fixed point. 
\begin{prop}[Proposition \ref{twist-ch}]\label{intro:prop}
When quiver data $X$ and $X'$ are fixed by the torus action and related by the twist $X'=\mathsf{T} \cdot X$,
the equivariant characters transform under the twist as follows;
\begin{align*}
\ch V_1(X') &= \ch V_0(X), \\
\ch V_0(X') &= (t_1^{-1} + t_2^{-1}) \ch V_0(X) + \ch W - (t_1t_2)^{-1} \ch V_1(X).
\end{align*}
\end{prop}

Proposition \ref{intro:prop} is useful to arrive at the idea of the core-chain decomposition for a fixed point of the torus action. 
From the equivariant characters we can see the weight space decomposition of $V_0$ and $V_1$.\footnote{By the twist
the homological data $(k,n)$ of the perverse coherent sheaf $E$ change.}
In the $0$-chamber the weight space decompositions of $V_0$ and $V_1$ are read from the corresponding super partition. 
Since the twist is an isomorphism, we can obtain 
the weight space decomposition of $V_0$ and $V_1$ by making an appropriate inverse twist. 
\begin{prop}[Proposition \ref{formula:inverse-twist}]
Assume that the equivariant characters of $V_0$ and $V_1$ of the initial quiver data $X$ are
\begin{align*}
\ch V_0(\Gamma(X)) = \ch_{Y_0} + \sum_{c \in C^{(+)}(\Gamma(X))} t_1^{-1}(1+q + \cdots + q^{m_c-1}) w(\beta_c), \\
\ch V_1(\Gamma(X)) = \ch_{Y_0 \setminus S_0} + \sum_{c \in C(\Gamma(X))} (1+q + \cdots + q^{m_c}) w(\beta_c).
\end{align*}
Then the equivariant characters for $X^{(\pm)} = \mathsf{T}^{\mp 1}\cdot X$ are given as follows:
\begin{align*}
\ch V_0(\Gamma(X^{(-)})) &= \ch_{Y_0} + \left(\ch_{\mathrm{Add}(Y_0)}
- (t_1t_2)^{-1}  \sum_{c' \in C^{(0)}(\Gamma(X))} w(\beta_{c'})\right)  \CR
& \qquad + \sum_{c\in C^{(+)} (\Gamma(X))} t_1^{-1}(1+q + \cdots + q^{m_{c}-2})  w^{(-)}(\beta_{c}), 
\\
\ch V_1(\Gamma(X^{(+)})) &= \left( \ch_{Y_0^{*}} - \ch_{\mathrm{Rem}(Y_0^{*})} \right)
+ t_1 t_2 ( \ch_{\mathrm{Add}(Y_0^{*})} -  \ch_{S_0} ) \CR
& \qquad  + \sum_{c \in C(\Gamma(X))} (1+q + \cdots + q^{m_c+1}) w^{(+)}(\beta_c), 
\end{align*}
where $w^{(\pm)}(\beta_c) := t_1^{\pm 1}\cdot  w(\beta_c) $. For simplicity we write $Y_0^{*}:= Y_0 \setminus S_0$. 
\end{prop}
Based on Proposition \ref{formula:inverse-twist}, we propose that fixed points in the general chamber are described 
by weighted bipartite tree graphs, where the white and the black nodes correspond to bases of $V_0$ and $V_1$
which are consistent with the weight space decomposition. 

\begin{con}[Conjecture \ref{con:core-chain}]
In the general chamber the set of fixed points of the torus action 
is in one to one correspondence with the set of weighted framed bipartite graphs which allow the core-chain decomposition.
\end{con}

For the precise meaning of the core-chain decomposition of weighted framed bipartite graphs, see Section \ref{sec:bipartite}.
The description of the fixed points in terms of the bipartite graph is also motivated 
by the computation of the instanton partition function by the method of the Jeffrey-Kirwan (JK) residue. 
As was argued in \cite{FHK}, in the integral representation of the partition function 
in terms of the JK residue, the poles are labeled by bipartite tree graphs.
In the argument of \cite{FHK} the weight of each node in the graph was lost,
{while} the equivariant characters tell us the weight of the nodes.

In this paper we have obtained a geometric representation of the quantum toroidal algebra 
$\mathcal{U}_{q,t}(\widehat{\widehat{\mathfrak{gl}}}_{1|1})$ on the equivariant $K$-group 
$\bigoplus_{k=0}^\infty \bigoplus_{n=0}^\infty K_{\mathrm{loc}}(M^0(v_{k,n}))$ 
in the $0$-chamber. The twist operation $\mathsf{T}^m$,
which gives a one to one correspondence between the fixed points in the $m$-chamber and those in the $0$-chamber,
leads to an isomorphism 
\begin{equation}\label{chamber-sum}
\bigoplus_{m=0}^\infty \bigoplus_{n=0}^\infty K_{\mathrm{loc}}(M^m(v_{0,n}))
\simeq \bigoplus_{k=0}^\infty \bigoplus_{n=0}^\infty K_{\mathrm{loc}}(M^0(v_{k,n})),
\end{equation}
where $M^m(v_{k,n})$ is the moduli space of stable perverse coherent sheaves with the homological data $(k,n)$ in the $m$-chamber. 
Hence we expect to have an action of $\mathcal{U}_{q,t}(\widehat{\widehat{\mathfrak{gl}}}_{1|1})$ on the left hand side.
Since the {induced action by the twist $\mathsf{T}$} connects 
the fixed points in the different chambers, the construction of the geometric correspondence
is an interesting challenge.

One of the intriguing aspects of the quantum toroidal $\mathfrak{gl}_{1|1}$ algebra is that the mode expansion of the Cartan currents is shifted \cite{KOS2}.
In the  $\mathfrak{gl}_1$ case, the algebra is unshifted and possesses the Miki duality \cite{Miki}, which is closely related to the bi-spectral duality 
of the Macdonald polynomials. The Miki duality for shifted quantum toroidal algebras is an important open problem. 
We expect that a free field representation of the shifted algebra can give helpful insights to this issue. 
In \cite{Zhao:2024myn} it was shown that there is an action of the infinite dimensional Clifford algebra 
on the left hand side of \eqref{chamber-sum}. {It is an interesting problem to construct a free field representation 
of the quantum toroidal $\mathfrak{gl}_{1|1}$ algebra, possibly via the boson-fermion correspondence.  
We leave this problem to investigation in future. }

\subsection{Organization of the paper}

The paper is organized as follows;
Sections \ref{sec:quiver} and \ref{sec:superpartition} are review parts. 
In Section \ref{sec:quiver} following Nakajima-Yoshioka \cite{NY1}, 
we introduce the stability conditions in the quiver description of the moduli space of perverse coherent 
sheaves on the blow-up and briefly look at the wall crossing phenomena. 
In Section \ref{sec:superpartition} we show that in the $0$-chamber 
the fixed points of the torus action on the moduli space are in one to one correspondence with
super partitions. 
In Sections \ref{sec:corresp} and \ref{sec:matching}, we show that the quantum toroidal $\mathfrak{gl}_{1|1}$ algebra acts 
on the set of fixed points in the $0$-chamber.
We first construct the raising and lowering operators $e_i$ and $f_i$ by correspondence. 
The Cartan currents $\psi_i^{\pm}$, which are diagonalized on the fixed point basis, are defined 
in terms of the tautological vector bundles on the moduli space. 
In Section \ref{sec:matching} we confirm that after suitable normalization the geometric representation constructed in Section 4
exactly matches with the representation on the super Fock module of the quantum toroidal $\mathfrak{gl}_{1|1}$ algebra. 
The subject in Sections \ref{sec:wall01} -- \ref{sec:bipartite} is the set of fixed points of the torus action in general chambers. 
It gives a basis of the localized $K$-group of the moduli space (see Subsection \ref{subsubsec:Kloc}). In Section 6, as a first step, we work out 
the wall crossing of $\mathcal{W}_0$ and identify the fixed points in the $1$-chamber. With the help of the twisting isomorphism 
of the moduli space, we can generalize the story to the $m$-chamber. In Section \ref{sec:twist} we describe the twist operation
in terms of the quiver data. Finally we propose that the fixed points are labeled by weighted bipartite tree graphs 
with the core-chain decomposition. 
Supplementary materials and some of the technical details are presented in Appendices. 

{
\paragraph{Use of AI tools.}
In the preparation of this paper, the authors used Claude Code (Anthropic) to assist with:
\begin{itemize}
\item drafting and checking parts of the text under the instructions of the authors, and the TikZ coding of the figures;
\item editorial revision, such as merging several versions, unifying the notation, and checking for typos.
\end{itemize}
All the statements and proofs have been independently verified by the authors, who take full responsibility for the contents of the paper.
}


\subsection{Notations and conventions}

\subsubsection{Equivariant characters}
\label{subsubsec:eqchar}

There is a $\mb{T}=(\C^{*})^2$ action on the projective plane $\mathbb{P}^2$ and its blow-up $\widehat{\mathbb{P}}^2$
{(see \eqref{T-action}). 
The torus action on $\widehat{\mathbb{P}}^2$ induces an action on the moduli space of perverse coherent sheaves. 
Throughout the paper we use the same notation $\mb{T}$ for the torus acting on the moduli spaces. }
For a $\mb{T}$-module $M$ with the weight decomposition $M = \bigoplus_{w} M_w$, we define its equivariant character by
\begin{equation}
\ch M (t_1, t_2) := \sum_{w = (w_1, w_2)} (\dim M_w) t_1^{w_1} t_2^{w_2},
\end{equation}
where $t_1$ and $t_2$ are the equivariant parameters of the $\mb{T}$-action. 
The dual space of $M$ is denoted by $M^\vee$. We have
\begin{equation}
\ch M^\vee (t_1,t_2) = \ch M (t_1^{-1}, t_2^{-1}),
\qquad \ch \Hom(M,N) = \ch M^\vee \cdot \ch N. 
\end{equation}

The boxes in a Young diagram $Y$ are labeled by $(a,b) \in Y,~a,b = 1,2,\ldots$.\footnote{In most of this paper the range of 
indices of the boxes in a Young diagram is the positive integers. But we change the convention, 
when we discuss the core-chain decomposition of the bipartite graphs. The indices start from $0$, so that the position of the framed node is $(0,0)$.}
In the correspondence with an ideal $\mc{I} \subset \C[x_{1}, x_{2}]$, 
the box $(a,b)$ corresponds to the monomial $x_{1}^{a-1} x_{2}^{b-1}$. 
We define the equivariant character of a Young diagram $Y$ by
\begin{equation}
\ch Y (t_1,t_2) = \sum_{(a,b) \in Y} t_1^{1-a} t_2^{1-b},
\end{equation}
which is consistent with the correspondence with the ideal $\mc{I} \subset \C[x_{1}, x_{2}]$. 
We write
\begin{equation}\label{chidef}
\chi_{s} = t_{1}^{1-a} t_{2}^{1-b}
\end{equation}
for the weight of a box $s = (a,b)$, so that $\ch Y = \sum_{s \in Y} \chi_{s}$. 
We use the same notation for any $(a,b) \in \Z^{2}$.

{Let $\lambda_{i}$ be the length of the $i$-th row of $Y$, and $\lambda^{\vee}_{j}$ the length of the $j$-th column of $Y$.
For a box $s = (i,j)$, the arm length $a_{Y}(s)$ and the leg length $l_{Y}(s)$ of $s$ in $Y$ are defined by
\begin{equation}\label{armlegdef}
a_{Y}(s) = \lambda_{i} - j,
\qquad
l_{Y}(s) = \lambda^{\vee}_{j} - i.
\end{equation}
In this paper they are used only in \S \ref{subsec:fixedpoints} and Appendix \ref{subsec:armleg}.}

\subsubsection{Equivariant $K$-groups and localization}
\label{subsubsec:Kloc}
{For a variety $M$ with a $\mb T$-action, we denote by $K_{\mb T}(M)$ the Grothendieck group of $\mb T$-equivariant coherent sheaves on $M$.
It is a module over $R := K_{\mb T}(\mathrm{pt}) = \Z[t_{1}^{\pm 1}, t_{2}^{\pm 1}]$.
In this paper we only use the $\mb T$-equivariant $K$-groups, and simply write $K(M) = K_{\mb T}(M)$.
When $M$ is smooth, $K(M)$ is a ring by the tensor product.
For a $\mb T$-equivariant morphism $f \colon M \to N$, we have the push-forward $f_{\ast} \colon K(M) \to K(N)$ if $f$ is proper, and the pull-back $f^{\ast} \colon K(N) \to K(M)$ if $N$ is smooth.

For a $\mb T$-equivariant locally free sheaf $E$ on $M$ and an indeterminate $u$, we denote the generating series of the exterior products by
\begin{equation}\label{exterior-series}
\wedge_{-u} (E) = \sum_{i=0}^\infty (-u)^{i}~[\wedge^{i} E].
\end{equation}
More generally, for a class $\alpha = E - E' \in K(M)$ with $\mb T$-equivariant locally free sheaves $E, E'$, we put
\begin{equation}
\label{wedgealpha}
\wedge_{-u} \alpha = \frac{\wedge_{-u} (E)}{\wedge_{-u} (E')},
\qquad
\wedge_{-u} (\alpha + \alpha') = \wedge_{-u} \alpha \cdot \wedge_{-u} \alpha'.
\end{equation}
We define the $K$-theoretic Euler class of $\alpha$ by
\begin{equation}
\label{eKdef}
e^K(\alpha) := \wedge_{-1}(\alpha^\vee) = \frac{e^{K}(E)}{e^{K}(E')},
\end{equation}
where $\alpha^\vee = E^\vee - E'^\vee$ is the dual of $\alpha$, provided that $e^{K}(E')$ is invertible.
When $M$ is a point, $\alpha$ is identified with a virtual $\mb T$-module, and its class in $K(\mathrm{pt}) = R$ with the equivariant character $T = \ch \alpha = \sum_{i} a_{i} - \sum_{j} b_{j}$, where $a_{i}, b_{j}$ are monomials in $t_{1}, t_{2}$.
Then we have
\begin{align}
\label{wdef}
\wedge_{-u} T = \frac{\prod_{i}(1 - u a_{i})}{\prod_{j}(1 - u b_{j})}.
\end{align}
In particular, for a $\mb T$-module, $\wedge_{-u} T$ is the generating function of the elementary symmetric polynomials in the eigenvalues $a_{i}$ of the torus action.}

{Suppose that $M$ is smooth and the fixed point set $M^{\mb T}$ is finite.
We set
\[
K_{\mathrm{loc}}(M) := K(M) \otimes_{R} \mathbb{Q}(t_{1}, t_{2}).
\]
For $y \in M^{\mb T}$, let $\iota_{y} \colon \{y\} \to M$ be the inclusion and $\mo_{y} = \iota_{y \ast} 1$.
We write $F|_{y} = \iota_{y}^{\ast} F$ for $F \in K(M)$.
By the localization theorem \cite{Thom}, the classes $\mo_{y}$ form a basis of $K_{\mathrm{loc}}(M)$ over $\mathbb{Q}(t_{1}, t_{2})$, and we have
\begin{equation}
\label{locformula}
F = \sum_{y \in M^{\mb T}} \frac{F|_{y}}{e^{K}(T_{y}M)} \, \mo_{y},
\qquad
\mo_{y}|_{y'} = \delta_{y,y'} \, e^{K}(T_{y}M).
\end{equation}
We call $\{ \mo_{y} \}_{y \in M^{\mb T}}$ the fixed point basis.
A $\mb T$-equivariant vector bundle $E$ acts on $K_{\mathrm{loc}}(M)$ by the tensor product, and it is diagonal in the fixed point basis with the eigenvalues $\ch E|_{y}$.}

{For example, let $\mc V$ be the tautological bundle on the Hilbert scheme $(\C^{2})^{[n]}$ of $n$ points on $\C^{2}$, whose fiber at $\mc I \in (\C^{2})^{[n]}$ is $\C[x_{1}, x_{2}]/\mc I$.
The $\mb T$-fixed points are the monomial ideals $\mc I_{Y}$ labeled by Young diagrams $Y$ with $|Y| = n$, and we identify the fixed point $y = \mc I_{Y}$ with the Young diagram $Y$.
The restriction of $\mc V$ to $y$ has the character $\ch \mc V|_{y} = \ch Y = \sum_{s \in Y} \chi_{s}$.
Hence we have
\begin{equation}
\label{wedgeVY}
\wedge_{-u} \mc V|_{y} = \prod_{s \in Y} (1 - u \chi_{s}).
\end{equation}
Similarly, we identify the fixed points of $M^{0}(v)$ in \eqref{Mmdef} with the super partitions $(Y,S)$ in \S \ref{subsec:fixedpoints}.
The generating series of this form for the tautological bundles $\mc V_{0}, \mc V_{1}$ on $M^{0}(v)$ are used in \S \ref{subsec:cartan} to construct the Cartan currents, which are diagonal in the fixed point basis.}

{The operators $e_{i,r}, f_{i,r}$ in \S \ref{subsec:operators} are defined by correspondences with proper projections, and act on $K(M^{0}(v))$ without the localization.
The localization is used for the fixed point basis, the matrix elements \eqref{efD}, and the currents $\Psi_{i}(z)$ in Definition \ref{defn:cartan} as rational functions of $z$.}

\subsubsection{King-Nakajima-Yoshioka quiver data}

We employ the quiver description of the moduli space of the perverse coherent sheaves on the blow-up $\widehat{\mathbb{P}}^2$,
which was developed by King \cite{King}, Nakajima and Yoshioka \cite{NY1}.
The King-Nakajima-Yoshioka quiver defined in Section \ref{sec:quiver} (see Figure \ref{blowupADHM}) is a generalization of 
the ADHM quiver (the double of the Jordan quiver). It has a pair of nodes $(V_0,V_1)$
and the framing node $W$ with dimensions $v_k:=\dim_{\C} V_k$ and $r:= \dim_{\C} W$. 
The quiver data are denoted by $X=(B_1, B_2, d, I,J)$, where $B_\alpha \in \Hom_{\C} (V_1,V_0),~d \in \Hom_{\C}(V_0, V_1)$
and $I \in \Hom_{\C} (W, V_0),~J \in \Hom_{\C} (V_1, W)$.
{We call the maps $I$ and $J$ the framing and the coframing, respectively.}
The moment map is defined by
\begin{equation}
\Hom_{\C}(V_1,V_0) \ni \mu (X) := B_1 d B_2 - B_2 d B_1 +IJ.
\end{equation}
Note that $A_\alpha := B_\alpha d \in \End_{\C}(V_0)$ and $\widetilde{A}_\alpha := d B_\alpha \in \End_{\C}(V_1)$.
The quiver data $X_0 := (A_\alpha, I, Jd)$ and $X_1 := (\widetilde{A}_\alpha, dI, J)$ give ADHM data of the Jordan quiver
with the nodes $(V_0,W)$ and $(V_1, W)$, respectively. The corresponding moment maps are $\mu(X)\cdot d$ and $d\cdot \mu(X)$. 

{
The sheaf $\mo_{C}(-m-1)$ plays a crucial role in the definition of the $m$-stability. 
In the quiver description it can be described by a representation $C_m$
of the Kronecker quiver, which is regarded as a KNY quiver data with $W=0$ \cite{NY1}:
\begin{equation}\label{Kronecker}
C_{m} \colon
\quad
(V_{0}, V_{1})=(\C^{m}, \C^{m+1}),
\quad
B_{1}=\begin{bmatrix} 1_{m} & 0 \end{bmatrix},
\quad
B_{2}=\begin{bmatrix} 0 & 1_{m} \end{bmatrix},
\quad
d=0,
\end{equation}
In particular $C_{0}$ is the simple representation
$(V_{0},V_{1})=(0,\C)$ at the vertex $1$, corresponding to
$\mo_{C}(-1)$.
}%

\subsubsection{Moduli spaces and walls}
\label{subsubsec:moduliwalls}

\begin{figure}[h]
\begin{center}
\includegraphics[trim=0.00 0.00 0.26 0.92]{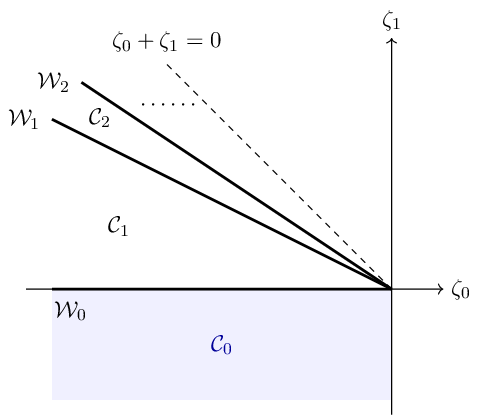}
\end{center}
\caption{The chambers $\mathcal{C}_{m}$ are separated by the walls $\mathcal{W}_m$, which
are accumulating to the line $\zeta_0+\zeta_1=0$, when $m \to \infty$.}\label{Walls}
\end{figure}

The stability parameters for the KNY quiver are denoted by $\zeta := (\zeta_1, \zeta_2) \in \R^2$. 
In the rank one case, we denote the moduli space of $\zeta$-stable representations of the KNY quiver by $M_{\zeta}(v_{k,n}) = M_{\zeta}(1,k,n)$, where 
\begin{equation}
v_{k,n} = (v_0, v_1) = \left(n+{k(k+1) \over 2}, n+{k(k-1) \over 2} \right),
\end{equation}
with $k:=v_{0} - v_{1}$, $n:={v_{0} + v_{1}-k^{2} \over 2} =v_{0} - {k(k+1) \over 2}$. 
The region $\zeta_0 < 0, \zeta_0 + \zeta_1 < 0$ in the space of stability parameters is decomposed 
into the chambers $\mathcal{C}_{m}$ separated by the walls $\mathcal{W}_m$ defined by 
\begin{equation}\label{m-chamber}
\mathcal{C}_{0}:= \lbrace \zeta_0 < 0, \zeta_1 <0 \rbrace, \quad 
\mathcal{C}_{m} := \lbrace (m-1) \zeta_0 + m \zeta_1 > 0 > m \zeta_0 + (m+1) \zeta_1 \rbrace~~(m \geq 1),
\end{equation}
and
\begin{equation}\label{wall}
\mathcal{W}_m~:~~ m \zeta_0 + (m+1) \zeta_1 =0, \quad (m \in \mb{Z}_{\geq 0}).
\end{equation}
Note that the boundary of the $m$-chamber $\mathcal{C}_{m}$ is $\mathcal{W}_{m-1}$ and $\mathcal{W}_{m}$ (see Figure \ref{Walls}).\footnote{$\mathcal{W}_{-1}~:~ \zeta_0 =0$.}

The moduli space of (framed) $m$-stable perverse coherent sheaves $(E,\Phi)$
on the blow-up $\widehat{\mathbb{P}}^2$ is denoted by $\widehat{M}^{m}(c)$,
where $c= \operatorname{ch} E$ is the homology data. 
The main result (Theorem 1.5) in \cite{NY1} tells that for $\zeta \in \mathcal{C}_{m}$ we have an isomorphism\footnote{
In this paper we indicate the moduli spaces on the perverse coherent sheaf side by putting $~\widehat{~~}~$ on $M$.}
\begin{equation}
M_{\zeta} (v) \simeq \widehat{M}^m(c). 
\end{equation}
{
For each $m \in \Z_{\ge 0}$ we fix a stability parameter $\zeta^{(m)} \in \mathcal{C}_{m}$.
Since the $\zeta$-stability does not change when $\zeta$ moves in a chamber,
we call the $\zeta^{(m)}$-stability simply the $m$-stability, and write
\begin{equation}
\label{Mmdef}
M^{m}(v) := M_{\zeta^{(m)}}(v).
\end{equation}
For a dimension vector $v = (v_{0}, v_{1})$, we also fix
$\zeta^{(\infty)}=(\zeta^{(\infty)}_{0}, \zeta^{(\infty)}_{1})$ satisfying
\begin{equation}
\label{zetainfty}
\zeta^{(\infty)}_{0} < 0, \qquad
-{\ell \over \ell+1} \zeta^{(\infty)}_{0} < \zeta^{(\infty)}_{1} < - \zeta^{(\infty)}_{0}
\end{equation}
for all positive integers $\ell \le \min \lbrace v_{0}, v_{1} \rbrace$.
We call the $\zeta^{(\infty)}$-stability the $\infty$-stability, and write $M^{\infty}(v) := M_{\zeta^{(\infty)}}(v)$.
}

\section{Quiver description of the moduli space}
\label{sec:quiver}

In this section we review the results by Nakajima-Yoshioka \cite{NY1}. 

\subsection{Stability of framed perverse coherent sheaves}

Let us consider the blow-up $p : \widehat{\mathbb{P}}^2 \longrightarrow \mathbb{P}^2$ 
of the projective plane $\mathbb{P}^2$
at $0 = [1, 0, 0]$, where $[x_0, x_1, x_2]$ denotes the homogeneous coordinates of $\mathbb{P}^2$. 
Then $\widehat{\mathbb{P}}^2$ is the closed subvariety of $\mathbb{P}^2 \times \mathbb{P}^1$ defined by
\begin{equation}
\big\{ [x_0, x_1, x_2] \times [z_1, z_2] \in \mathbb{P}^2 \times \mathbb{P}^1 \mid x_1 z_2 = x_2 z_1 \big\},
\end{equation}
and $p$ is the projection to the first factor. 
The $\mb T=(\C^{\ast})^{2}$-action on 
$\widehat{\PP}^{2}$ is defined by
\begin{equation}\label{T-action}
[x_{0}, x_{1}, x_{2}] \times [z_1,z_2] \longrightarrow [x_{0}, t_1 x_{1} , t_2 x_{2}] \times [t_1 z_1, t_2 z_2],
\end{equation}
where 
$(t_1, t_2) \in \mb T$. 
Taking $[x_{0}, y z_{1}, yz_{2}] 
\times [z_{1}, z_{2}] \in \widehat{\PP}^{2}$, 
we have two $\mb T$-equivariant coordinates
$\C^{2} \to \widehat{\PP}^{2}$ 
defined by
\begin{equation} 
	(z_{1}, y) \mapsto [1, yz_{1}, y] \times [z_{1}, 1],
	\quad
	(y, z_{2}) \mapsto [1, y, yz_{2}] \times [1, z_{2}],
\end{equation}
where the $\mb T$-action on $\C^{2}$ is defined by
$((t_1/t_2 ) z_{1}, t_2 y)$ and 
$(t_1  y, (t_2/t_1) z_{2})$.

The structure sheaf of the exceptional curve (divisor) $C := \{ y=0 \}$ is denoted by $\mathcal{O}_C$.
Let $\ell_{\infty} := \{ [0, x_1, x_2]\}$ on $\PP^2$ and 
denote its inverse image $p^{-1}(\ell_\infty)$ on $\widehat{\PP}^2$ by the same notation
$\ell_{\infty} = \lbrace x_{0}=0\rbrace$.
We set 
$F_{1}=\lbrace z_{1}=0\rbrace, 
F_{2}=\lbrace z_{2}=0\rbrace$.
We denote the structure sheaf of $\widehat{\mathbb{P}}^2$ by $\mathcal{O}$.
Let $\mathcal{O}(C)$ be the line bundle associated with the divisor $C$ and 
$\mathcal{O}(mC) := \mathcal{O}(C)^{\otimes m}$ its $m$-th
tensor product.\footnote{When $m <0$ we take the tensor product with the dual line bundle.}
Similarly $\mathcal{O}(mC + n \ell_\infty)$ means the tensor product of $\mathcal{O}(mC)$ and
the $n$-times tensor powers of the line bundle corresponding to $\ell_\infty$. 
We can twist $\mathcal{O}_C$ by the line bundle $\mathcal{O}_{\mathbb{P}^1}(n)$ over $\mathbb{P}^1 \simeq C$. 
The result is denoted by $\mathcal{O}_C(n)$. 
We have $\mathcal{O}_C \otimes \mathcal{O}(C) = \mathcal{O}_C(-1)$, since $C$ has
the self-intersection number $-1$. 

For a coherent sheaf $E$ on $\widehat{\mathbb{P}}^2 = \widehat{\mathbb{C}}^2 \cup \ell_{\infty}$, the tensor product of $E$ with $\mathcal{O}(-mC)$ is denoted by $E(-mC)$. 
When it is locally free along $\ell_\infty$, a framing is a trivialization $\Phi: E\vert_{\ell_\infty} \stackrel{\simeq}{\longrightarrow}
\mathcal{O}_{\ell_\infty}^{\oplus r}$, where $r$ is the rank of $E$. 
A {\it framed sheaf} on the blow-up is a pair $(E, \Phi)$ of a coherent sheaf on $\widehat{\PP}^2$ and a framing $\Phi$.

Let $f: Y \rightarrow X$ be a birational morphism of projective varieties. 
We assume $\mathbf{R}f_*\mathcal{O}_Y\simeq\mathcal{O}_X$ and $f$ has relative dimension at most one \cite[\S 3]{Bridge}.
The idea of the perverse coherent sheaf was introduced by Bridgeland \cite{Bridge} (See also \cite{Nagao-Nakajima})
in the context of birational geometry. 
Then the category of the perverse coherent sheaves $\operatorname{Per}(Y/X)$ is an (abelian) full subcategory 
of the derived category $D^b(\operatorname{Coh} Y)$ of coherent sheaves on $Y$. 
This gives the core of a $t$-structure of $D^b(\operatorname{Coh} Y)$. 
We have an explicit characterization of $\operatorname{Per}(Y/X)$ as follows:

\begin{lem}[\cite{Bridge}, Lemma 3.2]
An object $E$ of $D^b(\operatorname{Coh} Y)$ is perverse coherent if and only if the following 
three conditions are satisfied:
\begin{enumerate}
\item $H_i(E) =0$, unless $i=0,1$.
\item $\mathbf{R}^1f_{*}H_0(E) =0$ and $\mathbf{R}^0f_{*}H_1(E) =0$.
\item $\Hom (H_0(E), C) =0$ for any sheaf $C$ on $Y$ satisfying $\mathbf{R}f_{*}(C) =0$. 
\end{enumerate}
\end{lem}

Nakajima and Yoshioka proved that a perverse coherent sheaf satisfying the hypotheses
of \cite[(2.1)]{NY2} and semistable in the sense
of \cite[Definition~2.2]{NY2} is isomorphic to
a coherent sheaf concentrated in degree zero
\cite[Lemma~2.6(1)]{NY2}.
Hence it is enough to consider sheaves for our purposes in this paper.

\begin{defn}[\cite{NY1}]\label{def:perverse}
A framed sheaf $(E, \Phi)$ on the blow-up is called stable perverse coherent if the following conditions are satisfied;
\begin{description}
\item{(0)}
$E$ is a coherent sheaf on $\widehat{\mathbb{P}}^2$.
\item{(1)}
$\Hom (E(-C), \mathcal{O}_C) =0$.
\item{(2)}
$\Hom (\mathcal{O}_C, E) =0$.
\item{(3)}
$E$ is torsion free outside $C$. 
\end{description}
\end{defn}

In Definition \ref{def:perverse} the condition (2) is equivalent to the torsion freeness of $p_*(E)$ on $p(C)$
(see the proof of Lemma 6.1 in \cite{NY1}).
In fact, for the skyscraper sheaf $\mathbb{C}_0$ at $[1:0:0]$, we have
$\Hom (\mathcal{O}_C, E) = \Hom (p^{*}(\mathbb{C}_0), E) = \Hom (\mathbb{C}_0, p_{*}(E))=0$
by the condition (2). Hence the conditions (2) and (3) are combined to the condition that $p_*(E)$ is torsion free.
We can consider a more general stability condition depending on $m \in \mathbb{Z}_{\geq 0}$. 

\begin{defn}[\cite{NY1}, \cite{NY3}]
\label{m-stablity}
A framed coherent sheaf $(E, \Phi)$ on the blow-up is called $m$-stable for $m \geq 0$, 
if $E(-mC) = E \otimes \mathcal{O}(-mC)$ is stable perverse coherent.
\end{defn}

Following \cite{NY1}, we introduce the moduli space of $m$-stable framed perverse coherent sheaves on $\widehat{\PP}^{2}$. 
{Let us fix a homological data $c = (r,c_1, \mathrm{ch}_2 = \frac{1}{2}(c_1^2 -2 c_2)) \in H^{0}(\widehat{\mathbb{P}}^2) 
\oplus H^{2}(\widehat{\mathbb{P}}^2) \oplus  H^{4}(\widehat{\mathbb{P}}^2)$.} 
We denote the moduli space {of} $m$-stable framed sheaves $(E, \Phi)$ with $\mathrm{ch}(E) =c$ by $\widehat{M}^m(c)$. 
From Definition \ref{m-stablity}, we have an obvious isomorphism
\begin{eqnarray}
\label{isomr}
\widehat{M}^{m}(c) \cong \widehat{M}^{m-k}(c'),
\quad
(E, \Phi) \mapsto (E(-kC), \Phi (-kC))
\end{eqnarray}
{for $0 \le k \le m$,} where $E(-kC)=E \otimes \mo(-kC)$,
$\Phi(-kC)=\Phi \otimes 
\id_{\mo(-kC)}$, and $c'=c \cdot \exp(\ch (\mo(-k C)))$.
We also denote by $\widehat{M}^{\infty}(r,k,n)$ the moduli space of   
framed torsion-free sheaves on $\widehat{\PP}^{2}$ with 
{rank $r$, $c_{1}=-k [C]$ and $c_{2}=n$.}
By \cite[Proposition~7.1]{NY1}, for fixed $r, k$ and $n$
and all sufficiently large $m$, the moduli space
$\widehat{M}^{m}(r,k,n)$ is naturally isomorphic to
the moduli space $\widehat{M}^{\infty}(r,k,n)$ of framed
torsion-free sheaves on $\widehat{\PP}^{2}$.
Taking {large enough} $m$, the isomorphism \eqref{isomr} induces an isomorphism
$\widehat{M}^{\infty}(c) \cong \widehat{M}^{\infty}(c')$.

{When $r=1$, the moduli space
$\widehat{M}^{\infty}(1,0,n)$ is identical to the Hilbert
scheme $(\widehat{\C}^{2})^{[n]}$ of $n$ points on $\widehat{\C}^{2}$,}
and \eqref{isomr} gives an isomorphism
\begin{eqnarray}
\label{isom}
\widehat{M}^{m}(1,k,n) \cong \widehat{M}^{m-k}(1,0,n),
\quad
(E, \Phi) \mapsto (E(-kC), \Phi (-kC))
\end{eqnarray}
{for $0 \le k \le m$.}
This induces an isomorphism
$\widehat{M}^{\infty}(1,k,n) \cong \widehat{M}^{\infty}(1,0,n)$
and we have 
\[
\widehat{M}^{\infty}(1,k,n)=
 \lbrace \mc I(-kC) \mid  \mc I \in (\widehat{\C}^{2})^{[n]} \rbrace.
\] 

\subsection{King-Nakajima-Yoshioka quiver}
\label{subsec:adhm1}

\begin{figure}[h]
\begin{center}
\includegraphics[trim=52.00 12.00 39.19 1.37]{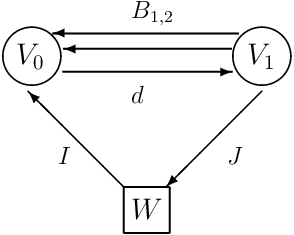}
%
\end{center}
\caption{Quiver for the framed sheaves on the blow-up.}
\label{blowupADHM}
\end{figure}

We consider the rank one case, unless otherwise stated. 
Following \cite[\S 1]{NY1}, let us introduce the quiver $Q$ (See Figure \ref{blowupADHM}),
which we call the King-Nakajima-Yoshioka (KNY) quiver;\footnote{
The moduli spaces $M_{\zeta}(v)$ are closely related to the Cherkis bow varieties
for the bow diagram on a circle with one triangle part and one two-way part,
which deal with the same linear data $(B_{1}, B_{2}, d, I, J)$ under a stronger stability condition;
see \cite[Remark 2.3]{NTbow}.}

{We denote a representation of the KNY quiver by $X=(B_1, B_2, d, I,J)$ and call it simply (KNY) quiver data.}
We set $(v_{0},v_{1}) = (\dim V_{0}, \dim V_{1})$ {and} $r = \dim W$
for vector spaces $V_0, V_1, W$.
{When $r=1$, we define} $k:=v_{0} - v_{1}$, $n:=\frac{1}{2}\left(v_{0} + v_{1}- k^2 \right)$ {and set}
\begin{equation}
v_{k,n} = \left( 
n+{k(k+1) \over 2}, n+{k(k-1) \over 2}
\right) =(v_{0}, v_{1}).
\end{equation}
Introducing stability parameters $(\zeta_0, \zeta_1) \in \mathbb{R}^2$, we can define
the $\zeta$-stability condition for a representation of the KNY quiver.
\begin{defn}[\cite{NY1}]
Suppose $\dim W =r \neq 0$. $X=(B_1, B_2, d, I,J)$ is $\zeta$-semistable, if the following 
conditions are satisfied: 
\begin{itemize}
\item $\mathbf{(S1)}$
For subspaces $S_0 \subset V_0$ and $S_1 \subset V_1$ such that $B_\alpha(S_1) \subset S_0,
d(S_0) \subset S_1$ and $\operatorname{Ker} J \supset S_1$, 
we have $\zeta_0 \dim S_0 + \zeta_1 \dim S_1 \leq 0$.
\item $\mathbf{(S2)}$
For subspaces $T_0 \subset V_0$ and $T_1 \subset V_1$ such that $B_\alpha(T_1) \subset T_0,
d(T_0) \subset T_1$ and $\operatorname{Im} I \subset T_0$, 
we have $ \zeta_0 \operatorname{codim} T_0 + \zeta_1  \operatorname{codim} T_1  \geq 0$.
\end{itemize}
$X=(B_1, B_2, d, I,J)$ is $\zeta$-stable, if the inequalities are strict, unless $(S_0, S_1) = (0,0)$ and $(T_0, T_1) = (V_0,V_1)$, respectively. 
\end{defn}

The $\zeta$-stability condition is a generalization of King's stability condition for locally free sheaves on the blow-up.

\begin{defn}[\cite{King}]
To obtain an ADHM type description of a framed moduli space of locally free sheaves
on the blow-up, we impose the following stability due to A. King:
\begin{itemize}
\item 
With the same assumption as $\mathbf{(S1)}$, we have
$\dim S_0 > \dim S_1$ or $S_0=S_1=0$. 
\item 
With the same assumption as $\mathbf{(S2)}$, 
we have
$\operatorname{codim} T_1 > \operatorname{codim} T_0$ or $(T_0, T_1)=(V_0, V_1)$. 
\end{itemize}
\end{defn}
Note that when $\zeta_0 + \zeta_1 =0$ and $\zeta_0 < 0$, the $\zeta$-stability is nothing but the stability condition due to King.

\begin{rem}
If we take $T_1 = V_1$ in the condition $\mathbf{(S2)}$, then $\operatorname{codim} T_1=0$.
In this case the condition $\mathbf{(S2)}$ reads if $\operatorname{Im} B_\alpha \subset T_0$ and
$\operatorname{Im} I \subset T_0$, then $T_0=V_0$. In particular $V_0 = \operatorname{Im} B_1 + \operatorname{Im} B_2 + \operatorname{Im} I$. 
\end{rem}

{We focus on the case where $r=1$, and} 
define the moduli space of the $\zeta$-stable representation $X=(B_1, B_2, d, I,J)$ of the KNY quiver by
\begin{equation}
M_{\zeta} (v) := \Big\{ (B_1, B_2, d,  I,J) \mid \mu_{\mathbb{C}} = 0,~ \hbox{$\zeta$-stability}  \Big\} 
/ \mathrm{GL}(V_0) \times \mathrm{GL}(V_1),
\end{equation}
where {$v=(v_0,v_1)=(\dim V_0, \dim V_1)$, and}
\begin{equation}
 \mu_{\mathbb{C}} = B_1 d B_2 - B_2 dB_1 + IJ.
\end{equation}
Then the main result of \cite{NY1} is 
\begin{thm}[\cite{NY1}, Theorem 1.5]\label{NY1-main}
Fix $m \in \mathbb{Z}_{\geq 0}$ and assume 
\begin{equation}\label{chamber}
\zeta_0 < 0, \qquad 0 < -(m \zeta_0 + (m+1) \zeta_1) {\ll} 1.
\end{equation}
Then the moduli space {$M_{\zeta} (v_{k,n})$} is isomorphic to 
the moduli space {$\widehat{M}^m(1,k,n)$} of $m$-stable perverse coherent sheaves on $\widehat{\mathbb{P}}^2$.
\end{thm}

{By \cite[\S 4.3]{NY1} the $\zeta$-stability does not change when $\zeta$ moves in a chamber.
In \eqref{chamber} the symbol $\ll 1$ means that $-(m \zeta_0 + (m+1) \zeta_1)$ is sufficiently small, that is,
$\zeta$ is above the wall $\mathcal{W}_{m-1}$ and does not cross the wall $\mathcal{W}_{m}$ in \eqref{wall}.
Thus the parameters $\zeta$ in \eqref{chamber} belong to the chamber $\mathcal{C}_{m}$ in \eqref{m-chamber}, just below the wall $\mathcal{W}_{m}$.}
{The domain $\zeta_0 + \zeta_1 <0, \zeta_0 <0$ of stability parameters of our interest
is decomposed into the chambers $\mathcal{C}_{m}$ separated by the walls $\mathcal{W}_{m}$ for $m \in \Z_{\ge 0}$.}

In the $0$-chamber $\mathcal{C}_{0}$, the first condition of $\zeta$-stability becomes trivial 
and the second condition is satisfied if and only if $(T_0, T_1) = (V_0, V_1)$.
In particular, since $T_0 := \Img B_1 + \Img B_2 + \Img I$ 
and $T_1 := \Img d$ satisfy the assumption of $\mathbf{(S2)}$, the $\zeta$-stability in the $0$-chamber 
implies $V_0 = \Img B_1 + \Img B_2 + \Img I$ and $V_1= \Img d$. 

\begin{lem}
\label{lem:infty}
All stability parameters $\zeta^{(m)}$ 
satisfying $m > \min \lbrace 
v_{0}, v_{1} \rbrace$
give equivalent stability conditions
for $Q$-representations on $V_{0} \oplus V_{1}$ {with the framing node $W$}.
\end{lem}
\proof
In the region $\zeta_{0}<0, 
\zeta_{1}< - \zeta_{0}$, 
all the walls are defined by dimension vectors $(\ell, \ell-1)$ 
with $\ell \le \min \lbrace v_{0}, v_{1} \rbrace$ by \cite{NY1}.
Hence all the stability 
parameters $\zeta^{(m)}$
satisfying 
$m > \min \lbrace v_{0}, v_{1} 
\rbrace$ lie in the single chamber.
\endproof
%
Recall the stability parameters $\zeta^{(m)}$, $\zeta^{(\infty)}$ and the moduli spaces
$M^{m}(v)$, $M^{\infty}(v)$ of $m$-stable and $\infty$-stable representations in \S \ref{subsubsec:moduliwalls}.
By Lemma \ref{lem:infty}, we have $M^{\infty}(v) = M^{m}(v)$ for $m > \min \lbrace v_{0}, v_{1} \rbrace$.

By Theorem \ref{NY1-main}, $M^{m}(v_{k,n})$ is isomorphic to the moduli space $\widehat{M}^{m}(1,k,n)$ of
$m$-stable framed perverse coherent sheaves on $\widehat{\PP}^{2}$ with $c_{1}=-k [C]$ and $c_{2}=n$.
Hence $M^{\infty}(v_{k,n})$ is isomorphic to the moduli space $\widehat{M}^{\infty}(1,k,n)$ of framed
torsion-free sheaves on $\widehat{\PP}^{2}$ as remarked in the previous subsection.



\subsection{Three term complex for the quiver data (KNY complex)}
\label{subsec:deformation-complex}

Associated with the construction of the moduli space by the GIT quotient is the following three-term complex;
\begin{defn}
For KNY quiver data $X$ and $Y$, we define the following complex $C^{\bullet}(X,Y)$;
\begin{equation}\label{3-term}
C^0(X,Y) \overset{\sigma}{\longrightarrow} C^1(X,Y) \overset{\tau}{\longrightarrow} C^2(X,Y),
\end{equation}
where
\begin{align*}
C^0(X,Y) &:= \Hom(V_0^{X}, V_0^{Y}) \oplus \Hom(V_1^{X}, V_1^{Y}), \\
C^1(X,Y) &:= \Hom (V_1^{X}, V_0^{Y})^{\oplus 2} \oplus \Hom(V_0^{X}, V_1^{Y}) \oplus \Hom (W^{X}, V_0^{Y}) \oplus \Hom(V_1^{X}, W^{Y}), \\
C^2(X,Y) &:= \Hom(V_1^{X}, V_0^{Y}).
\end{align*}
Since \eqref{3-term} comes from the KNY quiver, we call it the KNY complex. The maps $\sigma$ and $\tau$ are defined by
\begin{align*}
\sigma(\xi_0, \xi_1) &:= \Big(\xi_0 B_1^{X} - B_1^{Y} \xi_1, \xi_0 B_2^{X} - B_2^{Y} \xi_1, \xi_1 d^{X} - d^{Y} \xi_0, \xi_0 I^{X}, - J^{Y} \xi_1 \Big) \\
\tau(\widetilde{B}_1, \widetilde{B}_2, \widetilde{d}, \widetilde{I}, \widetilde{J}) 
&:= (B_1^{Y}d^{Y} \widetilde{B}_2 + B_1^{Y}\widetilde{d} B_2^{X} + \widetilde{B}_1 d^{X} B_2^{Y}) - (B_1 \leftrightarrow B_2) + I^{Y} \widetilde{J} + \widetilde{I} J^{X}.
\end{align*}
\end{defn}
Note that each term of the complex comes from gauge symmetry, linear maps and moment maps, respectively. 

\begin{defn}\label{def:quiver-Hom}
Let $X=(B_1, B_2, d, I,J)$ and $X'=(B_1', B_2', d', I',J')$ be KNY quiver data.
We define the space of homomorphisms between two data by
$$
\Hom(X, X') := \{ (\xi_0, \xi_1, b_{WW'}) \mid \xi_0 \in \Hom(V_0, V_0'),
\xi_1 \in \Hom(V_1, V_1'), b_{WW'} \in \Hom(W,W') \},
$$
where $(\xi_0, \xi_1, b_{WW'})$ satisfy
\begin{align*}
& \xi_0 B_\alpha = B_\alpha' \xi_1, \qquad  \xi_1 d = d' \xi_0, \\
& \xi_0 I = I' b_{WW'}, \qquad b_{WW'} J = J' \xi_1.
\end{align*}
\end{defn}

\begin{prop}\label{Ext-formula}
From the KNY complex \eqref{3-term} we can compute
$$
\Hom(X,Y) \simeq \Ker \sigma, \qquad \Ext^1(X,Y) \simeq \Ker \tau / \Img \sigma, \qquad \Ext^2(X,Y) \simeq \Coker \tau.
$$
\end{prop}

\begin{proof}
Since this is a standard result, we only provide a proof of $\Ext^1(X,Y) \simeq \Ker \tau / \Img \sigma$. 
For an extension $0 \longrightarrow Y \longrightarrow Z \longrightarrow X \longrightarrow 0$,
we choose a splitting $V_k^Z \sim V_k^Y \oplus V_k^X~(k=0,1)$ and $W^Z \simeq W^Y \oplus W^X$. 
Since $Y$ is a subrepresentation the quiver data of $Z$ are (upper) triangular;
\begin{equation}
B_\alpha^Z = 
\left[
\begin{array}{cc}
B_\alpha^Y & \tilde{B}_\alpha \\
0 & B_\alpha^X
\end{array}
\right], \quad
d^Z =
\left[
\begin{array}{cc}
d^Y & \tilde{d} \\
0 & d^X
\end{array}
\right], 
\quad
I^Z =
\left[
\begin{array}{cc}
I^Y & \tilde{I} \\
0 & I^X
\end{array}
\right], 
\quad
J^Z = 
\left[
\begin{array}{cc}
J^Y & \tilde{J} \\
0 & J^X
\end{array}
\right], 
\end{equation} 
Note that the off-diagonal blocks $(\tilde{B}_1,\tilde{B}_2, \tilde{d}, \tilde{I}, \tilde{J})$ are elements in $C^1$. 
In the decomposition of the condition $\mu^Z=0$, the diagonal components $\mu^X=\mu^Y=0$ are automatically satisfied. 
The off-diagonal $(Y,X)$ component gives the condition $\tau=0$. 
A change of the splitting is described by $\xi = (\xi_0, \xi_1) \in C^0(X,Y)$ and it causes a shift $\sigma(\xi)$ of 
the off-diagonal component. Hence, the equivalence class of the extension is $\Ker \tau / \Img \sigma$.
\end{proof}

When we compute the dimension of $\Ext^1(X,Y)$ from the Euler character 
\begin{equation}
\chi(X,Y) := \sum_{k} (-1)^k \dim \Ext^k(X,Y)
= \dim C^0(X,Y) - \dim C^1(X,Y) + \dim C^2(X,Y)
\end{equation}
of the KNY complex, $\Ext^2(X,Y)$ gives an obstruction. 
To show its vanishing, we can use the Serre duality between $\Ext^2$ and $\Hom$;
\begin{lem}
For $m \geq 0$, we have
\begin{align*}
\Ext^2 (C_m, X)^\vee &\simeq \Hom(X, C_{m+1}), \\
\Ext^2(X, C_m)^\vee &\simeq \Hom(C_{m-1}, X)~(m \geq 1), \qquad \Ext^2(X, C_0) =0.
\end{align*}
\end{lem}

\subsection{Wall-crossing diagram for general $k$}
\label{subsec:wcgeneral}

By taking the tensor product with $\mo_{\widehat{\PP}^{2}}(-m C)$, we have an isomorphism
\begin{align}
\label{tensor}
M^{m}(v_{k,n}) \cong
\widehat{M}^{m}(1,k,n) \cong 
\widehat{M}^{0} (1,k+m,n) \cong 
M^{0} \left( v_{k+m,n} \right).
\end{align}
In particular, we have
\begin{align}
\label{0n}
M^{\infty}(v_{0,n}) =
M^{n}(v_{0,n}) \cong M^{0} 
\left( v_{n,n} \right).
\end{align}
Hence for $m \ge n -k$, we have 
$M^{m}(v_{k,n})=M^{\infty}(v_{k,n})$
in general.

We have a wall-crossing diagram:

\begin{figure}[h]
\[\raisebox{-91.265pt}{\includegraphics[trim=0.00 0.00 0.57 0.99]{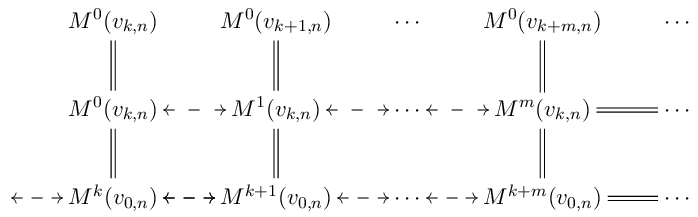}}
\]
\caption{
The vertical equalities are the isomorphisms by the twist operation.
The horizontal arrows are birational morphisms (see Proposition \ref{prop:wallW_m}).}
\label{crossing-diagram}
\end{figure}

Let $\zeta^{\pm}$ be parameters on the two sides of the wall $\mathcal{W}_{m}$ and
$\zeta^{0} \in \mathcal{W}_{m}$ generic. Let $\overline{M}(v)$ denote the moduli space of
$\zeta^{0}$-semistable representations.
{Note that $\overline{M}(v)$ is not a moduli space of stable representations as in \eqref{Mmdef}, but the GIT quotient,
whose points correspond to the $S$-equivalence classes of $\zeta^{0}$-semistable representations.}
If $M^{m}(v)$ or $M^{m+1}(v)$ is nonempty,
there is a diagram of projective birational morphisms
\begin{align}
\label{flip}
\xymatrix{
M^{m}(v) \ar[rd]_{\ \xi_{-}\ }  & & \ar[ld]^{\ \xi_{+}\ } M^{m+1}(v)
\\
&\overline{M}(v)&
}
\end{align}
by the variation of GIT quotients \cite{Th, DH} (see also \cite[\S 3]{NY2}).
The morphisms $\xi_{\pm}$ are isomorphisms over the $\zeta^{0}$-stable locus
{where $\Hom(C_{m}, X) = 0$,}
hence we have a birational map $M^{m}(v) \dashrightarrow M^{m+1}(v)$.

\begin{prop}
\label{prop:wallW_m}
The morphism $\xi_{+}$ (resp.\ $\xi_{-}$) is an isomorphism if and only if
$\Hom(X, C_{m}) = 0$ for all $X \in M^{m+1}(v)$
(resp.\ $\Hom(C_{m}, X) = 0$ for all $X \in M^{m}(v)$).
\end{prop}

\begin{proof}
The complements of the $\zeta^{0}$-stable locus
are the Brill--Noether loci $\{\Hom(C_{m}, X) \neq 0\}$ and
$\{\Hom(X, C_{m}) \neq 0\}$ (\cite[Prop.~3.15]{NY2}, Proposition \ref{prop:quiver315}).
These are nowhere dense by the dimension count of \eqref{bnstrat}, \eqref{bnstrat2}
and \S\ref{subsec:corrdiagram}, which gives the assertion.
\end{proof}

\begin{figure}[h]
\begin{center}
\includegraphics[trim=0.00 0.00 0.44 0.83]{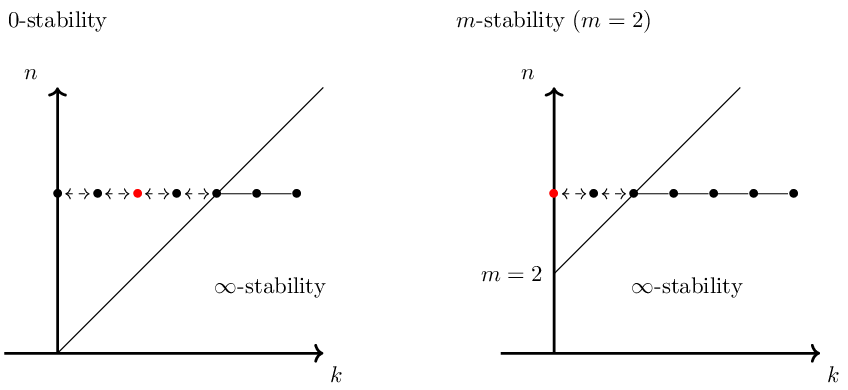}
\end{center}
\caption{
{Dashed arrows} denote the birational maps of Proposition \ref{prop:wallW_m} and straight lines denote isomorphisms.}
\label{fig:wcdiagram}
\end{figure}

\begin{rem}
The dashed arrows of Figure \ref{fig:wcdiagram} are those birational maps induced by \eqref{flip}, 
and the straight lines, being the case of Lemma \ref{lem:infty},
are isomorphisms by Proposition \ref{prop:wallW_m}. 
For $v = v_{0,1}$ and $m = 0$, 
the map $\xi_-$ is an isomorphism, and the map $\xi_{+}$ is the blow-up 
$\widehat{\C}^{2} \to \C^{2}$,\footnote{The $\zeta^{0}$-stable locus is $\C^{2} \setminus \{(0,0)\}$.}
(see the example in \S \ref{subsec:wcexample}).
\end{rem}

By Lemma \ref{lem:infty}, 
we have $M^{m}(v_{0,n}) \cong 
\widehat{M}^{\infty}(1,0,n)$ 
for any $m\ge n$, and 
\[
\widehat{M}^{ \infty} \left(1,k,n \right)
\cong 
M^{n+{k(k-1) \over 2}} \left(v_{k,n} \right)
=M^{0} \left(v_{n,n+{k(k+1) \over 2}} \right).
\]

\begin{prop}
\label{prop:kgen}
For $k \ge n \ge 0$, we have an isomorphism
$M^{0}(v_{k,n}) \cong \widehat{M}^{\infty}(1,0,n)$.
\end{prop}
\proof
By \eqref{tensor} and 
Lemma \ref{lem:infty},
we have
\[
M^{0}(v_{k,n}) \cong M^{k}(v_{0,n})
\cong \widehat{M}^{\infty}(1,0,n).
\]
This gives the assertion.
\endproof

\subsubsection{Example of the wall-crossing diagram}
\label{subsec:wcexample}

{We illustrate the diagram \eqref{flip} for $v = v_{0,1} = (1,1)$ and $m = 0$, that is, for the wall $\mathcal{W}_{0}$.
In this case we have $M^{0}(v) \cong \widehat{M}^{0}(1,0,1) = \C^{2}$ and $M^{1}(v) \cong \widehat{M}^{1}(1,0,1) = \widehat{\C}^{2}$.
The morphism $\xi_{-}$ is an isomorphism, so that $\overline{M}(v) = \C^{2}$, and $\xi_{+}$ is the blow-up $\widehat{\C}^{2} \to \C^{2}$.
The $\zeta^{0}$-stable locus is $\C^{2} \setminus \lbrace (0,0) \rbrace$, and the origin is the $S$-equivalence class 
of the $\zeta^{0}$-semistable representations which are not $\zeta^{0}$-stable.
Below we describe the sheaves over the origin.}

We take the ideal sheaf $\mc I_{P}$ of a point $P$ on 
the exceptional curve $C=\lbrace u=0\rbrace$.
This ideal $\mc I_{P}$ belongs to
$\widehat{M}^{1}(1,0,1)=
\widehat{\C}^{2}$. 
We have the following 
exact sequences
\begin{align*}
\xymatrix{
0 \ar[r] & \mc I_{P} \ar[r] \ar[d]& \mo_{\widehat{\C}^{2}} \ar[d] 
\ar[r] & 
\mo_{P} \ar[r] & 0 \\
0 \ar[r] & \mo_{C}(-1) \ar[r] & \mo_{C} \ar[r] & 
\mo_{P} \ar@{=}[u] \ar[r] & 0 \\
}
\end{align*}
and 
\[
0 \to \mo_{\widehat{\C}^{2}}(-C) 
\to \mc I_{P} \to \mo_{C}(-1)
\to 0. 
\]
On the other hand, 
we have a non-trivial extension class
in
$\Ext^{1}(\mo_{\widehat{\C}^{2}}(-C),  \mo_{C})=H^{1}(\mo_{C}(-2))=\C$. 
Taking the corresponding 
exact sequence
\[
0 \to  \mo_{C}(-1)
\to E_{0} \to 
\mo_{\widehat{\C}^{2}}(-C)
\to 0,
\]
we get a perverse coherent 
sheaf $E_{0} \in \widehat{M}^{0}
(1,0,1)=\C^{2}$.
In fact, 
by $\Hom(\mo_{C}, \mo_{\widehat{\C}^{2}}
(-C))=0$ and non-splitness of the
exact sequence, we have 
$\Hom(\mo_{C}, E_{0} )=0$ and 
$\Hom(E_{0}, \mo_{C}(-1) )=0$.
Hence $E_{0}$ is a $0$-stable perverse coherent sheaf uniquely determined
by the extension class, and 
the torsion part of $E_{0}$ is 
$\mo_{C}(-1)$.\footnote{Recall that it is not torsion free on $C$.}

\section{Super partitions and torus fixed points in the zero-chamber}
\label{sec:superpartition}

\subsection{Super partitions}
\label{subsec:superpartitions}

\newcommand{\sqbox}[2]{\draw[ thick,fill=white] (#1-0.5,#2-0.5) -- (#1-0.5,#2+0.5) -- (#1+0.5,#2+0.5) -- (#1+0.5,#2-0.5) -- (#1-0.5,#2-0.5);}
\newcommand{\trbox}[2]{\draw[ thick,fill=gray] (#1-0.5,#2-0.5) -- (#1-0.5,#2+0.5) -- (#1+0.5,#2+0.5) -- (#1-0.5,#2-0.5);}
\newcommand{\syb}[2]{\ifnum#2>0 \foreach \syi in {1,...,#2}{\sqbox{\syi-1}{#1}}\fi}
\newcommand{\syt}[2]{\syb{#1}{#2}\trbox{#2}{#1}}

%
\renewcommand{\sqbox}[2]{%
\fill[white] (#1-0.5,#2-0.5) -- (#1-0.5,#2+0.5) -- (#1+0.5,#2+0.5) -- cycle;
\fill[black] (#1-0.5,#2-0.5) -- (#1+0.5,#2-0.5) -- (#1+0.5,#2+0.5) -- cycle;
\draw[thick] (#1-0.5,#2-0.5) -- (#1-0.5,#2+0.5) -- (#1+0.5,#2+0.5) -- (#1+0.5,#2-0.5) -- cycle;
\draw[thick] (#1-0.5,#2-0.5) -- (#1+0.5,#2+0.5);}
\renewcommand{\trbox}[2]{\draw[thick,fill=white] (#1-0.5,#2-0.5) -- (#1-0.5,#2+0.5) -- (#1+0.5,#2+0.5) -- (#1-0.5,#2-0.5);}

\begin{figure}[h]
\begin{center}
\raisebox{-63.892pt}{\includegraphics[trim=0.00 0.00 1.17 1.35]{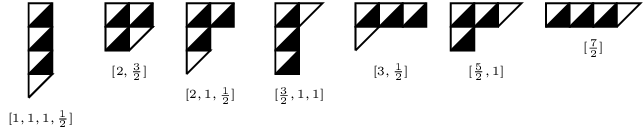}}
\end{center}
\caption{
Following \cite{Galakhov:2024cry,Galakhov:2024zqn} and \cite{FHK}, 
we depict each super partition with $(n,k)=(3,1)$ by
its super Young diagram: an integer entry is a row of full boxes,
while a half-integer entry $p+\tfrac12$ is a row of $p$ full boxes
ending on a (white) triangle.
Here each full box is split along its bottom-left--top-right diagonal,
with the upper-left triangle white and the lower-right triangle black.
}\label{Fig:superpartition}
\end{figure}

We first review the definitions of super partition and super Young diagram following \cite{Galakhov:2024cry,Galakhov:2024zqn}
 (see also \cite{Blondeau-Fournier:2011sft,Blondeau-Fournier:2012exj}) and settle the notations. 
A super partition is a generalization of a partition, where the set of integers $\mathbb{Z}$ is replaced by
the set of half-integers $\mathbb{Z}/2$. Namely, it is a non-increasing sequence of non-negative elements in $\mathbb{Z}/2$;
\begin{equation}
\Lambda_1 \geq \Lambda_2 \geq \ldots \geq \Lambda_i \geq  \ldots \geq \Lambda_{\ell(\Lambda)}, \qquad \Lambda_i \in \mathbb{Z}_{> 0}/2,
\end{equation}
where $\ell(\Lambda)$ is the number of non-zero components in $\Lambda$.\footnote{In this paper we use the notation $\Lambda$
for a super partition to distinguish it from the (ordinary) partition, which will be denoted by $\lambda$.}
We introduce a natural $\mathbb{Z}_2$ grading 
of $\mathbb{Z}/2$ such that integral elements are even and non-integral elements are odd. 
We require that if $\Lambda_k$ is odd, the inequality is strict $\Lambda_{k-1} > \Lambda_k > \Lambda_{k+1}$. 
We denote $|\Lambda| = \displaystyle{\sum_{i=1}^{\ell(\Lambda)}} \Lambda_i$ and call it the level of $\Lambda$. 
As in the case of partitions it is convenient to identify a super partition with the super Young diagram,
which consists of full boxes split into two triangles and upper left (white) triangles
 (See Figure \ref{Fig:superpartition}).\footnote{In \cite{Blondeau-Fournier:2011sft}
and \cite{Blondeau-Fournier:2012exj} it is represented by a circle.}

\vspace{5mm}

If the component $\Lambda_k$ of a super partition is even (bosonic) or odd (fermionic), 
we call the corresponding row of the super Young diagram even or odd, accordingly. 
If a row is even, the {rightmost entry} of the row is a full box and if it is odd, the {rightmost entry} of the row is an upper triangle. 
It is convenient to think of a full box as a combination of an upper triangle and a lower triangle. 
One can express a super partition $\Lambda$ by a pair $(\lambda, \barsigma)$, where $\lambda$ is a partition
and $\barsigma = (\sigma_i),~ \sigma_i \in \{0, 1\}$. The components of $\Lambda$ are given by
\begin{equation}
\Lambda_ i = \lambda_i - \frac{1}{2} \sigma_i.
\end{equation}
The $k$-th row is bosonic (even) or fermionic (odd) according to $\sigma_k = 0$ or $\sigma_k =1$. 

\begin{figure}[h]
$$
\raisebox{-37.230pt}{\includegraphics[trim=0.00 0.00 0.79 0.75]{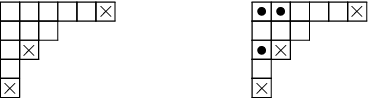}}
$$
\caption{Left diagram: Super partition $\Lambda = (\frac{11}{2}, 3, \frac{3}{2}, 1, \frac{1}{2})$ 
as a pair of a Young diagram $Y$ and the set of marked boxes $S$. 
The marked boxes are counted as $\frac{1}{2}$. The fermion number of $\Lambda$ is $3$ and 
for each row and each column the number of marked boxes is at most one. \\
Right diagram: For each pair of marked boxes we associate a box with $\bullet$. 
The irrelevant boxes are boxes with $\times$ or $\bullet$. The number of irrelevant boxes is
$3 + \frac{3\cdot 2}{2}= 6$.}\label{super-Young}
\end{figure}

There is yet another way of representing super partitions, which was employed to identify 
the fixed points of the torus action on the moduli space of perverse coherent sheaves 
on the blow-up of $\mathbb{P}^2$ in \cite{NY2}.
This is a generalization of the fact that the fixed points of the torus action on the moduli space of framed instantons 
on $\mathbb{P}^2$ are labelled by $r$-tuples of Young diagrams.
In \cite{NY2} the fixed points are labeled by pairs $(Y,S)$ of Young diagrams $Y$ 
and a subset $S$ of removable boxes in $Y$. We call a box in $S$ marked. 
In each row of $Y$ the rightmost box $\mathsf{s}= (k, \lambda_k)$ is removable, if $\lambda_{k-1} \geq \lambda_k > \lambda_{k+1}$. 
When $\mathsf{s}$ is marked, or $\mathsf{s} \in S$, we replace $\lambda_k$ by $\lambda_k -\frac{1}{2}$ to obtain a super partition. 
Then we have $\lambda_{k-1} > \lambda_k -\frac{1}{2} > \lambda_{k+1}$ and  the $k$-th row is regarded as fermionic.
Conversely given a super partition $\Lambda$ we obtain the partition for $Y$ by $\lambda_k \to \lambda_k + \frac{1}{2}$ 
for each fermionic row, namely we replace all the upper half-triangles by the full boxes. 
We put a marking $\times$ in the boxes obtained in this way (see Figure \ref{super-Young}).
Let $k=|S|$, then the super partition $(Y,S)$ has $k$ fermionic rows and $k$ fermionic columns.
For this reason, we call $k$ the fermionic number of the super partition. 
For a pair of two marked boxes $\mathsf{s} \neq \mathsf{s}'$, 
we associate an irrelevant box in $Y$, which is represented by a box with $\bullet$ in Figure \ref{super-Young}.
Namely two end points of the hook of the irrelevant box are given two marked points.
There are $\frac{1}{2}k(k-1)$ such boxes. We will include the marked points to the set of irrelevant boxes of $(Y,S)$
and define the set of relevant boxes as the complement of the set of irrelevant boxes. 
Note that the number of the relevant boxes is $|Y|- \frac{1}{2}k(k+1)$. 
In the following we use the notation $\Lambda$ for the super partition and $(Y,S)$ for the Young diagram $Y$ 
with the set $S$ of marked points in an interchangeable manner. 

\subsection{ADHM data from KNY quiver data}

We can obtain a stable ADHM data from a $\zeta$-stable representation of the KNY quiver.

\begin{lem}\label{d-surj}
In the $0$-chamber $\zeta_0<0, \zeta_1 <0$, 
$d$ in a $\zeta$-stable representation $X=(B_1,B_2, d, I, J)$ is a surjection. 
\end{lem}
\begin{proof}
In the $0$-chamber the first stability condition is trivial. 
By choosing $(T_0, T_1) = (V_0, \operatorname{Im} d)$ in the second stability condition, we obtain $\zeta_1 \operatorname{codim} (\operatorname{Im} d )\geq 0$,
which implies $d$ is surjective. \end{proof}

\begin{prop}\label{toADHM}
Let $X=(B_1,B_2, d, I, J)$ be a $\zeta$-stable representation of the {KNY} quiver in the $0$-chamber. 
Then,
\begin{enumerate}
\item~
$A =(A_1,A_2, I_A, J_A) := (B_1d, B_2d, I, Jd) $
gives a stable ADHM {data} on $V_0$.
\item
$K:= \operatorname{Ker} d \subset V_0$ satisfies 
$K \subset  \operatorname{Ker} A_1 \cap  \operatorname{Ker} A_2 \cap  \operatorname{Ker} J_A$ and $\dim K= v_0 - v_1$. 
\end{enumerate}
and we have an isomorphism
$$
\begin{aligned}
\widehat{M}^{0}(c) \simeq \{ (A,K) \mid {} & \hbox{A: stable ADHM data on $V_0$},~{K \subset \operatorname{Ker} A_1 \cap \operatorname{Ker} A_2 \cap \operatorname{Ker} J_A},\\
& \dim K = v_0 - v_1 \} / \mathrm{GL}(V_0).
\end{aligned}
$$
In particular, when $v_0=v_1$, $K=0$ and $\widehat{M}^{0}(c)$ is isomorphic to the framed moduli space $M(r,n)$ of 
the torsion free sheaves on $\mathbb{P}^2$. 
\end{prop}

\begin{proof}
Since $\operatorname{Im} d = V_1$ by Lemma \ref{d-surj}, $\dim \operatorname{Ker} d  = \dim V_0 - \dim V_1 = v_0 - v_1$. 
To check the stability of $A$, suppose $T_0 \subset V_0$ is $A$-invariant and $T_0 \supset \operatorname{Im} I$. 
We set $T_1 := d(T_0) \subset V_1$, then $d(T_0) \subset T_1$ by definition. $A_\alpha(T_0) = B_\alpha d(T_0) \subset T_0$ 
implies $B_\alpha (T_1) \subset T_0$. The assumptions for the second stability condition are satisfied. 
The inequality $\zeta_0 \operatorname{codim} T_0 + \zeta_1 \operatorname{codim} T_1 \geq 0$ for $\zeta_0, \zeta_1 <0$ implies
$\operatorname{codim} T_0 = \operatorname{codim} T_1 =0$. Hence, $T_0 = V_0$.\footnote{$T_1=V_1$ also follows from the fact that
$d$ is surjective. } Finally by multiplying  $d$ on $\mu = B_1 d B_2 - B_2 d B_1 + IJ =0$ from the right, we obtain $A_1 A_2 - A_2 A_1 + I_A J_A =0$. 

Conversely, given a pair $(A,K)$ we define $V_1 := V_0 /K$ and $d : V_0 \longrightarrow V_1$ as the projection map. 
Since $K \subset  \operatorname{Ker} A_1 \cap  \operatorname{Ker} A_2 \cap  \operatorname{Ker} J_A$, $A_\alpha$ and $J_A$ induce
 the maps $B_\alpha$ and $J$ on the quotient space $V_1$. Since $d$ is a projection, it is surjective and $A_1 A_2 - A_2 A_1 + I_A J_A =0$
 implies $B_1 d B_2 - B_2 d B_1 + IJ =0$. Finally to check the second stability condition, suppose a pair of subspaces $(T_0, T_1) \subset (V_0,V_1)$ 
satisfies $B_\alpha(T_1) \subset T_0$, $d(T_0) \subset T_1$ and $\operatorname{Im} I \subset T_0$. 
Then we have $A_\alpha(T_0) = B_\alpha d (T_0) \subset B_\alpha (T_1) \subset T_0$. Hence, the stability of the ADHM data implies $T_0=V_0$. 
Since $d$ is a surjection we also have $T_1 \supset d(V_0) = V_1$. 
\end{proof}

Recall at a fixed point of the torus action we have $J_A = Jd =0$ for a stable ADHM data. Since $d$ is surjective, we conclude that $J=0$ and 
$A_1$ and $A_2$ are mutually commuting. Then $T_0 := \mathbb{C}[A_1, A_2] \cdot \operatorname{Im} I \subset V_0$
is $A_\alpha$-stable and $T_0 \supset \operatorname{Im} I$. 
The stability implies $T_0 = V_0$. In the rank one case a standard argument \cite{N0.5} implies that there is a Young diagram $Y$ such that 
\begin{equation}
V_0 \simeq \bigoplus_{(i,j) \in Y} \mathbb{C} \cdot A_1^{i-1} A_2^{j-1}. 
\end{equation} 
For a Young diagram $Y$, we define its equivariant character by
\begin{equation}
\mathsf{ch}_Y(t_1,t_2) := \bigoplus_{(i,j) \in Y} t_1^{1-i} t_2^{1-j}.
\end{equation}
With this notation the equivariant character of $V_0$ is $\mathsf{V}_0(t_1, t_2) = \mathsf{ch}_Y(t_1, t_2)$,
where the action of $A_1, A_2 \in \operatorname{Hom}_{\mathbb{C}} (V_0, V_0)$ 
on a box $(i,j) \in Y$ is given by the shift in the horizontal and the vertical directions $A_1 \cdot (i,j) = (i+1, j), A_2 \cdot (i,j) = (i, j+1)$. 
Hence, $(i,j) \in \operatorname{Ker} A_1 \cap \operatorname{Ker} A_2$ means\footnote{Since $J_A=0$, 
$\operatorname{Ker} J_A = V_0$ and $ \operatorname{Ker} A_1 \cap \operatorname{Ker} A_2 \cap \operatorname{Ker} J_A = 
\operatorname{Ker} A_1 \cap \operatorname{Ker} A_2$.}
 $(i+1,j) \notin Y$ and $(i,j+1) \notin Y$. 
{Namely $(i,j) \in \Rem(Y)$, where $\Rem(Y)$ is the set of removable boxes in $Y$. }
{We identify a box $(i,j) \in Y$ with a basis vector of the summand $\mathbb{C} \cdot A_1^{i-1} A_2^{j-1}$ of $V_0$.
Then $\operatorname{Ker} A_1 \cap \operatorname{Ker} A_2$ is the subspace of $V_0$ spanned by $\Rem(Y)$.
Since the $\mb T$-weights of the removable boxes are distinct, the $\mb T$-invariant subspace $K= \operatorname{Ker} d \subset \operatorname{Ker} A_1 \cap \operatorname{Ker} A_2$ is spanned by a subset $S \subset \Rem(Y)$ of the removable boxes.} Since $V_1 \simeq V_0/ K$, we obtain 
\begin{equation}
V_1 \simeq \bigoplus_{(i,j) \in Y \setminus S} \mathbb{C} \cdot A_1^{i-1} A_2^{j-1}. 
\end{equation} 
Hence, the equivariant character of $V_1$ is $\mathsf{V}_1(t_1, t_2) = \mathsf{ch}_{Y \setminus S} (t_1, t_2)$. 

\begin{prop}
\label{toADHM1}
{Let $X=(B_1,B_2, d, I, J)$ be a $\zeta$-stable representation of the KNY quiver in the $0$-chamber.
Then} $\widetilde{A} = (\widetilde{A}_1, \widetilde{A}_2, \widetilde{I}_A, \widetilde{J}_A)
:= (dB_1, dB_2, dI, J)$ gives a stable ADHM data on $V_1$ {(see \cite{NY1} Section 7.2).}
\end{prop}
\begin{proof}
{The argument is similar to Proposition \ref{toADHM}.} By multiplying  $d$ on $\mu = B_1 d B_2 - B_2 d B_1 + IJ =0$ from the left, we obtain $\widetilde{A}_1 \widetilde{A}_2 
- \widetilde{A}_2 \widetilde{A}_1 + \widetilde{I}_A \widetilde{J}_A =0$. 
To check the stability of $\widetilde{A}$, suppose $T_1 \subset V_1$ is $\widetilde{A}$-invariant and that $T_1 \supset \Img dI$.
We set $T_0 :=  B_1 (T_1) + B_2 (T_1) + \Img I \subset V_0$.\footnote{Recall that in the $0$-chamber $V_0 = \Img B_1 + \Img B_2 + \Img I$. }
Then $B_\alpha(T_1) \subset T_0$ and $\Img I \subset T_0$ by definition. 
Moreover, $\widetilde{A}$-invariance of $T_1$ and $T_1 \supset \Img dI$ imply $d(T_0) \subset  dB_1(T_1) + dB_2(T_1) + \Img dI  \subset T_1$. 
Thus, all the assumptions for the second stability condition are satisfied and we have 
$\zeta_0 \operatorname{codim} T_0 + \zeta_1 \operatorname{codim} T_1 \geq 0$. In the $0$-chamber this is satisfied 
if and only if $\operatorname{codim} T_0 = \operatorname{codim} T_1 =0$. Namely, $T_1 = V_1$ and $T_0 =V_0$.
The second equality is consistent with $T_0 =  \Img B_1 + \Img B_2 + \Img I = V_0$ in the $0$-chamber. 
\end{proof}

\subsection{Torus fixed points of moduli spaces}
\label{subsec:fixedpoints}

Let $\varphi_{t}$ be the automorphism of
$\widehat{\PP}^{2}$ given by $t=(t_1,t_2) \in \mb T$. 
We define a $\mb T$-action on the moduli space $\widehat{M}^{m}(c)$ of framed stable perverse coherent sheaves $(E, \Phi)$ by
$$
(E, \Phi) \mapsto \left((\varphi_t^{-1})^\ast E, \Phi'\right),
$$
where $\Phi' \colon (\varphi_t^{-1})^\ast E |_{\ell_{\infty}} \to \mo_{\PP^1}$ is the pull-back
$$
(\varphi_t^{-1})^\ast \Phi \colon (\varphi_t^{-1})^\ast E \to (\varphi_t^{-1})^\ast \mo_{\PP^1} \cong \mo_{\PP^{1}}.
$$ 

Since $C$ is $\mb T$-invariant, $\mc O(-kC)$ has
a canonical $\mb T$-equivariant structure, 
and $\varphi_t^\ast (E(-kC))
= (\varphi_t^\ast E)(-kC)$ is compatible with the
framing, the isomorphism \eqref{isomr} is $\mb T$-equivariant.

{For $m=0$ and for $m \gg n$, combinatorial descriptions of the fixed point set are known, which we recall below.
The fixed points in the general chambers are studied in the second part of the paper.}

We first consider the $0$-chamber.
Let $y \in M^{0}(v_{k,n})^{\mb T}$.
By Proposition \ref{toADHM} and the discussion following it,
$y$ determines a Young diagram $Y$ with
{$\mathsf{V}_{0} = \mathsf{ch}_{Y}$} and a subset $S \subset {\Rem(Y)}$ of
removable boxes with {$\mathsf{V}_{1} = \mathsf{ch}_{Y \setminus S}$},
that is, a super partition $(Y,S)$.
Since $(v_{0}, v_{1}) = v_{k,n}$, we have
\[
\lvert Y \rvert = v_{0} = n + {k(k+1) \over 2},
\qquad
\lvert S \rvert = v_{0} - v_{1} = k .
\]
Conversely, for such a pair $(Y,S)$, the monomial ADHM datum $A$ of
$Y$ and the subspace $K \subset \Ker A_{1} \cap \Ker A_{2}$ spanned
by the boxes in $S$ give a $\mb T$-fixed point by the converse
construction in the proof of Proposition \ref{toADHM}.
{Hence we have the labeling of the fixed points in \cite{NY2}:}
\[
M^{0} \left( v_{k,n} \right)^{\mb T}
=
\left\lbrace (Y, S) \ \middle| \
\lvert Y \rvert = n + {k(k+1) \over 2}, \
S \subset {\Rem(Y)}, \
\lvert S \rvert = k
\right\rbrace .
\]
In particular, the fermionic number of $(Y,S)$ is $k$, and the number
of relevant boxes of $(Y,S)$ is
$\lvert Y \rvert - {1 \over 2} k(k+1) = n$.

{Our convention for Young diagrams is the transpose of the one in \cite{NY2}.
By \S \ref{subsubsec:eqchar} the box $(a,b)$ in the $a$-th row and the $b$-th column of $Y$
corresponds to the monomial $x_{1}^{a-1} x_{2}^{b-1}$, so that the exponent of $x_{1}$ is
constant along a row, while it is constant along a column in \cite[\S 5.3]{NY2}.
Hence the rows and the columns are interchanged when we quote \cite{NY2}.}

In \cite[\S 5.5]{NY2} the same fixed points are labeled by pairs
$({\lambda_{f}}, {\lambda_{b}})$ of Young diagrams with
$\lvert {\lambda_{f}} \rvert + \lvert {\lambda_{b}} \rvert = n$ and
$\ell({\lambda_{f}}) \le k$
{(they are the transposes of the Young diagrams $Y^{2}$ and $Y^{1}$ in \cite[\S 5.5]{NY2}, where $Y^{2}$ has at most $k$ columns)}, and the two labelings are related by the
bijection ${\Xi}$ of Lemma \ref{lem:Phi}.
{In the following we identify a fixed point $y \in M^{0}(v)^{\mb T}$ with the super partition $(Y,S)$, and write $y = (Y,S)$;} the pair $({\lambda_{f}}, {\lambda_{b}})$ appears in
the description by equivariant ideals in the next subsection.

By \cite[Proposition 5.2]{NY2},
the tangent space at the fixed point {$y = (Y, S)$}
has the following $\mb T$-weight decomposition:
\begin{align}
	\label{wtdecomp1-0}
\sum_{s} t_1^{-l_{Y}(s)} t_2^{a_{Y \setminus S}(s)+1} + 
t_1^{l_{Y \setminus S}(s)+1} t_2^{-a_{Y}(s)}
\end{align}
where $a_{Y}(s)$ {and $l_{Y}(s)$ are the arm length and the leg length of $s$ in $Y$ defined in \eqref{armlegdef}
(by the transposition they are the numbers of the boxes above $s$ and to the right of $s$ in \cite{NY2})},
and the summation runs over the relevant
boxes $s$ of $(Y,S)$.

Next we consider the $m$-chamber with $m \gg n$.
The fixed point set $M^{n}(v_{0,n})^{\mb T}$
is parametrized by
pairs $(\lambda_{f}, \lambda_{b})$ of Young diagrams such that $\lvert \lambda_{f}\rvert
+\lvert \lambda_{b}\rvert=n$.
At $(\lambda_{f}, \lambda_{b})$, 
we have
\begin{align}
\notag
\wedge_{-1} T^{\ast}_{(\lambda_{f}, \lambda_{b})} 
\widehat{M}^{\infty}(1,0,n)
&=
\prod_{s \in \lambda_{f}} 
\left(1-
t_1^{-L_{\lambda_{f}}(s)}
(t_2/t_1)^{A_{\lambda_{f}}(s)+1}
\right)
\left(1 -
t_1^{L_{\lambda_{f}}(s)+1}
(t_2/t_1)^{-A_{\lambda_{f}}(s)}
\right)
\\
\label{Nfactor}
& \cdot
\prod_{t \in \lambda_{b}} 
\left(1-
(t_1/t_2)^{-L_{\lambda_{b}}(t)}
t_2^{A_{\lambda_{b}}(t)+1}
\right)
\left(1-
(t_1/t_2)^{L_{\lambda_{b}}(t)+1}
t_2^{-A_{\lambda_{b}}(t)}
\right),
\end{align}
where $\wedge_{-1}$ is defined by \eqref{exterior-series} and \eqref{wdef} with $u = 1$.

\subsection{Equivariant ideal on the blow-up and a pair of partitions $({\lambda_{f}}, {\lambda_{b}})$}
\label{subsec:eqideal}
We take the coordinate ring $\C[y, z_{1}, z_{2}]$ of 
$\widehat{\C}^{2}$.
We set $\deg y=-1$, and $\deg z_{1}=\deg z_{2}=1$, and 
identify coherent sheaves on $\widehat{\C}^{2}$ with graded 
$\C[y, z_{1}, z_{2}]$-modules.
We parametrize the fixed points $I_{\lambda_{f} \lambda_{b}}$ in $(\widehat{\C}^{2})^{[n]}$
by pairs $(\lambda_{f}, \lambda_{b})$ of partitions
via
\begin{align*}
I_{\lambda_{f} \lambda_{b}} \Big|_{z_{2}=1}
&=
\langle z_{1}^{j-1} y^{(\lambda_{f})_{j}} 
\mid j \ge 1 \rangle
=
\langle z_{1}^{(\lambda_{f})^\vee_{i}} y^{i-1} 
\mid i \ge 1 \rangle,
\\
I_{\lambda_{f} \lambda_{b}} \Big|_{z_{1}=1}
&=
\langle y^{(\lambda_{b})^\vee_{j}} z_{2}^{j-1}  
\mid  j \ge 1 \rangle
=
\langle y^{i-1} z_{2}^{(\lambda_{b})_{i}}  
\mid i \ge 1\rangle,
\end{align*}
where $(\lambda_{f})^\vee=((\lambda_{f})^\vee_{i})$ and $(\lambda_{b})^\vee=((\lambda_{b})^\vee_{j})$ are 
the transposes of $\lambda_{f}$ and $\lambda_{b}$.
\begin{prop}
The ideal $I_{\lambda_{f} \lambda_{b}}$ of $\C[y,z_{1},z_{2}]$ corresponding to $(\lambda_{f}, \lambda_{b})$
is generated by 

\[
y^{i-1} z_{1}^{(\lambda_{f})^\vee_{i}} z_{2}^{(\lambda_{b})_{i}} \qquad (i = 1, 2, \ldots).
\]
\end{prop}
\proof
In $\Gamma( D_{+}(z_{2}), \mo_{\widehat{\C}^{2}}) 
=\C[y, z_{1}, z_{2}=1 ]$,
and
$\Gamma( D_{+}(z_{1}), \mo_{\widehat{\C}^{2}}) 
=\C[y, z_{1}=1, z_{2} ]$,
we can directly check the assertion by
computing 
$I_{\lambda_{f} \lambda_{b}} \Big|_{z_{2}=1} \subset \C[z_{1}, y]$
and
$I_{\lambda_{f} \lambda_{b}} \Big|_{z_{1}=1} \subset \C[ y, z_{2} ]$.
\endproof

Let us fix $n \in \mathbb{Z}_{\geq 0}$. Then for any $m \ge n$, we have
\[
 \widehat{M}^{\infty}(1,0,n) =
M^{n}(v_{0,n}) = M^{m}(v_{0,n}) \cong 
M^{0}(v_{m,n})= \widehat{M}^{0}(1,m,n), 
\]
where the isomorphism in the middle is given by $I \mapsto I(-m C)=y^{m}\cdot I$.
As was shown in \cite[\S5.3]{NY2}, we also have an isomorphism 
\[
\widehat{M}^{0}(1,m,n)
\cong 
\left\lbrace (\mc I_{0}, \mc I_{1}) \in (\C^{2})^{[n+m(m+1)/2]} \times 
(\C^{2})^{[n+m(m-1)/2]} 
\ \Big| \ \mc I_{0} \subset \mc I_{1} \subset \C[x_{1}, x_{2}],
\mc I_{1} / \mc I_{0} \cong \C^m 
\right\rbrace
\]
sending $\mc J$ to $(p_\ast \mc J, p_\ast (\mc J(C)))$
where $\C^m$ is the $m$-dimensional vector space with trivial
$\C[x_{1}, x_{2}]$-module structure.
For a fixed point $I_{\lambda_{f} \lambda_{b}}$, this gives a super 
partition $(Y, S)$.
This induces a bijection
\[
M^{n}(v_{0,n})^{\mb T}  \cong 
M^{0}(v_{m,n})^{\mb T}, \quad
(\lambda_{f}, \lambda_{b}) \mapsto {(Y, S)}
\]
for any $m \ge n$.

{Following \cite[\S 5.5]{NY2} with the rows and the columns interchanged (see Subsection \ref{subsec:fixedpoints}), we construct a super partition from a pair of partitions $(\lambda_{f}, \lambda_{b})$ and $k \ge 0$ as follows:}
the vacuum super partition $\Lambda^{(k)}_{\emptyset}$ with
fermion number $k$ is the staircase partition $(k, k-1, \ldots, 1)$ with
marked boxes placed at the right end of each row, and for general
$(\lambda_{f}, \lambda_{b} \, ; k)$ the Young diagram $Y$ is
obtained by merging the family of rows
$(k - i + 1 + (\lambda_{f})_{i})_{i=1}^{k}$
(the $i$-th staircase row with $(\lambda_{f})_{i}$ boxes attached
on the right) with the rows of $\lambda_{b}$, sorted by length.
After the merging the marked boxes 
are placed at the right ends of the rows
coming from the former (staircase $+\lambda_{f}$) family, at
the lowest possible row among rows of equal length.

\begin{defn}
\label{defn:Phi}
For $k \ge 0$ and a pair of partitions $(\lambda_{f},\lambda_{b})$ with
$\ell(\lambda_{f}) \le k$, we denote by
${\Xi}(\lambda_{f}, \lambda_{b}; k) = (Y,S)$ the super partition
constructed above.
\end{defn}
{This is the correspondence of \cite[\S 5.5]{NY2} up to the transposition of Young diagrams, and it is the same as the correspondence between super partitions and the data $(\lambda, \mu, m)$ in \cite[\S 2.1 and Appendix D]{KOS}, where $\lambda = \lambda_{b}$, $\mu = \lambda_{f}$ and $m = k$.}

\begin{lem}[{\cite[\S 5.5]{NY2}}]
\label{lem:Phi}
${\Xi}$ is a bijection from the set of pairs
$(\lambda_{f}, \lambda_{b})$ with $\ell(\lambda_{f}) \le k$ onto the
set of super partitions $(Y,S)$ with $\lvert S \rvert = k$.
The inverse sends $(Y,S)$ to the pair $(\lambda_{f}, \lambda_{b})$,
where $(\lambda_{f})_{i} = \ell_{i} - (k-i+1)$ for the lengths
$\ell_{1} > \cdots > \ell_{k}$ of the marked rows, and $\lambda_{b}$
consists of the lengths of the unmarked rows.
\end{lem}
\proof
{We include a proof for completeness.}
Since a marked box is removable, the marked rows of $(Y,S)$ have
distinct lengths $\ell_{1} > \cdots > \ell_{k} \ge 1$, and
$(\lambda_{f})_{i} = \ell_{i} - (k-i+1) \ge 0$ is non-increasing in $i$.
Conversely, for $(\lambda_{f}, \lambda_{b}; k)$ the $k$ rows
$k - i + 1 + (\lambda_{f})_{i}$ have distinct lengths, and among rows
of equal length only the last box of the lowest row is removable, so
the marks in the construction are placed in the unique admissible way.
The two maps are inverse to each other.
\endproof
In particular $\lvert Y \rvert = \tfrac{1}{2}k(k+1) + \lvert \lambda_{f} \rvert + \lvert \lambda_{b} \rvert$,
in accordance with $\lvert Y \rvert = n + \tfrac{1}{2}k(k+1)$ and
$n = \lvert {\lambda_{f}} \rvert + \lvert {\lambda_{b}} \rvert$ in
\S \ref{subsec:fixedpoints}.

For example, for $\lambda_{f} = \lambda_{b} = \emptyset$ and $n = 0$, the ideal sheaf $I_{\emptyset \emptyset}(-mC) = y^{m} \cdot \mo_{\widehat{\C}^{2}}$ corresponds to the pair
\[
(\mc I_{0}, \mc I_{1}) = \bigl( p_{\ast} \mo_{\widehat{\C}^{2}}(-mC), \ p_{\ast} \mo_{\widehat{\C}^{2}}(-(m-1)C) \bigr) = \bigl( \mathfrak{m}^{m}, \ \mathfrak{m}^{m-1} \bigr),
\]
where $\mathfrak{m} = (x_{1}, x_{2})$ with $x_{1}=yz_{1}$ and $x_{2}=yz_{2}$.
The monomials $x_{1}^{a} x_{2}^{b}$ outside $\mc I_{0}$ are those with $a + b \le m-1$, and the monomials in $\mc I_{1} \setminus \mc I_{0}$ are those with $a + b = m-1$.
Hence the corresponding super partition is the vacuum super partition $\Lambda^{(m)}_{\emptyset} = \Xi(\emptyset, \emptyset; m)$, that is, the staircase $(m, m-1, \ldots, 1)$ whose marked boxes (gray) are the boxes with $a + b = m-1$.
For $m = 5$ it is as follows:
\begin{center}
\includegraphics[trim=0.00 0.00 0.96 0.04]{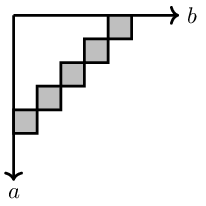}
\end{center}

\begin{lem}
\label{lem:YfYb}
{Let $m \ge n$, and let $(Y,S) \in M^{0}(v_{m,n})^{\mb T}$ be the
fixed point of the moduli space of KNY quiver representations which
corresponds to $I_{\lambda_{f} \lambda_{b}}(-mC) \in \widehat{M}^{0}(1,m,n)^{\mb T}$
under the isomorphism $M^{0}(v_{m,n}) \cong \widehat{M}^{0}(1,m,n)$ of
Theorem \ref{NY1-main}.
Then
\[
(Y,S) = {\Xi}(\lambda_{f}, \lambda_{b}; m)
\]
of Definition \ref{defn:Phi}.}
\end{lem}
\proof
Under the isomorphism of \cite[\S 5.3]{NY2} recalled above, $I_{\lambda_{f} \lambda_{b}}(-mC) = y^{m} \cdot I_{\lambda_{f} \lambda_{b}}$ corresponds to the pair
\[
(\mc I_{0}, \mc I_{1}) = \bigl( p_{\ast} I_{\lambda_{f} \lambda_{b}}(-mC), \ p_{\ast} I_{\lambda_{f} \lambda_{b}}(-(m-1)C) \bigr).
\]
Hence $Y$ consists of the boxes $(a,b)$ with $x_{1}^{a} x_{2}^{b} \notin \mc I_{0}$, and $Y \setminus S$ consists of those with $x_{1}^{a} x_{2}^{b} \notin \mc I_{1}$,
so that $S$ consists of the boxes $(a,b)$ with $x_{1}^{a} x_{2}^{b} \in \mc I_{1} \setminus \mc I_{0}$.
We describe the monomials $x_{1}^{a} x_{2}^{b}$ in $\mc I_{0}$ and $\mc I_{1}$, where $x_{1}=yz_{1}$ and $x_{2}=yz_{2}$.

Let $\ell$ be such that $(\lambda_{f})^\vee_{i} = (\lambda_{b})_{i} = 0$ for $i > \ell$.
For the ideal 
$I_{\lambda_{f} \lambda_{b}}=\langle  y^{i-1} z_{1}^{(\lambda_{f})^\vee_{i}} z_{2}^{(\lambda_{b})_{i}} \mid i 
\ge 1\rangle \subset
\C[y, z_{1}, z_{2}]$, the ideal $\mc I_{0}$ is equal to the degree $0$ part
\begin{align*}
(y^{m} \cdot I_{\lambda_{f} \lambda_{b}})_{0}
&=
y^{m} \cdot I_{\lambda_{f} \lambda_{b}} \cap \C[z_{1}, z_{2}]_{m}
\\
&=
y^{m} \left \lbrace 
\bigoplus_{j=\ell}^{\infty} y^{j} \C[z_{1}, z_{2}]_{m+j}
\oplus
\bigoplus_{i=1}^{\ell} y^{i-1} 
z_{1}^{(\lambda_{f})^\vee_{i}} z_{2}^{(\lambda_{b})_{i}} \C[ z_{1}, z_{2}]_{m-(\lambda_{f})^\vee_{i}-(\lambda_{b})_{i} + i - 1} 
\right \rbrace,
\end{align*}
where $m-(\lambda_{f})^\vee_{i}-(\lambda_{b})_{i} + i - 1 \ge 0$ by $(\lambda_{f})^\vee_{i}+(\lambda_{b})_{i} \le n \le m$.
Hence the monomials $x_{1}^{a} x_{2}^{b} = y^{m+i-1} z_{1}^{a} z_{2}^{b}$ for
\[ 
a \ge (\lambda_{f})^\vee_{i}, \qquad b \ge (\lambda_{b})_{i}, \qquad a+b=m+i-1 \qquad (i \ge 1)
\]
form a basis of $\mc I_{0}$.

In Figure \ref{fig:separable} these monomials are shown for $i = 1, \ldots, 5$ as the boxes with the number $i$, and the monomials outside $\mc I_{0}$ are the boxes of the diagram.
These are the monomials $x_{1}^{a} x_{2}^{b}$ in $\mc I_{0}$ on the line $a + b = m+i-1$.
We show this by the following inequalities.

\begin{center}
\begin{minipage}{\textwidth}
\makeatletter\def\@captype{figure}\makeatother
\centering
\includegraphics[trim=0.00 0.00 0.51 0.00]{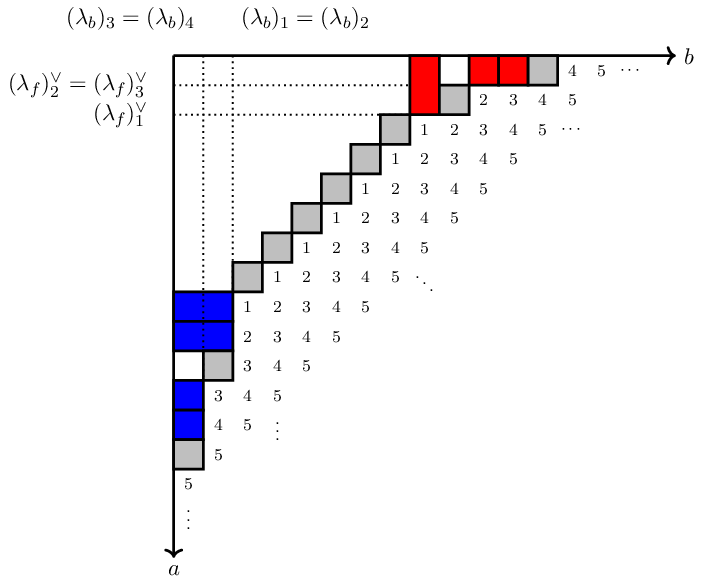}
\caption{The super partition $\Xi(\lambda_{f}, \lambda_{b}; m)$ for
$(\lambda_{f})^\vee = (2,1,1)$, $\lambda_{b} = (2,2,1,1)$ and $m = n = 10$.
}\label{fig:separable}
\end{minipage}
\end{center}
{In other words, the monomial
$x_{1}^{a} x_{2}^{b}$ belongs to $\mc I_{0}$ if and only if
\begin{equation}
\label{YfYbcond0}
 a+b \ge m, \qquad a \ge (\lambda_{f})^\vee_{a+b-m+1}, \qquad b \ge (\lambda_{b})_{a+b-m+1},
\end{equation}
since $y^{a+b-m} z_{1}^{a} z_{2}^{b} \in I_{\lambda_{f} \lambda_{b}}$ is equivalent to
$y^{a+b-m} z_{1}^{a} \in I_{\lambda_{f} \lambda_{b}}|_{z_{2}=1}$ and
$y^{a+b-m} z_{2}^{b} \in I_{\lambda_{f} \lambda_{b}}|_{z_{1}=1}$.
Replacing $m$ by $m-1$, it belongs to $\mc I_{1}$ if and only if
\begin{equation}
\label{YfYbcond1}
 a+b \ge m-1, \qquad a \ge (\lambda_{f})^\vee_{a+b-m+2}, \qquad b \ge (\lambda_{b})_{a+b-m+2}.
\end{equation}}

We show that Figure \ref{fig:separable} describes these conditions: the monomials in $\mc I_{0}$ are those outside the diagram, and the monomials in $\mc I_{1} \setminus \mc I_{0}$ are the gray boxes.
Indeed, by \eqref{YfYbcond0} the ideal $\mc I_{0}$ contains no monomial with $a + b \le m-1$, and on the line
$a + b = m+i-1$ $(i \ge 1)$ it contains the monomials with
$a \ge (\lambda_{f})^\vee_{i}$ and $b \ge (\lambda_{b})_{i}$.
Hence the monomials outside $\mc I_{0}$ form the staircase $(m, m-1, \ldots, 1)$ with the columns of the heights $(\lambda_{f})^\vee_{i}$ (red) and the rows of
the lengths $(\lambda_{b})_{i}$ (blue) inserted, where they do not overlap since $(\lambda_{f})^\vee_{1}+(\lambda_{b})_{1} \le n \le m$.
Among them, the monomials satisfying \eqref{YfYbcond1}, that is, the monomials in $\mc I_{1} \setminus \mc I_{0}$, are the gray boxes.

Thus $Y$ is the diagram in Figure \ref{fig:separable} and $S$ consists of the gray boxes.
Hence the corresponding super partition is
{$(Y,S)=\Xi(\lambda_{f},\lambda_{b};m)$.}
\endproof

In \cite[Proposition D.1]{KOS}, the agreement of the equivariant characters of the tangent spaces at the fixed points under this correspondence was proved combinatorially. Lemma \ref{lem:YfYb} gives a geometric explanation of this agreement, since for $m \ge n$ the twist $\mathsf{T}^{m} \colon E \mapsto E(-mC)$ gives the $\mb T$-equivariant isomorphism $M^{m}(v_{0,n}) \cong M^{0}(v_{m,n})$ of \eqref{tensor} (see Subsection \ref{subsubsec:twist}), and it sends the fixed point $I_{\lambda_{f} \lambda_{b}}$ to $\Xi(\lambda_{f}, \lambda_{b}; m)$.

We describe the fixed points in terms of the cohomology of the twisted ideal sheaves.
For a $\mb T$-fixed ideal sheaf $\mc I$ on $\widehat{\PP}^{2}$,
we have $V_{0} = H^{1}(\mc I(-\ell_{\infty}))$ and
$V_{1} = H^{1}(\mc I(C - 2\ell_{\infty})) \cong H^{1}(\mc I(C - \ell_{\infty}))$,
where the isomorphism is given by the multiplication of $z_{0}$.
We write $\mo_{Z} = \mo / \mc I$ for the $0$-dimensional scheme $Z$
with the supports $P^{(1)} = \lbrace y = z_{2} = 0 \rbrace$ and
$P^{(2)} = \lbrace z_{1} = y = 0 \rbrace$, and set
$Z^{(1)} = Z \cap D_{+}(z_{1})$ and $Z^{(2)} = Z \cap D_{+}(z_{2})$.
We define Young diagrams $Y^{(1)}, Y^{(2)}$ by
\begin{align*}
H^{0}(\mo_{Z^{(1)}})
&=
\bigoplus_{(i,j) \in Y^{(1)}}
t_{1}^{-i+1} (t_{2}/t_{1})^{-j+1},
\qquad
H^{0}(\mo_{Z^{(2)}})
=
\bigoplus_{(i,j) \in Y^{(2)}}
(t_{1}/t_{2})^{-i+1} t_{2}^{-j+1}.
\end{align*}

\begin{prop}
\label{prop:cohfixed}
For the fixed point $E = \mc I(-kC) \in M^{0}(v_{k,n})^{\mb T}$ with $k \ge 0$, we have
\begin{align}
\notag
V_{0}
&=
H^{1}(\mc I(-kC - \ell_{\infty}))
=
t_{1}^{-k} H^{0}(\mo_{Z^{(1)}})
\oplus
t_{2}^{-k} H^{0}(\mo_{Z^{(2)}})
\oplus
H^{1}(\mo_{\widehat{\PP}^{2}}(-kC - \ell_{\infty}))
\\
\label{V0coh}
&=
\bigoplus_{(i,j) \in Y^{(1)}} t_{1}^{-k}
t_{1}^{-i+1} (t_{2}/t_{1})^{-j+1}
\oplus
\bigoplus_{(i,j) \in Y^{(2)}}
(t_{1}/t_{2})^{-i+1} t_{2}^{-j+1} t_{2}^{-k}
\oplus
\bigoplus_{l, m \ge 0 \atop l+m \le k-1}
t_{1}^{-l} t_{2}^{-m},
\\
\notag
V_{1}
&=
H^{1}(\mc I((-k+1)C - 2\ell_{\infty}))
=
t_{1}^{-k+1} H^{0}(\mo_{Z^{(1)}})
\oplus
t_{2}^{-k+1} H^{0}(\mo_{Z^{(2)}})
\oplus
H^{1}(\mo_{\widehat{\PP}^{2}}((-k+1)C - 2\ell_{\infty}))
\\
\label{V1coh}
&=
\bigoplus_{(i,j) \in Y^{(1)}} t_{1}^{-k+1}
t_{1}^{-i+1} (t_{2}/t_{1})^{-j+1}
\oplus
\bigoplus_{(i,j) \in Y^{(2)}}
(t_{1}/t_{2})^{-i+1} t_{2}^{-j+1} t_{2}^{-k+1}
\oplus
\bigoplus_{l, m \ge 0 \atop l+m \le k-2}
t_{1}^{-l} t_{2}^{-m}.
\end{align}
\end{prop}
\begin{proof}
We calculate these characters using the exact sequence
\[
0 \to \mc I \to \mo_{\widehat{\PP}^{2}} \to \mo_{Z} \to 0.
\]
Since $H^{0}(\mo_{\widehat{\PP}^{2}}(mC - h\ell_{\infty})) = H^{1}(\mo_{Z}) = 0$, we have
\[
0 \to
H^{0}(\mo_{Z}(mC - h\ell_{\infty})) \to
H^{1}(\mc I(mC - h\ell_{\infty})) \to
H^{1}(\mo_{\widehat{\PP}^{2}}(mC - h\ell_{\infty}))
\to 0
\]
for $h = 1, 2$.
We have
\[
H^{0}(\mo_{Z}(mC - h\ell_{\infty})) =
t_{1}^{m} H^{0}(\mo_{Z^{(1)}}) \oplus
t_{2}^{m} H^{0}(\mo_{Z^{(2)}}),
\]
and
\begin{align*}
H^{1}(\mo_{\widehat{\PP}^{2}}(-kC - \ell_{\infty}))
&=
\bigoplus_{l, m \ge 0 \atop l+m \le k-1}
t_{1}^{-l} t_{2}^{-m},
\qquad
H^{1}(\mo_{\widehat{\PP}^{2}}((-k+1)C - 2\ell_{\infty}))
=
\bigoplus_{l, m \ge 0 \atop l+m \le k-2}
t_{1}^{-l} t_{2}^{-m}
\end{align*}
for $k \ge 0$.
This gives \eqref{V0coh} and \eqref{V1coh}.
\end{proof}

\section{Construction of geometric representation in the zero-chamber}
\label{sec:corresp}

In this section in terms of the correspondence we construct the action of the quantum toroidal algebra of type $\mathfrak{gl}_{1|1}$
on the set of the fixed points in the $0$-chamber. The representation space is spanned by super partitions. 
It is a level zero representation where the Cartan modes are mutually commuting. The super partitions are simultaneous eigenstates 
of the Cartan modes. 

In \S \ref{subsec:corrdiagram} -- \S \ref{subsec:operators} we introduce the moduli spaces $\mk Z_{i}(v)$ of the correspondence diagrams
with the projections $p, q$ to $M^{0}(v)$ and $M^{0}(v^{+i})$, and define the operators $e_{i} = q_{\ast}p^{\ast}$ and $f_{i} = p_{\ast}q^{\ast}$.
The relations among their currents are stated in \S \ref{subsec:relations} (Theorem \ref{thm:raw}) and proved in Appendix \ref{sec:proofraw}.
\subsection{Moduli space of correspondence diagram}
\label{subsec:corrdiagram}

For a partition $Y$,
we consider the set
${\Add(Y)}=
\lbrace
(i,j) \not \in Y
\mid (i-1,j), (i,j-1) \in Y \rbrace$
of addable boxes to $Y$ and the set 
${\Rem(Y)}= \lbrace
(i,j) \in Y
\mid (i+1,j), (i,j+1) \not \in Y \rbrace$
of removable boxes from $Y$.
For a super partition $(Y,S)$,
we consider the sets\footnote{The partition $Y^{*}:= Y \setminus S$ corresponds to $V_1$.}
${\Add(Y \setminus S)} \setminus S
=\lbrace
(i,j) \not \in Y
\mid (i-1,j), (i,j-1) \in Y 
\setminus S \rbrace$ and ${\Rem(Y\setminus S)}$.

For $v =(v_{0}, v_{1}) \in
\Z_{\ge 0}^{2}$ with $v_{0} \ge v_{1}$, 
we consider the moduli space $\mk Z_{0}(v)$ of 
correspondence diagrams
\begin{align}
\label{correspdgm0}
\xymatrix{
\mc I_{1}' \ar@{=}[r] & 
\mc I_{1} 
\\
\mc I_{0}' \ar@{^(->}[r] \ar@{^(->}[u] &
\mc I_{0} \ar@{^(->}[u]
}
\end{align}
such that 
$(\mc I_{0} , \mc I_1)
\in M^0(v)$, and 
$(\mc I_{0}' , \mc I_1')
\in M^0(v^{+0})$, where $v^{+0}=(v_0+1, v_1)$.
We can regard $\mk Z_{0}(v)$ as the moduli 
space of triples
\begin{align}
\label{correspdgm1}
\mc E^{\bullet}=\left( 
\mc E^{1} \subset \mc E^{2} \subset \mc E^{3}
\right)
=
\left( \mc I_{0}' \subset \mc I_{0} 
\subset \mc I_{1}=\mc I_{1}'
\right).
\end{align}
We consider morphisms $p \colon \mk Z_{0}(v) \to M^{0}(v)$,
$q \colon \mk Z_{0}(v) \to M^{0}(v^{+0})$
defined by $p(\mc E^{\bullet}) 
= \left( \mc I_{0} \subset \mc I_{1} \right)$, 
$q(\mc E^{\bullet}) 
= \left( \mc I_{0}' \subset \mc I_{1}' \right)$.
We have the tautological line bundle $L_0$ on $\mk Z_{0}(v)$ whose fiber
at $\mc E^{\bullet}$ is the space 
$\Gamma(\C^{2}, \mc I_{0}/\mc I_{0}')$ of global sections.

The torus $\mb T$ acts on $\mk Z_{0}(v)$, and
the set $\mk Z_{0}(v)^{\mb T}$ of $\mb T$-fixed points
is parametrized by pairs of super partitions
$(Y, S)$ and $(Y', S')$
such that

\[
Y' = Y \sqcup \lbrace \rule{2.2mm}{2.2mm} \rbrace, \qquad
S' = S \sqcup \lbrace \rule{2.2mm}{2.2mm} \rbrace,
\]
where $\rule{2.2mm}{2.2mm}$ 
belongs to ${\Add(Y \setminus S)} \setminus S$.

We also consider the moduli space $\mk Z_{1}(v)$ of correspondence
diagrams
\[
\xymatrix{
\mc I_{1}' \ar@{^(->}[r] & 
\mc I_{1} 
\\
\mc I_{0}' \ar@{=}[r] \ar@{^(->}[u] &
\mc I_{0} \ar@{^(->}[u]
}
\]
such that 
$(\mc I_{0} , \mc I_1)
\in M^0(v)$, and 
$(\mc I_{0}' , \mc I_1')
\in M^0(v^{+1})$, where $v^{+1}={(v_0, v_1+1)}$.
We can regard $\mk Z_{1}(v)$ as the moduli space 
parametrizing triples.
\[
\mc F^{\bullet}=\left( 
\mc F^{1} \subset \mc F^{2} 
\subset \mc F^{3}
\right)
=
\left( 
\mc I_{0}'=\mc I_{0} \subset 
\mc I_{1}' \subset \mc I_{1}
\right).
\]
We consider morphisms $p \colon 
\mk Z_{1}(v) \to M^{0}(v)$,
$q \colon \mk Z_{1}(v) \to M^{0}(v^{+1})$
defined by $p(\mc F^{\bullet}) 
= \left( \mc I_{0} \subset \mc I_{1} \right)$, 
$q(\mc F^{\bullet}) 
= \left( \mc I_{0}' \subset \mc I_{1}' \right)$.
We have the tautological line bundle $L_1$ on $\mk Z_{1}(v)$ whose fiber
at $\mc F^{\bullet}$ is 
$\Gamma(\C^{2}, \mc I_{1}/\mc I_{1}')$.
We have a $\mb T$-action on $\mk Z_{1}(v)$ and
the $\mb T$-fixed point set 
$\mk Z_{1}(v)^{\mb T}$ is parametrized by pairs 
$(Y, S), (Y', S')$ of super partitions
such that $Y'=Y$ and 
$S'=S \setminus
\lbrace \rule{2.2mm}{2.2mm} \rbrace$
for a box $\rule{2.2mm}{2.2mm} \in S$.

We have a quiver description of the moduli spaces $\mk Z_{i}(v)$
in terms of the following quiver:
\begin{figure}[h]
\begin{center}
\includegraphics[trim=0.00 0.00 0.27 0.59]{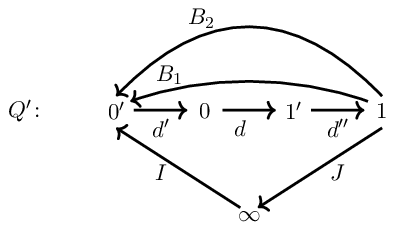}
\end{center}
\caption{The arrows $B_1, B_2, I, J,$ and the composite $d''dd'$ correspond to the ones in Figure \ref{blowupADHM}.}
\end{figure}

We set
\begin{align}
\notag
\mb M'&:=
\Hom(V_{0'}, V_{0})
{ \oplus} 
\Hom(V_{0}, V_{1'})
{ \oplus} 
\Hom(V_{1'}, V_{1})
{ \oplus} 
{\big(} Q \otimes
\Hom(V_{1}, V_{0'}) {\big)}
\\
\notag
&{ \oplus} 
\Hom(W, V_{0'})
{ \oplus} 
{\big(} \wedge^2 Q \otimes
\Hom(V_{1}, W) {\big)},
\\
\notag
\mb L'&:=
\wedge^2 Q \otimes
\Hom(V_{1}, V_{0'}),
\\
\label{mlg'}
G'&:=
\GL(V_{0'}) 
\times
\GL(V_{0}) 
\times
\GL(V_{1'}) 
\times
\GL(V_{1}),
\end{align}
and define a map $\mu' \colon 
\mb M' \to \mb L'$ by
\[
\mu'(B_{1},B_{2}, d,d',d'',{I},{J})
=
B_{1}d''dd'B_{2} - 
B_{2} d''dd' B_{1} +IJ.
\]
We consider the stable locus\footnote{The superscript $-$ 
stands for the negative stability parameters corresponding to $0$-stability 
parameters in {\eqref{m-chamber}}.}
${\mu'}^{-1}(0)^{-}$ defined by the stability condition
that any invariant subspace $S$ containing 
$\im {I}$ coincides with $V=V_0 \oplus V_1 \oplus V_{0'} \oplus V_{1'}$.
Note that the stability condition implies that 
$d''dd'$ is surjective.

For the first moduli space $\mk Z_{0}(v)$, we take $V_{0'}=V_{0}
\oplus \C$ and $V_{1'}=V_{1}$.
For the second one $\mk Z_{1}(v)$, we take $V_{0'}=V_{0}$ 
and $V_{1'}=V_{1} \oplus \C$.
Then we set $\mk Z_{i}(v)=
{\mu'}^{-1}(0)^{-}/G'$.
We define 
$$
p \colon \mk Z_{i}(v) \longrightarrow M^0(v); \qquad 
(B_1, B_2,  d', d, d'',{I},{J}) \mapsto (d'B_1, d'B_2,d''d, d'{I}, {J}),
$$
and 
$$
q \colon \mk Z_{i}(v) \longrightarrow M^0(v^{+i}); \qquad
(B_1,B_2, d', d, d'',{I},{J}) \mapsto (B_1d'', B_2d'', dd', {I}, {J}d'').
$$

We have $\dim \mk Z_{0}=2v_0-k^2-2k$ and 
$\dim \mk Z_{1}=2v_0-k^2-1$ where 
$k=v_0-v_1$ and $v_0 \ge {k(k+1) \over 2}$.
On the other hand, we have
$\dim M^0(v)=2v_0-k^2-k$.
The reason for the discrepancy is that
even if $M^0(v) \neq \emptyset$, we have
$\mk Z_{0}=\mk Z_1=\emptyset$ for $v_0 < {k^2+k \over 2}$
where we cannot add a box to $Y$ to get 
a super partition $(Y \sqcup \lbrace 
\rule{2.2mm}{2.2mm}\rbrace, S \sqcup \lbrace 
\rule{2.2mm}{2.2mm}\rbrace)$.

\begin{lem}
\label{lem:Zsmooth}
${\mu'}^{-1}(0)^{-}$ is smooth of dimension $\dim \mb M' - \dim \mb L'$, and $G'$ acts freely on it.
Hence $\mk Z_{i}(v)$ is smooth of the dimension given above.
\end{lem}
\proof
We put $D = d''dd'$.
As in \cite{NY1}, the differential of $\mu'$ is surjective at a stable point: an element $\xi \in \Hom(V_{0'}, V_{1})$ annihilating its image
satisfies $\xi B_{a}D = DB_{a}\xi$ ($a = 1, 2$), $\xi {I} = 0$ and ${J}\xi = 0$, hence $\xi$ vanishes on the subspace generated by $\im {I}$ under $B_{1}D, B_{2}D$,
which is $V_{0'}$ by the stability.
An element $g \in G'$ stabilizing a stable point fixes ${I}(1)$ and commutes with $B_{a}D$, so that $g_{0'} = 1$, and then
$g_{0} = g_{1'} = g_{1} = 1$ since $d', d, d''$ are surjective.
\endproof

\begin{rem}
\label{rem:Zproj}
{The moduli space $\mk Z_{1}(v)$ is a projective bundle over $M^{0}(v)$, and $\mk Z_{0}(v)$ is a projective bundle over $M^{0}(v^{+0})$, which gives another proof of the smoothness.}
\begin{enumerate}
\item[(1)] The morphism $p \colon \mk Z_{1}(v) \to M^{0}(v)$ is the $\PP^{k-1}$-bundle of hyperplanes of $\mathop{{\mathrm{Ker}}}\nolimits (d \colon V_{0} \to V_{1})$, where $k = v_{0} - v_{1}$:
a point of $\mk Z_{1}(v)$ over $(B_{1}, B_{2}, d, {I}, {J})$ is given by a quotient $V_{1'}$ of $V_{0}$ of dimension $v_{1} + 1$ through which $d$ factors.
\item[(2)] The morphism $q \colon \mk Z_{0}(v) \to M^{0}(v^{+0})$ is the $\PP^{k}$-bundle of lines of $\mathop{{\mathrm{Ker}}}\nolimits (V_{0'} \to V_{1})$:
a point of $\mk Z_{0}(v)$ over a point of $M^{0}(v^{+0})$ is given by the quotient $V_{0}$ of $V_{0'}$ by such a line.
\end{enumerate}
In particular these two morphisms are proper.
The other two projections $q \colon \mk Z_{1}(v) \to M^{0}(v^{+1})$ and $p \colon \mk Z_{0}(v) \to M^{0}(v)$ are also proper:
$M^{0}(v)$ and $M^{0}(v^{+i})$ are projective over the affine quotients \cite{NY1}, and $p, q$ are compatible with the closed embedding
of the affine quotients, since the cokernel of the inclusion in the correspondence diagram has length one and is supported at the origin.
Their fibers are not of constant dimension, so that only one of the two projections of $\mk Z_{i}(v)$ is a projective bundle.
\end{rem}

\subsection{Character of the tangent space}
\label{subsec:tangentchar}

{For a fixed point $z = (y, y') \in \mk Z_{i}^{\mb T}$, we write $y = (Y,S) \in M^{0}(v)^{\mb T}$ and $y' = (Y',S') \in M^{0}(v^{+i})^{\mb T}$.}
We set 
{
\begin{align}
\label{boxdef}
\begin{aligned}
Y' &= Y \sqcup \lbrace \rule{2.2mm}{2.2mm} \rbrace, & S' &= S \sqcup \lbrace \rule{2.2mm}{2.2mm} \rbrace & &\text{for } i=0,
\\
Y' &= Y, & S' &= S \setminus \lbrace \rule{2.2mm}{2.2mm} \rbrace & &\text{for } i=1.
\end{aligned}
\end{align}
}
The tautological bundles $\mc V_{0}, 
\mc V_{1}$ over a fixed point 
$z=((Y,S),(Y',S'))$ are decomposed into $\mb T$-weight spaces according to  
super partitions $(Y,S), (Y',S')$:
\begin{align}
\label{v0v1}
\mc V_{0}|_{y}&=
\bigoplus_{(i,j) \in Y} 
\chi_{(i,j)}, 
\quad
\mc V_{1}|_{y}=
\bigoplus_{(i,j) \in Y \setminus S} 
\chi_{(i,j)},
\quad
\mc V_{0'}|_{y}=
\bigoplus_{(i,j) \in Y'} 
\chi_{(i,j)},
\quad
\mc V_{1'}|_{y}=
\bigoplus_{(i,j) \in Y' \setminus S'} 
\chi_{(i,j)}
\end{align}
{where $\chi_{(i,j)}$ is the weight \eqref{chidef}.}

From \eqref{mlg'} and \eqref{v0v1}, we see that
$T_{z} \mk Z_{0}
-T_{y} M^0(v)
$
is equal to 
\begin{align}
\notag
& \Hom (V_{0'}, V_{0}) 
 +Q \otimes \Hom (V_{1}, \chi_{\rule{2.2mm}{2.2mm}}) 
+\Hom (W, \chi_{\rule{2.2mm}{2.2mm}}) 
- \wedge^2 Q \otimes \Hom (V_1, \chi_{\rule{2.2mm}{2.2mm}})
-\Hom (V_{0'}, V_{0'}) 
\\
&= 
 \chi_{\rule{2.2mm}{2.2mm}}
\left(
 t_{1}V_{1}^{\vee}
+t_{2}V_{1}^{\vee}  
- t_1 t_2V_1^{\vee}
-V_{0}^{\vee} 
+ 1 - \frac{1}{\chi_{\rule{2.2mm}{2.2mm}}}
\right),
\label{charmkz0}
\end{align}
and $T_{z} \mk Z_{0}
-T_{y'} M^0(v^{+0})
$
is equal to 
\begin{align}
\label{charmkz0+}
& \Hom (V_{0'}, V_{0}) 
-\Hom (V_{0}, V_{0}) 
+\Hom (V_{0}, V_{1})
-\Hom (V_{0'}, V_{1})
= 
\frac{1}{
 \chi_{\rule{2.2mm}{2.2mm}}}
\left( V_{0}- V_1 \right),
\end{align}
where $\rule{2.2mm}{2.2mm}$ is the box defined by \eqref{boxdef}.
Similarly, we see that
$T_{z} \mk Z_{1}
-T_{y} M^0(v)
$
is equal to 
\begin{align}
\label{charmkz1}
& \Hom (V_{0}, V_{1'}) 
-\Hom (V_{0}, V_{1})
 +\Hom (V_{1'},V_1) 
-\Hom (V_{1'}, V_{1'}) 
= 
 \chi_{\rule{2.2mm}{2.2mm}}
\left(
V_{0}^{\vee}
-
V_{1'}^{\vee}
\right),
\end{align}
and 
$T_{z} \mk Z_{1}
-T_{y'} M^0(v^{+1})
$
is equal to 
\begin{align}
\label{charmkz1+}
\frac{1}{\chi_{\rule{2.2mm}{2.2mm}}}
\left(
V_1 +t_1t_2 V_0 -t_1 V_0 - t_2 V_0
-t_1t_2
\right).
\end{align}

We first write the above characters as sums over the rows.
For {$y = (Y,S)$} we write $Y = (\lambda_{1} \ge \lambda_{2} \ge \cdots)$ and $F = \lbrace i \mid (i, \lambda_{i}) \in S \rbrace$.
For a partition $\nu$ we put $a_{i} = (i, \nu_{i}+1)$ and $r_{i} = (i, \nu_{i})$ for $i \ge 1$, where $\nu_{i} = 0$ for $i > \ell(\nu)$
and $\chi_{r_{i}}$ is defined by {\eqref{chidef}} also when $\nu_{i} = 0$.
\begin{lem}
    \label{lem:rowform}
We have
\begin{align}
\label{rowform}
1 - (1 - t_{1}^{-1})(1 - t_{2}^{-1}) \sum_{s \in \nu} \chi_{s}
= \sum_{i=1}^{L+1} \chi_{a_{i}} - t_{1}^{-1}t_{2}^{-1} \sum_{i=1}^{L} \chi_{r_{i}}.
\end{align}
\end{lem}
\begin{proof}
    Summing over each row of $\nu$, for $L \ge \ell(\nu)$ we have \eqref{rowform}
since $(1 - t_{1}^{-1})(1 - t_{2}^{-1})\sum_{s \in \nu}\chi_{s} = \sum_{i=1}^{L+1} t_{1}^{-i+1}(1 - t_{2}^{-\nu_{i}}) - \sum_{i=2}^{L+1} t_{1}^{-i+1}(1 - t_{2}^{-\nu_{i-1}})$
and the terms without $t_{2}$ add up to $1$.
\end{proof}
We also use the dual of \eqref{rowform}, which is obtained by replacing $\chi_{s}$ with $\chi_{s}^{-1}$ and $t_{1}, t_{2}$ with $t_{1}^{-1}, t_{2}^{-1}$.

\begin{lem}
\label{lem:rowchar}
Let $k$ be the row of the box $\rule{2.2mm}{2.2mm}$ and $L \ge \ell(Y) + 1$.

\textup{(a)} Let $\nu$ be the partition corresponding to $Y \setminus S$. For $z \in \mk Z_{0}^{\mb T}$, we have
\begin{align*}
T_{z} \mk Z_{0} - T_{y} M^0(v)
&= \sum_{i \le L+1,\, i \notin F \sqcup \lbrace k \rbrace} \frac{\chi_{\rule{2.2mm}{2.2mm}}}{\chi_{a_{i}}}
- t_{1}t_{2} \sum_{i=1}^{L} \frac{\chi_{\rule{2.2mm}{2.2mm}}}{\chi_{r_{i}}},
\qquad
T_{z} \mk Z_{0} - T_{y'} M^0(v^{+0})
= \sum_{i \in F} \frac{\chi_{a_{i}}}{\chi_{\rule{2.2mm}{2.2mm}}}.
\end{align*}

\textup{(b)} Let $\nu$ be the partition corresponding to $Y$. For $z \in \mk Z_{1}^{\mb T}$, we have
\begin{align*}
T_{z} \mk Z_{1} - T_{y} M^0(v)
&= \sum_{i \in F,\, i \neq k} \frac{\chi_{\rule{2.2mm}{2.2mm}}}{\chi_{r_{i}}},
\qquad
T_{z} \mk Z_{1} - T_{y'} M^0(v^{+1})
= \sum_{i \le L,\, i \notin F} \frac{\chi_{r_{i}}}{\chi_{\rule{2.2mm}{2.2mm}}}
- t_{1}t_{2} \sum_{i=1}^{L+1} \frac{\chi_{a_{i}}}{\chi_{\rule{2.2mm}{2.2mm}}}.
\end{align*}
\end{lem}
\proof
(a) By \eqref{v0v1} we have $V_{1} = \sum_{s \in \nu} \chi_{s}$ and $V_{0} = V_{1} + \sum_{i \in F} \chi_{a_{i}}$,
since the marked box in the $i$-th row is $a_{i}$ for $i \in F$, and $\rule{2.2mm}{2.2mm} = a_{k}$ with $k \notin F$.
By the dual of \eqref{rowform}, the right hand side of \eqref{charmkz0} is
\[
\chi_{\rule{2.2mm}{2.2mm}} \Big( 1 - (1 - t_{1})(1 - t_{2}) V_{1}^{\vee} - \sum_{i \in F} \chi_{a_{i}}^{-1} \Big) - 1
= \chi_{\rule{2.2mm}{2.2mm}} \Big( \sum_{i=1}^{L+1} \chi_{a_{i}}^{-1} - t_{1}t_{2} \sum_{i=1}^{L} \chi_{r_{i}}^{-1} - \sum_{i \in F} \chi_{a_{i}}^{-1} \Big) - 1,
\]
and the term $i = k$ of the first sum cancels $-1$. The second equality is \eqref{charmkz0+}.

(b) We have $V_{0} = \sum_{s \in \nu} \chi_{s}$, $V_{1} = V_{0} - \sum_{i \in F} \chi_{r_{i}}$, $\rule{2.2mm}{2.2mm} = r_{k}$ with $k \in F$, and
$V_{1'} = V_{1} + \chi_{\rule{2.2mm}{2.2mm}}$. Hence the first equality is \eqref{charmkz1}.
By \eqref{rowform} multiplied by $t_{1}t_{2}$ we have $(1 - t_{1})(1 - t_{2})V_{0} = t_{1}t_{2} - t_{1}t_{2}\sum_{i=1}^{L+1}\chi_{a_{i}} + \sum_{i=1}^{L}\chi_{r_{i}}$,
and the second equality follows from \eqref{charmkz1+}.
\endproof

We can recast the sums over the rows in Lemma \ref{lem:rowchar} as the sums over boxes as follows;
\begin{cor}
\label{lem:adarem}
We have
\begin{align}
\label{weight0}
T_{z} \mk Z_{0}
-T_{y} M^0(v)
&=
\sum_{{\color{lightgray} \rule{2.2mm}{2.2mm}} \in {\Add(Y \setminus S)} \setminus S
\sqcup
\lbrace \rule{2.2mm}{2.2mm} \rbrace}
{\chi_{\rule{2.2mm}{2.2mm}}
\over \chi_{{\color{lightgray} \rule{2.2mm}{2.2mm}}}}
-
t_{1} t_{2}
\sum_{{\color{lightgray} \rule{2.2mm}{2.2mm}} \in {\Rem(Y \setminus S)}}
{\chi_{\rule{2.2mm}{2.2mm}}
\over \chi_{{\color{lightgray} \rule{2.2mm}{2.2mm}}}},
\\
\label{weight0+}
T_{z} \mk Z_{0}
-T_{y'} M^0(v^{+0})
&=
\sum_{{\color{lightgray} \rule{2.2mm}{2.2mm}} \in S }
{\chi_{{\color{lightgray} \rule{2.2mm}{2.2mm}}}
\over
\chi_{\rule{2.2mm}{2.2mm}}},
\\
\label{weight1}
T_{z} \mk Z_{1}
-T_{y} M^0(v)
&=
\sum_{{\color{lightgray} \rule{2.2mm}{2.2mm}} \in S \setminus \lbrace
\rule{2.2mm}{2.2mm} \rbrace }
{\chi_{\rule{2.2mm}{2.2mm}}
\over
\chi_{{\color{lightgray} \rule{2.2mm}{2.2mm}}}},
\\
\label{weight1+}
T_{z} \mk Z_{1}
-T_{y'} M^0(v^{+1})
&=
\sum_{{\color{lightgray} \rule{2.2mm}{2.2mm}} \in {\Rem(Y)} \setminus S}
{\chi_{{\color{lightgray} \rule{2.2mm}{2.2mm}}}
\over \chi_{\rule{2.2mm}{2.2mm}}}
-
t_{1} t_{2}
\sum_{{\color{lightgray} \rule{2.2mm}{2.2mm}} \in {\Add(Y)}}
{\chi_{{\color{lightgray} \rule{2.2mm}{2.2mm}}}
\over
\chi_{\rule{2.2mm}{2.2mm}}},
\end{align}
where $\chi_{{\color{lightgray} \rule{2.2mm}{2.2mm}}}=t_{1}^{-i+1}
t_{2}^{-j+1}$ for ${\color{lightgray} \rule{2.2mm}{2.2mm}}=(i,j)$.
\end{cor}
\proof
In \eqref{rowform} the term $\chi_{a_{i}}$ with $\nu_{i-1} = \nu_{i}$ ($i \ge 2$) cancels $t_{1}^{-1}t_{2}^{-1}\chi_{r_{i-1}}$, and the remaining terms are
$\chi_{a_{i}}$ with $a_{i} \in {\Add(\nu)}$ and $t_{1}^{-1}t_{2}^{-1}\chi_{r_{i}}$ with $r_{i} \in {\Rem(\nu)}$. Hence
\begin{align}
\label{shellrow}
\sum_{i=1}^{L+1} \chi_{a_{i}} - t_{1}^{-1}t_{2}^{-1} \sum_{i=1}^{L} \chi_{r_{i}}
= \sum_{s \in {\Add(\nu)}} \chi_{s} - t_{1}^{-1}t_{2}^{-1} \sum_{s \in {\Rem(\nu)}} \chi_{s},
\end{align}
and similarly for the dual.
In Lemma \ref{lem:rowchar} (a) the boxes $a_{i}$ with $i \in F \sqcup \lbrace k \rbrace$ removed from the sum form
$S' = S \sqcup \lbrace \rule{2.2mm}{2.2mm} \rbrace \subset {\Add(Y \setminus S)}$, and $\lbrace a_{i} \mid i \in F \rbrace = S$.
In (b) the boxes $r_{i}$ with $i \in F$ removed from the sum form $S \subset {\Rem(Y)}$, and $\lbrace r_{i} \mid i \in F,\ i \neq k \rbrace = S \setminus \lbrace \rule{2.2mm}{2.2mm} \rbrace$.
\endproof

The character of $T_{z} \mk Z_{i}$ itself is written in terms of the arm and leg lengths in Proposition \ref{prop:blupcorresp} of Appendix \ref{subsec:armleg}.
In \cite{FT} the matrix elements of the operators on the Hilbert schemes are derived from the character of the tangent space of the nested Hilbert scheme at the fixed points;
for $v = (n,n)$ and $(n+1,n)$, where $\mk Z_{0}(n,n) \cong \mk Z_{1}(n+1,n)$ is a fiber of the nested Hilbert scheme (Lemma \ref{lem:ZFl}),
Proposition \ref{prop:blupcorresp} is to be compared with it.
In the sequel we only use the differences in Lemma \ref{lem:rowchar} and Corollary \ref{lem:adarem}.

\subsection{Operators $e_i$ and $f_i$}
\label{subsec:operators}
For {$y = (Y,S) \in M^{0}(v)^{\mb T}$}, we set 
{$\lvert y \rangle = \lvert Y, S\rangle=\mo_{y}$.}
They form a basis of the localized $K$-theory group
$K_{\mathrm{loc}}(M^{0}(v))$ of the moduli space in the $0$-chamber (see Subsection \ref{subsubsec:Kloc}).
We denote by $\langle Y, S \rvert$ the linear function on $K_{\mathrm{loc}}(M^{0}(v))$
defined by $\langle Y, S \rvert \cdot
\lvert Y', S'\rangle = \delta_{
(Y,S), (Y',S')}$.

Recall that we have morphisms 
$p \colon \mk Z_{i} \to 
M^{0}(v)$ and $q \colon \mk Z_{i} \to 
M^{0}(v^{+i})$.
At a fixed point {$z = ((Y,S), (Y',S')) \in \mk Z_{i}^{\mb T}$} with the box $\rule{2.2mm}{2.2mm}$,
the fiber of the tautological line bundle $L_{i}$ has $\mb T$-weight $\chi_{\rule{2.2mm}{2.2mm}}$ by \eqref{v0v1}.
For $i=0,1$ and $r \in \Z$, we consider homomorphisms
\begin{align}
\label{eirfir}
\begin{aligned}
e_{i,r}&=q_{\ast} \left( L_{i}^{\otimes r} \otimes p^{\ast}(-) \right) \colon K(M^{0}(v)) \to K(M^{0}(v^{+i})),
\\
f_{i,r}&=p_{\ast} \left( L_{i}^{\otimes r} \otimes q^{\ast}(-) \right) \colon K(M^{0}(v^{+i})) \to K(M^{0}(v))
\end{aligned}
\end{align}
of the $\mb T$-equivariant $K$-groups.
They are defined without the localization, since $M^{0}(v)$, $M^{0}(v^{+i})$ are smooth and $p, q$ are proper (Remark \ref{rem:Zproj}).
We write $e_{i} = e_{i,0} = q_{\ast}p^{\ast}$ and $f_{i} = f_{i,0} = p_{\ast}q^{\ast}$, and consider the generating currents
\begin{align}
\label{currents}
e_{i}(z) = \sum_{r \in \Z} e_{i,r} z^{-r},
\quad
f_{i}(z) = \sum_{r \in \Z} f_{i,r} z^{-r},
\quad
\delta(z) = \sum_{r \in \Z} z^{r}.
\end{align}
The indices $i = 0, 1$ are the vertices of the quiver; the currents $e_{i}(z), f_{i}(z)$ correspond to the generators
$E_{i+1}(z), F_{i+1}(z)$ of the quantum toroidal algebra in \S \ref{subsec:qta} (see Subsection \ref{subsec:sinh}).
In the fixed point basis the matrix elements of $e_{i,r}$ and $f_{i,r}$ are those of $e_{i}$ and $f_{i}$ multiplied by $\chi_{\rule{2.2mm}{2.2mm}}^{r}$,
so that the matrix elements of $e_{i}(z)$ and $f_{i}(z)$ are those of $e_{i}$ and $f_{i}$ multiplied by $\delta(\chi_{\rule{2.2mm}{2.2mm}}/z)$.
We compute the matrix elements of $e_{i}$ and $f_{i}$ {in $K_{\mathrm{loc}}$ by the localization formula \eqref{locformula}.}
For the embeddings
$\iota \colon M(v)^{\mb T} \to M(v)$ and $\eta \colon \mk Z_{i}(v)^{\mb T} \to \mk Z_{i}(v)$,
we have the following diagrams:
\[
\xymatrix{
K(M^0(v^{+i})) & \ar[l]^-{q_{\ast}} 
K(\mk Z_{i}(v)) 
\\
K(M^0(v^{+i})^{\mb T}) 
\ar[u]_{\iota_{\ast}} & \ar[l]^-{q_{\mb T \ast}} 
K(\mk Z_{i}(v)^{\mb T}) \ar[u]_{\eta_{\ast}} 
},
\quad
\xymatrix{
K(\mathfrak{Z}_{i}(v)) \ar[d]^{\eta^{\ast}} 
& \ar[l]^-{p^{\ast}} K(M^0(v)) 
\ar[d]_{\iota^{\ast}}
\\
K(\mk Z_{i}(v)^{\mb T})
& \ar[l]^-{p_{\mb T}^{\ast}}   
K( M^0(v)^{\mb T} )
}
\]
where $p_{\mb T}=p|_{\mk Z_{i}(v)^{\mb T}} \colon \mk Z_{i}(v)^{\mb T} \to 
M^0(v)^{\mb T}$
and $q_{\mb T}=q|_{\mk Z_{i}(v)^{\mb T}} \colon \mk Z_{i}(v)^{\mb T} \to 
M^{0}(v^{+i})^{\mb T}$.
Here we use the same letter $\iota$ for the embedding $M^{0}(v^{+i})^{\mb T} \to M^{0}(v^{+i})$.
We also have the diagrams with $p$ and $q$ interchanged.
Then by the self-intersection formula, we have

\begin{align}
\label{selfint}
\begin{aligned}
q_{\ast} p^{\ast}
&=
\iota_{\ast}
q_{\mb T \ast}
(\eta_{\ast})^{-1} 
(\eta^{\ast})^{-1} p_{\mb T}^{\ast}
\iota^{\ast}
=
\frac{1}{\wedge_{-1} T_z^\ast \mk Z_{i}(v)}
\iota_{\ast} \circ
q_{\mb T \ast} \circ
p_{\mb T}^{\ast} \circ
\iota^{\ast},
\\
p_{\ast} q^{\ast}
&{}=
\iota_{\ast}
p_{\mb T \ast}
(\eta_{\ast})^{-1} 
(\eta^{\ast})^{-1} q_{\mb T}^{\ast}
\iota^{\ast}
=
\frac{1}{\wedge_{-1} T_z^\ast \mk Z_{i}(v)}
\iota_{\ast} \circ
p_{\mb T \ast} \circ
q_{\mb T}^{\ast} \circ
\iota^{\ast},
\end{aligned}
\end{align}
where the factor $1/\wedge_{-1} T_z^\ast \mk Z_{i}(v)$ is taken at each fixed point $z \in \mk Z_{i}(v)^{\mb T}$.
For $y \in M^0(v)^{\mb T}$ and $y' \in M^0(v^{+i})^{\mb T}$, we have
\begin{align}
\label{iotaOy}
\iota^{\ast} \mo_{y}
=\wedge_{-1} T^{\ast}_{y} M^0(v)
\cdot \mo_{y},
\qquad
\iota^{\ast} \mo_{y'}
=\wedge_{-1} T^{\ast}_{y'} M^0(v^{+i})
\cdot \mo_{y'}.
\end{align}

Setting $u = 1$ in \eqref{wdef}, by \eqref{selfint} and \eqref{iotaOy}, 
for $z = (y, y') \in \mk Z_{i}^{\mb T}$ with {$y = (Y,S)$ and $y' = (Y',S')$}, we have
\begin{align}
\label{efD}
\begin{aligned}
\langle Y', S' \rvert e_{i} \lvert Y, S \rangle
&= \frac{\wedge_{-1} T^{\ast}_{y} M^{0}(v)}{\wedge_{-1} T^{\ast}_{z} \mk Z_{i}}
= \wedge_{-1}\left( T^{\ast}_{y} M^{0}(v) - T^{\ast}_{z} \mk Z_{i} \right),
\\
\langle Y, S \rvert f_{i} \lvert Y', S' \rangle
&= \frac{\wedge_{-1} T^{\ast}_{y'} M^{0}(v^{+i})}{\wedge_{-1} T^{\ast}_{z} \mk Z_{i}}
= \wedge_{-1}\left( T^{\ast}_{y'} M^{0}(v^{+i}) - T^{\ast}_{z} \mk Z_{i} \right).
\end{aligned}
\end{align}
The differences of the characters are given in \eqref{charmkz0} --- \eqref{charmkz1+} and in Corollary \ref{lem:adarem}.
Note that the trivial weight $1$ does not appear in these four characters.
In Lemma \ref{lem:rowchar} (a) the term $-1$ of \eqref{charmkz0} is cancelled by the term $\chi_{\rule{2.2mm}{2.2mm}}/\chi_{a_{k}} = 1$ coming from $\rule{2.2mm}{2.2mm} = a_{k}$,
and in (b) the term $\chi_{\rule{2.2mm}{2.2mm}}/\chi_{r_{k}} = 1$ coming from $\rule{2.2mm}{2.2mm} = r_{k}$ is cancelled since $V_{1'} = V_{1} + \chi_{\rule{2.2mm}{2.2mm}}$;
this is why the sums omit $i = k$.
The remaining terms are not equal to $1$: the weights of distinct boxes are distinct, and
$t_{1}t_{2}\chi_{\rule{2.2mm}{2.2mm}} = \chi_{r_{i}}$ in (a) (resp.\ $t_{1}t_{2}\chi_{a_{i}} = \chi_{\rule{2.2mm}{2.2mm}}$ in (b)) would mean $\nu_{k-1} = \nu_{k}$ (resp.\ $\nu_{k+1} = \nu_{k}$),
so that $\rule{2.2mm}{2.2mm}$ would not be addable to $Y \setminus S$ (resp.\ removable from $Y$).
Hence {\eqref{wdef} with $u = 1$} is defined for these characters and has no factor $1 - 1 = 0$, so that the matrix elements \eqref{efD} are nonzero.

Hence by {\eqref{efD} and Corollary} \ref{lem:adarem}, we have
\begin{align}
\label{e0total}
e_{0} \mo_{{(Y,S)}}
&=
\sum_{\rule{2.2mm}{2.2mm} \in {\Add(Y\setminus S)} \setminus S}
\frac{
\prod_{{\color{lightgray} \rule{2.2mm}{2.2mm}} \in {\Rem(Y\setminus S)}} 
(1- \frac{\chi_{{\color{lightgray} \rule{2.2mm}{2.2mm}}}}
{t_{1} t_{2}\chi_{\rule{2.2mm}{2.2mm}}})}
{\prod_{{\color{lightgray} \rule{2.2mm}{2.2mm}} \in {\Add(Y\setminus S)} \setminus S'} 
(1-{\chi_{{\color{lightgray} \rule{2.2mm}{2.2mm}}}
\over 
\chi_{\rule{2.2mm}{2.2mm}}})}
\cdot \mo_{{(Y \sqcup \lbrace \rule{2.2mm}{2.2mm} \rbrace,\, S \sqcup \lbrace \rule{2.2mm}{2.2mm} \rbrace)}},
\\
\label{f0total}
f_{0} \mo_{{(Y',S')}}
&=
\sum_{\rule{2.2mm}{2.2mm} \in S'}
\prod_{{\color{lightgray} \rule{2.2mm}{2.2mm}} \in S} 
{1
\over
(1- {\chi_{\rule{2.2mm}{2.2mm}}
\over
\chi_{{\color{lightgray} \rule{2.2mm}{2.2mm}}}})
}
\cdot \mo_{{(Y' \setminus \lbrace \rule{2.2mm}{2.2mm} \rbrace,\, S' \setminus \lbrace \rule{2.2mm}{2.2mm} \rbrace)}},
\\
\label{e1total}
e_{1} \mo_{{(Y,S)}}
&=
\sum_{\rule{2.2mm}{2.2mm} \in S}
\prod_{{\color{lightgray} \rule{2.2mm}{2.2mm}} \in S' } 
{1
\over
(1- {\chi_{{\color{lightgray} \rule{2.2mm}{2.2mm}}}
\over
\chi_{\rule{2.2mm}{2.2mm}}})
}
\cdot \mo_{{(Y,\, S \setminus \lbrace \rule{2.2mm}{2.2mm} \rbrace)}},
\\
\label{f1total}
f_{1} \mo_{{(Y',S')}}
&=
\sum_{\rule{2.2mm}{2.2mm}
\in  {\Rem(Y')} \setminus S'}
{\prod_{{\color{lightgray} \rule{2.2mm}{2.2mm}} \in {\Add(Y')}} 
(1- 
{\chi_{\rule{2.2mm}{2.2mm}}
\over 
t_1 t_2 \chi_{{\color{lightgray} \rule{2.2mm}{2.2mm}}}})
\over
\prod_{{\color{lightgray} \rule{2.2mm}{2.2mm}} \in {\Rem(Y')} \setminus S} 
(1- 
{\chi_{\rule{2.2mm}{2.2mm}}
\over 
\chi_{{\color{lightgray} \rule{2.2mm}{2.2mm}}}})
}
\cdot \mo_{{(Y',\, S' \sqcup \lbrace \rule{2.2mm}{2.2mm} \rbrace)}},
\end{align}
where $S' = S \sqcup \lbrace \rule{2.2mm}{2.2mm} \rbrace$ in \eqref{e0total}, $S = S' \setminus \lbrace \rule{2.2mm}{2.2mm} \rbrace$ in \eqref{f0total},
$S' = S \setminus \lbrace \rule{2.2mm}{2.2mm} \rbrace$ in \eqref{e1total}, and $S = S' \sqcup \lbrace \rule{2.2mm}{2.2mm} \rbrace$ in \eqref{f1total}.

We set $F=\lbrace i \mid (i, \lambda_i) \in S \rbrace$, 
and $\sigma_i= \begin{cases} 1 & i\in F \\ 
0 & i \not \in F.\end{cases}$
We write $Y = (\lambda_1 \geq \lambda_2 \geq \cdots)$, and
in the following proposition and its proof we denote by $k$
the row index of the black box $\rule{2.2mm}{2.2mm}$:
in (1) the box $\rule{2.2mm}{2.2mm} = (k, \lambda_k+1)$ is added
to the $k$-th row of $Y$ with a mark, and
in (2) the box $\rule{2.2mm}{2.2mm} = (k, \lambda_k)$ is the marked box
at the end of the $k$-th row.
This $k$ is different from $k = v_0 - v_1 = \lvert S \rvert$ used elsewhere,
and it corresponds to the row index in \cite[(5.9)--(5.12)]{KOS}.
We use these notations to show \eqref{e0total}-\eqref{e1total}
coincide with \cite[(5.9)-(5.12)]{KOS}.
\begin{prop}
\label{conj}
(1) When $(Y',S')=(Y \sqcup 
\lbrace \rule{2.2mm}{2.2mm} \rbrace,
S \sqcup 
\lbrace \rule{2.2mm}{2.2mm} \rbrace)$,
we have 
\begin{align}
\label{e0}
\langle Y', S' \rvert
e_{0} \lvert Y, S \rangle
&=
\frac{\prod_{{\color{lightgray} \rule{2.2mm}{2.2mm}} \in {\Rem(Y \setminus S)}} 
1- \frac{\chi_{{\color{lightgray} \rule{2.2mm}{2.2mm}}}}
{t_{1} t_{2}\chi_{\rule{2.2mm}{2.2mm}}}}
{\prod_{{\color{lightgray} \rule{2.2mm}{2.2mm}} \in {\Add(Y\setminus S)} \setminus S' } 
1-\frac{\chi_{{\color{lightgray} \rule{2.2mm}{2.2mm}}}}
{\chi_{\rule{2.2mm}{2.2mm}}}}
=\frac
{(1-t_1^{-1})\prod_{i=1 \atop i \neq k}^{\infty}
1- 
t_1^{k-i-1} t_2^{\lambda_k-\lambda_i+\sigma_i}}
{
(1- t_1^{k-i} t_2^{\lambda_k-\lambda_i})^{\delta_{\sigma_i, 0}}},
\\
\langle Y, S \rvert
f_{0} \lvert Y', S' \rangle
&=\prod_{{\color{lightgray} \rule{2.2mm}{2.2mm}} \in S} 
\frac{1}
{1- \frac{\chi_{\rule{2.2mm}{2.2mm}}}
{\chi_{{\color{lightgray} \rule{2.2mm}{2.2mm}}}}}
= \frac{1}
{\prod_{i \in F}
1- t_1^{i-k} t_2^{\lambda_i-\lambda_k-1}}
\end{align}
(2) When
$(Y' ,S')= (Y, S \setminus  \lbrace \rule{2.2mm}{2.2mm} \rbrace)$,
we have 
\begin{align}
\label{e1}
\langle Y', S' \rvert
e_{1} \lvert Y, S \rangle
&=
\prod_{{\color{lightgray} \rule{2.2mm}{2.2mm}} \in S' } 
\frac{1}
{
1- \frac{\chi_{{\color{lightgray} \rule{2.2mm}{2.2mm}}}}
{\chi_{\rule{2.2mm}{2.2mm}}}
}
=
\prod_{i \in F \atop i \neq k}
\frac{1}{
1- t_1^{k-i} t_2^{\lambda_k-\lambda_i}},
\\
\langle Y, S \rvert
f_{1} \lvert Y', S' \rangle
&=
\frac{\prod_{{\color{lightgray} \rule{2.2mm}{2.2mm}} \in {\Add(Y)}}
1- \frac{\chi_{\rule{2.2mm}{2.2mm}}}
{t_1 t_2 \chi_{{\color{lightgray} \rule{2.2mm}{2.2mm}}}}}
{\prod_{{\color{lightgray} \rule{2.2mm}{2.2mm}} \in {\Rem(Y)} \setminus S}
1- \frac{\chi_{\rule{2.2mm}{2.2mm}}}
{\chi_{{\color{lightgray}\rule{2.2mm}{2.2mm}}}}}
=
\frac{
(1-t_1^{-1})
\prod_{i=1 \atop i \neq k}^{\infty}
1- 
t_1^{i-k-1} t_2^{\lambda_i-\lambda_k}}
{(1- t_1^{i-k} t_2^{\lambda_i-\lambda_k})^{\delta_{\sigma_i, 0}}}
.
\end{align}
Here the factor $(1-t_1^{-1})$ accounts for the $k$-th row, which is excluded
from the products over $i \neq k$ (see the proof).
\end{prop}
\proof
To show the above results, we first note the following fact. For a partition $Y=(\lambda_1 \geq \lambda_2 \geq \ldots)$, 
defining  ${\overline{\Rem}(Y)} = \{ (i, \lambda_i) \}_{1 \leq i \leq \ell(Y)} $ and ${\overline{\Add}(Y)} = \{ (i, \lambda_i+1) \}_{1 \leq i \leq \ell(Y)+1} $, 
we have ${\overline{\Rem}(Y)} \supset {\Rem(Y)}$ and ${\overline{\Add}(Y)} \supset {\Add(Y)}$. Then the elements in ${\overline{\Rem}(Y)} \setminus {\Rem(Y)}$ are
in one to one correspondence with the elements in ${\overline{\Add}(Y)} \setminus {\Add(Y)}$. Namely $\Box = (i, \lambda_i) \in {\overline{\Rem}(Y)} \setminus {\Rem(Y)}$,
if and only if $\Box^\prime = (i+1, \lambda_{i+1} +1) \in {\overline{\Add}(Y)} \setminus {\Add(Y)}$. Since $\chi_\Box = t_1t_2  \chi_{\Box^\prime}$, by multiplying 
a common factor in the numerator and the denominator, we can replace {$\Rem$ and $\Add$} in \eqref{e0} and \eqref{e1} with {$\overline{\Rem}$ and $\overline{\Add}$}.

Recall that $\rule{2.2mm}{2.2mm} = (k, \lambda_k+1)$ in (1) and $\rule{2.2mm}{2.2mm} = (k, \lambda_k)$ in (2),
where $\lambda_i$ are the lengths of the rows of $Y$.
Note that the initial super partition $\Lambda$ in \cite[(5.10)]{KOS} is $(Y', S')$ for $f_0$, whose $k$-th row has length $\lambda_k+1$. 
We also note that as a partition $Y \setminus S = \{ \lambda_i - \sigma_i \}$. 
Let us set $q=t_2$ and $t=t_1^{-1}$ so that $\chi_{\Box} = q^{1-j} t^{i-1} $ for $\Box = (i,j)$. 
As a consequence we have
\begin{align}
\langle Y', S' \rvert e_{0} \lvert Y, S \rangle
&=
\frac{
\prod_{\Box \in {\overline{\Rem}(Y \setminus S)}}
(1- \frac{\chi_{\Box}}
{t_{1} t_{2}\chi_{\rule{1.5mm}{1.5mm}}})}
{\prod_{\Box \in {\overline{\Add}(Y\setminus S)} \setminus S' }
(1-\frac{\chi_{\Box}}
{\chi_{\rule{1.5mm}{1.5mm}}})}
= (1-t) \prod_{\substack{i=1 \\ i \neq k}}^\infty \frac{ 1- q^{((\lambda_k+1) - (\lambda_i-\sigma_i) -1)}t^{i-k+1}}
{(1- q^{((\lambda_k+1)-(\lambda_i+1))}t^{i-k})^{\delta_{\sigma_i,0}}}, 
\\
\langle Y, S \rvert
f_{0} \lvert Y', S' \rangle
&=\prod_{\Box \in S} 
{1
\over
(1- {\chi_{\rule{1.5mm}{1.5mm}}
\over
\chi_{\Box}})
}
=  \prod_{i \in F} \frac{1}{1- q^{\lambda_i - (\lambda_k+1)}t^{k-i}}, \\
\langle Y', S' \rvert
e_{1} \lvert Y, S \rangle
&=
\prod_{\Box \in S' } 
{1
\over
(1- {\chi_{\Box}
\over
\chi_{\rule{1.5mm}{1.5mm}}})
}
= \prod_{\substack{i \in F \\ i \neq k}} \frac{1}{1- q^{\lambda_k - \lambda_i}t^{i-k}}, \\
\langle Y, S \rvert
f_{1} \lvert Y', S' \rangle
&=
{\prod_{\Box \in {\overline{\Add}(Y)}} 
(1- 
{\chi_{\rule{1.5mm}{1.5mm}}
\over 
t_1 t_2 \chi_{\Box}})
\over
\prod_{\Box \in {\overline{\Rem}(Y)} \setminus S} 
(1- 
{\chi_{\rule{1.5mm}{1.5mm}}
\over 
\chi_{\Box}}) }
= (1-t) \prod_{\substack{i=1 \\ i \neq k}}^\infty \frac{1-q^{(\lambda_i+1)-\lambda_k-1}t^{k-i+1}}
{(1- q^{\lambda_i - \lambda_k}t^{k-i})^{\delta_{\sigma_i,0}}}.
\end{align}
Here the factor $(1-t)$ in the first and the last formulas comes from the box
$(k, \lambda_k) \in {\overline{\Rem}(Y \setminus S)}$, resp. $(k, \lambda_k+1) \in {\overline{\Add}(Y)}$,
which gives $1 - t_1^{-1} = 1-t$ and is excluded from the products over $i \neq k$;
when this box does not exist, that is, $\lambda_k = 0$ for $e_0$, the same factor arises
from the tail of the infinite product.
We see a complete matching with the $u \to 1$ limits of the ratios of
the Nekrasov factors in \cite[(5.9)--(5.12)]{KOS} up to
normalization factors.
\endproof

\paragraph{Moves and currents.}
{For a fixed point $y = (Y,S)$ and $r \in \Z$, the matrix elements of $e_{i,r}, f_{i,r}$ ($i = 0, 1$) are nonzero exactly for the following fixed points $y'$:
\begin{align}
\label{moves}
\begin{aligned}
\langle y' \rvert e_{0,r} \lvert y \rangle \neq 0 &\iff y' = (Y \sqcup \lbrace \bx \rbrace, S \sqcup \lbrace \bx \rbrace), & \bx &\in {\Add(Y \setminus S)} \setminus S,
\\
\langle y' \rvert e_{1,r} \lvert y \rangle \neq 0 &\iff y' = (Y, S \setminus \lbrace \bx \rbrace), & \bx &\in S,
\\
\langle y' \rvert f_{0,r} \lvert y \rangle \neq 0 &\iff y' = (Y \setminus \lbrace \bx \rbrace, S \setminus \lbrace \bx \rbrace), & \bx &\in S,
\\
\langle y' \rvert f_{1,r} \lvert y \rangle \neq 0 &\iff y' = (Y, S \sqcup \lbrace \bx \rbrace), & \bx &\in {\Rem(Y)} \setminus S.
\end{aligned}
\end{align}
Indeed, by \S \ref{subsec:corrdiagram} these are the fixed points $y'$ with $(y, y') \in \mk Z_{i}^{\mb T}$ for $e_{i,r}$ and with $(y', y) \in \mk Z_{i}^{\mb T}$ for $f_{i,r}$,
and the matrix elements \eqref{efD} are nonzero, as we noted after Lemma \ref{lem:rowchar}.
In particular, $\langle y' \rvert f_{i,r} \lvert y \rangle \neq 0$ if and only if $\langle y \rvert e_{i,s} \lvert y' \rangle \neq 0$.
We call such a pair $(y, y')$ a move by $g = e_{i}, f_{i}$ at the box $\bx$, and write ${y' \xleftarrow{g,\, \bx} y}$.}
Note that $S \subset {\Add(Y \setminus S)}$ and ${\Add(Y \setminus S)} \cap Y = S$.
In terms of the super Young diagram, {a move by $e_{0}$ adds a marked box, a move by $e_{1}$ removes the mark of a marked box, a move by $f_{0}$ removes a marked box, and a move by $f_{1}$ marks a removable box without mark}
(cf.\ the diagrams of \cite[\S 3.3]{KOS}).
In the following pictures of the super Young diagrams, where only the right end of a row is drawn, the four moves are
\newcommand{\rowpic}[4]{%
\begin{scope}[shift={(#2,#1)}]
\draw[thick] (-3.5,0.5) -- (-0.5,0.5);
\draw[thick] (-3.5,-0.5) -- (-0.5,-0.5);
\node at (-2,0) {$\cdots\cdots$};
\syb{0}{#3}
\ifnum#4=1 \trbox{#3}{0}\fi
\end{scope}}
\[
\raisebox{-40.322pt}{\includegraphics[trim=0.00 0.00 1.14 0.66]{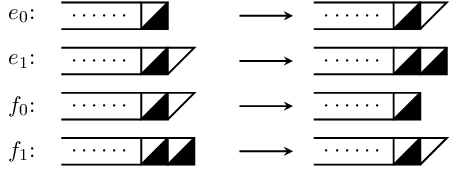}}
\]
{We write $g_{0} = e_{i,0}, f_{i,0}$ for the zero mode of the current $g(z) = e_{i}(z), f_{i}(z)$.}
Since the matrix elements of $e_{i,r}, f_{i,r}$ are those of $e_{i,0}, f_{i,0}$ multiplied by $\chi_{\bx}^{r}$, we have
\begin{align}
\label{curdelta}
\langle y' \rvert g(z) \lvert y \rangle = \langle y' \rvert g_{0} \lvert y \rangle\, \delta(\chi_{\bx}/z).
\end{align}

\subsection{Relations among the currents}
\label{subsec:relations}
\label{subsec:cartan}

In this subsection we state the relations among the currents of the operators $e_{i}, f_{i}$ in \S \ref{subsec:operators}.

We introduce multiplication operators $\Psi_{i}(z)$ for $i=0,1$, defined by the tautological bundles $\mc V_{0}, \mc V_{1}$, and their expansions $\psi^{\pm}_{i}(z)$.
They appear in the commutators of $e_{i}(z)$ and $f_{i}(z)$ (Theorem \ref{thm:raw}), as the Cartan generators $\psi^{\pm}_{j}$ of the quantum toroidal $\mk{gl}_{1}$ algebra
in \cite[Theorem 3.5]{FT}.

For a partition $\mu$, we set $V_{\mu}=\sum_{s \in \mu}
\chi_{s}$.
{By \eqref{rowform} and \eqref{shellrow} for $\nu = \mu$ we have the identity}
\begin{align}
\label{shell}
\sum_{s \in {\Add(\mu)}} \chi_{s}
- t_{1}^{-1} t_{2}^{-1} \sum_{s \in {\Rem(\mu)}} \chi_{s}
= 1 - (1-t_{1}^{-1})(1-t_{2}^{-1}) V_{\mu},
\end{align}
together with its dual version obtained by replacing
$\chi_{s}$ with $\chi_{s}^{-1}$ and $t_{1}, t_{2}$ with
$t_{1}^{-1}, t_{2}^{-1}$.

With the notation \eqref{exterior-series}, following \cite[(11)]{FT} we use the generating series
\begin{align*}
a(z) = \wedge_{-1/z} \mc V_{1},
\quad
a^{\vee}(z) = \wedge_{-z} \mc V_{0}^{\vee}
\end{align*}
with coefficients in {$K(M^{0}(v))$, which are defined without the localization.}
{At the fixed point $y = (Y,S)$, we have $\ch \mc V_{0}|_{y} = \ch Y$ and $\ch \mc V_{1}|_{y} = \ch (Y \setminus S)$ by \S \ref{subsec:fixedpoints}, so that
\[
a(z)|_{y} = \prod_{s \in Y \setminus S} \Big(1 - \frac{\chi_{s}}{z}\Big),
\qquad
a^{\vee}(z)|_{y} = \prod_{s \in Y} \Big(1 - \frac{z}{\chi_{s}}\Big).
\]
When $v_{0} = v_{1}$, we have $S = \emptyset$, and $a(z)$ is the generating series in \cite[(11)]{FT} (see \eqref{wedgeVY}).}
\begin{defn}
\label{defn:cartan}
On the localized $K$-group of $M^{0}(v)$ with
$k=v_{0}-v_{1}$, we define multiplication operators
\begin{align}
\label{psi0}
{\Psi_{0}}(z)
&=
(-z)^{-k} \,
\det \mc V_{0} \otimes (\det \mc V_{1})^{-1}
\cdot
{1 \over 1- z^{-1}}
\cdot
{a(z) \, a(t_{1}t_{2}z)
\over
a(t_{1}z)\, a(t_{2}z)},
\\
\label{psi1}
{\Psi_{1}}(z)
&=
(-z)^{k} \,
\det \mc V_{1} \otimes (\det \mc V_{0})^{-1}
\cdot
\left( 1- {z \over t_{1}t_{2}} \right)
\cdot
{a^{\vee}(z/t_{1}) \, a^{\vee}(z/t_{2})
\over
a^{\vee}(z) \, a^{\vee}(z/t_{1}t_{2})},
\end{align}
and define $\psi_{i}^{+}(z)$ (resp. $\psi_{i}^{-}(z)$) as the
expansion of the rational function $\Psi_{i}(z)|_{y}$ at each fixed
point $y$ as a formal Laurent series in $z^{-1}$ (resp. in $z$),
that is, the expansion in the region $|z| \gg 1$ (resp. $|z| \ll 1$).
\end{defn}
Both $\psi_{i}^{+}(z)$ and $\psi_{i}^{-}(z)$ represent the same
rational function $\Psi_{i}(z)$, namely $\Psi_{i}(z)$ is not the sum of
them. They differ as formal series by a sum of delta functions
supported at the poles of $\Psi_{i}(z)|_{y}$: for a single pole we have
\[
(1-p/z)^{-1} \big|_{|z|>|p|} - (1-p/z)^{-1} \big|_{|z|<|p|}
= \sum_{n \in \mb Z} (p/z)^{n} = \delta(p/z).
\]
This difference $\psi_{i}^{+}(z) - \psi_{i}^{-}(z)$ is computed
in Step 4 of the proof of Theorem \ref{thm:raw} {in Appendix \ref{sec:proofraw}.}
By Lemma \ref{lem:psieigen} below, the mode expansions of $\psi^{+}_{0}(z)$, $\psi^{-}_{0}(z)$, $\psi^{+}_{1}(z)$, $\psi^{-}_{1}(z)$
start from $z^{-k}$, $z^{1-k}$, $z^{k+1}$, $z^{k}$, respectively.
The dependence on $k$ comes from the monomial factors $(-z)^{\mp k}$ in \eqref{psi0} and \eqref{psi1}.

\begin{lem}
\label{lem:psieigen}
For {$y = (Y,S) \in M^{0}(v)^{\mb T}$}, the
operators ${\Psi_{0}}(z), {\Psi_{1}}(z)$ act on $\mo_{y}$ by
multiplication as follows:
\begin{align}
\label{psi0eigen}
{\Psi_{0}}(z) \Big|_{y}
&=
{\displaystyle
\prod_{{\color{lightgray} \rule{2.2mm}{2.2mm}} \in {\Rem(Y \setminus S)}}
\left( 1- {\chi_{{\color{lightgray} \rule{2.2mm}{2.2mm}}} \over t_{1}t_{2} z} \right)
\over
\displaystyle
\prod_{{\color{lightgray} \rule{2.2mm}{2.2mm}} \in {\Add(Y \setminus S)} \setminus S}
\left( 1- {\chi_{{\color{lightgray} \rule{2.2mm}{2.2mm}}} \over z} \right)
\cdot
\prod_{{\color{lightgray} \rule{2.2mm}{2.2mm}} \in S}
\left( 1- {z \over \chi_{{\color{lightgray} \rule{2.2mm}{2.2mm}}}} \right)},
\\
\label{psi1eigen}
{\Psi_{1}}(z) \Big|_{y}
&=
{\displaystyle
\prod_{{\color{lightgray} \rule{2.2mm}{2.2mm}} \in {\Add(Y)}}
\left( 1- {z \over t_{1}t_{2} \chi_{{\color{lightgray} \rule{2.2mm}{2.2mm}}}} \right)
\over
\displaystyle
\prod_{{\color{lightgray} \rule{2.2mm}{2.2mm}} \in {\Rem(Y)} \setminus S}
\left( 1- {z \over \chi_{{\color{lightgray} \rule{2.2mm}{2.2mm}}}} \right)
\cdot
\prod_{{\color{lightgray} \rule{2.2mm}{2.2mm}} \in S}
\left( 1- {\chi_{{\color{lightgray} \rule{2.2mm}{2.2mm}}} \over z} \right)}.
\end{align}
\end{lem}
\proof
We first show \eqref{psi0eigen}.
Since each marked box is addable to $Y \setminus S$, we have
$S \subset {\Add(Y \setminus S)}$.
Using
$1- \chi_{{\color{lightgray} \rule{2.2mm}{2.2mm}}}/z
= -(\chi_{{\color{lightgray} \rule{2.2mm}{2.2mm}}}/z)
(1- z/ \chi_{{\color{lightgray} \rule{2.2mm}{2.2mm}}})$
for the boxes in $S$, the right hand side of
\eqref{psi0eigen} is equal to
\[
(-z)^{-k}
\prod_{{\color{lightgray} \rule{2.2mm}{2.2mm}} \in S}
\chi_{{\color{lightgray} \rule{2.2mm}{2.2mm}}}
\cdot
{\prod_{{\color{lightgray} \rule{2.2mm}{2.2mm}} \in {\Rem(Y \setminus S)}}
\left( 1- \chi_{{\color{lightgray} \rule{2.2mm}{2.2mm}}} / t_{1}t_{2} z \right)
\over
\prod_{{\color{lightgray} \rule{2.2mm}{2.2mm}} \in {\Add(Y \setminus S)}}
\left( 1- \chi_{{\color{lightgray} \rule{2.2mm}{2.2mm}}} / z \right)}.
\]
Here
$\prod_{{\color{lightgray} \rule{2.2mm}{2.2mm}} \in S}
\chi_{{\color{lightgray} \rule{2.2mm}{2.2mm}}}$
is the weight of
$\det \mc V_{0} \otimes (\det \mc V_{1})^{-1}$ at $y$ by
\eqref{v0v1}. {Applying $\wedge_{-1/z}$ of \eqref{wdef} with $u = 1/z$ to both sides of \eqref{shell} for $\mu = Y \setminus S$ and taking the inverses, we get}
\begin{align*}
{\prod_{{\color{lightgray} \rule{2.2mm}{2.2mm}} \in {\Rem(Y \setminus S)}}
\left( 1- \chi_{{\color{lightgray} \rule{2.2mm}{2.2mm}}} / t_{1}t_{2} z \right)
\over
\prod_{{\color{lightgray} \rule{2.2mm}{2.2mm}} \in {\Add(Y \setminus S)}}
\left( 1- \chi_{{\color{lightgray} \rule{2.2mm}{2.2mm}}} / z \right)}
&=
{1 \over 1- z^{-1}}
\cdot
\prod_{{\color{lightgray} \rule{2.2mm}{2.2mm}} \in Y \setminus S}
{\left( 1- \chi_{{\color{lightgray} \rule{2.2mm}{2.2mm}}}/z \right)
\left( 1- \chi_{{\color{lightgray} \rule{2.2mm}{2.2mm}}}/t_{1}t_{2}z \right)
\over
\left( 1- \chi_{{\color{lightgray} \rule{2.2mm}{2.2mm}}}/t_{1}z \right)
\left( 1- \chi_{{\color{lightgray} \rule{2.2mm}{2.2mm}}}/t_{2}z \right)}
\\
&=
{1 \over 1- z^{-1}}
\cdot
{a(z) \, a(t_{1}t_{2}z)
\over
a(t_{1}z)\, a(t_{2}z)}
\Bigg|_{y}.
\end{align*}
This gives \eqref{psi0eigen}.

We can show \eqref{psi1eigen} in a similar manner. We have $S \subset {\Rem(Y)}$, and using
$1 - \chi_{{\color{lightgray} \rule{2.2mm}{2.2mm}}}/z = -(\chi_{{\color{lightgray} \rule{2.2mm}{2.2mm}}}/z)(1 - z/\chi_{{\color{lightgray} \rule{2.2mm}{2.2mm}}})$ 
for the boxes in $S$, the right hand side of \eqref{psi1eigen} is equal to
\[
(-z)^{k} \prod_{{\color{lightgray} \rule{2.2mm}{2.2mm}} \in S} \chi_{{\color{lightgray} \rule{2.2mm}{2.2mm}}}^{-1}
\cdot
{\prod_{{\color{lightgray} \rule{2.2mm}{2.2mm}} \in {\Add(Y)}} \left( 1 - z/t_{1}t_{2}\chi_{{\color{lightgray} \rule{2.2mm}{2.2mm}}} \right)
\over
\prod_{{\color{lightgray} \rule{2.2mm}{2.2mm}} \in {\Rem(Y)}} \left( 1 - z/\chi_{{\color{lightgray} \rule{2.2mm}{2.2mm}}} \right)}.
\]
Here $\prod_{{\color{lightgray} \rule{2.2mm}{2.2mm}} \in S} \chi_{{\color{lightgray} \rule{2.2mm}{2.2mm}}}^{-1}$ is the weight of $\det \mc V_{1} \otimes (\det \mc V_{0})^{-1}$ at $y$.
Applying $\wedge_{-z/t_{1}t_{2}}$ to both sides of the dual version of \eqref{shell} for $\mu = Y$, we get
\[
{\prod_{{\color{lightgray} \rule{2.2mm}{2.2mm}} \in {\Add(Y)}} \left( 1 - z/t_{1}t_{2}\chi_{{\color{lightgray} \rule{2.2mm}{2.2mm}}} \right)
\over
\prod_{{\color{lightgray} \rule{2.2mm}{2.2mm}} \in {\Rem(Y)}} \left( 1 - z/\chi_{{\color{lightgray} \rule{2.2mm}{2.2mm}}} \right)}
=
\left( 1 - {z \over t_{1}t_{2}} \right)
\cdot
{a^{\vee}(z/t_{1}) \, a^{\vee}(z/t_{2})
\over
a^{\vee}(z) \, a^{\vee}(z/t_{1}t_{2})}
\Bigg|_{y},
\]
which gives \eqref{psi1eigen}.
\endproof

For $i, j = 0, 1$ we set $\Theta_{ij}(z,w) = P_{ij}(z,w)/Q_{ij}(z,w)$ with
\begin{align}
\label{theta}
\begin{aligned}
P_{00} = P_{11} &= w, & Q_{00} = Q_{11} &= z,
\\
P_{01} &= z(z-w)(t_{1}t_{2}z-w), & Q_{01} &= w(t_{1}z-w)(t_{2}z-w),
\\
P_{10} &= z(z-t_{1}w)(z-t_{2}w), & Q_{10} &= w(z-w)(z-t_{1}t_{2}w),
\end{aligned}
\end{align}
so that $\Theta_{ij}(z,w)\, \Theta_{ji}(w,z) = 1$.

\begin{thm}
\label{thm:raw}
On $\bigoplus_{v} K_{\mathrm{loc}}(M^{0}(v))$ the currents $e_{i}(z), f_{i}(z)$ in \eqref{currents} and $\psi^{\pm}_{i}(z)$ in Definition \ref{defn:cartan}
satisfy the following relations for $i, j = 0, 1$:
\begin{align}
\label{gl11-1}
Q_{ij}(z,w)\, e_{i}(z)e_{j}(w) &= - P_{ij}(z,w)\, e_{j}(w)e_{i}(z),
\\
\label{gl11-2}
P_{ij}(z,w)\, f_{i}(z)f_{j}(w) &= - Q_{ij}(z,w)\, f_{j}(w)f_{i}(z),
\\
\label{gl11-3}
[e_{i}(z), f_{j}(w)] &= \delta_{ij}\, \delta(z/w) \big( \psi_{i}^{-}(z) - \psi_{i}^{+}(z) \big),
\\
\label{gl11-4}
Q_{ij}(z,w)\, \psi_{i}^{\pm}(z)e_{j}(w) &= - P_{ij}(z,w)\, e_{j}(w)\psi_{i}^{\pm}(z),
\\
\label{gl11-5}
P_{ij}(z,w)\, \psi_{i}^{\pm}(z)f_{j}(w) &= - Q_{ij}(z,w)\, f_{j}(w)\psi_{i}^{\pm}(z),
\end{align}
where $[e_{i}(z), f_{j}(w)] = e_{i}(z)f_{j}(w) - f_{j}(w)e_{i}(z)$ is the commutator, and the $\psi^{\pm}_{i}(z)$ commute with each other.
\end{thm}

The relations \eqref{gl11-1}--\eqref{gl11-5} are analogues of the relations (1)--(5) of the quantum toroidal $\mk{gl}_{1|1}$ algebra in \cite{FT}.
The proof of Theorem \ref{thm:raw} is given in Appendix \ref{sec:proofraw}.

\section{Complete matching with the quiver quantum toroidal algebra}
\label{sec:matching}

In this section we compare the operators of \S \ref{sec:corresp} with the quiver quantum toroidal algebra
\cite{Galakhov:2021xum, Galakhov:2021vbo, Noshita:2021dgj}.
After recalling the algebra in \S \ref{subsec:qta}, in \S \ref{subsec:sinh} we multiply the operators by the square roots of the determinants of the tangent bundles
and state the main result of this section:
the resulting currents $E_{i}(z), F_{i}(z), K_{i}^{\pm}(z)$ satisfy the relations of \S \ref{subsec:qta} with the structure function $\varphi^{j \Rightarrow i}$ itself and with the shift
$(r_{1}, r_{2}) = (-1, 1)$ (Theorem \ref{thm:sinh}).
In \S \ref{subsec:proofsinh} we prove Theorem \ref{thm:sinh} by the relations among the currents of the operators without the normalization (Theorem \ref{thm:raw} in \S \ref{subsec:relations})
and the computations in their proof in Appendix \ref{sec:proofraw}.
In \S \ref{subsec:fock} we show that the representation coincides with the super Fock module of \cite{KOS2} (Theorem \ref{thm:fock}).
On the part $v_{0} = v_{1}$ the composites of the operators agree with the operators of Feigin--Tsymbaliuk \cite{FT} 
on the Hilbert schemes (Theorem \ref{thm:composite} in Appendix \ref{subsec:composite}).

\subsection{Quantum toroidal algebra of type $\mathfrak{gl}_{1|1}$}
\label{subsec:qta}

The shifted quantum toroidal algebra $\mathcal{U}_{q,t}(\widehat{\widehat{\mathfrak{gl}}}_{1|1})$
of type $\mathfrak{gl}_{1\vert 1}$ is generated by $E_{i,k}, F_{i,k}, K_{i, \pm r}^{\pm}$
and a central element $C$, where $i \in \{1,2 \}, k \in \mathbb{Z}$ and $r \in \mathbb{Z}_{\geq 0}$. 
The algebra is $\mathbb{Z}_2$-graded. The generators $E_{i,k}, F_{i,k}$ are odd and the other generators are even.
To write down the defining relations of the algebra it is convenient to introduce the generating currents;
\begin{align}\label{EF-modes}
E_i(z) &= \sum_{k \in \mathbb{Z}} E_{i,k} z^{-k}, \qquad F_i(z) = \sum_{k \in \mathbb{Z}} F_{i,k} z^{-k}, \\
K_i^{\pm}(z) &= \sum_{r \geq 0} K_{i, \pm r}^{\pm} z^{\mp r}
= K_{i,0}^{\pm} \exp 
\left( \pm \sum_{r=1}^\infty H_{i, \pm r}z^{\mp r} \right).
\end{align}
One of the canonical ways to write down the commutation relations of the quantum toroidal algebra 
is based on the deformed Cartan matrix.
However, for the Lie superalgebra $\mathfrak{gl}_{1\vert 1}$ the Cartan matrix vanishes and this does not work.
We employ the idea of the quiver quantum toroidal algebra to deduce the commutation relations 
\cite{Galakhov:2021xum, Galakhov:2021vbo, Noshita:2021dgj},
which are given by\footnote{Usually we impose $K_{i,0}^{+} K_{i,0}^{-} = K_{i,0}^{-} K_{i,0}^{+} =1$ 
for the zero modes of the unshifted algebra. But in the shifted case we do not assume it.
There are also Serre relations, which we omit in this paper.}
\begin{align}\label{K-zero-mode}
K_i^{\pm}(z) K_j^{\pm}(w) &= K_j^{\pm}(w) K_i^{\pm}(z),
\\
\label{KK-com}
K_i^{-}(z) K_j^{+}(w) &= \frac{\varphi^{j \Rightarrow i}(z,Cw)}{\varphi^{j \Rightarrow i}(Cz,w)}
K_j^{+}(w) K_i^{-}(z),
\\
\label{KE-com}
K_i^{\pm}(C^{\frac{1\mp 1}{2}}z) E_j(w) &= \varphi^{j \Rightarrow i}(z,w)  
E_j(w) K_i^{\pm}(C^{\frac{1\mp 1}{2}}z), 
\\
\label{KF-com}
K_i^{\pm}(C^{\frac{1\pm 1}{2}}z) F_j(w) &= \varphi^{j \Rightarrow i}(z,w)^{-1}  
F_j(w) K_i^{\pm}(C^{\frac{1\pm 1}{2}}z),
\\
\label{shifted}
\left[ E_i(z), F_j(w) \right]_{+} &= \delta_{ij} \left[ \delta \left( \frac{Cw}{z} \right) z^{r_i} K_i^{+}(z) - 
\delta \left( \frac{Cz}{w} \right)K_i^{-}(w) \right], 
\\
\label{EE-com}
E_i(z) E_j(w) &= (-1) \cdot \varphi^{j \Rightarrow i}(z,w)  E_j(w) E_i(z),  
\\
\label{FF-com}
F_i(z) F_j(w) &= (-1) \cdot \varphi^{j \Rightarrow i}(z,w)^{-1}  F_j(w) F_i(z), 
\end{align}
where $r_i \in \mathbb{Z}$, which only appears in \eqref{shifted}, is the shift parameter.
The structure function $\varphi^{i \Rightarrow j}(z,w)$ is defined as follows;
\beqa\label{bond1}
 \varphi^{1 \Rightarrow 1}(z,w)  &=&  \varphi^{2\Rightarrow 2}(z,w)  = 1, 
 \\
 \varphi^{1 \Rightarrow 2}(z,w) &=&   \varphi^{2 \Rightarrow 1}(z,w)^{-1} \CR
 &=& \frac{\phi(q_2;z,w)  \phi(q_2^{-1};z,w)}{\phi(q_1;z,w)  \phi(q_1^{-1};z,w)}
 = \frac{(z-q_2 w)(z - q_2^{-1}w)}{(z-q_1 w)(z - q_1^{-1}w)},
\eeqa
where {$(q_1,q_2):= (q/t, qt)$}\footnote{$(q,t)$ are natural 
parameters of the super Macdonald polynomials.} and we introduce the notation
$\phi(p;z,w) := (z - p^{-1}w)$.
We may employ the symmetric form $\phi(p;z,w) := (p^{\frac{1}{2}}z - p^{-\frac{1}{2}}w)$, 
see the symmetrized normalization in the next subsection.

The algebra is a Hopf superalgebra with the following coproduct;\footnote{For the definition of the counit and the antipode see \cite{Noshita:2021dgj}.}
\begin{align}
\Delta E_i(z) &= E_i(z) \otimes 1 + K_i^{-}(C_1 z ) \otimes E_i(C_1 z), 
\\
\Delta F_i(z) &= F_i(C_2z) \otimes K_i^{+}(C_2 z) + 1 \otimes F_i(z), 
\\
\Delta K_i^{+}(z) &= K_i^{+}(z) \otimes K_i^{+}(C_1^{-1}z),
\\
\Delta K_i^{-}(z) &= K_i^{-}(C_2^{-1} z) \otimes K_i^{-}(z),
\\
\Delta C &= C \otimes C,
\end{align}
where $C_1 = C \otimes 1$ and $C_2 = 1 \otimes C$.

\subsection{Symmetrized normalization and the quantum toroidal algebra}
\label{subsec:sinh}

In this subsection we adjoin $t_{1}^{1/2}, t_{2}^{1/2}$ to the coefficients and work in the localized $K$-groups. We put
\[
q_{1} = (t_{1}t_{2})^{1/2},
\qquad
q_{2} = (t_{2}/t_{1})^{1/2},
\]
and for a monomial $u = t_{1}^{a}t_{2}^{b}$ we put $u^{1/2} = t_{1}^{a/2}t_{2}^{b/2}$ and $[u] = u^{1/2} - u^{-1/2}$.
For a virtual character $T = \sum_{i} a_{i} - \sum_{j} b_{j}$ as in \eqref{wdef} we put $\det T = \prod_{i} a_{i}/\prod_{j} b_{j}$ and
\begin{align}
\label{wtdef}
(\det T)^{-1/2}\, \wedge_{-1}(-T^{\vee}) = \frac{\prod_{j}[b_{j}]}{\prod_{i}[a_{i}]},
\end{align}
which is multiplicative in $T$.

\subsubsection*{Operators}
For $i = 0, 1$ we define
\begin{align}
\label{efdet}
\widetilde{e}_{i} = \Big( \frac{\det T^{\ast}M^{0}(v)}{\det T^{\ast}\mk Z_{i}} \Big)^{-1/2} q_{\ast}p^{\ast},
\qquad
\widetilde{f}_{i} = \Big( \frac{\det T^{\ast}M^{0}(v^{+i})}{\det T^{\ast}\mk Z_{i}} \Big)^{-1/2} p_{\ast}q^{\ast}.
\end{align}
This means that in the localization formula \eqref{efD} the contribution of each fixed point $z = (y, y') \in \mk Z_{i}^{\mb T}$ is multiplied by
the square root of the weight at $z$ of the line bundle $\det T^{\ast}\mk Z_{i} \otimes p^{\ast}(\det T^{\ast}M^{0}(v))^{-1}$,
resp.\ $\det T^{\ast}\mk Z_{i} \otimes q^{\ast}(\det T^{\ast}M^{0}(v^{+i}))^{-1}$:
\begin{align}
\label{efDsinh}
\begin{aligned}
\langle Y', S' \rvert \widetilde{e}_{i} \lvert Y, S \rangle
&= (\det T)^{-1/2}\, \wedge_{-1}(-T^{\vee}), & T &= T_{z} \mk Z_{i} - T_{y} M^{0}(v),
\\
\langle Y, S \rvert \widetilde{f}_{i} \lvert Y', S' \rangle
&= (\det T')^{-1/2}\, \wedge_{-1}(-T'^{\vee}), & T' &= T_{z} \mk Z_{i} - T_{y'} M^{0}(v^{+i}).
\end{aligned}
\end{align}
In each operator the cotangent bundle of the source of the correspondence is used.
By Corollary \ref{lem:adarem} and \eqref{wtdef}, the matrix elements are those of Proposition \ref{conj} with each factor $1 - u^{-1}$ replaced by $[u]$:
when $(Y',S')=(Y \sqcup \lbrace \bx \rbrace, S \sqcup \lbrace \bx \rbrace)$, we have
\begin{align}
\label{sinh0}
\langle Y', S' \rvert \widetilde{e}_{0} \lvert Y, S \rangle
= \frac{\prod_{\square \in {\Rem(Y \setminus S)}} [t_{1}t_{2}\chi_{\bx}/\chi_{\square}]}
{\prod_{\square \in {\Add(Y \setminus S)} \setminus S'} [\chi_{\bx}/\chi_{\square}]},
\qquad
\langle Y, S \rvert \widetilde{f}_{0} \lvert Y', S' \rangle
= \prod_{\square \in S} \frac{1}{[\chi_{\square}/\chi_{\bx}]},
\end{align}
and when $(Y',S') = (Y, S \setminus \lbrace \bx \rbrace)$, we have
\begin{align}
\label{sinh1}
\langle Y', S' \rvert \widetilde{e}_{1} \lvert Y, S \rangle
= \prod_{\square \in S'} \frac{1}{[\chi_{\bx}/\chi_{\square}]},
\qquad
\langle Y, S \rvert \widetilde{f}_{1} \lvert Y', S' \rangle
= \frac{\prod_{\square \in {\Add(Y)}} [t_{1}t_{2}\chi_{\square}/\chi_{\bx}]}
{\prod_{\square \in {\Rem(Y)} \setminus S} [\chi_{\square}/\chi_{\bx}]}.
\end{align}
With $t_{1} = e^{\epsilon_{1}}$, $t_{2} = e^{\epsilon_{2}}$ and $u = e^{x}$ we have $[u] = 2\sinh(x/2)$, so that every matrix element is a ratio of products of $2\sinh(x/2)$;
we call \eqref{efdet} the normalization of $\sinh$ type.

\subsubsection*{Currents}
Let $\varsigma$ be the operator acting on $K_{\mathrm{loc}}(M^{0}(v))$ by $(-1)^{k}$ for $k = v_{0} - v_{1}$.
For an operator $g$ defined by the correspondence $\mk Z_{i}$ and $a \in \frac{1}{2}\Z$, we write $g L_{i}^{a}$ for the operator whose matrix elements are
those of $g$ multiplied by $\chi_{\bx}^{a}$, where $\bx$ is the box of the move; for $a \in \Z$ this is the operator with $L_{i}^{\otimes a}$ inserted as in \eqref{eirfir}.
For $n \in \Z$ we define
\begin{align}
\label{EFmodes}
E_{1,n} = \widetilde{e}_{0}L_{0}^{\, n},
\qquad
F_{1,n} = \widetilde{f}_{0}L_{0}^{\, n-\frac{1}{2}}\varsigma,
\qquad
E_{2,n} = q_{1}^{-n}\, \widetilde{e}_{1}L_{1}^{\, n},
\qquad
F_{2,n} = q_{1}^{-n}\, \widetilde{f}_{1}L_{1}^{\, n+\frac{1}{2}}\varsigma,
\end{align}
and $E_{i}(z) = \sum_{n \in \Z} E_{i,n}z^{-n}$, $F_{i}(z) = \sum_{n \in \Z} F_{i,n}z^{-n}$ for $i = 1, 2$.
{With the generating series $a(z)$ and $a^{\vee}(z)$ in \S \ref{subsec:relations},} we define
\begin{align}
\label{Kdef}
\mc K_{1}(z) = \frac{1}{1 - z} \cdot \frac{a(z)\, a(t_{1}t_{2}z)}{a(t_{1}z)\, a(t_{2}z)},
\qquad
\mc K_{2}(z) = (z - q_{1}) \cdot \frac{a^{\vee}(q_{2}z)\, a^{\vee}(z/q_{2})}{a^{\vee}(q_{1}z)\, a^{\vee}(z/q_{1})},
\end{align}
and define $K_{i}^{\pm}(z) = \sum_{n \ge 0} K^{\pm}_{i,\pm n}z^{\mp n}$ by
\begin{align}
\label{Kexp}
z^{r_{i}}K_{i}^{+}(z) = \big[ \mc K_{i}(z) \big]^{+},
\qquad
K_{i}^{-}(z) = \big[ \mc K_{i}(z) \big]^{-},
\qquad
(r_{1}, r_{2}) = (-1, 1),
\end{align}
where $[\ ]^{\pm}$ denotes the expansion in $z^{\mp 1}$.
Indeed, $\mc K_{1}(z)$ has the expansions $-z^{-1} + \cdots$ in $z^{-1}$ and $1 + \cdots$ in $z$, and $\mc K_{2}(z)$ has the expansions
$z + \cdots$ in $z^{-1}$ and $-q_{1} + \cdots$ in $z$, so that
$K^{+}_{1,0} = -1$, $K^{-}_{1,0} = 1$, $K^{+}_{2,0} = 1$, $K^{-}_{2,0} = -q_{1}$.

\begin{thm}
\label{thm:sinh}
The currents $E_{i}(z), F_{i}(z), K_{i}^{\pm}(z)$ $(i = 1, 2)$ on $\bigoplus_{v} K_{\mathrm{loc}}(M^{0}(v))$ satisfy the defining relations
\eqref{K-zero-mode}--\eqref{shifted} and those of $E_{i}(z)E_{j}(w)$, $F_{i}(z)F_{j}(w)$ of the shifted quantum toroidal algebra
$\mathcal{U}_{q,t}(\widehat{\widehat{\mathfrak{gl}}}_{1|1})$ in \S \ref{subsec:qta} with
\[
C = 1,
\qquad
(q_{1}, q_{2}) = \big( (t_{1}t_{2})^{1/2}, (t_{2}/t_{1})^{1/2} \big),
\qquad
(r_{1}, r_{2}) = (-1, 1),
\]
where the relations involving the structure function $\varphi^{j \Rightarrow i}(z,w)$ are understood in the cleared form, that is, multiplied by its denominator.
\end{thm}
{The proof is given in \S \ref{subsec:proofsinh}. It uses the relations among the currents of the operators $e_{i}, f_{i}$ without the normalization (Theorem \ref{thm:raw})
and the computations in their proof in Appendix \ref{sec:proofraw}.

Compared with the relations of the quantum toroidal algebra in \S \ref{subsec:qta} at $C = 1$, in Theorem \ref{thm:raw} the function $\Theta_{ij}(z,w)$ differs from the structure function
$\varphi^{j+1 \Rightarrow i+1}(z,w)$ by the monomials $(w/z)^{\pm 1}$ and by a rescaling of the variable, the commutator in \eqref{gl11-3} is not the anticommutator,
and the leading powers of $\psi^{\pm}_{i}(z)$ depend on $k$.
In the proof of Theorem \ref{thm:sinh} we show that all of these differences disappear after the normalization of the operators.}

\subsection{Proof of Theorem \ref{thm:sinh}}
\label{subsec:proofsinh}

For a fixed point {$y = (Y,S)$} we put
\[
D(y) = \prod_{\square \in S} \chi_{\square}^{1/2},
\]
the square root of the weight of $\det \mc V_{0} \otimes (\det \mc V_{1})^{-1}$ at $y$.
\begin{lem}
\label{lem:twist}
For a move ${y' \xleftarrow{g,\, \bx} y}$ with {$y = (Y,S)$}, $k = \lvert S \rvert$ and $\chi = \chi_{\bx}$, the matrix element of
$\widetilde{g} = \widetilde{e}_{i}, \widetilde{f}_{i}$ is that of $g = e_{i}, f_{i}$ multiplied by
\begin{align}
\label{detfactor}
\begin{aligned}
g = e_{0} &\colon \chi^{\frac{k-1}{2}} D(y)^{-1},
&\qquad
g = e_{1} &\colon \chi^{-\frac{k}{2}} D(y),
\\
g = f_{0} &\colon \chi^{\frac{k}{2}} D(y)^{-1},
&\qquad
g = f_{1} &\colon q_{1}\chi^{-\frac{k+1}{2}} D(y).
\end{aligned}
\end{align}
\end{lem}
\proof
By \eqref{efD} and \eqref{efDsinh} the factor is $(\det T_{g}(y;\bx))^{-1/2}$ for the character $T_{g}(y;\bx)$ in \eqref{sourcetable} {of \S \ref{subsec:source}}.
At $y$ we have $\det V_{0}/\det V_{1} = D(y)^{2}$, $\rank V_{0} - \rank V_{1} = k$ and $\det\big( (t_{1} + t_{2} - t_{1}t_{2})V \big) = \det V$ for any character $V$.
Hence by \eqref{sourcetable}
\begin{align*}
\det T_{e_{0}} &= \chi^{1-k}D(y)^{2},
&
\det T_{e_{1}} &= \chi^{k}D(y)^{-2},
\\
\det T_{f_{0}} &= \chi^{-k}D(y)^{2},
&
\det T_{f_{1}} &= \chi^{k+1}D(y)^{-2}(t_{1}t_{2})^{-1}.
\end{align*}
\endproof

By Lemma \ref{lem:twist} the operators $\widetilde{e}_{i}, \widetilde{f}_{i}$ are obtained from $e_{i,r}, f_{i,r}$ in two steps:
the line bundle $L_{i}$ is inserted with an exponent depending on $k$, and the result is multiplied from one side by the operator $D^{\pm 1}$, which is diagonal in the fixed point basis.
The operator $D$ enters as $e_{0}D^{-1}$, $e_{1}D$, $f_{0}D^{-1}$, $f_{1}D$.
Because of the exponents depending on $k$, the operators $\widetilde{e}_{i}, \widetilde{f}_{i}$ are not conjugate to $e_{i}, f_{i}$ by a diagonal operator, and the relations do change.
For example, if two boxes $\bx_{1}, \bx_{2}$ are added by $\widetilde{e}_{0}$ one after another, the product of the factors \eqref{detfactor} depends on the order,
and the ratio of the two orders is $\chi_{\bx_{1}}/\chi_{\bx_{2}}$; this cancels the monomial $\Theta_{00}(z,w) = w/z$ in \eqref{gl11-1}.

\begin{lem}
\label{lem:EFentries}
\textup{(1)} For a move ${y' \xleftarrow{g,\, \bx} y}$ with {$y = (Y,S)$}, $k = \lvert S \rvert$ and $\chi = \chi_{\bx}$, the matrix elements of the currents are
\begin{align*}
\langle y' \rvert E_{1}(z) \lvert y \rangle &= \chi^{\frac{k-1}{2}}D(y)^{-1}\, \langle y' \rvert e_{0} \lvert y \rangle\, \delta(\chi/z),
\\
\langle y' \rvert E_{2}(z) \lvert y \rangle &= \chi^{-\frac{k}{2}}D(y)\, \langle y' \rvert e_{1} \lvert y \rangle\, \delta(\chi/q_{1}z),
\\
\langle y' \rvert F_{1}(z) \lvert y \rangle &= (-1)^{k}\chi^{\frac{k-1}{2}}D(y)^{-1}\, \langle y' \rvert f_{0} \lvert y \rangle\, \delta(\chi/z),
\\
\langle y' \rvert F_{2}(z) \lvert y \rangle &= (-1)^{k}q_{1}\chi^{-\frac{k}{2}}D(y)\, \langle y' \rvert f_{1} \lvert y \rangle\, \delta(\chi/q_{1}z),
\end{align*}
for $g = e_{0}, e_{1}, f_{0}, f_{1}$ respectively.

\textup{(2)} On $K_{\mathrm{loc}}(M^{0}(v))$ with $k = v_{0} - v_{1}$ we have
\begin{align}
\label{KPsi}
\mc K_{1}(z) = (-z)^{k-1}D^{-2}\, \Psi_{0}(z),
\qquad
\mc K_{2}(z/q_{1}) = -q_{1}(-z)^{-k}D^{2}\, \Psi_{1}(z).
\end{align}
\end{lem}
\proof
(1) follows from Lemma \ref{lem:twist} and \eqref{EFmodes}; for the vertex $2$ we have $\sum_{n} q_{1}^{-n}\chi^{n}z^{-n} = \delta(\chi/q_{1}z)$.
(2) follows from \eqref{psi0}, \eqref{psi1}, since $D^{2}$ is the weight of $\det \mc V_{0} \otimes (\det \mc V_{1})^{-1}$, $1/(1 - z^{-1}) = -z/(1 - z)$ and
$q_{1}^{2} = t_{1}t_{2}$, $q_{2}/q_{1} = t_{1}^{-1}$, $q_{1}q_{2} = t_{2}$.
\endproof

Thus a box $\bx$ has the spectral value $\chi_{\bx}$ at the vertex $1$ and $\chi_{\bx}/q_{1}$ at the vertex $2$, and
the vertex $i$ of the quantum toroidal algebra corresponds to the vertex $i-1$ of the quiver and to the correspondence $\mk Z_{i-1}$.

\proof[Proof of Theorem \ref{thm:sinh}]
{We deduce the relations from Theorem \ref{thm:raw}, the steps of its proof in Appendix \ref{sec:proofraw}, and Lemma \ref{lem:EFentries}.}
We write $z_{0} = z$, $z_{1} = q_{1}z$, $w_{0} = w$, $w_{1} = q_{1}w$. By \eqref{theta} and \eqref{bond1} we have
\begin{align}
\label{Thetaphi}
\Theta_{ij}(z_{i}, w_{j}) \cdot \Big( \frac{z_{i}}{w_{j}} \Big)^{\epsilon_{ij}} = \varphi^{j+1 \Rightarrow i+1}(z, w),
\qquad
\epsilon_{00} = \epsilon_{11} = 1,
\quad
\epsilon_{01} = \epsilon_{10} = -1,
\end{align}
for $i, j = 0, 1$; for instance
$\Theta_{01}(z, q_{1}w)\, q_{1}w/z = (z - q_{1}w)(q_{1}z - w)/(t_{1}z - q_{1}w)(t_{2}z - q_{1}w)\cdot q_{1}
= (z - q_{1}w)(z - q_{1}^{-1}w)/(z - q_{2}w)(z - q_{2}^{-1}w)$ by $q_{1}/t_{1} = q_{2}$ and $q_{1}/t_{2} = q_{2}^{-1}$.

\emph{Relations of $K_{i}^{\pm}(z)$ with $E_{j}(w)$, $F_{j}(w)$.}
Consider a move ${y' \xleftarrow{e_{j},\, \bx} y}$ and put $\chi = \chi_{\bx}$.
Along the move $e_{0}$ we have $k \mapsto k+1$ and $D^{2} \mapsto D^{2}\chi$, and along $e_{1}$ we have $k \mapsto k-1$ and $D^{2} \mapsto D^{2}\chi^{-1}$.
Hence by \eqref{KPsi} and \eqref{Psiratio} we have
\[
\frac{\mc K_{1}(z)|_{y'}}{\mc K_{1}(z)|_{y}} = \Big( -\frac{z}{\chi} \Big)^{\pm 1} \cdot \big( -\Theta_{0j}(z, \chi) \big),
\qquad
\frac{\mc K_{2}(z)|_{y'}}{\mc K_{2}(z)|_{y}} = \Big( -\frac{q_{1}z}{\chi} \Big)^{\mp 1} \cdot \big( -\Theta_{1j}(q_{1}z, \chi) \big),
\]
with the upper sign for $j = 0$ and the lower sign for $j = 1$.
By \eqref{Thetaphi} these are $\varphi^{j+1 \Rightarrow 1}(z, w)$ and $\varphi^{j+1 \Rightarrow 2}(z, w)$ at the spectral value $w = \chi$ $(j = 0)$, $w = \chi/q_{1}$ $(j = 1)$ of the box.
Multiplying by the denominator of $\varphi$ and expanding in $z^{\mp 1}$, we obtain \eqref{KE-com} as in Step 1 of the proof of Theorem \ref{thm:raw}, and \eqref{KF-com} in the same way,
since $F_{j}(w)$ moves $y'$ to $y$. The factors $z^{r_{i}}$ in \eqref{Kexp} do not affect these relations.
The relations \eqref{K-zero-mode} and \eqref{KK-com} at $C = 1$ hold since $K_{i}^{\pm}(z)$ are diagonal in the fixed point basis.

\emph{Relations of $E_{i}(z)E_{j}(w)$ and $F_{i}(z)F_{j}(w)$.}
{Fix $i, j \in \lbrace 0, 1 \rbrace$ and fixed points $y, y''$.
As in Step 2 of the proof of Theorem \ref{thm:raw}, let $I_{i,j} = I_{e_{i},e_{j}}(y, y'')$ be the set of the pairs $(\bx, \bx')$ of boxes with a path
${y'' \xleftarrow{e_{i},\, \bx} y_{1} \xleftarrow{e_{j},\, \bx'} y}$,
and $I^{\circ}_{i,j} \subset I_{i,j}$ the subset of the pairs for which the path
${y'' \xleftarrow{e_{j},\, \bx'} y_{2} \xleftarrow{e_{i},\, \bx} y}$ in the other order also exists.
Then $(\bx, \bx') \in I^{\circ}_{i,j}$ if and only if $(\bx', \bx) \in I^{\circ}_{j,i}$.
Here $\bx$ is the box of the move by $e_{i}$ and $\bx'$ is the box of the move by $e_{j}$.
The pairs $(\bx, \bx') \in I_{i,j}$ contribute to the entry $(y'', y)$ of $E_{i+1}(z)E_{j+1}(w)$, and the pairs with $(\bx', \bx) \in I_{j,i}$ to that of $E_{j+1}(w)E_{i+1}(z)$.
For $(\bx, \bx') \in I_{i,j}$ and $(\bx', \bx) \in I_{j,i}$ respectively, we define the monomials $m_{A}$ and $m_{B}$ by
\begin{align*}
\langle y'' \rvert E_{i+1}(z) \lvert y_{1} \rangle \langle y_{1} \rvert E_{j+1}(w) \lvert y \rangle
&= m_{A}\, \langle y'' \rvert e_{i} \lvert y_{1} \rangle \langle y_{1} \rvert e_{j} \lvert y \rangle\,
\delta(\chi_{\bx}/z_{i})\, \delta(\chi_{\bx'}/w_{j}),
\\
\langle y'' \rvert E_{j+1}(w) \lvert y_{2} \rangle \langle y_{2} \rvert E_{i+1}(z) \lvert y \rangle
&= m_{B}\, \langle y'' \rvert e_{j} \lvert y_{2} \rangle \langle y_{2} \rvert e_{i} \lvert y \rangle\,
\delta(\chi_{\bx}/z_{i})\, \delta(\chi_{\bx'}/w_{j}),
\end{align*}
so that $m_{A}$ and $m_{B}$ are the products of the factors of Lemma \ref{lem:EFentries} (1) along the two paths.}
Using $D(y_{1}) = D(y)\chi_{\bx}^{\pm 1/2}$ for a move ${y_{1} \leftarrow y}$ by $e_{0}$ or $f_{1}$ (upper sign) and by $e_{1}$ or $f_{0}$ (lower sign), we find for the currents $E_{i+1}(z)E_{j+1}(w)$
\begin{align*}
(i,j) = (0,0) &\colon &
m_{A} &= D^{-2}\chi_{\bx'}^{\frac{k-2}{2}}\chi_{\bx}^{\frac{k}{2}},
&
m_{B} &= D^{-2}\chi_{\bx}^{\frac{k-2}{2}}\chi_{\bx'}^{\frac{k}{2}},
\\
(i,j) = (1,1) &\colon &
m_{A} &= D^{2}\chi_{\bx'}^{-\frac{k+1}{2}}\chi_{\bx}^{-\frac{k-1}{2}},
&
m_{B} &= D^{2}\chi_{\bx}^{-\frac{k+1}{2}}\chi_{\bx'}^{-\frac{k-1}{2}},
\\
(i,j) = (0,1) &\colon &
m_{A} &= \chi_{\bx'}^{\frac{1-k}{2}}\chi_{\bx}^{\frac{k-2}{2}},
&
m_{B} &= \chi_{\bx}^{\frac{k}{2}}\chi_{\bx'}^{-\frac{k+1}{2}},
\\
(i,j) = (1,0) &\colon &
m_{A} &= \chi_{\bx'}^{\frac{k}{2}}\chi_{\bx}^{-\frac{k+1}{2}},
&
m_{B} &= \chi_{\bx}^{\frac{1-k}{2}}\chi_{\bx'}^{\frac{k-2}{2}},
\end{align*}
where $D = D(y)$ and $k = \lvert S \rvert$ at $y$. Hence $m_{A}/m_{B} = (\chi_{\bx}/\chi_{\bx'})^{\epsilon_{ij}}$ in all cases.
By \eqref{eecleared} and \eqref{Thetaphi}, for the pairs in {$I^{\circ}_{i,j}$} the ratio of the entries of $E_{i+1}(z)E_{j+1}(w)$ and $E_{j+1}(w)E_{i+1}(z)$ is
$-\varphi^{j+1 \Rightarrow i+1}(z,w)$ at the spectral values of the two boxes.
For {$(\bx, \bx') \in I_{i,j} \setminus I^{\circ}_{i,j}$ and $(\bx', \bx) \in I_{j,i} \setminus I^{\circ}_{j,i}$} the factor in front of the missing term vanishes as in Step 2 (b),
since the numerator and the denominator of $\varphi^{j+1 \Rightarrow i+1}(z,w)$ are those of $\Theta_{ij}(z_{i},w_{j})$ up to monomials.
This proves the relation of $E_{i}(z)E_{j}(w)$.
For $F_{i+1}(z)F_{j+1}(w)$, {with the paths by $f_{j}, f_{i}$ in place of $e_{j}, e_{i}$,} the signs $(-1)^{k}$ along the two paths agree, the monomials $m_{A}, m_{B}$ are computed in the same way, and
$m_{A}/m_{B} = (\chi_{\bx}/\chi_{\bx'})^{-\epsilon_{ij}}$, which proves the relation of $F_{i}(z)F_{j}(w)$ by \eqref{gl11-2}.

\emph{The relation \eqref{shifted}.}
For the paths ${y'' \xleftarrow{e_{i},\, \bx} y_{1} \xleftarrow{f_{j},\, \bx'} y}$ and ${y'' \xleftarrow{f_{j},\, \bx'} y_{2} \xleftarrow{e_{i},\, \bx} y}$
we find $m_{B} = -m_{A}$ in all cases, since the signs $(-1)^{k}$ of $F_{j+1}$ are taken at $y$ and at $y_{2}$, where $k$ differs by one; for instance for $(i,j) = (0,0)$
\[
m_{A} = (-1)^{k}D^{-2}\chi_{\bx'}^{\frac{k}{2}}\chi_{\bx}^{\frac{k-2}{2}} = -m_{B}.
\]
Hence the entries of the anticommutator $[E_{i+1}(z), F_{j+1}(w)]_{+}$ are $m_{A}$ times those of the commutator $[e_{i}(z_{i}), f_{j}(w_{j})]$.
By Step 3 of the proof of Theorem \ref{thm:raw} they vanish unless $i = j$ and $y'' = y$.
For $i = j$ and $y'' = y$ we have $\bx = \bx' = \bx$ and
\[
m_{A} = (-1)^{k}\chi_{\bx}^{k-1}D^{-2} \quad (i = 0),
\qquad
m_{A} = (-1)^{k}q_{1}\chi_{\bx}^{-k}D^{2} \quad (i = 1).
\]
Since $\chi^{a}\delta(\chi/z) = z^{a}\delta(\chi/z)$, by \eqref{gl11-3} and \eqref{KPsi} the diagonal entries are
\begin{align*}
[E_{1}(z), F_{1}(w)]_{+} &= (-1)^{k}z^{k-1}D^{-2}\, \delta(z/w)\big( \psi_{0}^{-}(z) - \psi_{0}^{+}(z) \big)
\\
&= \delta(z/w)\Big( \big[ \mc K_{1}(z) \big]^{+} - \big[ \mc K_{1}(z) \big]^{-} \Big),
\\
[E_{2}(z), F_{2}(w)]_{+} &= (-1)^{k}q_{1}(q_{1}z)^{-k}D^{2}\, \delta(z/w)\big( \psi_{1}^{-}(q_{1}z) - \psi_{1}^{+}(q_{1}z) \big)
\\
&= \delta(z/w)\Big( \big[ \mc K_{2}(z) \big]^{+} - \big[ \mc K_{2}(z) \big]^{-} \Big),
\end{align*}
which is \eqref{shifted} at $C = 1$ by \eqref{Kexp}.
\endproof

\begin{rem}
\label{rem:shift}
\textup{(1)} At a fixed point {$y = (Y,S)$}, by Lemma \ref{lem:psieigen} and \eqref{KPsi} we have
\begin{align}
\label{Kfixed}
\begin{aligned}
\mc K_{1}(z)\big|_{y} &= -\frac{1}{z} \cdot
\frac{\prod_{\square \in {\Rem(Y \setminus S)}}(1 - \chi_{\square}/t_{1}t_{2}z)}{\prod_{\square \in {\Add(Y \setminus S)}}(1 - \chi_{\square}/z)}
= - \frac{\prod_{\square \in {\Rem(Y \setminus S)}}(z - \chi_{\square}/t_{1}t_{2})}{\prod_{\square \in {\Add(Y \setminus S)}}(z - \chi_{\square})},
\\
\mc K_{2}(z)\big|_{y} &= z \cdot
\frac{\prod_{\square \in {\Add(Y)}}(1 - q_{1}\chi_{\square}/z)}{\prod_{\square \in {\Rem(Y)}}(1 - \chi_{\square}/q_{1}z)}
= \frac{\prod_{\square \in {\Add(Y)}}(z - q_{1}\chi_{\square})}{\prod_{\square \in {\Rem(Y)}}(z - \chi_{\square}/q_{1})},
\end{aligned}
\end{align}
where we used $\lvert {\Add(\nu)} \rvert = \lvert {\Rem(\nu)} \rvert + 1$ for a partition $\nu$, and for $\mc K_{2}(z)$ also
$\prod_{\square \in {\Add(Y)}}\chi_{\square} = q_{1}^{-2\lvert {\Rem(Y)} \rvert}\prod_{\square \in {\Rem(Y)}}\chi_{\square}$ as in the proof of Theorem \ref{thm:composite}.
The shift $(r_{1}, r_{2}) = (-1, 1)$ does not depend on $k$ nor on $v$: it is the number of the removable boxes minus the number of the addable boxes of $Y \setminus S$ for the vertex $1$,
and the number of the addable boxes minus the number of the removable boxes of $Y$ for the vertex $2$.

\textup{(2)} Let $\widetilde{\Psi}_{0}(z) = (-z)^{k}\det \mc V_{1} \otimes (\det \mc V_{0})^{-1} \cdot \Psi_{0}(z)$ and
$\widetilde{\Psi}_{1}(z) = (-z)^{-k}\det \mc V_{0} \otimes (\det \mc V_{1})^{-1} \cdot \Psi_{1}(z)$ be the classes \eqref{psi0}, \eqref{psi1} without the monomial factors.
Then $\mc K_{1}(z) = -z^{-1}\, \widetilde{\Psi}_{0}(z)$ and $\mc K_{2}(z/q_{1}) = -q_{1}\, \widetilde{\Psi}_{1}(z)$.
If we replace only $\Psi_{i}(z)$ by $\widetilde{\Psi}_{i}(z)$ and keep the operators $e_{i}, f_{i}$, the relation \eqref{gl11-3} does not hold:
by Step 4 of the proof of Theorem \ref{thm:raw} the residues differ by $\prod_{\square \in S}(-\chi_{\square}/\chi_{\bx})^{\pm 1}$ for each box $\bx$.
The monomial factors are absorbed by the factors \eqref{detfactor} of the operators.

\textup{(3)} On the part $k = 0$, by Theorem \ref{thm:composite} and \eqref{KPsi} we have $\mc K_{1}(z)\, \mc K_{2}(z/q_{1}) = q_{1}^{-1}\Psi^{J}(z)$, whose expansions in $z^{\mp 1}$ both start from $z^{0}$:
the total shift $r_{1} + r_{2}$ is zero, in accordance with Theorem \ref{thm:FT}.
\end{rem}
\subsection{Comparison with the super Fock module}
\label{subsec:fock}
We compare the representation of Theorem \ref{thm:sinh} with the super Fock module of \cite[\S 2.1]{KOS2}.
It is a representation of the algebra in \S \ref{subsec:qta} with $C = 1$ and the shift $(r_{1}, r_{2}) = (-1, 1)$ on the space with the basis
$\lvert \lambda, \barsigma \rangle$ labeled by the super partitions, where $(\lambda, \barsigma)$ corresponds to $(Y,S)$ as in \S \ref{sec:superpartition}:
$\lambda_{i}$ is the length of the $i$-th row of $Y$, and $\sigma_{i} = 1$ if $(i, \lambda_{i}) \in S$ and $\sigma_{i} = 0$ otherwise.
It depends on the parameters $q, t$ with $q_{1}^{2} = q/t$, $q_{2}^{2} = qt$ and on a spectral parameter $u$.
We take
\begin{align}
\label{qtdict}
q = t_{2}^{-1},
\qquad
t = t_{1},
\qquad
u = 1,
\end{align}
so that $\chi_{(i,j)} = q^{j-1}t^{1-i}$ and the parameters $(q/t)^{1/2}$, $(qt)^{1/2}$ of \cite{KOS2} are $q_{1}^{-1}$, $q_{2}^{-1}$ for $q_{1}, q_{2}$ in Theorem \ref{thm:sinh};
the structure function \eqref{bond1} is invariant under $q_{i} \mapsto q_{i}^{-1}$.
We use the following facts from \cite[(2.35)--(2.42)]{KOS2}.
\begin{enumerate}
\item[(F1)] $E_{1}(z)$ (resp.\ $E_{2}(z)$) sends $\lvert \lambda, \barsigma \rangle$ to a sum over the rows $k$ with $\sigma_{k} = 0$ (resp.\ $\sigma_{k} = 1$) of the vectors
obtained by adding a marked box to the $k$-th row (resp.\ by removing the mark of the $k$-th row), with the coefficient
\begin{align*}
&(-1)^{\sum_{i<k}\sigma_{i}} \prod_{i=1}^{k-1} \frac{1 - q^{\lambda_{i}-\lambda_{k}-\sigma_{i}}t^{k-i-1}}{1 - q^{\lambda_{i}-\lambda_{k}-\sigma_{i}}t^{k-i}}\ \delta\Big( \frac{z}{q^{\lambda_{k}}t^{1-k}} \Big),
\\
\text{resp.} \quad
&(1-t)(-1)^{\sum_{i<k}\sigma_{i}} \prod_{i=1}^{k-1} \frac{1 - q^{\lambda_{i}-\lambda_{k}}t^{k-i+1}}{1 - q^{\lambda_{i}-\lambda_{k}}t^{k-i}}\ \delta\Big( \frac{z}{q^{\lambda_{k}-\frac{1}{2}}t^{\frac{1}{2}-k}} \Big).
\end{align*}
\item[(F2)] $F_{1}(z)$ and $F_{2}(z)$ have matrix elements only along the inverses of the moves in (F1), with the same delta functions.
\item[(F3)] $K_{i}^{\pm}(z)$ are diagonal, and with $\ell = \ell(\lambda)$ the eigenvalues of $z^{r_{i}}K_{i}^{+}(z)$ and $K_{i}^{-}(z)$ are the expansions in $z^{\mp 1}$ of
\[
\frac{1}{z - t^{-\ell}} \prod_{i=1}^{\ell} \frac{z - q^{\lambda_{i}-\sigma_{i}}t^{-i}}{z - q^{\lambda_{i}-\sigma_{i}}t^{1-i}}
\quad (i = 1),
\qquad
\big( z - (t/q)^{\frac{1}{2}}t^{-\ell} \big) \prod_{i=1}^{\ell} \frac{z - q^{\lambda_{i}-\frac{1}{2}}t^{\frac{3}{2}-i}}{z - q^{\lambda_{i}-\frac{1}{2}}t^{\frac{1}{2}-i}}
\quad (i = 2).
\]
\end{enumerate}

\begin{thm}
\label{thm:fock}
Under \eqref{qtdict}, the representation of Theorem \ref{thm:sinh} on $\bigoplus_{v} K_{\mathrm{loc}}(M^{0}(v))$ is isomorphic to the super Fock module of \cite{KOS2}
up to the sign of $E_{1}(z)$ and $K_{1}^{\pm}(z)$:
there are nonzero $c(Y,S) \in \Q(t_{1}^{1/2}, t_{2}^{1/2})$ such that the linear map $\lvert Y, S \rangle \mapsto c(Y,S)\, \lvert \lambda, \barsigma \rangle$
intertwines $-E_{1}(z), F_{1}(z), -K_{1}^{\pm}(z)$, $E_{2}(z), F_{2}(z), K_{2}^{\pm}(z)$ of Theorem \ref{thm:sinh} with $E_{1}(z), F_{1}(z), K_{1}^{\pm}(z)$, $E_{2}(z), F_{2}(z), K_{2}^{\pm}(z)$ of the super Fock module.
\end{thm}
\proof
We write $E_{i}^{\mathrm{F}}(z), F_{i}^{\mathrm{F}}(z), K_{i}^{\mathrm{F},\pm}(z)$ for the currents of the super Fock module, and identify $\lvert \lambda, \barsigma \rangle$ with the fixed point {$y = (Y,S)$}.

In both representations the currents $K_{i}^{\pm}(z)$ are diagonal in the bases above, and $E_{i}(z)$, $F_{i}(z)$ have matrix elements only along the moves and their inverses.
The proof consists of the following five steps.
In Step 1 we show that the eigenvalues of the Cartan currents agree up to the sign for $i = 1$.
In Step 2 we show that $E_{i}^{\mathrm{F}}(z)$ and $E_{i}(z)$, and also $F_{i}^{\mathrm{F}}(z)$ and $F_{i}(z)$, have nonzero matrix elements along the same moves with the same delta functions.
Hence it is enough to find nonzero $c(y)$ such that
\begin{align}
\label{cEF}
\langle y' \rvert E_{i,0}^{\mathrm{F}} \lvert y \rangle\, c(y) = (-1)^{i} c(y')\, \langle y' \rvert E_{i,0} \lvert y \rangle,
\qquad
\langle y \rvert F_{i,0}^{\mathrm{F}} \lvert y' \rangle\, c(y') = c(y)\, \langle y \rvert F_{i,0} \lvert y' \rangle
\end{align}
for every move $y' \leftarrow y$ by $e_{i-1}$.
The first equation determines $c(y')$ from $c(y)$, so that $c(y)$ must be the product of the ratios of the matrix elements of the two representations along a path of moves from $(\emptyset, \emptyset)$ to $y$,
and we have to show that this product does not depend on the path.
In Step 4 we show this for two paths which differ by the order of two consecutive moves, and in Step 5 we show that any two paths are connected by such exchanges.
This gives $c(y)$ satisfying the first equation of \eqref{cEF}.
In Step 3 we show that the product of the matrix elements of $E_{i,0}$ and $F_{i,0}$ along a move and its inverse is the same in the two representations up to the sign $(-1)^{i}$,
so that the second equation of \eqref{cEF} follows from the first.

\emph{Step 1: the Cartan currents.}
In (F3) for $i = 1$ let $\nu$ be the partition $\nu_{i} = \lambda_{i} - \sigma_{i}$ corresponding to $Y \setminus S$. By \eqref{qtdict} we have
$q^{\nu_{i}}t^{1-i} = \chi_{a_{i}}$ and $q^{\nu_{i}}t^{-i} = \chi_{r_{i}}/t_{1}t_{2}$ in the notation of \S \ref{subsec:tangentchar}, and $t^{-\ell} = \chi_{a_{\ell+1}}$. Hence the eigenvalue is
\[
\frac{\prod_{i=1}^{\ell}(z - \chi_{r_{i}}/t_{1}t_{2})}{\prod_{i=1}^{\ell+1}(z - \chi_{a_{i}})}
= \frac{\prod_{\square \in {\Rem(Y \setminus S)}}(z - \chi_{\square}/t_{1}t_{2})}{\prod_{\square \in {\Add(Y \setminus S)}}(z - \chi_{\square})}
= - \mc K_{1}(z)\big|_{y}
\]
by the multiplicative form of \eqref{shellrow} and \eqref{Kfixed}.
For $i = 2$ let $\nu$ be the partition corresponding to $Y$. Then $q^{\lambda_{i}-\frac{1}{2}}t^{\frac{3}{2}-i} = q_{1}\chi_{a_{i}}$, $q^{\lambda_{i}-\frac{1}{2}}t^{\frac{1}{2}-i} = \chi_{r_{i}}/q_{1}$ and
$(t/q)^{\frac{1}{2}}t^{-\ell} = q_{1}\chi_{a_{\ell+1}}$, and the eigenvalue is
\[
\frac{\prod_{i=1}^{\ell+1}(z - q_{1}\chi_{a_{i}})}{\prod_{i=1}^{\ell}(z - \chi_{r_{i}}/q_{1})}
= \frac{\prod_{\square \in {\Add(Y)}}(z - q_{1}\chi_{\square})}{\prod_{\square \in {\Rem(Y)}}(z - \chi_{\square}/q_{1})}
= \mc K_{2}(z)\big|_{y}
\]
in the same way.
Thus $K_{1}^{\mathrm{F},\pm}(z) = -K_{1}^{\pm}(z)$ and $K_{2}^{\mathrm{F},\pm}(z) = K_{2}^{\pm}(z)$.

\emph{Step 2: the moves.}
By (F1) the vectors appearing in $E_{1}^{\mathrm{F}}(z)\lvert \lambda, \barsigma \rangle$ and $E_{2}^{\mathrm{F}}(z)\lvert \lambda, \barsigma \rangle$ are labeled by the moves $e_{0}$ and $e_{1}$ of \eqref{moves}:
for $E_{1}^{\mathrm{F}}$ the box $\bx = (k, \lambda_{k}+1)$ with $\sigma_{k} = 0$ is in ${\Add(Y \setminus S)} \setminus S$ unless $k \ge 2$ and $\lambda_{k-1} - \sigma_{k-1} = \lambda_{k}$, and in the latter case
the factor $i = k-1$ of the coefficient vanishes; for $E_{2}^{\mathrm{F}}$ the box $\bx = (k, \lambda_{k})$ with $\sigma_{k} = 1$ is in $S$.
For the other rows the coefficients are nonzero, since $q$ and $t$ are generic.
The delta functions are $\delta(z/\chi_{\bx})$ and $\delta(q_{1}z/\chi_{\bx})$, since $q^{\lambda_{k}}t^{1-k} = \chi_{(k,\lambda_{k}+1)}$ and
$q^{\lambda_{k}-\frac{1}{2}}t^{\frac{1}{2}-k} = \chi_{(k,\lambda_{k})}/q_{1}$; these are the delta functions of $E_{1}(z)$ and $E_{2}(z)$ in Lemma \ref{lem:EFentries}.
Hence $E_{i}^{\mathrm{F}}(z)$ and $E_{i}(z)$ have nonzero matrix elements along the same moves with the same delta functions, and so do $F_{i}^{\mathrm{F}}(z)$ and $F_{i}(z)$ by (F2).

\emph{Step 3: the products along a move and its inverse.}
Let ${y' \xleftarrow{e_{i-1},\, \bx} y}$ be a move, and consider the entry $(y,y)$ of the relation \eqref{shifted} at $C = 1$.
A box cannot give both a move $e_{i-1}$ and a move $f_{i-1}$ from the same $y$, and distinct boxes have distinct spectral values.
Hence by \eqref{deltaexp} the coefficient of the delta function of $\bx$ gives
\[
\langle y \rvert F_{i,0} \lvert y' \rangle \langle y' \rvert E_{i,0} \lvert y \rangle = c_{p}\big( \mc K_{i}(z)|_{y} \big),
\]
where $p$ is the spectral value of $\bx$ and $c_{p}(\Phi) = \lim_{z \to p}(1 - p/z)\Phi(z)$.
The same holds for the super Fock module with the eigenvalues in (F3). By Step 1 we get
\begin{align}
\label{EFprod}
\langle y \rvert F_{i,0}^{\mathrm{F}} \lvert y' \rangle \langle y' \rvert E_{i,0}^{\mathrm{F}} \lvert y \rangle
= (-1)^{i}\, \langle y \rvert F_{i,0} \lvert y' \rangle \langle y' \rvert E_{i,0} \lvert y \rangle.
\end{align}

\emph{Step 4: the squares.}
Let $y_{2} \xleftarrow{e_{i-1},\, \bx_{1}} y$ and $y_{1} \xleftarrow{e_{j-1},\, \bx_{2}} y$ be two moves from the same $y$ with $\bx_{1} \neq \bx_{2}$, and suppose that
the two moves can be done in both orders, so that we have two paths
\[
y'' \xleftarrow{e_{i-1},\, \bx_{1}} y_{1} \xleftarrow{e_{j-1},\, \bx_{2}} y,
\qquad
y'' \xleftarrow{e_{j-1},\, \bx_{2}} y_{2} \xleftarrow{e_{i-1},\, \bx_{1}} y
\]
with the same end point $y''$.
We have four products of matrix elements, two for the geometric representation and two for the super Fock module:
\begin{align*}
A_{1} &= \langle y'' \rvert E_{i,0} \lvert y_{1} \rangle \langle y_{1} \rvert E_{j,0} \lvert y \rangle,
&
A_{2} &= \langle y'' \rvert E_{j,0} \lvert y_{2} \rangle \langle y_{2} \rvert E_{i,0} \lvert y \rangle,
\\
A_{1}^{\mathrm{F}} &= \langle y'' \rvert E_{i,0}^{\mathrm{F}} \lvert y_{1} \rangle \langle y_{1} \rvert E_{j,0}^{\mathrm{F}} \lvert y \rangle,
&
A_{2}^{\mathrm{F}} &= \langle y'' \rvert E_{j,0}^{\mathrm{F}} \lvert y_{2} \rangle \langle y_{2} \rvert E_{i,0}^{\mathrm{F}} \lvert y \rangle.
\end{align*}
All of them are nonzero by Step 2.
We compare the ratio $A_{1}/A_{2}$ of the geometric representation with the ratio $A_{1}^{\mathrm{F}}/A_{2}^{\mathrm{F}}$ of the super Fock module.
Let $p_{1}, p_{2}$ be the spectral values of $\bx_{1}, \bx_{2}$, which are the same in the two representations by Step 2.
In each representation, the entry $(y'', y)$ of the relation of $E_{i}(z)E_{j}(w)$ in the cleared form, at the delta functions of $\bx_{1}$ and $\bx_{2}$, shows that the ratio of the two products is
$-\varphi^{j \Rightarrow i}(p_{1}, p_{2})$;
here the numerator and the denominator of $\varphi^{j \Rightarrow i}$ do not vanish simultaneously, since $t_{1}, t_{2}$ are generic.
Since the two representations satisfy the same relation, we get
\begin{align}
\label{squares}
\frac{A_{1}}{A_{2}} = -\varphi^{j \Rightarrow i}(p_{1}, p_{2}) = \frac{A_{1}^{\mathrm{F}}}{A_{2}^{\mathrm{F}}},
\qquad \text{that is,} \qquad
\frac{A_{1}^{\mathrm{F}}}{A_{1}} = \frac{A_{2}^{\mathrm{F}}}{A_{2}}.
\end{align}

\emph{Step 5: the paths.}
We consider the graph whose vertices are the super partitions and whose edges are the moves $e_{0}, e_{1}$.
The number $2\lvert Y \rvert - \lvert S \rvert$ increases by one along each edge, and the vertex $(\emptyset, \emptyset)$ is the unique one without incoming edge:
the incoming edges at $(Y,S)$ are the moves $e_{0}$ from $(Y \setminus \lbrace \bx \rbrace, S \setminus \lbrace \bx \rbrace)$ for $\bx \in S$ and the moves $e_{1}$ from
$(Y, S \sqcup \lbrace \bx \rbrace)$ for $\bx \in {\Rem(Y)} \setminus S$, all of which exist.
Any two incoming edges at $(Y,S)$, with the boxes $\bx_{1} \neq \bx_{2}$, are the last edges of two paths as in Step 4:
the common source is obtained from $(Y,S)$ by undoing both moves, and both orders are possible.
Indeed, for two moves $e_{0}$ and for two moves $e_{1}$ this is clear, and for $e_{0}$ with $\bx_{1} \in S$ and $e_{1}$ with $\bx_{2} \in {\Rem(Y)} \setminus S$ we have to check that
$\bx_{1}$ is addable to $(Y \setminus S) \setminus \lbrace \bx_{2} \rbrace$, that is, $\bx_{2}$ is not the left or upper neighbour of $\bx_{1}$;
this holds since $\bx_{2}$ is removable from $Y$ and $\bx_{1} \in Y$.
By induction on $2\lvert Y \rvert - \lvert S \rvert$ it follows that any two paths from $(\emptyset, \emptyset)$ to $(Y,S)$ are connected by a sequence of exchanges of two consecutive edges as in Step 4.

For a path $\gamma$ from $(\emptyset, \emptyset)$ to $y$ let $c(y)$ be the product over the edges ${y_{2} \xleftarrow{e_{i-1}} y_{1}}$ of $\gamma$ of the ratios
$(-1)^{i}\langle y_{2} \rvert E_{i,0}^{\mathrm{F}} \lvert y_{1} \rangle / \langle y_{2} \rvert E_{i,0} \lvert y_{1} \rangle$.
By \eqref{squares} it does not depend on $\gamma$, and by the definition we have
the first equation of \eqref{cEF} for every move ${y' \leftarrow y}$ by $e_{i-1}$.
Together with \eqref{EFprod} we get the second equation of \eqref{cEF}.
Since the delta functions agree by Step 2 and $K_{i}^{\mathrm{F},\pm}(z) = (-1)^{i}K_{i}^{\pm}(z)$ by Step 1, the map $\lvert Y, S \rangle \mapsto c(Y,S)\lvert \lambda, \barsigma \rangle$ has the required property.
\endproof

\begin{rem}
\textup{(1)} The parameters \eqref{qtdict} are the inverses of $q = t_{2}$, $t = t_{1}^{-1}$ used in the proof of Proposition \ref{conj} for the comparison with the Nekrasov factors in \cite{KOS}.
\textup{(2)} Theorem \ref{thm:fock} replaces the comparison of the eigenvalues of the Cartan currents and the remarks on the structure functions in the previous version of this paper:
after the normalization of $\sinh$ type no monomial factor and no rescaling of the variable other than the factor $q_{1}$ at the vertex $2$ remain.
\end{rem}



\section{Across the first wall $\mathcal{W}_0 : \zeta_1=0$}
\label{sec:wall01}

We have seen that in the $0$-chamber $\mathcal{C}_{0}$
we have an action of the quantum toroidal $\mathfrak{gl}_{1|1}$ algebra
on the torus fixed points labeled by super partitions. 
In the remaining part of the paper, we will turn to the general chambers. 
Recall that the walls in the region
$\zeta_{0}<0$, $\zeta_{0}+\zeta_{1}<0$ are
\[
\mathcal{W}_{m} \colon \ m \zeta_{0} + (m+1) \zeta_{1}=0
\qquad (m \in \Z_{\ge 0}),
\]
and the chamber $\mathcal{C}_{m}$ containing $\zeta^{(m)}$ is the region between $\mathcal{W}_{m-1}$ and $\mathcal{W}_{m}$.
The definition of the $m$-stability (see Def. \ref {m-stablity}) implies that a stable perverse coherent sheaf 
$E$ in the chamber $\mathcal{C}_{m}$ satisfies
\begin{description}
\item{1.~}
$\Hom (E, \mathcal{O}_C(-m-1)) =0$.
\item{2.~}
$\Hom (\mathcal{O}_C(-m), E) =0$.
\item{3.~}
$E$ is torsion free outside $C$. 
\end{description}
Note that the sheaf $\mo_{C}(-m-1)$ plays a crucial role in the definition of the $m$-stability. 
Since the support of $\mo_{C}(-m-1)$ is the exceptional divisor $C$, it can be described by a representation 
of the Kronecker quiver, which is regarded as a KNY quiver data with $W=0$. In particular the corresponding representation 
is characterized as follows;
\begin{prop}[\cite{NY1},Theorem 2.13, Proposition 5.3]\label{C_m-matrix}
On the wall $\mathcal{W}_{m}$ there is exactly one $\zeta$-{(semi-)}stable representation with $W=0$, namely
\[
C_{m} \colon
\quad
(V_{0}, V_{1})=(\C^{m}, \C^{m+1}),
\quad
B_{1}=\begin{bmatrix} 1_{m} & 0 \end{bmatrix},
\quad
B_{2}=\begin{bmatrix} 0 & 1_{m} \end{bmatrix},
\quad
d=0,
\]
which corresponds to the sheaf $\mo_{C}(-m-1)$.
In particular $C_{0}$ is the simple representation
$(V_{0},V_{1})=(0,\C)$ at the vertex $1$, corresponding to
$\mo_{C}(-1)$.
\end{prop}

\subsection{$0$-stability vs.\ $1$-stability}

In this section as a first step we describe the wall crossing between {$\mathcal{C}_{0}$ and $\mathcal{C}_{1}$}
which are separated by the first wall $\mathcal{W}_0: \zeta_1 =0$. 
We are interested in the $\mb T$-fixed points on both sides of {$\mathcal{W}_0$ and}
the isomorphism $M^{1}(v_{k,n}) \cong M^{0}(v_{k+1,n})$ {at} \eqref{tensor} on the level of quiver representations.
By definition a perverse coherent sheaf $E$ on the blow-up $\widehat{\mathbb{P}}^2$ is $0$-stable if and only if
\begin{equation*}
\Hom(E, \mathcal{O}_C(-1)) = \Hom(\mathcal{O}_C, E) =0.
\end{equation*}
Similarly $E$ is $1$-stable, if and only if
\begin{equation*}
\Hom(E, \mathcal{O}_C(-2)) = \Hom(\mathcal{O}_C(-1), E) =0. 
\end{equation*}
Since
\begin{align*}
\Hom(E, \mathcal{O}_C(-1)) = 0 &\Longrightarrow \Hom(E, \mathcal{O}_C(-2)) = 0, \\
\Hom(\mathcal{O}_C(-1), E) = 0 &\Longrightarrow \Hom(\mathcal{O}_C, E) = 0,
\end{align*}
it is enough to look at $\Hom(E, \mathcal{O}_C(-1))$ and $\Hom(\mathcal{O}_C(-1), E)$ 
to work out the wall crossing {across} $\mathcal{W}_0$.
Namely if $\Hom(E, \mathcal{O}_C(-1)) = \Hom(\mathcal{O}_C(-1), E)=0$, $E$ is stable on both sides of $\mathcal{W}_0$.
On the other hand if $\Hom(E, \mathcal{O}_C(-1)) = 0, \Hom(\mathcal{O}_C(-1), E) \neq 0$,
$E$ is $0$-stable but not $1$-stable. Similarly if $\Hom(E, \mathcal{O}_C(-1)) \neq 0, \Hom(\mathcal{O}_C(-1), E) = 0$,
$E$ is $1$-stable but not $0$-stable.

We can examine these conditions for stability in terms of the quiver description.
Suppose two framed coherent sheaves $(E,\Phi)$ and $(E', \Phi')$ have KNY quiver descriptions
$X=(B_1, B_2, d, I,J)$ and $X'=(B_1', B_2', d', I',J')$. 
Let $\Hom(X,X')$ be the space of homomorphisms from $X$ to $X'$ (see Definition \ref{def:quiver-Hom}). 
Then we have
\begin{prop}[\cite{NY1}, Proposition 5.5]\label{Hom-equivalence}
The space $\Hom_{\mathrm{Coh}}(E,E')$ of homomorphisms $\xi: E \rightarrow E'$ of {framed} coherent sheaves is 
isomorphic to $\Hom(X,X')$.
\end{prop}

The quiver representation of $\mathcal{O}_C(-1)$ is the representation $C_0$ 
of the Kronecker quiver {(see Proposition \ref{C_m-matrix}),
where all the linear maps $(B_1, B_2, d, I,J)$ vanish.}\footnote{Later we will 
identify it as a $0$-chain in the bipartite graph.}
\begin{prop}\label{prop:01stability}
We have the following identities;
\begin{align*}
\dim \Hom(\mathcal{O}_C(-1), E) &= \dim \Hom(C_0, X) = \dim \Ker ((B_1,B_2,J): V_1 \longrightarrow V_0^{\oplus 2} \oplus W), \\
\dim \Hom(E, \mathcal{O}_C(-1)) &= \dim \Hom(X, C_0) = \dim \Coker (d: V_0 \longrightarrow V_1).
\end{align*}
\end{prop}

\begin{proof}
Let $\varphi = (\varphi_0, \varphi_1) \in \Hom(C_0, X)$. Since $(V_0,V_1)=(0, \mathbb{C})$ for $C_0$, 
we have $\varphi_0=0$ and $\varphi_1 : \mathbb{C} \to V_1$. We also have $b_{WW'}=0$. 
Hence, non trivial conditions for $X=(B_1, B_2, d, I,J)$ are
\begin{equation}
0 = B_\alpha \varphi_1, \qquad 0= J \varphi_1.
\end{equation}
which means $v:= \varphi_1(1) \in \Ker B_\alpha \cap \Ker J$.

Similarly let $\psi=(\psi_0, \psi_1) \in \Hom(X, C_0)$. Then we have $\psi_0=0$ and $\psi_1 \in V_1^\vee$. 
We also have $b_{WW'}=0$. Hence non-trivial condition is only $\psi_1 d =0$.
\end{proof}

In particular Proposition \ref{prop:01stability} implies 
\begin{cor}\label{0vs1}
\begin{align}
\label{0-stability}
\hbox{$E$ is $0$-stable.} &\Longrightarrow \hbox{$d$ is surjective.}
\\
\label{1-stability}
\hbox{$E$ is $1$-stable.} &\Longrightarrow \hbox{$(B_1,B_2,J)$ is injective.}
\end{align}
\end{cor}

{The fact} \eqref{0-stability} is consistent with the fact that in the $0$-chamber the fixed points of the torus action are
given by super partitions. On the other hand \eqref{1-stability} imposes a condition on the super partitions.
Namely all the removable boxes have to be marked, since an unmarked removable box is in $\Ker B_1 \cap \Ker B_2$. 
Furthermore there are $1$-stable objects which are not $0$-stable. They are not described by super partitions any more.

{ To work out the wall crossing of the wall $\mathcal{W}_0 := \{ \zeta_1 =0 \}$ 
in terms of the quiver description of the moduli space,
we introduce $\zeta^{-} \in \mathcal{C}_{0}= \{ \zeta_1 <0 \}$ and $\zeta^{+} \in \mathcal{C}_{1}= \{ 0 < \zeta_1 \ll 1 \}$
for the stability parameters on the two sides of $\mathcal{W}_{0}$, 
so that $M^{\zeta^{-}}(v_{k,n})=\widehat{M}^{0}(c)$ and
$M^{\zeta^{+}}(v_{k,n})=\widehat{M}^{1}(c)$.
}%
In \cite{NY2} a characterization of the stable perverse coherent sheaves that become unstable
after the wall crossing was provided by examining the stability conditions which are changed under the wall crossing. 
The change of the moduli spaces of stable perverse coherent sheaves under the wall crossing is
described by \cite[Prop. 3.15]{NY2}.\footnote{The generalization 
to general $m$ is presented as in \cite[Prop.~4.7]{NY3}.} 
By Prop.~\ref{Hom-equivalence} we can translate it in the language of the quiver data as follows:
\begin{prop}[Quiver version of \cite{NY2}, Prop. 3.15]\label{prop:quiver315}
~
\vspace{0.1mm}
\begin{enumerate}
\item 
Suppose $X^{-} \in M^{\zeta^{-}}(v) \setminus M^{\zeta^{+}}(v)$. 
Then $V:= \Hom (C_0, X^{-}) = \Ker (B_1,B_2,J) \neq 0$ and the evaluation homomorphism gives rise to an exact sequence
$$
0 \longrightarrow V \otimes C_0 \longrightarrow X^{-} \longrightarrow X' \longrightarrow 0,
$$
such that $X'=X^{-}/(V \otimes C_0)$ is stable for both $\zeta^{\pm}$. Moreover it induces an injection 
$\delta : V^\vee \to \Ext^1(X', C_0) \simeq (\Ker \overline{d})^\vee$. 
Conversely, if $X'$ is stable for both $\zeta^{\pm}$ and $X^{-}$ is the extension corresponding to a non zero subspace $V^\vee$ 
of $\Ext^1(X', C_0)$, then $X^{-} \in M^{\zeta^{-}}(v) \setminus M^{\zeta^{+}}(v)$ and $V$ is naturally identified with
$\Hom (C_0, X^{-})$. 
\item
Suppose $X^{+} \in M^{\zeta^{+}}(v) \setminus M^{\zeta^{-}}(v)$. 
Then $U:= \Hom (X^{+}, C_0) = (\mathop{{\mathrm{Coker}}}\nolimits d)^\vee \neq 0$ and the evaluation homomorphism gives rise to an exact sequence
$$
0 \longrightarrow X' \longrightarrow X^{+} \longrightarrow U^\vee \otimes C_0 \longrightarrow 0,
$$
such that $X'= \Ker (X^{+} \to U^\vee \otimes C_0)$ is stable for both $\zeta^{\pm}$. Moreover it induces an injection 
$\delta : U^\vee \to \Ext^1(C_0, X')$. 
Conversely, if $X'$ is stable for both $\zeta^{\pm}$ and $X^{+}$ is the extension corresponding to a non zero subspace $U^\vee$ 
of $\Ext^1(C_0, X')$, then $X^{+} \in M^{\zeta^{+}}(v) \setminus M^{\zeta^{-}}(v)$ and $U$ is naturally identified with
$\Hom (X^{+}, C_0)$. 
\end{enumerate}
\end{prop}

Hence, on the quiver side we have the following bijections;
\begin{align}
\label{bnstrat}
&\lbrace X^{-} \in M^{\zeta^{-}}(v) \setminus M^{\zeta^{+}}(v) \mid \dim \Hom(C_{0},X^{-})=i
\rbrace 
\CR
&\longleftrightarrow
\left \lbrace (X', V') \ \left| \
\begin{array}{l}
X' \in M^{\zeta^{-}}(v-i e_{1}) \cap M^{\zeta^{+}}(v-ie_{1}),
\\
V' = \delta(V^\vee) \in \Gr \left( i, \Ext^{1}(X', C_{0}) \right)
\end{array}
\right. \right \rbrace,
\\
\label{bnstrat2}
&\lbrace X^{+} \in M^{\zeta^{+}}(v) \setminus M^{\zeta^{-}}(v) \mid \dim \Hom( X^{+},C_{0})=i
\rbrace
\CR
&\longleftrightarrow
\left \lbrace (X', U') \ \left| \
\begin{array}{l}
X' \in M^{\zeta^{-}}(v-i e_{1}) \cap M^{\zeta^{+}}(v-ie_{1}),
\\
U' = \delta(U^\vee) \in \Gr \left( i, \Ext^{1}(C_{0}, X') \right)
\end{array}
\right. \right \rbrace,
\end{align}
with $e_{1}=(0,1)$,\footnote{$e_{1}$ is the dimension vector of $C_0$.}
$\dim \Ext^{1}(X',C_{0})=k+i$ and $\dim \Ext^{1}(C_{0},X')=k+i+r$.\footnote{$k=v_0 - v_1 \geq 0$ and $r$ is the rank.}
Thus, the wall-crossing at $\mathcal{W}_{0}$
is stratified by the {\it Brill--Noether index} $i$.
The two extremal strata correspond to the exact sequences
$0 \to V \otimes \mo_{C}(-1) \to E^{-} \to E' \to 0$ and
$0 \to E' \to E^{+} \to U^{\vee}\otimes \mo_{C}(-1) \to 0$
on the coherent sheaf side.

\begin{proof}
Though the proposition follows from its sheaf version (\cite[Prop. 3.15]{NY2}),
we give a direct proof of the first assertion for a pedagogical reason. The second one is proved similarly. 
Under the assumption of {\bf (S2)} in the definition of $\zeta$-stability, 
the $\zeta^{-}$-stability of $X$ is equivalent to $\Hom(X, C_{m'})=0$ for any $m' \geq 0$
and the $\zeta^{+}$-stability is equivalent to $\Hom(C_0, X)=0$ and $\Hom(X, C_{m'})=0$ for any $m' \geq 1$. 
Hence $X^{-} \in M^{\zeta^{-}}(v) \setminus M^{\zeta^{+}}(v)$ if and only if $\dim V=i \neq 0$. 
Set $X':= X^{-}/(V \otimes C_0)$ for $ i >0$. To check $\Hom(C_0, X')=0$, assume $0 \neq \overline{\varphi} : C_0 \to X'$.
Its pull-back $0 \to V \otimes C_0 \to \pi^{-1}( \Img \overline{\varphi} ) \to C_0 \to 0$ splits, because 
$\Ext^1(C_0,C_0)=0$, which contradicts the maximality of $V$. Since a quotient of $X'$ is also regarded as a quotient of $X$,
we have $\Hom(X', C_0) =0$ by $\zeta^{-}$-stability. We conclude $X'$ is both $\zeta^{\pm}$-stable. 

Note that we have a long exact sequence
$$
0 \longrightarrow \Hom(X', C_0) \longrightarrow \Hom(X^{-}, C_0) \longrightarrow V^\vee = \Hom(V \otimes C_0, C_0)
 \stackrel{\delta}{\longrightarrow} \Ext^1 (X', C_0).
$$
Since $\Hom(X^{-}, C_0)=0$, the connecting homomorphism $\delta$ is injective. $\delta(V^\vee)$ is an $i$-dimensional 
subspace of $\Ext^1 (X', C_0)$. Conversely, given $(X', [V])$, the long exact sequence 
and the injectivity of $\delta$ imply $\Hom(X^{-}, C_0) =0$ for the extension $X^{-}$. 
On the other hand, from
$$
0 \longrightarrow \Hom(C_0, V \otimes C_0) = V \longrightarrow \Hom(C_0, X^{-}) \longrightarrow \Hom(C_0, X') =0,
$$
we see $\Hom(C_0, X^{-}) =V$. We conclude $X^{-}$ is $\zeta^{-}$-stable, but $\zeta^{+}$-unstable. 
\end{proof}

{
\begin{defn}[Brill-Noether index]
Following \cite{NY2} we define 
the Brill-Noether locus as follows;
\begin{align}
\label{BN1}
\widehat{M}^m(c)_i :=& \{ E^{-} \in \widehat{M}^m(c)\mid \dim \Hom(\mathcal{O}_C(-m-1), E^{-}) =i \},
\\
\label{BN2}
\widehat{M}^{m+1}(c)^i :=& \{ E^{+} \in \widehat{M}^{m+1}(c) \mid \dim \Hom(E^{+}, \mathcal{O}_C(-m-1)) =i\}.
\end{align}
We will call the non-negative integer $i$ in \eqref{BN1} and \eqref{BN2} Brill-Noether index. 
\end{defn}
}%
In the quiver description the Brill-Noether index has a simple meaning.
For example, when we cross the wall $\mathcal{W}_0$,  Prop. \ref{prop:01stability} implies
that the indices in the chambers $\mathcal{C}_{0}$ and  $\mathcal{C}_{1}$ are
$$
i =\dim \Hom(C_0, X) = \dim \Ker ((B_1,B_2,J): V_1 \longrightarrow V_0^{\oplus 2} \oplus W),
$$
and 
$$
i= \dim \Hom(X, C_0) = \dim \Coker (d: V_0 \longrightarrow V_1),
$$
respectively.

\subsection{$\Ext^1(C_0, X)$ and $\Ext^1(X, C_0)$}

In the last subsection we have seen that the change of the moduli spaces under the crossing of the wall $\mathcal{W}_0$ is 
described by the subspaces of $\Ext^1(C_0, X)$ and $\Ext^1(X, C_0)$. 
By the {KNY} complex (see subsection \ref{subsec:deformation-complex}), we obtain
\begin{prop}
From the quiver data $\Ext^1(X, C_0)$ and $\Ext^1(C_0, X)$ are computed as follows:
\begin{align}
\label{ext-1}
\Ext^1(X, C_0) &\simeq (\Ker d)^\vee = \mathop{{\mathrm{Coker}}}\nolimits~(d^\vee : V_1^\vee \longrightarrow V_0^\vee ),
\\
\label{ext-2}
\Ext^1(C_0, X) &\simeq \lbrace (b_1, b_2, \kappa) \in V_0^{\oplus 2} \oplus W \mid 
B_1 d b_2 - B_2 d b_1 +I \kappa =0 \rbrace / \lbrace (B_1 v, B_2 v, J v ) \mid v \in V_1 \rbrace.
\end{align}
\end{prop}

\begin{proof}
We use the formula $\Ext^1(X,Y) \simeq \Ker \tau / \Img \sigma$ for the deformation complex \eqref{3-term}.
When $Y=C_0$, we have $C^0= \Hom(V_1, \mathbb{C}) = V_1^\vee, C^1= \Hom (V_0, \mathbb{C}) = V_0^\vee$ and
$C^2=0$. Hence, the complex is $V_1^\vee \stackrel{\sigma}{\longrightarrow} V_0^\vee \stackrel{\tau}{\longrightarrow} 0$,
where $\sigma(\xi_1) = \xi_1 d$. We obtain \eqref{ext-1}.
When $X=C_0$, we have $C^0 = \Hom(\mathbb{C}, V_1)=V_1, C^1 = V_0^{\oplus 2} \oplus W$ and $C^2=V_0$. 
The maps $\sigma$ and $\tau$ are given by
$$
\sigma : v \mapsto (-B_1 v, -B_2v,-Jv), \qquad \tau : (b_1,b_2, \kappa) \mapsto B_1 d b_2 - B_2 d b_1 + I \kappa,
$$
which lead to \eqref{ext-2}.
\end{proof}

\subsection{Corner-marked partitions}
\label{subsubsec:corner}
To describe the fixed point sets of the torus action on both sides of the wall $\mathcal{W}_0$, 
we let 
\begin{equation}
\Rem (Y) = \lbrace \text{removable boxes of } Y \rbrace,
\qquad
\Add (Y) = \lbrace \text{addable boxes of } Y \rbrace
\end{equation}
be the sets of {\it convex} and {\it concave} corners of the
boundary path of a Young diagram $Y$.
Since convex and concave corners alternate along the boundary
path {of $Y$} and both ends are concave, we always have
\begin{align}
\label{addrem}
\# \Add (Y) = \# \Rem (Y) + 1 =: R(Y)+1{.}
\end{align}
We identify a box $(a,b)$ {in $Y$} with the monomial $x_{1}^{a}
x_{2}^{b}$ in the coordinate ring $R=\C[x_{1},x_{2}]$ of
$\C^{2}$, so that $a$ increases to the right and $b$ upwards,
and a fixed point of $M^{0}(v_{k,n})$ corresponds to a flag
$I \subset \overline{I}$ of monomial ideals with
$Y \leftrightarrow R/I$, $Y \setminus S \leftrightarrow R/\overline{I}$.

In this language, the super partition description of
$M^{0}(v_{k,n})^{\mb T}$ recalled in \S \ref{subsec:fixedpoints}
and its counterpart on the other side of $\mathcal{W}_{0}$ are
summarized as follows.
\begin{thm}
\label{thm:corner}
Let $Y$ run over the partitions of
$v_{0}=n+{k(k+1) \over 2}$.
Then
\begin{enumerate}
\item[(1)] $M^{0}(v_{k,n})^{\mb T} \longleftrightarrow
\lbrace (Y,S) \mid S \subset \Rem (Y), \ \# S =k \rbrace$
\quad ({\it convex-corner-marked partitions}),
\item[(2)] $M^{1}(v_{k,n})^{\mb T} \longleftrightarrow
\lbrace (Y,\overline{A}) \mid \overline{A} \subset \Add (Y),
\ \# \overline{A} =k+1 \rbrace$
\quad ({\it concave-corner-marked partitions}),
\end{enumerate}
and in both cases the Brill--Noether index is the number of
unmarked corners
\begin{equation}
\label{bnindex}
i = 
{
\begin{cases}
\#(\Rem (Y) \setminus S) = R(Y)-k \qquad \hbox{ in (1)}
\\
\#(\Add (Y) \setminus \overline{A}) \qquad \hbox{ in (2)}
\end{cases}}
\end{equation}
\end{thm}
{From the bijections \eqref{bnstrat} and \eqref{bnstrat2} we obtain}
\begin{cor}
\[
\# M^{0}(v_{k,n})^{\mb T}
=\sum_{Y \vdash v_{0}} \binom{R(Y)}{k},
\qquad
\# M^{1}(v_{k,n})^{\mb T}
=\sum_{Y \vdash v_{0}} \binom{R(Y)+1}{k+1}.
\]
\end{cor}
Thus {\it crossing the wall $\mathcal{W}_{0}$ amounts to replacing the
$k$ marks on convex corners by $k+1$ marks on concave corners
along the same boundary path of the same partition $Y$}.
A fixed point is stable on both sides if and only if $i=0$,
that is $S=\Rem (Y)$, resp.\ $\overline{A}=\Add (Y)$.

\subsection{
Quiver description of the fixed points in the chamber $\mathcal{C}_{1}$}
\label{subsubsec:eplus}
By \eqref{bnstrat}, a $\mb T$-fixed point $X^{+}$ of
$M^{\zeta^{+}}(v)$ with $\dim \Hom(X^{+},C_{0})=i$ is
determined by a pair $(X', U')$ where $X'$ is a fixed point
with Brill--Noether index $0$ of type $(v_{0}, v_{1}-i)$ and
$U' \in \Gr(i, \Ext^{1}(C_{0},X'))^{\mb T}$.
Since Brill--Noether index $0$ means that the marked set is
{\it all} of the corners, $X'$ is nothing but a partition
$\widetilde{Y}$ of $v_{0}$ having exactly
$\widetilde{k}:=k+i$ removable boxes, with
$\widetilde{S}:=\Rem(\widetilde{Y})$ and
$Y:=\widetilde{Y} \setminus \widetilde{S}$.

\begin{prop}
\label{prop:eplus}
Let $r=1$ and let $X'$ be the Brill--Noether index $0$ fixed
point attached to $\widetilde{Y}$ as above, and let $I'$ be
the monomial ideal with $R/I'$ spanned by $\widetilde{Y}$.
\begin{enumerate}
\item[(1)] The $\mb T$-weight decomposition of
$\Ext^{1}(C_{0},X')$, which is of dimension
$\widetilde{k}+1$, consists of the following
$\widetilde{k}+1$ lines, written in the presentation of a
class by a pair $(b_{1},b_{2}) \in V_{0}^{\oplus 2}$
(the third component always vanishes):
\begin{align*}
\theta^{\mathrm{col}}
&=\left[ (x_{2}^{q_{0}},\, 0) \right],
&&
q_{0}=\max \lbrace q \mid (0,q) \in \widetilde{Y} \rbrace,
\\
\theta^{\mathrm{row}}
&=\left[ (0,\, x_{1}^{p_{0}}) \right],
&&
p_{0}=\max \lbrace p \mid (p,0) \in \widetilde{Y} \rbrace,
\\
\theta^{(p,q)}
&=\left[ (x_{1}^{p+1}x_{2}^{q},\, 0) \right]
=\left[ -(0,\, x_{1}^{p}x_{2}^{q+1}) \right],
&&
(p,q) \ \text{an inner corner of } \widetilde{Y},
\end{align*}
where an {\it inner corner} is a box $(p,q)$ with
$(p+1,q), (p,q+1) \in \widetilde{Y}$ and
$(p+1,q+1) \notin \widetilde{Y}$ (there are
$\widetilde{k}-1$ of them, and automatically $(p,q) \in Y$),
and the last equality comes from the gauge
$(b_{1},b_{2}) \sim (b_{1}+B'_{1}v,\, b_{2}+B'_{2}v)$ with
$v=x_{1}^{p}x_{2}^{q} \in V'_{1}$.
These $\widetilde{k}+1$ weight lines are naturally indexed by
$\Add (\widetilde{Y})$: the top of the $0$-th column
$(0,q_{0}+1)$ for $\theta^{\mathrm{col}}$, the right end of
the $0$-th row $(p_{0}+1,0)$ for $\theta^{\mathrm{row}}$, and
$(p+1,q+1)$ for $\theta^{(p,q)}$.
\item[(2)] The fixed points with $\dim \Hom(X^{+},C_{0})=i$
are in one-to-one correspondence with the pairs of
$\widetilde{Y}$ and a sum $U'$ of $i$ of the lines in
{\rm (1)}, and the extension
$0 \to X' \to X^{+} \to C_{0}^{\oplus i} \to 0$ is given by
\[
V_{0}=\bigoplus_{(a,b) \in \widetilde{Y}}
\C\, x_{1}^{a}x_{2}^{b},
\qquad
V_{1}=\left( \bigoplus_{(a,b) \in Y}
\C\, x_{1}^{a}x_{2}^{b} \right)
\oplus \bigoplus_{l=1}^{i} \C\, \varepsilon_{l},
\]
\[
d=\text{the projection}
\ (\text{boxes in } \widetilde{S} \mapsto 0, \
\text{no } \varepsilon_{l}\text{-component}),
\qquad
B_{1}|_{Y}=x_{1} \cdot,
\quad
B_{2}|_{Y}=x_{2} \cdot
\quad (\text{mod } I'),
\]
\[
B_{1} \varepsilon_{l}=b_{1}^{(l)},
\quad
B_{2} \varepsilon_{l}=b_{2}^{(l)}
\ (\text{representatives of the chosen classes}),
\qquad
z(1)=1,
\quad
w=0.
\]
In particular $\Hom(X^{+},C_{0})=(\mathop{{\mathrm{Coker}}}\nolimits d)^{\vee}
=\langle \varepsilon_{1}^{\vee}, \ldots,
\varepsilon_{i}^{\vee} \rangle$ is exactly
$i$-dimensional.
\end{enumerate}
\end{prop}
Under the bijection of Theorem \ref{thm:corner} (2), the set
$\overline{A}$ of marked concave corners is the
{\it complement} of $U'$, that is
$\overline{A}=\Add (\widetilde{Y}) \setminus A$ where $A$ is
the set of chosen weight lines, and $Y=\widetilde{Y}$.
Numerically, the number of fixed points lying over a fixed
$\widetilde{Y}$ is $\binom{\widetilde{k}+1}{i}$, which agrees
with the number $\binom{k+i+r}{i}$ of $\mb T$-fixed points of
the fibre $\Gr(i,k+i+r)$ in \eqref{bnstrat} for $r=1$.
Note also the contrast with the $\zeta^{-}$ side: at a fixed
point the flag data of $E^{-}$ type sits in $d$, while the
$E^{+}$ type data sits in the $\varepsilon$-columns of
$B_{\alpha}$.


\subsection{Character of $\Ext^1(C_0,X)$ 
}

We can confirm that Proposition \ref{prop:eplus} is consistent with a computation of the character 
of $\Ext^1(C_0,X)$ whose subspaces correspond to $1$-stable quiver data $X^{+}$ which becomes unstable 
in the $0$-chamber $\mathcal{C}_{0}$.\footnote{As we will see in the next section, we have 
an isomorphism $\Ext^{1}(X',C_{0}) \cong \Ext^{1}(C_{0},X)^{\vee}$, where $X'= \mathsf{T}\cdot X$.
By applying the twist to a $1$-stable data $X$, we obtain a $0$-stable data $X'= \mathsf{T}\cdot X$.}
Assume that the core of a quiver data $X$ is a super partition $(Y_0, S_0)$ and that $X$ is $1$-stable. 
Then all the removable boxes of $Y_0$ are marked, namely $S_0 = \mathrm{Rem}(Y_0)$. 
Since the character of the canonical $0$-chain (starting from the origin) is
\begin{equation}
U_0 =1, \qquad F_0=0,
\end{equation}
we obtain\footnote{We compute $\ch \Ext^1 (C_0,X)$ as the Euler character of the (KNY) complex.
We should check the vanishing of the even part.}
\begin{align}
\ch \Ext^1 (C_0,X)
&= (t_1+t_2-t_1t_2) \ch (Y_0) + t_1t_2 - \ch (Y_0 \setminus S_0) \\
&= (t_1+t_2-t_1t_2) \ch (Y_0) + t_1t_2 - \ch (Y_0) + \ch \mathrm{Rem}(Y_0) \\
&= t_1 t_2 \ch \mathrm{Add}(Y_0),
\end{align}
where we have used the identity
\begin{equation}
\ch \mathrm{Add}(Y_0) - (t_1t_2)^{-1} \ch \mathrm{Rem}(Y_0) = 1 - (1-t_1^{-1})(1-t_2^{-1}) \ch (Y_0). 
\end{equation}
Hence, if $(a,b)$ is the coordinates of a $0$-chain in $X$, then $(a+1, b+1) \in \mathrm{Add}(Y_0)$. 
We recover
\begin{prop}
When $\dim \Hom(C_0,X) = i (\geq 1)$, we have an extension 
$$
0 \longrightarrow X' \longrightarrow X^{+} \longrightarrow C_0^{\oplus i} \longrightarrow 0,
$$
where the core of $X'$ is $(Y', S')$ with $S'= \mathrm{Rem}(Y')$. 
The weights of the $0$-chains $\epsilon_k$ are from the following list which corresponds to the generators of $\Ext(C_0, X)$;
\begin{enumerate}
\item $\theta^{\mathrm{col}} \leftrightarrow (-1, q_0)$, where $q_0:= \max\{q \mid (0,q) \in Y'\}$.
\item $\theta^{\mathrm{row}} \leftrightarrow (p_0, -1)$, where $p_0:= \max\{p \mid (p,0) \in Y'\}$.
\item $\theta^{(p,q)} \leftrightarrow (p,q)$, where $(p+1,q), (p,q+1) \in Y'$ and $(p+1, q+1) \notin Y'$. 
\end{enumerate}
\end{prop}

%

\section{Twist operation in terms of the quiver data}
\label{sec:twist}
\subsection{The twist $E \mapsto E(-C)$ on the torus fixed points}
\label{subsubsec:twist}

We can describe the twist $\mathsf{T}:E \mapsto E(-C)$ by using the data (representations) $X= (B_1, B_2, d, I,J)$ of the KNY quiver.
It is instructive to recall Corollary \ref{0vs1}.

The isomorphism $M^{1}(v_{k,n}) \cong M^{0}(v_{k+1,n})$ of
\eqref{tensor}, induced by the twist $E \mapsto E(-C)$, is realized on
the quiver side by the following explicit operation; here the
injectivity of $(B_{1},B_{2},w)$, which follows from
$\zeta^{+}$-stability, is what makes the construction work.

\begin{prop}
\label{prop:twist}
Let $X= (B_1, B_2, d, I,J) \in M_{\zeta^{+}}(v)$ be $\zeta^{+}$-stable data of the KNY quiver 
with the dimension vector $v=(v_0, v_1)$.\footnote{Together with {the} dimension $r= \dim W$, these dimensions
correspond to the cohomological data $c \in H^{*}(\widehat{\mathbb{P}}^2)$ of the perverse coherent sheaf $E$.}
We construct new KNY data $X'= (B_1', B_2', d', I',J')$ with the same $W$ as follows;
\begin{equation}
V_1' := V_0, \qquad
V_0' := \mathop{{\mathrm{Coker}}}\nolimits~(V_1 \xrightarrow{\ (B_{1},B_{2},w)\ } V_0^{\oplus 2} \oplus W).
\end{equation}
For $u \in V_1'=V_0$ and $[(u_1,u_2,w)] \in V_0'$;
\begin{align}
& B_1'(u) = [(0,u,0)], \qquad B_2'(u) = [(u,0,0)], \\
& d'([u_1, u_2, w]) = B_1du_2- B_2 d u_1 + Iw \in V_1'=V_0, \\
& I'(w) = [(0,0,w)], \qquad J' = - Jd.
\end{align}
Then $d'$ is well-defined and $\mu(X') =0$. The dimension vector of $X'$ is $v'=(v_0+n+r, v_0)$
and $X' \in M_{\zeta^{-}}(v')$ is $\zeta^{-}$-stable. 
Moreover
\[
\mathop{{\mathrm{Ker}}}\nolimits d' = \Ext^{1}(C_{0},X)
\quad (\dim = k+r),
\qquad
\Ext^{1}(X',C_{0}) \cong \Ext^{1}(C_{0},X)^{\vee}.
\]
The assignment $\mathsf{T}$ gives an isomorphism
$M^{\zeta^{+}}(v) \cong M^{\zeta^{-}}(v')$, which corresponds
to $E \mapsto E(-C)$ on the coherent sheaf side.
\end{prop}

\proof
The well-definedness of $d'$ is exactly $\mu(X)=0$.
For $u \in V'_{1}=V_{0}$ we have $d'B'_{2}u=-A_{2}u$ and
$d'B'_{1}u=A_{1}u$, hence
$\mu(X')u=-[(A_{1}u,A_{2}u,0)]+z'w'u$, while the relation
for $du \in V_{1}$ gives $[(A_{1}u,A_{2}u,wdu)]=0$, that is
$[(A_{1}u,A_{2}u,0)]=-z'(wdu)$; therefore
$\mu(X')u=z'(wdu+w'u)=0$ by $w'=-wd$.
The injectivity of $(B_{1},B_{2},w)$ gives
$\dim V'_{0}=2v_{0}+r-v_{1}=v_{0}+k+r$.
Finally $d'$ is the map induced by the last map of the complex
computing $\Ext^{\bullet}(C_{0},X)$, so that
$\mathop{{\mathrm{Ker}}}\nolimits d'=\Ext^{1}(C_{0},X)$ is of dimension $k+r$, and its
surjectivity is equivalent to $\Hom(X',C_{0})=0$.
\endproof

The inverse of the twist is also described by the KNY quiver.
\begin{prop}
\label{prop:inverse-twist}
Let $X'= (B_1', B_2', d', I',J') \in M_{\zeta^{-}}(v)$ be $\zeta^{-}$-stable KNY data. 
We construct new KNY data $X= (B_1, B_2, d, I,J)$ with the same $W$ as follows;
\begin{align}
V_0 &:= V_1',  \qquad
V_1 := \Ker (V_1'^{\oplus 2} \oplus W \overset{q}{\longrightarrow} V_0'), \\
q(u_1,u_2,w) &:= B_2'u_1 + B_1'u_2 +I'w.
\end{align}
Then $q$ is surjective and\footnote{ $\operatorname{pr}_{1,2}$ and $\operatorname{pr}_W$ denote 
the projection maps from $V_1'^{\oplus 2} \oplus W$ to $V_1'= V_0$ and $W$, respectively.}
\begin{align}
& B_1 := \operatorname{pr}_1\vert_{V_1}, \qquad B_2 := \operatorname{pr}_2\vert_{V_1}, \qquad J:= \operatorname{pr}_W \vert_{V_1}, \\
& d(u) := (d'B_1' u,  - d'B_2'u, -J' u ) , \qquad I:= d'I'.
\end{align}
are well-defined. We have $X=\mathsf{T}^{-1}X'$ and $X$ is $\zeta^{+}$-stable.
\end{prop}
\begin{proof}
Since $q(d(u)) = - \mu(X')(u) =0$, the map $d:V_0 \longrightarrow V_1:= \Ker q$ is well-defined. 
The stability condition $\bf(S2)$ for $X'$ implies $V_0' = \Img B_1' + \Img B_2' + \Img I'$. 
Hence, $q$ is surjective. It is easy to check $\mu(X) = B_1 dB_2 - B_2 d B_1 +IJ =0$. 
By comparing the construction with the proof of Proposition \ref{prop:twist}, we see that $X'= \mathsf{T}(X)$ and 
$X$ is $\zeta^{+}$-stable.
\end{proof}


For $r=1$ we get $v'=(v_{0}+k+1, v_{0})=v_{k+1,n}$, so that
$\mathsf{T} \colon M^{1}(v_{k,n}) \cong M^{0}(v_{k+1,n})$, which is
the vertical identification in the wall-crossing diagram (Figure \ref{crossing-diagram})
in Section \ref{subsec:wcgeneral}.
The complex $V_{1}\xrightarrow{(B_{1},B_{2},w)}V_{0}^{\oplus 2} \oplus W
\to V_{0}$ is the fibre at the origin $0 \in \C^{2}$ of the
ADHM (Beilinson) monad of the ideal $I$, and $\mathsf{T}$ reads its
cohomology as the new $V'_{0}$.

\begin{thm}
\label{thm:twistfix}
On $\mb T$-fixed points, $\mathsf{T}$ is described by\footnote{ Since $\overline{A}$ is not a subset of $Y$, $(Y,\overline{A})$ 
is not a super partition. But $(Y \cup \overline{A}, \overline{A})$ defines a super partition.}
\[
\mathsf{T} \colon \ (Y, \overline{A}) \ \longmapsto \
(Y'', S'')=(Y \cup \overline{A}, \ \overline{A})
\]
in terms of Theorem \ref{thm:corner}, that is,
{\it one actually fills in the marked concave corners, and the
newly added boxes become the new marks}.
Each element of $\overline{A}$ is removable in
$Y \cup \overline{A}$, so that the right hand side is a
convex-corner-marked partition with
$\lvert Y'' \rvert =v_{0}+k+1$ and $\# S''=k+1$, that is a
fixed point of $M^{0}(v_{k+1,n})$.
\end{thm}
This gives a bijective explanation of the numerical
coincidence
$\# M^{1}(v_{k,n})^{\mb T}=\# M^{0}(v_{k+1,n})^{\mb T}$
in Theorem \ref{thm:corner}.

\begin{exam}
\label{exam:twist}
Let $v=(3,2)$, that is $k=1$ and $n=2$, so that
$v_{0}=3$ and $M^{1}(v_{1,2})^{\mb T}$ consists of
$5$ points by Theorem \ref{thm:corner} (2).
Writing a box as $(a,b)$, the list of the fixed points and
their images under $T$ is the following.
\begin{center}
\renewcommand{\arraystretch}{1.2}
\begin{tabular}{c|c|c|c|c}
$(Y,S) \in M^{0}(v_{1,2})^{\mb T}$ &
$(Y,\overline{A}) \in M^{1}(v_{1,2})^{\mb T}$ &
$i$ &
$\mathsf{T}(Y,\overline{A})=(Y'',S'')$ &
$Y''$
\\ \hline
$\left( (3), \lbrace (2,0) \rbrace \right)$
& $\left( (3), \lbrace (3,0),(0,1) \rbrace \right)$
& $0$
& $\left( (4,1), \lbrace (3,0),(0,1) \rbrace \right)$
& $(4,1)$
\\
$\left( (2,1), \lbrace (1,0) \rbrace \right)$
& $\left( (2,1), \lbrace (2,0),(1,1) \rbrace \right)$
& $1$
& $\left( (3,2), \lbrace (2,0),(1,1) \rbrace \right)$
& $(3,2)$
\\
$\left( (2,1), \lbrace (0,1) \rbrace \right)$
& $\left( (2,1), \lbrace (2,0),(0,2) \rbrace \right)$
& $1$
& $\left( (3,1,1), \lbrace (2,0),(0,2) \rbrace \right)$
& $(3,1,1)$
\\
&
$\left( (2,1), \lbrace (1,1),(0,2) \rbrace \right)$
& $1$
& $\left( (2,2,1), \lbrace (1,1),(0,2) \rbrace \right)$
& $(2,2,1)$
\\
$\left( (1,1,1), \lbrace (0,2) \rbrace \right)$
& $\left( (1,1,1), \lbrace (1,0),(0,3) \rbrace \right)$
& $0$
& $\left( (2,1,1,1), \lbrace (1,0),(0,3) \rbrace \right)$
& $(2,1,1,1)$
\end{tabular}
\end{center}
The column $Y''$ exhausts the partitions of $5$ with
$R(Y'')=2$, in accordance with
$M^{0}(v_{2,2})^{\mb T}=M^{1}(v_{1,2})^{\mb T}$.
The first column lists the $4$ fixed points of
$M^{0}(v_{1,2})^{\mb T}$ with the {\it same} $Y$; the two
rows with $Y=(2,1)$ (that is $i=1$) lie over the same base
$X'$, and the numbers of points over it are
$\binom{k+i}{i}=2$ on the $\zeta^{-}$ side and
$\binom{k+i+r}{i}=3$ on the $\zeta^{+}$ side, corresponding
to $\Gr(1,2)=\PP^{1}$ being replaced by
$\Gr(1,3)=\PP^{2}$.
For the two rows with $i=0$ the two constructions give
literally the same matrices, which is the fixed point picture
of the fact that $\xi_{0}$ and $\xi_{0}^{+}$ are isomorphisms
over the locus $i=0$.
\end{exam}

\subsection{An example : the tower of twists for $n=3$}
\label{subsubsec:tower}
Let us take the class of the ideal sheaf of $3$ points, that
is $n=\Delta=3$ and $k=0$.
Iterating Proposition \ref{prop:twist} we obtain
\[
M^{m}(v_{0,n}) \cong M^{\zeta^{+}}(v_{m,n})
\cong M^{\zeta^{-}}(v_{m+1,n}),
\]
which is the tower already drawn in
\S \ref{subsec:wcgeneral}.
In the flag notation $(N,k)=(v_{1}, v_{0}-v_{1})$ the twist
acts as $T \colon (N,k) \mapsto (N+k, k+1)$, so that for
$n=3$ the orbit is
\[
(3,0) \ \to \ (3,1) \ \to \ (4,2) \ \to \ (6,3) \ \to \
(9,4) \ \to \ \cdots,
\]
that is $v_{k,3}=(3,3), (4,3), (6,4), (9,6), (13,9)$ for
$k=0,1,2,3,4$.
Along the tower the instanton number $\Delta=n=3$ and hence
the dimension $2r\Delta=6$ are constant.
Composing Proposition \ref{prop:eplus} (2) with
Theorem \ref{thm:twistfix} one obtains the complete list of
the correspondences
$(Y,\overline{A}) \mapsto X^{+} \mapsto (Y'',S'')$ at each
stage, in the format of Example \ref{exam:twist}; since the
type of the image of $T$ is that of the {\it next} stage, the
fourth column of each stage reproduces the first column of
the next stage with the marks $S''$ added.
The numbers of fixed points are
\begin{center}
\renewcommand{\arraystretch}{1.2}
\begin{tabular}{c|c|c|c|c|c}
$k$ & $0$ & $1$ & $2$ & $3$ & $4$
\\ \hline
$v_{k,3}$ & $(3,3)$ & $(4,3)$ & $(6,4)$ & $(9,6)$ & $(13,9)$
\\
$\# M^{0}(v_{k,3})^{\mb T}$ & $3$ & $7$ & $9$ & $10$ & $10$
\\
$\# M^{1}(v_{k,3})^{\mb T}$ & $7$ & $9$ & $10$ & $10$ & $10$
\end{tabular}
\end{center}
which is consistent with Theorem \ref{thm:corner} and with
Proposition \ref{prop:kgen}: the wall-crossing at $\mathcal{W}_{0}$
becomes an isomorphism exactly from $k=n=3$ on, where the
number $10=\# \widehat{M}^{\infty}(1,0,3)^{\mb T}
=\sum_{a+b=3} p(a)p(b)$ stabilizes.

Finally, the super partition $(Y'',S'')$ obtained in
Theorem \ref{thm:twistfix} is exactly the datum encoded by
the directed bipartite graph of \cite{FHK} drawn on the
Young diagram: the white vertices ($=V_{0}$) sit at the lower
left corners of the boxes of $Y''$, the black vertices
($=V_{1}$) at the centres of the boxes of
$Y'' \setminus S''$, and the four types of edges are the
self-loop at $(0,0)$ ($=z \colon W \to V_{0}$), the white to
black edge inside the same box ($=d$), and the black to white
edges to the neighbouring boxes ($=B_{1}$ to the right,
$B_{2}$ upwards).  Only the marked boxes $S''$ carry no black
vertex, and these are the $k+1$ white triangles of
\cite{FHK}.


\subsection{Transformation law of the equivariant character under the twist}

\begin{prop}\label{twist-ch}
Assume that $X$ is a torus fixed point such that $(B_1, B_2, J)$ is injective.\footnote{The condition is equivalent to $\Hom(C_0, X)=0$.
See \eqref{ext-2}. Hence, it is satisfied, if $X$ is $1$-stable. See Corollary \ref{0vs1}.}
Under the twist $\mathsf{T}:E \to E(-C)$, the characters of $V_0(X)$ and $V_1(X)$ of the corresponding representation $X$ 
of the KNY quiver change as follows;
\begin{align}
\label{ch-twist-1}
\ch V_1(X') &= \ch V_0(X), \\
\label{ch-twist-2}
\ch V_0(X') &= (t_1^{-1} + t_2^{-1}) \ch V_0(X) + \ch W - (t_1t_2)^{-1} \ch V_1(X),
\end{align}
where $X'=\mathsf{T} \cdot X$ and $W$ is the framing node. 
Conversely if $X'$ satisfies the second stability condition, we have
\begin{align}\label{inverse-V0}
\ch V_0(X) &= \ch V_1(X'), \\
\label{inverse-V1}
\ch V_1(X) &= (t_1 + t_2 ) \ch V_1(X') + t_1t_2 \Big( \ch W - \ch V_0(X') \Big).
\end{align}
\end{prop}

\begin{proof}
The equation \eqref{ch-twist-1} follows from the definition of the twist (see Proposition \ref{prop:twist}). 
To show the equation \eqref{ch-twist-2}, combining the definition $V'_{0}:=\mathop{{\mathrm{Coker}}}\nolimits \left( V_{1}
\xrightarrow{\ (B_{1},B_{2},w)\ } V_{0}^{\oplus 2} \oplus W \right)$
with the assumption that $(B_1, B_2, J)$ is injective, we have an exact sequence
$$
0 \longrightarrow V_1 \xrightarrow{\ (B_{1},B_{2},w)\ } V_{0}^{\oplus 2} \oplus W 
\longrightarrow V_0' \longrightarrow 0. 
$$
The weight decomposition of $V_0'$ is fixed by the weight of the maps $(B_{1},B_{2},w)$
and we obtain the desired result.
By inverting \eqref{ch-twist-1} and \eqref{ch-twist-2} we obtain the transformation law of the inverse twist.
They are also derived from the construction of the inverse of $\mathsf{T}$ (see Proposition \ref{prop:inverse-twist}),
where the map $q : V_0^{\oplus 2} \oplus W \longrightarrow V_1'$ is surjective and we define $V_1 := \Ker q$. 
\end{proof}

Substituting $t_1=t_2=1$ we recover the change of the dimension vector under the twist;
\begin{equation}
v_1' = v_0 = N+n, \qquad v_0' = 2 v_0 + r - v_1 = v_0 + n +r,
\end{equation}
which implies
\begin{equation}
k'= v_0' - v_1' = k+r, \qquad
n' = \frac{1}{2}\left(v_0'+ v_1' - \frac{(k')^2}{r}\right) 
= \frac{1}{2}\left(3v_0 -v_1 - \frac{k^2}{r} -2k \right) =n.
\end{equation}
Hence, under the twist the fermion number is shifted by $r$, but the instanton number (the second Chern number) is kept intact.

The equivariant character of the tangent space $T_X$ at a stable fixed point of the moduli space is given by
\begin{align}
\ch T_X &= (t_1+t_2 - t_1 t_2) \ch V_1^\vee(X) \cdot \ch V_0(X) + \ch V_0^\vee(X) \cdot \ch V_1(X) \CR
& \qquad + \ch W^\vee \cdot \ch V_0(X) + t_1t_2 \ch V_1^\vee (X) \cdot \ch W \CR
& \qquad \qquad - \ch V_0^\vee (X) \cdot \ch V_0(X) - \ch V_1^\vee (X) \cdot \ch V_1(X).  
\end{align}

Since the twist $\mathsf{T}$ gives an equivariant isomorphism of the moduli space $\widehat{M}^m(c) \cong \widehat{M}^{m-1}(c\cdot e^{-[C]})$,
$\ch T_X$ is invariant under the twist. In fact we can check it directly by using the transformation law (see Appendix \ref{App:Nekrasov}). 

\begin{prop}
Under the twist $X'=\mathsf{T}\cdot X$, the equivariant character of the tangent space at a fixed point is kept intact; 
$\ch T_{X'} = \ch T_X$.
\end{prop}

\subsection{Recursion relations for the equivariant characters}

Assume that we have a super partition $\Lambda = (Y,S)$ as an initial fixed point in the $0$-chamber.
We can make the inverse twist recursively to obtain a fixed point $\mathsf{T}^{-j} \cdot \Lambda$ in the $j$-chamber. 
Let us consider two sequences of the equivariant characters defined by
\begin{equation}
\mathsf{c}_j := \ch V_0 (\mathsf{T}^{-j} \cdot \Lambda), \qquad
\mathsf{d}_j := \ch V_1 (\mathsf{T}^{-j} \cdot \Lambda).
\end{equation}
In the rank one case \eqref{inverse-V0} and \eqref {inverse-V1} imply the recursion relations
\begin{equation}
\mathsf{c}_j = \mathsf{d}_{j-1}, \qquad
\mathsf{d}_j = (t_1 + t_2) \mathsf{d}_{j-1} + t_1t_2 ( 1- \mathsf{c}_{j-1})
\end{equation}
with the initial condition $\mathsf{c}_0 = \ch_{Y}(t_1,t_2),~ \mathsf{c}_1 = \ch_{Y \setminus S}(t_1,t_2)$.  
Eliminating $\mathsf{d}_j$, we obtain an inhomogeneous three term linear recursion relation
\begin{equation}\label{3-term-recursion}
\mathsf{c}_{j+2} = (t_1 + t_2) \mathsf{c}_{j+1} + t_1t_2 ( 1- \mathsf{c}_{j}).
\end{equation}
It is interesting that a stationary solution to \eqref{3-term-recursion} is given by 
the character of $\mathbb{C}[t_1^{-1}, t_2^{-1}]$:
\begin{equation}
\mathsf{c}^{(0)}:= \frac{1}{(1-t_1^{-1})(1-t_2^{-1})} = \frac{t_1t_2}{(1-t_1)(1-t_2)}.
\end{equation}
Hence, we can eliminate the inhomogeneous term by introducing
$\widetilde{\mathsf{c}_j} = \mathsf{c}_j - \mathsf{c}^{(0)}$.
Since the characteristic values of the recursion relation are $t_1$ and $t_2$,
we have a general solution
\begin{equation}
\mathsf{c}_k (t_1, t_2)  = \alpha t_1^k + \beta t_2^k + \frac{t_1t_2}{(1-t_1)(1-t_2)},
\end{equation}
where we can fix $\alpha$ and $\beta$ by the initial data $\Lambda = (Y,S)$.


\subsection{Example of the inverse twist : $(5,3)$ sector} 

By making the twist operation twice, the $(v_0, v_1)=(2,2)$ sector in the $2$-chamber is
mapped to the $(5,3)$ sector in the $0$-chamber;
\begin{equation}
(v_0, v_1) = (2,2) \stackrel{\mathsf{T}}{\longrightarrow}  (3,2) \stackrel{\mathsf{T}}{\longrightarrow} (5,3).
\end{equation}
The fixed points in the $0$-chamber are super partitions and 
there are five super partitions with $(v_0, v_1)=(5,3)$;
$$
(1)~~\ytableaushort{{}{}{}{\times},{\times}}, \qquad (2)~~\ytableaushort{{}{}{\times},{}{\times}},
\qquad (3)~~\ytableaushort{{}{}{\times},{},{\times}},\qquad
(4)~~\ytableaushort{{}{},{}{\times},{\times}}. \qquad (5)~~\ytableaushort{{}{\times},{},{},{\times}}.
$$
The super partitions (4) and (5) are the transpose of (2) and (1), respectively. 
The equivariant characters are related by $t_1 \leftrightarrow t_2$. 
Let us evaluate the equivariant characters of the inverse twist of (1) -- (3). 
We denote $X^{(i)} = \mathsf{T}^{-i}(X^{(0)})~(i=1,2)$.
\begin{description}
\item{(1)}
$$
\ch V_0 (X^{(0)}) = 1 + t_1^{-1} + t_1^{-2} + t_1^{-3} + t_2^{-1},
\qquad
\ch V_1 (X^{(0)}) = 1 + t_1^{-1} + t_1^{-2}.
$$
$$
\ch V_0 (X^{(1)}) = 1 + t_1^{-1} + t_1^{-2},
\qquad
\ch V_1 (X^{(1)}) = 1+ t_1^{-1}.
$$
$$
\ch V_0 (X^{(2)}) = 1+ t_1^{-1},
\qquad
\ch V_1 (X^{(2)}) = 1+ {\color{red} t_1}.
$$
\end{description}
\begin{description}
\item{(2)}
$$
\ch V_0 (X^{(0)}) = 1 + t_1^{-1} + t_1^{-2} + t_2^{-1} + t_1^{-1}t_2^{-1},
\qquad
\ch V_1 (X^{(0)}) = 1 + t_1^{-1} + t_2^{-1}.
$$
$$
\ch V_0 (X^{(1)}) = 1 + t_1^{-1} + t_2^{-1},
\qquad
\ch V_1 (X^{(1)}) = 1+ {\color{red} t_1 t_2^{-1}}.
$$
$$
\ch V_0 (X^{(2)}) = 1+ {\color{red} t_1 t_2^{-1}}.
\qquad
\ch V_1 (X^{(2)}) = {\color{red} t_1} + {\color{red} t_1^2 t_2^{-1}}
$$
\item{(3)}
$$
\ch V_0 (X^{(0)}) = 1 + t_1^{-1} + t_1^{-2} + t_2^{-1} + t_2^{-2},
\qquad
\ch V_1 (X^{(0)}) = 1 + t_1^{-1} + t_2^{-1},
$$
$$
\ch V_0 (X^{(1)}) = 1 + t_1^{-1} + t_2^{-1},
\qquad
\ch V_1 (X^{(1)}) = 1 + {\color{red} 1}
$$
$$
\ch V_0 (X^{(2)}) = 1 + {\color{red} 1}
\qquad
\ch V_1 (X^{(2)}) = {\color{red} t_1} + {\color{red} t_2}
$$
\end{description}
We see that there appear terms with positive powers of $t_i$ (colored with red), 
which cannot come from any box in the super partition. Moreover, in the last case
the weight $(0,0)$ in $\ch V_1 (X^{(1)})$ and $\ch V_0 (X^{(2)})$ is of multiplicity two. 
As we will see, these terms are interpreted as contributions 
from the chains, which we introduce in the next section. 
In terms of the core-chain decomposition proposed in the next section, the above twists are 
described as 
\begin{align*}
&(1)~~~\ytableaushort{{}{\times}} + C_{0}(-1,0)
\stackrel{\mathsf{T}}{\longrightarrow} 
\ytableaushort{{}{}{\times}}
\stackrel{\mathsf{T}}{\longrightarrow} \ytableaushort{{}{}{}{\times},{\times}},
\\
&(2)~~~\ytableaushort{{\times}} + C_{1}(-2,1)
\stackrel{\mathsf{T}}{\longrightarrow} 
\ytableaushort{{}{\times},{\times}} + C_{0}(-1,1)
\stackrel{\mathsf{T}}{\longrightarrow} \ytableaushort{{}{}{\times},{}{\times}},
\\
&(3)~~~\ytableaushort{{\times}} + C_{1}(-1,0)
\stackrel{\mathsf{T}}{\longrightarrow} \ytableaushort{{}{\times},{\times}} + C_{0}(0,0)
\stackrel{\mathsf{T}}{\longrightarrow} \ytableaushort{{}{}{\times},{},{\times}},
\end{align*}
where $C_m(\beta)$ denotes an $m$-chain at $\beta \in \mathbb{Z}^2$.\footnote{
In our convention the range of indices of the boxes in a Young diagram has been the positive integers. 
But in the following we change the convention, the indices take non-negative integers, 
so that the position of the framed node of the bipartite graph is $(0,0)$.}

\section{Bipartite graph and the set of fixed points $(\widehat{M}^{m}(c))^{\mathbb{T}}$}
\label{sec:bipartite}

In the $0$-chamber the fixed points of the torus action on the moduli space are labeled by 
super partitions. In this section we argue that in the general chamber
the fixed points of the moduli space $\widehat{M}^{m}(c)$ of the $m$-stable perverse coherent sheaves are
described by weighted bipartite graphs with appropriate conditions. 

\begin{defn}
A weighted framed bipartite graph $\Gamma = (\Gamma_0, \Gamma_1, E, \infty, \mathrm{wt})$ 
consists of the following five data;
\begin{enumerate}
\item
$\Gamma_0$ is a finite set of the white nodes.
\item
$\Gamma_1$ is a finite set of the black nodes.
\item
$E \subset \Gamma_0 \times \Gamma_1$ is the set of edges. We use the notation $e=(w_e, b_e) \in E$.
\item 
$\infty \in \Gamma_0$ defines a framing of $\Gamma$. We call $\infty \in \Gamma_0$ the root node. 
\item 
A weight map $\mathrm{wt} : \Gamma_0 \cup \Gamma_1 \longrightarrow \mathbb{Z}^2$. 
The map $\mathrm{wt}$ is not assumed to be injective. 
\end{enumerate}
\end{defn}
We define the weight of an edge $e=(w_e, b_e)$ by $\mathrm{wt}(e) := \mathrm{wt}(w_e) - \mathrm{wt}(b_e)$ and 
assume $\mathrm{wt}(e) \in \{ (1,0), (0,1), (0,0) \}$. 
Taking the correspondence with the linear morphisms of the KNY quiver into account,
we call an edge $e \in E$ according to the following table;
\begin{table}[h]
\begin{center}
\begin{tabular}{|c|c|c|c|} \hline
Weight &  (1,0) & (0,1) & (0,0)  \\ \hline
Name & $B_1$-edge & $B_2$-edge & $d$-edge \\ \hline
\end{tabular}
\end{center}
\end{table}

\subsection{Bipartite graph from super partition}
\label{subsec:SP-bipartite}

Motivated by the correspondence to representations of the KNY quiver,
we set $v_0 := |\Gamma_0|$ and $v_1=|\Gamma_1|$.
We say $\Gamma$ is a bipartite graph of type $v=(v_0,v_1)$.
For each $(i,j) \in \mathbb{Z}^2$, we associate a box $[i, i+1] \times [j, j+1] \subset \mathbb{R}^2$,
which we identify with a box in a Young diagram if $i,j \geq 0$. 
It is convenient to put a white node at $(i,j)$ if $\mathrm{wt}(w) = (i,j)$ 
and put a black node at  $\left(i + \frac{1}{2}, j + \frac{1}{2} \right)$ if $\mathrm{wt}(b) = (i,j)$. 
We assume that the weight of the root node is $\mathrm{wt}(\infty)= (0,0)$. 

\begin{defn}\label{def:SP-bipartite}
For  a super partition $\Lambda = (Y,S)$, we define a weighted framed bipartite graph $\Gamma(\Lambda)$ 
of type $(|Y|, |Y \setminus S|)$ by the following data;
\begin{enumerate}
\item The weights of $\Gamma_0$ are $\{ (i,j) \in Y \}$ without multiplicity. 
\item The weights of $\Gamma_1$ are $\{ (i,j) \in Y \setminus S \}$ without multiplicity. 
\item The weight of the framing is $(0,0)$, unless $\Lambda$ is empty. 
\item The $d$ edges connect the white node and the black node with the same weight. 
\item For the white node with weight $(i,j) \neq (0,0)$ we write a $B_2$-edge from $(i,j-1)$, if $j >0$
and a $B_1$-edge from $(i-1, 0)$, if $j=0$. 
\end{enumerate}
Note that when $(i,j) \in Y$, neither $(i, j-1)$ nor $(i-1,0)$ is a removable box. 
\end{defn}

\begin{figure}[h]
\begin{center}
\includegraphics[trim=9.00 8.00 8.88 0.39]{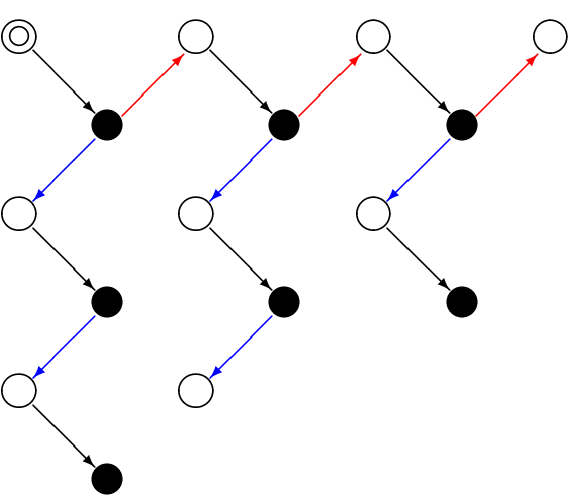}
\end{center}
\caption{Bipartite graph for the super partition $\Lambda = \left( \frac{7}{2}, 3, \frac{3}{2}\right)$
or $\Lambda^\vee=\left(3, \frac{5}{2}, 2, \frac{1}{2} \right)$. The double circle denotes the framing node or
the root node. $d$-edges, $B_2$ edges and $B_1$ edges are colored in black, blue and red, respectively.}\label{SP-Bipartite}
\end{figure}

The way of assigning the $B_\alpha$-edges is not unique. For example if $(1,0), (0,1), (1,1) \in Y$. 
For the white node at $(1,1)$, we may write either a $B_1$-edge from a black node at $(0,1)$ or 
a $B_2$-edge from a black node at $(1,0)$. In Definition \ref{def:SP-bipartite} we employ the convention of choosing $B_2$, 
whenever possible. Namely, the white nodes in the same column are connected by the chain of $d$-edges and $B_2$ edges.
Note that if we have white nodes at $(i,j)$ and $(i,j+1)$, then there must be a black node with weight $(i,j)$.
Otherwise, we have fermionic rows with the same length, which is forbidden. 
A $B_1$-edge is used only for shifting a column to the right (See Figure \ref{SP-Bipartite}).
In summary for a super partition $\Lambda=(Y, S)$ with the transpose $\Lambda^\vee = (\Lambda_1^\vee, \Lambda_2^\vee, \cdots, \Lambda_k^\vee, \cdots)$,
the corresponding bipartite graph $\Gamma(\Lambda)$ consists of $\lambda_1$ chains starting from a white node.
The $k$-th chain ends with a black node if the $k$-th column is even or a white node if it is odd. 
The adjacent chains are connected by $B_1$-edges from the first black node in the $k$-th chain to the top white node in the $(k+1)$-th chain.

\setlength\unitlength{3mm}

\subsection{Bipartite graphs for $\mathcal{O}_C(-m-1)$ ($C_m$-chain)}

In the definition of the $m$-stability of the perverse coherent sheaves, 
$\mathcal{O}_C(-m-1)$ plays a key role. It is known that any sheaves on a curve $C$
is described by a representation of the Kronecker quiver.
Note that a representation of the Kronecker quiver is regarded as 
a representation of the KNY quiver { with $r=0$.}\footnote{In the $D$-brane realization in physics,
the rank $r$ is the number of $D4$ branes wrapping the surface $\widehat{\mathbb{P}}^2$.
Since the support of $\mathcal{O}_C(-m-1)$ is the exceptional curve $C$, we have no $D4$ branes.}
The corresponding bipartite graph is given as follows
\begin{defn}
For $m \geq 0$ and $\beta \in \mathbb{Z}^2$, we define a $C_m$-chain $c$ at $\beta_c$ as a weighted bipartite graph $\Gamma$
{ without framing}, where
\begin{enumerate}
\item The weights of $\Gamma_1$ are $\beta_c + (k, -k),~0 \leq k \leq m$,
\item The weights of $\Gamma_0$ are $\beta_c + (k+1, -k),~0 \leq k \leq m-1$. 
\end{enumerate}
There is no $d$-edge in $c$ and the $B_\alpha$-edges of $c$ are
\begin{enumerate}
\item $B_1: \beta_c+(k,-k) \longrightarrow  \beta_c+(k+1,-k),~0 \leq k \leq m-1$
\item $B_2: \beta_c+(k+1,-k-1) \longrightarrow  \beta_c+(k+1,-k),~0 \leq k \leq m-1$
\end{enumerate}
\end{defn}
We note a $C_m$-chain is a bipartite graph of type $(m, m+1)$. 

The fact that the bipartite graph $C_m$-chain corresponds to 
the perverse coherent sheaf $\mathcal{O}_C(-m-1)$ is understood as follows;
recall the quiver representation for $\mathcal{O}_C(-m-1)$ is given by 
Proposition \ref{C_m-matrix}. Let $\lbrace e_0, e_1, \ldots, e_m \rbrace$ and 
$\lbrace f_1, f_2, \ldots, f_m \rbrace$ be bases of 
$V_1 \simeq \mathbb{C}^{m+1}$ and $V_0 \simeq \mathbb{C}^{m}$, respectively. 
Then the quiver datum of $C_m$ is
\begin{equation}
B_1 e_k =
\begin{cases}
f_{k+1}, \quad (0 \leq k \leq m-1) \\
0 \quad (k=m)
\end{cases},
\qquad
B_2 e_k =
\begin{cases}
0 \quad (k=0) \\
f_{k} \quad (1 \leq k \leq m)
\end{cases},
\end{equation}
and $d=I=J=0$. 


\setlength\unitlength{3mm}
\begin{figure}[h]
\begin{center}
\includegraphics[trim=8.00 8.00 25.88 42.90]{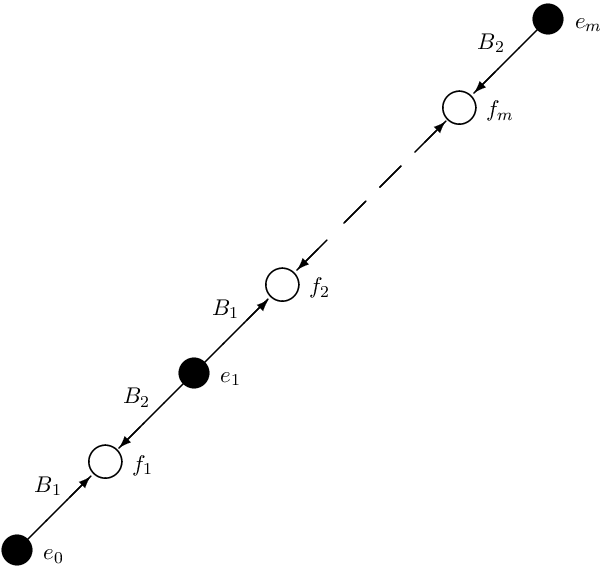}
\end{center}
\caption{Bipartite graph of the $C_m$-chain corresponding to $\mathcal{O}_C(-m-1)$}\label{Cm}
\end{figure}


\subsection{Core-Chain decomposition}
\label{subsec:core-chain}

Our aim is to find a characterization of the weighted bipartite graphs corresponding to the torus fixed points 
in the $m$-chamber. In the $0$-chamber these graphs are constructed from the super partitions explained in subsection \ref{subsec:SP-bipartite}.

\begin{defn}\label{def:decomposable}
A weighted framed bipartite graph $\Gamma$ is called decomposable, if the following 
conditions are satisfied;
\begin{itemize}
\item
The black nodes which do not have incoming $d$-edges are decomposed into $C_m$-chains without multiplicity. 
\item For each $C_m$-chain $c$ there is a $B_\alpha$-edge (called connecting edge) from a black node in $c$
to a white node in the complement of $c$. 
\item
The subgraph obtained by removing all the $C_m$-chains together with connecting edges is called the core of $\Gamma$.
The core is a bipartite graph corresponding to a super partition $(Y_0, S_0)$. 
\end{itemize}
\end{defn}

For a decomposable weighted bipartite graph $\Gamma$, we call a decomposition which satisfies the conditions in 
Definition \ref{def:decomposable} core-chain decomposition of $\Gamma$.
The decomposition is unique up to a choice of the connecting edge for each chain. 

\begin{figure}[h]
\begin{center}
\includegraphics[trim=6.00 5.00 6.10 0.96]{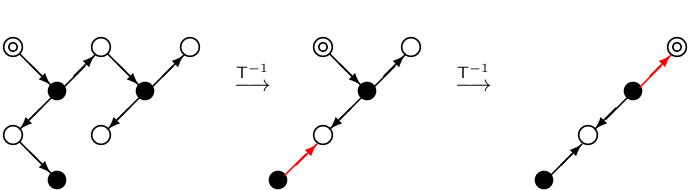}
%
%
\end{center}
\caption{Left diagram: Super partition $\Lambda = (\frac{5}{2}, \frac{3}{2})$ which is $0$-stable; Middle diagram: Super partition $\Lambda = (\frac{3}{2}, \frac{1}{2})$ 
with a $0$-chain which is $1$-stable; Right diagram: Super partition $\Lambda = (\frac{1}{2})$ with a single $1$-chain which is $2$-stable. 
The double circle node is the root node. The red arrow is the connecting edge.}
\label{Fig:core-chain}
\end{figure}

\begin{con}\label{con:core-chain}
There is a one to one correspondence between the set of fixed points $X \in (\widehat{M}^{m}(c))^{\mathbb{T}}$ and
the set of weighted framed bipartite graphs $\Gamma(X)$ which allow the core-chain decomposition in the following sense; 
\begin{enumerate}
\item
The black nodes with no $d$-edge are decomposed into $C_{m'}~(0 \leq m' \leq m-1)$-chains without multiplicity.
Each $C_{m'}$-chain is connected to its complement graph by a single $B_\alpha$-edge, called connecting edge. 
\item
We call the subgraph obtained by deleting all the $C_{m'}$-chains together with its connecting edge the core of the bipartite graph.
The core is the bipartite graph of a super partition. 
\item
The position of $C_{m'}$-chains is fixed by the weight of the \lq\lq initial\rq\rq\ black node. 
The possible positions are fixed by the equivariant character of $\Ext^1(C_{m'},X_{m'})$,
where $X_{m'}$ is the quiver data obtained by removing all the chains $C_\ell$ with $m' \leq \ell$. 
\end{enumerate}
\end{con}
Note that there is an upper bound on the number of $C_{m'}$-chains by $v_0 \geq v_1$.
%
%
An example of the core-chain decomposition is given in Figure \ref{Fig:core-chain}.
\setlength\unitlength{1.5mm}

\subsection{Fixed points in $(n,k)=(3,0),v=(3,3)$ sector}
\vspace{-5mm}
\begin{center}
\renewcommand{\arraystretch}{1.4}
\setlength{\tabcolsep}{2pt}
\raisebox{-170.476pt}{\includegraphics[trim=0.00 0.00 0.88 0.87]{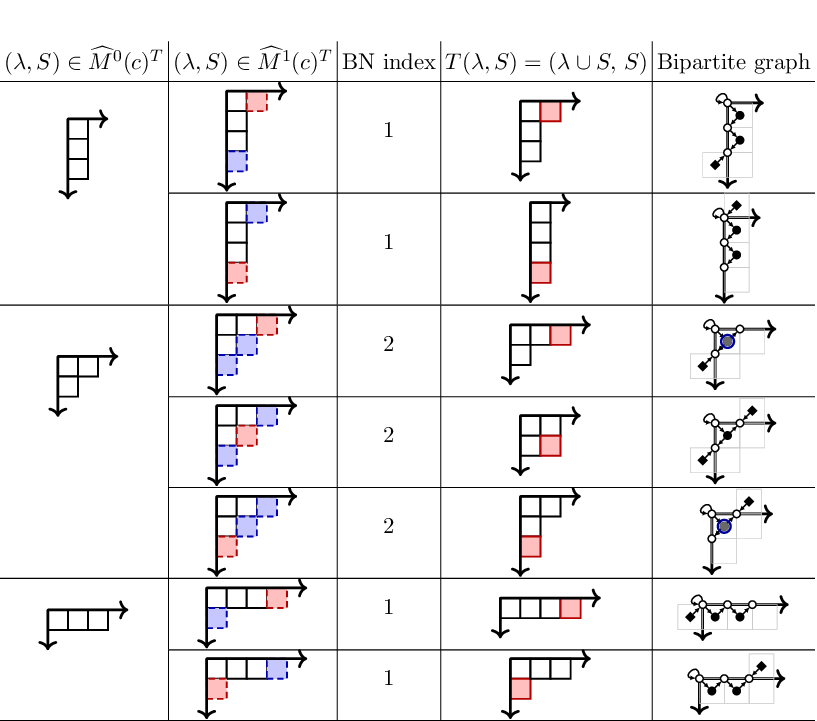}}%
\\[4pt]
\end{center}

The numbers of the fixed points in the $0$-chamber and the $1$-chamber are $\#\Mh0(c)^T=3$ and $\#\Mh1(c)^T=7$, respectively.
We put the white box weight $(a,b)$ at the left-upper corner of the box $(a,b)$, namely at $(a,b)$.
The black box with the same weight is put at the center of the same box, namely at $(a + 1/2, b + 1/2)$. 
When there are more than two nodes of the same weight and color, we say it has multiplicity.\footnote{
A pair of a white node and a black node with the common weight does not mean multiplicity.}
A white node \kern-0.5bp\raisebox{-0.500bp}{\includegraphics[viewport=-0.50 0.51 4.67 6.18,clip]{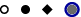}}\kern-0.5bp{}
 corresponds to a box in $\lambda$
and a black node \kern-0.5bp\raisebox{-0.500bp}{\includegraphics[viewport=9.67 0.51 14.84 6.18,clip]{sym.eps}}\kern-0.5bp{}
 corresponds to a box in $Y=\lambda\setminus\Rem(\lambda)$.
A zero chain \kern-0.5bp\raisebox{-0.500bp}{\includegraphics[viewport=19.84 0.51 25.48 6.42,clip]{sym.eps}}\kern-0.5bp{}
 / \kern-0.5bp\raisebox{-1.510bp}{\includegraphics[viewport=30.48 -0.50 38.67 7.69,clip]{sym.eps}}\kern-0.5bp{}
$=\varepsilon_k$ gives an extra basis in $V_1$ corresponding to the $C_0$ component of the extension 
$0\to X'\to X\to C_0^{\oplus i}\to0$, where $i$ in the third column is the Brill-Noether index. 
The $0$-chain consists of a single black node and it is put at the position shifted by $(-1,-1)$ from the position of 
an unmarked box in $\Add(\lambda)\setminus S$ in the second column, where 
a blue box is unmarked and a red box is marked.
The black node in a $0$ chain is not in $\Img d$, namely there is no $d$-edge to a $0$ chain.
It is connected to the core by a single $B_\alpha$ edge.
A ring in the third and the fifth row indicates multiplicity two. There are two black nodes with weight $(0,0)$,
one from the core (super partition) and the other from a $0$-chain.


\subsection{Consistency with the twist operation}
\label{subsec:twist-bipartite}

Conjecture \ref{con:core-chain} is consistent with the transformation law of the equivariant characters under the twist operation $\mathsf{T}$. 
Namely if the initial quiver data $X$ allows the core-chain decomposition, the equivariant characters of both the {twisted} data $\mathsf{T}\cdot X$ 
and the inverse twist data $\mathsf{T}^{-1}\cdot X$ have the form of the core-chain decomposition. 
Since the core-chain decomposition is trivially satisfied in the $0$-chamber and any quiver data $X$ in the $m$-chamber is transformed to
a data in the $0$-chamber by twisting $m$ times, this means the conjecture is valid at the level of the weight space decomposition.

When a bipartite graph $\Gamma(X)$ comes from an $m$-stable datum $X$ of the KNY quiver,
it is decomposed into a core $(Y_0, S_0)$, which is a super partition, and a set $C(\Gamma(X))$ of $m'$-chains $C_{m'}$ with $0 \leq m' \leq m-1$. 
Accordingly, the characters $\ch V_0(X)$ and $\ch V_1(X)$ are given as follows;\footnote{$ V_0(\Gamma(X))$ is spanned by the set of white nodes
and $V_1(\Gamma(X))$ is spanned by the set of black nodes.}
\begin{align}
\ch V_0(\Gamma(X)) = \ch_{Y_0} + \sum_{c \in C^{(+)}(\Gamma(X))} t_1^{-1}(1+q + \cdots + q^{m_c-1}) w(\beta_c), \\
\ch V_1(\Gamma(X)) = \ch_{Y_0 \setminus S_0} + \sum_{c \in C(\Gamma(X))} (1+q + \cdots + q^{m_c}) w(\beta_c), 
\end{align}
where we defined $C^{(+)} (\Gamma(X)) := C(\Gamma(X)) \setminus C^{(0)}(\Gamma(X))$
with $C^{(0)}(\Gamma(X)) \subset C(\Gamma(X))$ being the subset of $0$-chains consisting of a single black node. 
The first terms are the characters of the core and the second terms are the contributions of the $m'$-chains $C_{m'}$;
$m_c$ is the length of the chain $C_{m'}$, $q=t_2/t_1$ and $w(\beta_c)$ is the coordinate of the initial black node.

\begin{prop}\label{formula:inverse-twist}
Let $X^{(\mp)} = \mathsf{T}^{\pm 1}\cdot X$ be the (inverse) twist of the quiver data.
From the transformation law of the equivariant character we obtain
\begin{align}
\label{formula1}
\ch V_0(\Gamma(X^{(-)})) &= \ch_{Y_0} + {\color{blue}\left(\ch_{\mathrm{Add}(Y_0)} 
- (t_1t_2)^{-1}  \sum_{c' \in C^{(0)}(\Gamma(X))} w(\beta_{c'})\right) } \CR
& \qquad + \sum_{c\in C^{(+)} (\Gamma(X))} t_1^{-1}(1+q + \cdots + q^{m_{c}-2})  w^{(-)}(\beta_{c}), 
\\
\label{formula2}
\ch V_1(\Gamma(X^{(-)})) &= \ch_{Y_0} + \sum_{c\in C^{(+)} (\Gamma(X))} (1+q + \cdots + q^{m_{c}-1})  w^{(-)}(\beta_{c}),  
\\
\label{formula3}
\ch V_0(\Gamma(X^{(+)})) &= \ch_{Y_0^{*}} + \sum_{c \in C(\Gamma(X))} t_1^{-1}(1+q + \cdots + q^{m_c})  w^{(+)}(\beta_c),
\\
\label{formula4}
\ch V_1(\Gamma(X^{(+)})) &= \left( \ch_{Y_0^{*}} {\color{blue}- \ch_{\mathrm{Rem}(Y_0^{*})}} \right)
{\color{red}+ t_1 t_2 ( \ch_{\mathrm{Add}(Y_0^{*})} -  \ch_{S_0} ) }\CR
& \qquad  + \sum_{c \in C(\Gamma(X))} (1+q + \cdots + q^{m_c+1}) w^{(+)}(\beta_c), 
\end{align}
where $w^{(\pm)}(\beta_c) := t_1^{\pm 1}\cdot  w(\beta_c) $. For simplicity we write $Y_0^{*}:= Y_0 \setminus S_0$. 
\end{prop}

\begin{proof}
The formulas \eqref{formula2} and \eqref{formula3} are nothing but 
$\ch V_1(\Gamma(X^{(-)})) = \ch V_0(\Gamma(X))$ and \newline
\noindent
$\ch V_0(\Gamma(X^{(+)})) = \ch V_1(\Gamma(X))$.
The combinatorial identity (see Lemma \ref{lem:rowform})
\begin{equation}\label{key-identity}
\ch_{\mathrm{Add}(Y)} - t_1^{-1}t_2^{-1}\ch_{\mathrm{Rem}(Y)} = 1 - (1-t_1^{-1})(1-t_2^{-1}) \ch_{Y}
\end{equation}
plays an important role to prove the remaining formulas.

From the transformation law \eqref{ch-twist-2}, we compute
\begin{align}
\ch V_0(\Gamma(X^{(-)}))
&= (t_1^{-1} + t_2^{-1}) \ch_{Y_0} +1 - (t_1t_2)^{-1} \ch_{Y_0 \setminus S_0} - (t_1t_2)^{-1}  \sum_{c \in C^{(0)}(\Gamma)} w(\beta_c) \CR
& \qquad + \sum_{c \in C^{(+)}(\Gamma)} t_1^{-2}(1+q + \cdots + q^{m_c-1}) w(\beta_c) -(t_1t_2)^{-1} \sum_{c \in C^{(+)}(\Gamma)} q^{m_c} w(\beta_c) \CR
&= \ch_{Y_0} +1 -(1-t_1^{-1})(1-t_2^{-1}) \ch_{Y_0} + (t_1t_2)^{-1} \ch_{S_0}  - (t_1t_2)^{-1}  \sum_{c \in C^{(0)}(\Gamma)} w(\beta_c)  \CR
& \qquad + \sum_{c' \in C^{(+)} (\Gamma)} t_1^{-1}(1+q + \cdots + q^{m_c-2}) w^{(-)} (\beta_{c'}) \CR
&= \ch_{Y_0} + \ch_{\mathrm{Add(Y_0)}} - (t_1t_2)^{-1} \Big( \ch_{\mathrm{Rem(Y_0)}} - \ch_{S_0}  \Big) - (t_1t_2)^{-1}  \sum_{c \in C^{(0)}(\Gamma)} w(\beta_c) \CR
& \qquad + \sum_{c' \in C^{(+)} (\Gamma)} t_1^{-1}(1+q + \cdots + q^{m_c-2}) w^{(-)} (\beta_{c'}),
\end{align}
where we have used the identity \eqref{key-identity} for the last equality. 
By definition $X$ is $m$-stable $\Longleftrightarrow  \Hom (C_{m-1}, X) =0, \Hom(X, C_m)=0$. 
Since $\Hom(C_{m+1}, X) =0 \Longrightarrow \Hom(C_m, X)=0$, if $X$ is $m(>0)$-stable, we have $\Hom(C_0,X)=0$, which implies
$S_0 = \mathrm{Rem}(Y_0)$. Hence we obtain \eqref{formula1}.

On the other hand for the inverse twist we use \eqref{inverse-V1} to compute
\begin{align}
\ch V_1(\Gamma(X^{(+)})) &= (t_1+t_2) \left( \ch_{Y_0^{*}} + \sum_{c \in C(\Gamma)} (1+q + \cdots + q^{m_c}) w(\beta_c) \right) \CR
& \qquad + t_1t_2 \left( 1 - \ch_{Y_0}
- \sum_{c \in C^{(+)}(\Gamma)} t_1^{-1}(1+q + \cdots + q^{m_c-1}) w(\beta_c) \right) \CR
&= (t_1 + t_2) (\ch_{Y_0^{*}}) + t_1t_2 ( 1- \ch_{Y_0^{*}} - \ch_{S_0} ) \CR
& \qquad +  t_1 \sum_{c \in C(\Gamma)} (1+q + \cdots + q^{m_c}) w(\beta_c) + \sum_{c \in C(\Gamma)} q^{m_c} t_2 \cdot w(\beta_c)  \CR
&= \ch_{Y_0^{*}} + t_1t_2 -(1-t_1)(1-t_2) \ch_{Y_0^{*}} - t_1 t_2 \ch_{S_0} \CR
& \qquad + \sum_{c \in C(\Gamma)} (1+q + \cdots + q^{m_c+1}) w^{(+)} (\beta_c).
\end{align}
Finally by the identity \eqref{key-identity} we obtain \eqref{formula4}.
\end{proof}

To identify the core $(Y'_0, S_0')$ in the formula \eqref{formula1}, 
we note that if $w(\beta_c)=(i,j)$ is the coordinates 
of a $0$-chain $c \in C^{(0)}(\Gamma)$, then $(i+1, j+1) \in \mathrm{Add}(Y_0)$, which we can confirm by computing 
the equivariant character of $\Hom(C_0, X)$.
Hence, by setting $S_0' := \mathrm{Add}(Y_0) \setminus  \widetilde{C}^{(0)}(\Gamma)$ we have $Y'_0= Y_0 \cup S_0'$ and 
\begin{align}
\ch V_0(\Gamma(X^{(-)})) &= \ch_{Y_0'} + \sum_{c' \in C^{(+)} (\Gamma)} t_1^{-1}(1+q + \cdots + q^{m_c-2}) w'(\beta_{c'}), \\
\ch V_1(\Gamma(X^{(-)})) &= \ch_{Y_0' \setminus S_0'} + \sum_{c' \in C^{(+)} (\Gamma)} (1+q + \cdots + q^{m_c-1}) w'(\beta_{c'}).
\end{align}
This means that the core-chain decomposition is kept intact under the twist.

Similarly, the formula \eqref{formula4} tells us that the core-chain decomposition is also kept intact under the inverse twist.
In fact, since $S_0 \subset \mathrm{Add}(Y_0 \setminus S_0)$, 
all the coefficients of the first term $ t_1 t_2 ( \ch_{\mathrm{Add}(Y_0 \setminus S_0)} - \ch_{S_0})$ are positive.
Hence we can identify the first term as the contribution of the new $0$ chains which arise due to the inverse twist. 
We can also identify the second term as the marked boxes in $Y_0 \setminus S_0$. 
Note that after the inverse twist all the removable boxes are marked.

In summary the twist of the bipartite graph consists of the following operations;
\begin{enumerate}
\item 
For $m \geq 1$, every $C_m$-chain is changed to a $C_{m-1}$-chain and the position of the chain is shifted to the right by one.
\item
If the core of the initial bipartite graph is $(Y_0, S_0)$, remove the marking of $S_0$. 
The marked boxes of the core of the new bipartite graph are $S_0' = \mathrm{Add}(Y_0) \setminus \widetilde{C}^{(0)} (\Gamma)$. 
The set of the $0$-chains, which consist of the black node, `removes' the marked boxes from the set of addable boxes of $Y_0$,
which are potentially marked. 
\end{enumerate}
Thus, under the twist operation the length of each chain decreases, while the core part \lq\lq grows\rq\rq.
Except in the $0$-chamber, all the removable boxes in the core are marked. 

Similarly the inverse twist of the bipartite graph consists of the following operations;
\begin{enumerate}
\item 
Every $C_m$-chain is changed to a $C_{m+1}$-chain and the position of the chain is shifted to the left by one.
There arise new $C_0$ chains whose positions are those of $\mathrm{Add}(Y_0 \setminus S_0) \setminus S_0$ shifted by $(-1,-1)$. 
\item
The core changes from $(Y_0, S_0)$ to $(Y_0 \setminus S_0, \mathrm{Rem}(Y_0 \setminus S_0))$.
Hence all the removable boxes are marked, which is consistent with the fact that after the inverse twist the quiver data is $m(>0)$-stable.
\end{enumerate}

\newpage
\vspace{10mm}
\begin{ack}
We would like to thank S.~Yanagida for useful discussions. 
Our work is supported in part by Grants-in-Aid for Scientific Research (Kakenhi);
23K03087 (H.K.), {26K06763} (R.O. and J.S.) and 24K06753 (J.S.).
The work of R.O. was partly supported by Osaka Central Advanced Mathematical Institute:
MEXT Joint Usage/Research Center on Mathematics and Theoretical Physics JPMXP0619217849, and the Research Institute for Mathematical Sciences,
an International Joint Usage/Research Center located in Kyoto University.
\end{ack}


\appendix

\section{Use of the KNY complex}
\subsection{Character of the tangent space at a fixed point}
\label{tangent-complex}

From the KNY quiver (Figure \ref{blowupADHM}) we can write down the following ($\mb{T}^2$ equivariant) tangent complex 
at a fixed point as a special case of the deformation complex (the complex (2.6) in \cite{NY1} and (4.4) in \cite{NY3});
\begin{align}\label{complex}
    \begin{matrix}
        {\rm Hom}(V_0,V_0)\\
        \oplus\\
        {\rm Hom}(V_1,V_1)
    \end{matrix} \quad\xrightarrow[]{\,\,\,\, dg \,\,\,\,}\quad
    \begin{matrix}
        {\rm Hom}(V_0,V_1)\\
        \oplus \\
       (t_1+t_2) \otimes{\rm Hom}(V_1,V_0)\\
        \oplus\\
        {\rm Hom}(W, V_0)\\
        \oplus\\
        t_1t_2 {\rm Hom}(V_1,W)
    \end{matrix}\quad
    \xrightarrow[]{\,\, d\mu \,\,} \quad 
    t_1 t_2 {\rm Hom}(V_1,V_0),
\end{align}
where $dg$ is the differential of the gauge transformation and $d\mu$ is the differential of the moment map (constraint) $\mu_{\mathbb{C}}$. 
The degree zero term is the gauge transformation $GL(v_0) \times GL(v_1)$. The degree one term comes from the matrix variables $(d, B_{1,2}, I, J)$.
The last term represents the constraint for the GIT-quotient. 

The equivariant character of the tangent space is computed as the middle cohomology of the complex \eqref{complex};
\begin{align}
\ch T\mathcal{M}(r,v_0,v_1) &= 
 \mathsf{V}_1 \mathsf{V}_0^\vee + (t_1+t_2) \mathsf{V}_0 \mathsf{V}_1^\vee 
 + \mathsf{V}_0 \mathsf{W}^\vee + t_1 t_2 \mathsf{W} \mathsf{V}_1^\vee  \CR
& \qquad  - \mathsf{V}_0 \mathsf{V}_0^\vee - \mathsf{V}_1\mathsf{V}_1^\vee - t_1t_2 \mathsf{V}_0 \mathsf{V}_1^\vee.
\end{align}
In the $0$-chamber the fixed points of the torus action are labelled by an $r$-tuple of the super partitions 
$\vec{\Lambda}= (\Lambda_1, \Lambda_2, \ldots, \Lambda_r)$. 
Each super partition is described by a pair $(Y_\alpha,S_\alpha)$ of a Young diagram $Y_\alpha$ and the set of the marked boxes $S_\alpha$. 
Introducing the equivariant parameters $\vec{a} = (a_1,a_2, \ldots, a_r)$, the equivariant characters at a fixed point $\vec{\Lambda}$ 
are\footnote{
In the $0$-chamber the stability conditions imply $\mathsf{V}_0 = \Img I \oplus (\Img B_1 + \Img B_2)$ and
$\mathsf{V}_1 = \Img d$.}
\begin{align}
\mathsf{W} &= \sum_{\alpha=1}^r e^{a_\alpha}, \\
\mathsf{V}_0 &= \sum_{\alpha=1}^r e^{a_\alpha} \ch_{Y_\alpha}(t_1, t_2), \\
\mathsf{V}_1 &= \sum_{\alpha=1}^r e^{a_\alpha} \ch_{Y_\alpha \setminus S_\alpha}(t_1, t_2).
\end{align}
Then the equivariant character of the tangent space at a fixed point $\vec{\Lambda}$ is
\begin{equation}
\ch T_{\vec{\Lambda}} \mathcal{M}(r,v_0,v_1) = \sum_{\alpha, \beta=1}^r e^{a_\beta - a_\alpha} \chi_{\alpha, \beta}(t_1, t_2),
\end{equation}
where
\begin{align}\label{Nekrasov}
\chi_{\alpha, \beta}(t_1, t_2) &=\mathsf{V}_0^\beta + t_1t_2 (\mathsf{V}_1^\alpha)^\vee 
- \mathsf{V}_1^\beta(\mathsf{V}_1^\alpha)^\vee -\mathsf{V}_0^\beta (\mathsf{V}_0^\alpha)^\vee \CR
& \qquad +(t_1+t_2 - t_1 t_2) \mathsf{V}_0^\beta (\mathsf{V}_1^\alpha)^\vee + \mathsf{V}_1^\beta(\mathsf{V}_0^\alpha)^\vee \CR
&=  \mathsf{V}_0^\beta + t_1t_2 (\mathsf{V}_1^\alpha)^\vee + (1-t_1)(t_2-1)  \mathsf{V}_0^\beta (\mathsf{V}_1^\alpha)^\vee \CR
& \qquad - (\mathsf{V}_0^\beta - \mathsf{V}_1^\beta) ((\mathsf{V}_0^\alpha)^\vee -(\mathsf{V}_1^\alpha)^\vee). 
\end{align}
Since
\begin{equation}
(\mathsf{V}_0^\alpha - \mathsf{V}_1^\alpha) =  \ch_{S_\alpha}(t_1, t_2),
\qquad
(\mathsf{V}_0^\beta - \mathsf{V}_1^\beta) =  \ch_{S_\beta}(t_1, t_2),
\end{equation}
the last term is indeed identified with the contribution of the irrelevant terms.
The equivariant character \eqref{Nekrasov} implies the Nekrasov factor for a pair of super partitions, which was employed in \cite{KOS}. 

\subsubsection{Facts on the instanton counting on the blow-up}

The relation of the quiver data (a matrix representation of the KNY quiver) and the (framed locally free) sheaf is obtained 
by considering the following complex \cite{NY1};
\begin{align}\label{sheaf-complex}
    \begin{matrix}
        V_0 \otimes \mathcal{O}(C - \ell_\infty) \\
        \oplus\\
        V_1 \otimes \mathcal{O}(-\ell_\infty) 
    \end{matrix} \quad\xrightarrow[]{\,\,\,\, \alpha \,\,\,\,}\quad
    \begin{matrix}
        \mathbb{C}^2 \otimes V_0 \otimes \mathcal{O} \\
        \oplus \\
        \mathbb{C}^2 \otimes V_1 \otimes \mathcal{O}\\
        \oplus\\
        V_1 \otimes \mathcal{O}
    \end{matrix}\quad
    \xrightarrow[]{\,\, \beta \,\,} \quad 
      \begin{matrix}
        V_0 \otimes \mathcal{O}(
        \ell_\infty) \\
        \oplus\\
        V_1 \otimes \mathcal{O}(-C+\ell_\infty) 
    \end{matrix},
\end{align}
where the moment map condition $\mu_{\mathbb{C}} =0$ implies $\beta\alpha =0$. 
The stability conditions imply the surjectivity of $\beta$ and the injectivity of $\alpha$. 
Hence $E= \operatorname{Ker} \beta / \operatorname{Im} \alpha$ gives a locally free sheaf. 
When the injectivity of  $\alpha$ is valid except at finitely many points or $\alpha$ is injective as 
a sheaf homomorphism, $E= \operatorname{Ker} \beta / \operatorname{Im} \alpha$ is only torsion free. 

Let $\widehat{M} (r,k,n) $ be the framed moduli space of { torsion free} sheaves $(E, \Phi)$ 
on the blow up $\widehat{\mathbb{P}}^2$ with rank $r$, $\langle c_1(E), [C] \rangle = -k$ 
and $\langle c_2(E) - \frac{r-1}{2r}c_1(E)^2, [\widehat{\mathbb{P}}^2] \rangle =n$. 
\begin{prop}[\cite{NYinst1}, Proposition 3.2]
\begin{enumerate}
\item
$(E,\Phi) \in \widehat{M} (r,k,n)$ is fixed by the torus action if and only if $E$ has
a decomposition $E= I_1(k_1 C) \oplus \cdots \oplus  I_r(k_r C)$ satisfying the following conditions
for $\alpha = 1, \ldots, r$;
\begin{enumerate}
\item
$I_\alpha(k_\alpha C)$ is the tensor product $I_\alpha \otimes \mathcal{O}(k_\alpha C)$, where $k_\alpha \in \mathbb{Z}$ and
$I_\alpha$ is an ideal sheaf of a $0$-dimensional subscheme $Z_\alpha$ contained in $\widehat{\mathbb{C}}^2 = \widehat{\mathbb{P}}^2 \setminus \ell_\infty$. 
\item
Under $\Phi$, $I_\alpha(k_\alpha C)\vert_{\ell_\infty}$ is mapped to the $\alpha$-th factor $\mathcal{O}_{\ell_\infty}$ of $\mathcal{O}_{\ell_\infty}^{\oplus r}$. 
\item
$I_\alpha$ is fixed by the $\mathbb{C}^{*} \times \mathbb{C}^{*}$ action coming from $\widehat{\mathbb{P}}^2$. 
\end{enumerate}
\item
The fixed point set consists of finitely many points parametrized by $r$-tuples \\
$((k_1, Y_1^1, Y_1^2), \ldots, (k_r, Y_r^1, Y_r^2))$, where $k_\alpha \in \mathbb{Z}$ and $(Y_\alpha^1, Y_\alpha^2)$ are Young diagrams 
satisfying
\begin{equation}
\sum_\alpha k_\alpha = k, \qquad \sum_{\alpha} (|Y_\alpha^1| + |Y_\alpha^2|) + \frac{1}{2r} 
\sum_{\alpha < \beta} |k_\alpha - k_\beta|^2 = n.
\end{equation}
\end{enumerate}
\end{prop}

\begin{thm}[\cite{NYinst1}, Theorem 3.4]
Let $(E, \Phi)$ be a fixed point of the $\tilde{T}$-action corresponding to $(\vec{k}, \vec{Y}^1, \vec{Y}^2)$. 
Then the $\tilde{T}$-module structure of the tangent space $T_{(E, \Phi)}\widehat{M} (r,k,n)$ is given by
$$
T_{(E, \Phi)} \widehat{M} (r,k,n) = \sum_{\alpha, \beta=1}^r e_\beta \cdot e_\alpha^{-1} \left( L_{\alpha, \beta}(t_1, t_2) + t_1^{k_\beta-k_\alpha}
N_{Y_\alpha^1, Y_\beta^1}(t_1, t_2/t_1) + t_2^{k_\beta-k_\alpha}N_{Y_\alpha^2, Y_\beta^2}(t_1/t_2, t_2) \right).
$$
\end{thm}

\begin{prop}[\cite{NY1}, Proposition 7.1]
Fix $r, k, n$. If $m$ is sufficiently large, $E(-mC)$ is stable perverse coherent if and only if $E$ is torsion free.
\end{prop}

This follows from Lemma 7.2 in \cite{NY1}, which shows the equivalence of 
the $\zeta$-stability conditions $(S1)$ or $(S1)'$ on the domain $\zeta_0 + \zeta_1 < 0$ and $\zeta_0 < 0$
and the injectivity of $\alpha$ in the complex \eqref{sheaf-complex}.


\subsection{Character of the extension class}
\label{extension-class}

The positions of the $m$-chains which appear when we cross the wall $\mathcal{W}_m$ are determined
by the character of $\Ext^1(C_m, X_m)$, where $X_m := \Gamma_{< m}(X)$ denotes the bipartite graph obtained by
deleting all the $C_{m'}$ chains with $m \leq m'$ together with their connecting edges.
We can compute $\ch \Ext^1(C_m, X_m)$ by looking at the Euler character of the deformation complex \eqref{3-term}.
Firstly, by the $\zeta$-stability we have $\Hom(C_m, X_m) = \Hom(X_m, C_{m+1})=0$.
Secondly, the Serre duality implies $\Ext^2(C_m, X_m) = \Hom(X_m, C_{m+1})^\vee =0$. 
Hence, the Euler character of the deformation complex \eqref{3-term} is simply $- \ch \Ext^1(C_m, X_m)$
and we obtain
\begin{align}\label{ch-Ext}
\ch \Ext^1 (C_m,\Gamma_{< m}(X)) &= \ch C^1(C_m, \Gamma_{< m}(X)) - \ch C^0(C_m, \Gamma_{< m}(X)) - \ch C^2(C_m, \Gamma_{< m}(X)) \CR
&= (t_1+t_2-t_1t_2) U_m^\vee \cdot \ch V_0(\Gamma_{< m}(X)) + F_m^\vee \cdot \ch V_1(\Gamma_{< m}(X)) \CR
& \qquad + t_1 t_2 U_m^\vee - F_m^\vee \cdot \ch V_0(\Gamma_{< m}(X)) - U_m^\vee \cdot \ch V_1(\Gamma_{< m}(X)),
\end{align}
where $U_m$ and $F_m$ are the standard characters of $C_m$ (starting from the origin).
\begin{equation}
U_m := 1 +q + \cdots + q^{m}, \qquad F_m := t_1^{-1}(1+q + \cdots + q^{m-1}), \quad F_0=0,
\end{equation}
with $q:= t_1^{-1}t_2$.
We inductively assume that the bipartite graph $\Gamma(X)$ constructed from the KNY quiver datum $X$ allows the core-chain decomposition;
\begin{align}
\ch V_0(\Gamma(X)) = \ch_{Y_0} + \sum_{c \in C^{(+)}(\Gamma)} t_1^{-1}(1+q + \cdots + q^{m_c-1}) w(\beta_c), \\
\ch V_1(\Gamma(X)) = \ch_{Y_0 \setminus S_0} + \sum_{c \in C(\Gamma)} (1+q + \cdots + q^{m_c}) w(\beta_c), 
\end{align}
where $(Y_0, S_0)$ is the core of $\Gamma(X)$ and $C(\Gamma)$ denotes the set of all the chains in $\Gamma(X)$. 
$C^{(+)}(\Gamma)$ excludes the set of $0$-chains and $w(\beta_c)$ is the weight of the initial position of the chain $c$. 
In the formula \eqref{ch-Ext} we define $\Gamma_{< m}(X)$ by removing the $m'$-chains with $m \geq m'$.

Let us begin with a $0$-stable fixed point, which is a super partition $(Y_0, S_0)$ and will be identified with the core of
a KNY quiver datum. The position of the $0$-chain is determined by 
\begin{align}
\ch \Ext^1(C_0, \Gamma_{< 0}(X)) &= (t_1+t_2-t_1t_2) \ch Y_0 + t_1 t_2 - ( \ch Y_0 - \ch S_0) \CR
&= t_1t_2 \left( 1-(1-t_1^{-1})(1-t_2^{-1}) \ch Y_0 \right) + \ch S_0 \CR
&= t_1 t_2 \ch \mathrm{Add}(Y_0) + \left( \ch S_0 - \ch \mathrm{Rem}(Y_0) \right). 
\end{align}
Recall that the set $S_0$ of the marked boxes is a subset of the removable boxes. 
If $S_0 \neq \mathrm{Rem}(Y_0)$, $(Y_0, S_0)$ is not $1$-stable, because an unmarked removable box is in $\Ker B_1 \cap \Ker B_2 \simeq \Hom(C_0, X) \neq 0$. 
If $S_0 = \mathrm{Rem}(Y_0)$, $(Y_0, S_0)$ is both $0$-stable and $1$-stable. 
In this case we can add $C_0$ at 
\begin{equation}
\mathcal{C}^{(0)} \subset \{ (a,b) \mid (a+1, b+1) \in \mathrm{Add} (Y_0) \}. 
\end{equation}
If $\mathcal{C}^{(0)}$ is not empty, the result is $1$-stable, but not $0$-stable any more.
Note that the number of $0$-chains cannot be greater than the number of the marked boxes $|\mathcal{C}^{(0)}| \leq |S_0|= |\mathrm{Rem}(Y_0)|$. 
Otherwise, $v_0 < v_1$. 

Now assume that we obtain a $1$-stable graph $\Gamma(X)$ whose characters are\footnote{$\Gamma(X)$ is different from the inverse twist of the
original datum $(Y_0, S_0)$, since the core part changes under the (inverse) twist. }
\begin{align}
\ch V_0(\Gamma(X)) &= \ch_{Y_0} , \\
\ch V_1(\Gamma(X)) &= \ch_{Y_0 \setminus S_0} + \sum_{c \in \mathcal{C}^{(0)} } w(\beta_c).
\end{align}
In the next step we add $1$-chains whose position is determined by 
\begin{align}
\ch \Ext^1(C_1, \Gamma_{< 1}(X)) 
&= (t_1+t_2-t_1t_2) (1+ t_1 t_2^{-1}) \ch_{Y_0}  + t_1 \left( \ch_{Y_0 \setminus S_0} + \sum_{c \in \mathcal{C}^{(0)} } w(\beta_c) \right) \CR
& \qquad + t_1 t_2 (1+ t_1 t_2^{-1})  - t_1 \ch_{Y_0} - (1+ t_1 t_2^{-1}) \left( \ch_{Y_0 \setminus S_0} + \sum_{c \in \mathcal{C}^{(0)} } w(\beta_c) \right) \CR
&= (1+ t_1 t_2^{-1}) \left( t_1t_2 - (1-t_1)(1-t_2) \ch_{Y_0} \right) \CR
& \qquad + t_1 \left( - \ch \mathrm{Rem}(Y_0) + \sum_{c \in \mathcal{C}^{(0)} } w(\beta_c) \right) \CR
& \qquad - (1+ t_1 t_2^{-1}) \left( - \ch \mathrm{Rem}(Y_0)  + \sum_{c \in \mathcal{C}^{(0)} } w(\beta_c) \right) \CR
&= (1+ t_1 t_2^{-1}) \left( t_1t_2 \ch \mathrm{Add}(Y_0) - \ch \mathrm{Rem}(Y_0) \right) \CR
& \qquad -(1-t_1+ t_1t_2^{-1}) \left( - \ch \mathrm{Rem}(Y_0)  + \sum_{c \in \mathcal{C}^{(0)} } w(\beta_c) \right) \CR
&=  (1+ t_1 t_2^{-1}) \left( t_1t_2 \ch \mathrm{Add}(Y_0) - \sum_{c \in \mathcal{C}^{(0)} } w(\beta_c) \right)
 + t_1 \left( - \ch \mathrm{Rem}(Y_0)  + \sum_{c \in \mathcal{C}^{(0)} } w(\beta_c) \right).
\end{align}

\section{{Proof of Theorem \ref{thm:raw}}}
\label{sec:proofraw}

In this appendix we prove Theorem \ref{thm:raw}. We use the moves introduced at the end of \S \ref{subsec:operators} 
and the characters $T_{g}(y; \bx)$ at the source introduced in \S \ref{subsec:source}.
The relations are checked entry by entry in the fixed point basis.
By \eqref{efD} and \eqref{wdef} the coefficient of a composition of two moves is $\wedge_{-1}(-T^{\vee})$ for the sum $T$ of the characters of the two steps,
and for two compositions with the same source and the same target the ratio of the coefficients is $\wedge_{-1}(-T^{\vee})$ for the difference $T$ of the two sums.
All the terms involving $V_{0}$ or $V_{1}$ cancel in this difference, so that the ratio is a function of the characters of the boxes moved only, 
independent of the fixed point.

In \S \ref{subsec:armleg} we write the character of $T_{z}\mk Z_{i}$ itself in terms of the arm and leg lengths; it is not used in the proof.

\subsection{{Tangent characters at the source}}
\label{subsec:source}

For a move ${y' \xleftarrow{g,\, \bx} y}$ by $g = e_{i}$ or $f_{i}$ we put
\[
T_{g}(y; \bx) = T_{z}\mk Z_{i} - T_{y}M^{0},
\]
where $z = (y, y')$ resp.\ $(y', y) \in \mk Z_{i}^{\mb T}$, namely the tangent space of the source $y$ is subtracted.
These characters are given by \eqref{charmkz0}, \eqref{charmkz1}, \eqref{charmkz0+} and \eqref{charmkz1+}, 
where $y$ is the source for $e_{0}, e_{1}$ and the target for $f_{0}, f_{1}$.
We rewrite them in terms of the source by $V_{0}|_{y'} = V_{0}|_{y} + \chi$, $V_{1}|_{y'} = V_{1}|_{y}$ on $\mk Z_{0}$ and
$V_{0}|_{y'} = V_{0}|_{y}$, $V_{1}|_{y'} = V_{1}|_{y} + \chi$ on $\mk Z_{1}$ by \eqref{v0v1}, where $\chi = \chi_{\bx}$.
For instance, for $f_{0}$ the source is $y'$ and $\chi^{-1}(V_{0}|_{y} - V_{1}|_{y}) = \chi^{-1}(V_{0}|_{y'} - V_{1}|_{y'}) - 1$;
for $e_{1}$ the source is $y$ and $\chi(V_{0}|_{y}^{\vee} - V_{1}|_{y'}^{\vee}) = \chi(V_{0}|_{y}^{\vee} - V_{1}|_{y}^{\vee}) - 1$.
Thus with $V_{a} = V_{a}|_{y}$ at the source $y$ we get
\begin{align}
\label{sourcetable}
\begin{aligned}
T_{e_{0}}(y; \bx) &= \chi\big( 1 - V_{0}^{\vee} + (t_{1} + t_{2} - t_{1}t_{2})V_{1}^{\vee} \big) - 1,
\\
T_{e_{1}}(y; \bx) &= \chi(V_{0}^{\vee} - V_{1}^{\vee}) - 1,
\\
T_{f_{0}}(y; \bx) &= \chi^{-1}(V_{0} - V_{1}) - 1,
\\
T_{f_{1}}(y; \bx) &= \chi^{-1}\big( V_{1} - (t_{1} + t_{2} - t_{1}t_{2})V_{0} - t_{1}t_{2} \big) - 1.
\end{aligned}
\end{align}
The formula \eqref{efD} for the matrix elements of the zero modes reads
\begin{align}
\label{sourceentry}
\langle y' \rvert g_{0} \lvert y \rangle = \wedge_{-1}\big( -T_{g}(y; \bx)^{\vee} \big).
\end{align}

\subsection{{Products of currents}}
\label{subsec:products}

We use \eqref{curdelta} for products of two currents as follows.
{Let $g, g' \in \lbrace e_{0}, e_{1}, f_{0}, f_{1} \rbrace$ and let $y$ be a fixed point.
Applying \eqref{curdelta} first to $g(w)$ and then to $g'(z)$, we get
\[
g'(z)g(w) \lvert y \rangle
= \sum_{(\bx, \bx')} \langle y'' \rvert g'_{0} \lvert y_{1} \rangle \langle y_{1} \rvert g_{0} \lvert y \rangle\,
\delta(\chi_{\bx}/z)\,\delta(\chi_{\bx'}/w)\, \lvert y'' \rangle.
\]
Here $y_{1}$ is determined by $y$ and $\bx'$ according to the move $g$ in \eqref{moves}, and
in the same way $y''$ is determined by $y_{1}$ and $\bx$ according to the move $g'$.
The sum is over all the pairs $(\bx, \bx')$ of boxes such that both $y_{1}$ and $y''$ are super partitions.

Such a pair is the same as a path
\[
{y'' \xleftarrow{g',\, \bx} y_{1} \xleftarrow{g,\, \bx'} y},
\]
where $\bx'$ is the box of the move by $g(w)$, which is applied first, and $\bx$ is the box of the move by $g'(z)$.
We always write the pair in the order $(\bx, \bx')$ of the variables $z, w$, not in the order of the moves.
For a fixed point $y''$ the entry $\langle y'' \rvert g'(z)g(w) \lvert y \rangle$ is the sum of the terms with a path from $y$ to $y''$.

We next multiply the products by polynomials in $z, w$.
By the definition \eqref{curdelta} of $\delta(\chi/z)$, for $a \in \Z$ we have
\[
z^{a}\delta(\chi/z) = \sum_{r \in \Z} \chi^{r}z^{a-r} = \chi^{a}\sum_{r \in \Z} (\chi/z)^{r-a} = \chi^{a}\delta(\chi/z),
\]
since replacing $r$ by $r + a$ does not change the sum over $r \in \Z$.
{For any polynomial $Q(z,w)$, applying this to each monomial $z^{a}w^{b}$ of $Q(z,w)$,} we get
\begin{align}
\label{deltasubst}
Q(z,w)\, \delta(\chi_{\bx}/z)\,\delta(\chi_{\bx'}/w)
= Q(\chi_{\bx}, \chi_{\bx'})\, \delta(\chi_{\bx}/z)\,\delta(\chi_{\bx'}/w).
\end{align}
Thus in front of the two delta functions the variables $z, w$ of a polynomial are replaced by $\chi_{\bx}, \chi_{\bx'}$.
This holds for polynomials and Laurent polynomials, where the product is a finite sum of the shifts above, but not for rational functions;
this is the reason why the relations \eqref{gl11-1}--\eqref{gl11-5} are written with polynomials on both sides.
}
Hence a relation of the form
\[
Q(z,w)\, g'(z)g(w) = -P(z,w)\, g(w)g'(z)
\]
with {any polynomials $Q, P$} is checked as follows. {For fixed points $y, y''$ let $I_{g',g}(y, y'')$ be the set of the pairs $(\bx, \bx')$ with a path
${y'' \xleftarrow{g',\, \bx} y_{1} \xleftarrow{g,\, \bx'} y}$, and $I^{\circ}_{g',g}(y, y'') \subset I_{g',g}(y, y'')$ the subset of the pairs for which the path
${y'' \xleftarrow{g,\, \bx'} y_{2} \xleftarrow{g',\, \bx} y}$ in the other order also exists.
Then $(\bx, \bx') \in I^{\circ}_{g',g}(y, y'')$ if and only if $(\bx', \bx) \in I^{\circ}_{g,g'}(y, y'')$.
Here $\bx$ is the box of the move by $g'$ and $\bx'$ is the box of the move by $g$.
We write $I_{g',g}$, $I^{\circ}_{g',g}$ when $y, y''$ are fixed.} {Multiplying each term of the sums for $g'(z)g(w)$ and $g(w)g'(z)$
by $Q(z,w)$ and $P(z,w)$ and using \eqref{deltasubst} term by term, we see that the entries $(y'', y)$ of the two sides are}
\begin{align*}
\langle y'' \rvert Q(z,w)\, g'(z)g(w) \lvert y \rangle
&= \sum_{(\bx, \bx') \in I_{g',g}} Q(\chi_{\bx}, \chi_{\bx'})\,
\langle y'' \rvert g'_{0} \lvert y_{1} \rangle \langle y_{1} \rvert g_{0} \lvert y \rangle\,
\delta(\chi_{\bx}/z)\,\delta(\chi_{\bx'}/w),
\\
- \langle y'' \rvert P(z,w)\, g(w)g'(z) \lvert y \rangle
&= - \sum_{{(\bx', \bx) \in I_{g,g'}}} P(\chi_{\bx}, \chi_{\bx'})\,
\langle y'' \rvert g_{0} \lvert y_{2} \rangle \langle y_{2} \rvert g'_{0} \lvert y \rangle\,
\delta(\chi_{\bx}/z)\,\delta(\chi_{\bx'}/w).
\end{align*}
The weights $\chi_{\square}$ of distinct boxes are distinct, so the series $\delta(\chi_{\bx}/z)\delta(\chi_{\bx'}/w)$ for distinct pairs are linearly independent
{over $\C(t_{1}, t_{2})$, the field where the matrix elements take values.
Indeed, the coefficient of $z^{-r}w^{-s}$ in $\delta(\chi_{\bx}/z)\delta(\chi_{\bx'}/w)$ is $\chi_{\bx}^{r}\chi_{\bx'}^{s}$,
and the characters $(r,s) \mapsto a^{r}b^{s}$ of $\Z^{2}$ for distinct pairs $(a,b)$ of nonzero elements of a field are linearly independent over the field.}
Therefore the relation holds if and only if, for all $y, y''$,
\[
Q(\chi_{\bx}, \chi_{\bx'})\,
\langle y'' \rvert g'_{0} \lvert y_{1} \rangle \langle y_{1} \rvert g_{0} \lvert y \rangle
= - P(\chi_{\bx}, \chi_{\bx'})\,
\langle y'' \rvert g_{0} \lvert y_{2} \rangle \langle y_{2} \rvert g'_{0} \lvert y \rangle
\qquad \text{for } {(\bx, \bx') \in I^{\circ}_{g',g}},
\]
and
\[
Q(\chi_{\bx}, \chi_{\bx'}) = 0 \ \text{ for } {(\bx, \bx') \in I_{g',g} \setminus I^{\circ}_{g',g}},
\qquad
P(\chi_{\bx}, \chi_{\bx'}) = 0 \ \text{ for } {(\bx', \bx) \in I_{g,g'} \setminus I^{\circ}_{g,g'}},
\]
since the matrix elements of the zero modes along a path are nonzero {by the note after Lemma \ref{lem:rowchar}}.

Since $\wedge_{-1}$ is multiplicative by {\eqref{wedgealpha}}, for a path ${y'' \xleftarrow{g',\, \bx'} y' \xleftarrow{g,\, \bx} y}$ we have
\begin{align}
\label{sourcepath}
\langle y'' \rvert g'_{0} \lvert y' \rangle \langle y' \rvert g_{0} \lvert y \rangle = \wedge_{-1}\big( -T_{g}(y; \bx)^{\vee} - T_{g'}(y'; \bx')^{\vee} \big).
\end{align}
Along a move ${y' \xleftarrow{g,\, \bx} y}$ the characters change by
\begin{align}
\label{Vchange}
\begin{aligned}
g = e_{0} &\colon V_{0}|_{y'} = V_{0}|_{y} + \chi_{\bx},
&\qquad
g = e_{1} &\colon V_{1}|_{y'} = V_{1}|_{y} + \chi_{\bx},
\\
g = f_{0} &\colon V_{0}|_{y'} = V_{0}|_{y} - \chi_{\bx},
&\qquad
g = f_{1} &\colon V_{1}|_{y'} = V_{1}|_{y} - \chi_{\bx},
\end{aligned}
\end{align}
and $V_{a}|_{y'} = V_{a}|_{y}$ for the other $a$.
{Hence for two moves the sum of the characters \eqref{sourcetable} along a path
depends on the order of the moves only through a few monomials.
We explain this in detail, since it is the source of the structure functions in Steps 2--4.

In \eqref{sourcetable} the character $T_{g}(y; \bx)$ depends on the source $y$ only through $V_{0} = V_{0}|_{y}$ and $V_{1} = V_{1}|_{y}$,
and it is linear in $V_{0}^{\vee}, V_{1}^{\vee}$ for $g = e_{0}, e_{1}$ and in $V_{0}, V_{1}$ for $g = f_{0}, f_{1}$.
Let ${y_{1} \xleftarrow{h,\, \bx'} y}$ be a move. By \eqref{Vchange} it changes only one of $V_{0}, V_{1}$, and only by the single monomial $\pm\chi_{\bx'}$.
Hence $T_{g}(y_{1}; \bx) - T_{g}(y; \bx)$ is obtained from \eqref{sourcetable} by keeping only the terms with $V_{0}, V_{1}$ and substituting this change for them.
With $\chi = \chi_{\bx}$, $\chi' = \chi_{\bx'}$ and $c = t_{1} + t_{2} - t_{1}t_{2}$, the result is
\begin{align}
\label{sourcediff}
\begin{array}{c|cccc}
T_{g}(y_{1}; \bx) - T_{g}(y; \bx) & h = e_{0} & h = f_{0} & h = e_{1} & h = f_{1}
\\ \hline
g = e_{0} & -\chi/\chi' & \chi/\chi' & c\,\chi/\chi' & -c\,\chi/\chi' \rule{0pt}{2.6ex}
\\
g = e_{1} & \chi/\chi' & -\chi/\chi' & -\chi/\chi' & \chi/\chi'
\\
g = f_{0} & \chi'/\chi & -\chi'/\chi & -\chi'/\chi & \chi'/\chi
\\
g = f_{1} & -c\,\chi'/\chi & c\,\chi'/\chi & \chi'/\chi & -\chi'/\chi
\end{array}
\end{align}
For instance, $h = e_{1}$ adds $\chi'$ to $V_{1}$, so that the term $\chi\, c\, V_{1}^{\vee}$ of $T_{e_{0}}(y; \bx)$ increases by $c\,\chi/\chi'$.

Now let $g, g'$ be two moves with the boxes $\bx', \bx$, and consider the two paths
${y'' \xleftarrow{g',\, \bx} y_{1} \xleftarrow{g,\, \bx'} y}$ and ${y'' \xleftarrow{g,\, \bx'} y_{2} \xleftarrow{g',\, \bx} y}$ with the sums of the characters
\[
T_{A} = T_{g}(y; \bx') + T_{g'}(y_{1}; \bx),
\qquad
T_{B} = T_{g'}(y; \bx) + T_{g}(y_{2}; \bx').
\]
Each of $T_{A}, T_{B}$ contains the characters $V_{0}, V_{1}$ of all the boxes of $y$, but in the difference
\begin{align}
\label{TABgeneral}
T_{A} - T_{B} = \big( T_{g'}(y_{1}; \bx) - T_{g'}(y; \bx) \big) - \big( T_{g}(y_{2}; \bx') - T_{g}(y; \bx') \big)
\end{align}
the characters at the common source $y$ cancel, and each of the two terms is one entry of \eqref{sourcediff}:
the first one with $(g, h, \chi, \chi') = (g', g, \chi_{\bx}, \chi_{\bx'})$ and the second one with $(g, h, \chi, \chi') = (g, g', \chi_{\bx'}, \chi_{\bx})$.
Thus $T_{A} - T_{B}$ is a linear combination of the two monomials $\chi_{\bx}/\chi_{\bx'}$ and $\chi_{\bx'}/\chi_{\bx}$ with the coefficients in $\lbrace 0, \pm 1, \pm c \rbrace$,
and it does not depend on $y$.
By \eqref{sourcepath} the ratio of the products of the matrix elements of the zero modes along the two paths is
$\wedge_{-1}(T_{B}^{\vee} - T_{A}^{\vee})$, which is therefore a ratio of products of a few factors of the form $1 - a\,\chi_{\bx}/\chi_{\bx'}$ or $1 - a\,\chi_{\bx'}/\chi_{\bx}$
with $a = 1, t_{1}^{\pm 1}, t_{2}^{\pm 1}, (t_{1}t_{2})^{\pm 1}$.
For $g = e_{j}$, $g' = e_{i}$ this ratio is $-\Theta_{ij}(z,w)$ at $z = \chi_{\bx}$, $w = \chi_{\bx'}$, as we see in \eqref{TAB} below.}

\subsection{{Proof}}
\label{subsec:proofrawsteps}

We record how the sets of addable and removable boxes change when a box is added.
\begin{lem}
\label{lem:ARshift}
Let $\mu$ be a partition, $\bx = (i,j) \in {\Add(\mu)}$ and $\lambda = \mu \sqcup \lbrace \bx \rbrace$. Then
\[
{\Add(\lambda)} \setminus \lbrace (i,j+1), (i+1,j) \rbrace = {\Add(\mu)} \setminus \lbrace \bx \rbrace,
\qquad
{\Rem(\lambda)} = \big( {\Rem(\mu)} \setminus \lbrace (i,j-1), (i-1,j) \rbrace \big) \sqcup \lbrace \bx \rbrace.
\]
The weights of the neighbours are $\chi_{(i,j \pm 1)} = t_{2}^{\mp 1}\chi_{\bx}$ and $\chi_{(i \pm 1,j)} = t_{1}^{\mp 1}\chi_{\bx}$.
\end{lem}
\proof
A box $\square \notin \lambda$ is addable to $\lambda$ if and only if its left and upper neighbours are in $\lambda$;
this condition differs from the one for $\mu$ only when $\square$ is the right or lower neighbour of $\bx$.
A box $\square \in \mu$ is removable from $\lambda$ if and only if its right and lower neighbours are not in $\lambda$;
this differs from the condition for $\mu$ only when $\square$ is the left or upper neighbour of $\bx$, and then $\square$ is not removable from $\lambda$.
Finally $\bx \in {\Rem(\lambda)}$.
\endproof

\paragraph{Step 1: \eqref{gl11-4}, \eqref{gl11-5}.}
At {$y = (Y,S)$} we have $\det\mc V_{0} \otimes (\det\mc V_{1})^{-1} = \prod_{\square \in S}\chi_{\square}$, $k = \lvert S \rvert$,
$a(cz) = \wedge_{-1/z}(c^{-1}V_{1})$ and $a^{\vee}(z/c) = \wedge_{-z}(c^{-1}V_{0}^{\vee})$,
so the definitions \eqref{psi0}, \eqref{psi1} of $\Psi_{0}, \Psi_{1}$ give
\begin{align}
\label{Psichar}
\begin{aligned}
\Psi_{0}(z)|_{y} &= \prod_{\square \in S}\Big( -\frac{\chi_{\square}}{z} \Big)
\wedge_{-1/z}\big( 1 - (1 - t_{1}^{-1})(1 - t_{2}^{-1})V_{1} \big)^{-1},
\\
\Psi_{1}(z)|_{y} &= \prod_{\square \in S}( -z/\chi_{\square} )
\wedge_{-z/t_{1}t_{2}}\big( 1 - (1 - t_{1})(1 - t_{2})V_{0}^{\vee} \big).
\end{aligned}
\end{align}
Consider a move ${y' \xleftarrow{e_{j},\, \bx} y}$ and put $w = \chi_{\bx}$.
By \eqref{moves} and \eqref{Vchange}, $e_{0}$ changes $S \mapsto S \sqcup \lbrace \bx \rbrace$, $V_{0}^{\vee} \mapsto V_{0}^{\vee} + \chi_{\bx}^{-1}$,
and $e_{1}$ changes $S \mapsto S \setminus \lbrace \bx \rbrace$, $V_{1} \mapsto V_{1} + \chi_{\bx}$, so \eqref{Psichar} gives
\begin{align*}
\frac{\Psi_{0}(z)|_{y'}}{\Psi_{0}(z)|_{y}}
&= -\frac{\chi_{\bx}}{z} = -\frac{w}{z} = -\Theta_{00}(z,w)
&& (j = 0),
\\
\frac{\Psi_{0}(z)|_{y'}}{\Psi_{0}(z)|_{y}}
&= (-z/\chi_{\bx})\, \wedge_{-1/z}\big( (1 - t_{1}^{-1})(1 - t_{2}^{-1})\chi_{\bx} \big)
&& (j = 1)
\\
&= -\frac{z}{w} \cdot \frac{(1 - w/z)(1 - w/t_{1}t_{2}z)}{(1 - w/t_{1}z)(1 - w/t_{2}z)}
= -\Theta_{01}(z,w),
\\
\frac{\Psi_{1}(z)|_{y'}}{\Psi_{1}(z)|_{y}}
&= (-z/\chi_{\bx})\, \wedge_{-z/t_{1}t_{2}}\big( -(1 - t_{1})(1 - t_{2})\chi_{\bx}^{-1} \big)
&& (j = 0)
\\
&= -\frac{z}{w} \cdot \frac{(1 - z/t_{1}w)(1 - z/t_{2}w)}{(1 - z/w)(1 - z/t_{1}t_{2}w)}
= -\Theta_{10}(z,w),
\\
\frac{\Psi_{1}(z)|_{y'}}{\Psi_{1}(z)|_{y}}
&= -\frac{\chi_{\bx}}{z} = -\frac{w}{z} = -\Theta_{11}(z,w)
&& (j = 1).
\end{align*}
Hence for a move ${y' \xleftarrow{e_{j},\, \bx} y}$, equivalently ${y \xleftarrow{f_{j},\, \bx} y'}$, we have
\begin{align}
\label{Psiratio}
Q_{ij}(z, \chi_{\bx})\, \Psi_{i}(z)|_{y'} = -P_{ij}(z, \chi_{\bx})\, \Psi_{i}(z)|_{y}
\qquad (i = 0, 1)
\end{align}
as rational functions of $z$.
Now by \eqref{curdelta} the entries $(y', y)$ of the two sides of \eqref{gl11-4} are
\begin{align*}
Q_{ij}(z,w)\psi_{i}^{\pm}(z)e_{j}(w) &\colon \quad
Q_{ij}(z, \chi_{\bx})\, \psi_{i}^{\pm}(z)|_{y'}\, \langle y' \rvert e_{j} \lvert y \rangle\, \delta(\chi_{\bx}/w),
\\
-P_{ij}(z,w)e_{j}(w)\psi_{i}^{\pm}(z) &\colon \quad
-P_{ij}(z, \chi_{\bx})\, \psi_{i}^{\pm}(z)|_{y}\, \langle y' \rvert e_{j} \lvert y \rangle\, \delta(\chi_{\bx}/w).
\end{align*}
Since $Q_{ij}, P_{ij}$ are polynomials in $z$, the expansions in $z^{\mp 1}$ of the two sides of \eqref{Psiratio} are
$Q_{ij}\psi_{i}^{\pm}|_{y'}$ and $-P_{ij}\psi_{i}^{\pm}|_{y}$, and \eqref{gl11-4} follows.
For \eqref{gl11-5} the entries $(y, y')$ of the two sides are
\begin{align*}
P_{ij}(z,w)\psi_{i}^{\pm}(z)f_{j}(w) &\colon \quad
P_{ij}(z, \chi_{\bx})\, \psi_{i}^{\pm}(z)|_{y}\, \langle y \rvert f_{j} \lvert y' \rangle\, \delta(\chi_{\bx}/w),
\\
-Q_{ij}(z,w)f_{j}(w)\psi_{i}^{\pm}(z) &\colon \quad
-Q_{ij}(z, \chi_{\bx})\, \psi_{i}^{\pm}(z)|_{y'}\, \langle y \rvert f_{j} \lvert y' \rangle\, \delta(\chi_{\bx}/w),
\end{align*}
and these agree by \eqref{Psiratio} again.

\paragraph{Step 2: \eqref{gl11-1}, \eqref{gl11-2}.}
Fix $y$ and $y''$.
{We write $I_{i,j} = I_{e_{i},e_{j}}(y, y'')$ and $I^{\circ}_{i,j} = I^{\circ}_{e_{i},e_{j}}(y, y'')$:
we have $(\bx, \bx') \in I_{i,j}$ when there is a path ${y'' \xleftarrow{e_{i},\, \bx} y_{1} \xleftarrow{e_{j},\, \bx'} y}$,
$(\bx', \bx) \in I_{j,i}$ when there is a path ${y'' \xleftarrow{e_{j},\, \bx'} y_{2} \xleftarrow{e_{i},\, \bx} y}$,
and $(\bx, \bx') \in I^{\circ}_{i,j}$ when both paths exist.}
For these paths put
\[
T_{A} = T_{e_{j}}(y; \bx') + T_{e_{i}}(y_{1}; \bx),
\qquad
T_{B} = T_{e_{i}}(y; \bx) + T_{e_{j}}(y_{2}; \bx'),
\]
where $T_{g}(y; \bx)$ is the character \eqref{sourcetable}.
By \eqref{curdelta} and \eqref{sourcepath}, the entries $(y'', y)$ of $e_{i}(z)e_{j}(w)$ and of $e_{j}(w)e_{i}(z)$ are
\[
\sum_{{(\bx, \bx') \in I_{i,j}}} \wedge_{-1}(-T_{A}^{\vee})\, \delta(\chi_{\bx}/z)\delta(\chi_{\bx'}/w)
\quad \text{and} \quad
\sum_{{(\bx', \bx) \in I_{j,i}}} \wedge_{-1}(-T_{B}^{\vee})\, \delta(\chi_{\bx}/z)\delta(\chi_{\bx'}/w).
\]
Hence \eqref{gl11-1} is equivalent to
\begin{align}
\label{eecleared}
Q_{ij}(\chi_{\bx}, \chi_{\bx'})\, \wedge_{-1}(-T_{A}^{\vee}) = -P_{ij}(\chi_{\bx}, \chi_{\bx'})\, \wedge_{-1}(-T_{B}^{\vee})
\end{align}
for every pair {with $(\bx, \bx') \in I_{i,j}$ or $(\bx', \bx) \in I_{j,i}$}, where $\wedge_{-1}(-T_{A}^{\vee})$ (resp.\ $\wedge_{-1}(-T_{B}^{\vee})$) is read as $0$ if {$(\bx, \bx') \notin I_{i,j}$ (resp.\ $(\bx', \bx) \notin I_{j,i}$)}.

(a) Pairs in {$I^{\circ}_{i,j}$}.
By \eqref{sourcetable} and \eqref{Vchange}, $T_{e_{i}}(y_{1}; \bx) - T_{e_{i}}(y; \bx)$ and $T_{e_{j}}(y_{2}; \bx') - T_{e_{j}}(y; \bx')$ are monomials {given by \eqref{sourcediff}}, and
{by \eqref{TABgeneral} we have}
\begin{align}
\label{TAB}
T_{A} - T_{B} =
\begin{cases}
\chi_{\bx'}/\chi_{\bx} - \chi_{\bx}/\chi_{\bx'} & (i,j) = (0,0), (1,1),
\\
(t_{1} + t_{2} - t_{1}t_{2})\chi_{\bx}/\chi_{\bx'} - \chi_{\bx'}/\chi_{\bx} & (i,j) = (0,1),
\\
\chi_{\bx}/\chi_{\bx'} - (t_{1} + t_{2} - t_{1}t_{2})\chi_{\bx'}/\chi_{\bx} & (i,j) = (1,0).
\end{cases}
\end{align}
For instance, for $(i,j) = (0,1)$ the move $e_{1}$ by $\bx'$ adds $\chi_{\bx'}$ to $V_{1}$, hence
$(t_{1}+t_{2}-t_{1}t_{2})\chi_{\bx}/\chi_{\bx'}$ to $T_{e_{0}}(\,\cdot\,; \bx)$,
and the move $e_{0}$ by $\bx$ adds $\chi_{\bx}$ to $V_{0}$, hence $\chi_{\bx'}/\chi_{\bx}$ to $T_{e_{1}}(\,\cdot\,; \bx')$.
Putting $z = \chi_{\bx}$, $w = \chi_{\bx'}$, we get
\begin{align*}
\frac{\wedge_{-1}(-T_{A}^{\vee})}{\wedge_{-1}(-T_{B}^{\vee})} = \wedge_{-1}(T_{B}^{\vee} - T_{A}^{\vee})
&= \frac{1 - \chi_{\bx'}/\chi_{\bx}}{1 - \chi_{\bx}/\chi_{\bx'}} = -\frac{w}{z} = -\Theta_{00}(z,w)
&& ((i,j) = (0,0), (1,1)),
\\
&= \frac{(1 - z/w)(1 - w/t_{1}t_{2}z)}{(1 - w/t_{1}z)(1 - w/t_{2}z)}
&& ((i,j) = (0,1))
\\
&= -\frac{z(z-w)(t_{1}t_{2}z-w)}{w(t_{1}z-w)(t_{2}z-w)} = -\Theta_{01}(z,w),
\\
&= \big( -\Theta_{01}(w,z) \big)^{-1} = -\Theta_{10}(z,w)
&& ((i,j) = (1,0)),
\end{align*}
which is \eqref{eecleared}.

(b) Pairs {with $(\bx, \bx') \in I_{i,j} \setminus I^{\circ}_{i,j}$ or $(\bx', \bx) \in I_{j,i} \setminus I^{\circ}_{j,i}$}. We use \eqref{moves} and Lemma \ref{lem:ARshift}.
{Since a path determines $y''$, we describe the pairs with $(\bx, \bx') \in I_{i,j}$ and those with $(\bx', \bx) \in I_{j,i}$ for all $y''$ together.}
For $(i,j) = (0,0)$ {both kinds of pairs are} the ordered pairs of distinct boxes of ${\Add(Y \setminus S)} \setminus S$
(the move $e_{0}$ does not change $Y \setminus S$), and for $(1,1)$ the ordered pairs of distinct boxes of $S$.
For $(i,j) = (0,1)$, {$(\bx, \bx') \in I_{i,j}$ means} $\bx' \in S$ and $\bx \in {\Add((Y \setminus S) \sqcup \lbrace \bx' \rbrace)} \setminus (S \setminus \lbrace \bx' \rbrace)$,
and {$(\bx', \bx) \in I_{j,i}$ means} $\bx \in {\Add(Y \setminus S)} \setminus S$ and $\bx' \in S \sqcup \lbrace \bx \rbrace$.
Thus {$I_{i,j} \setminus I^{\circ}_{i,j}$} consists of the pairs with $\bx$ the right or lower neighbour of $\bx'$,
$\chi_{\bx} = \chi_{\bx'}/t_{2}, \chi_{\bx'}/t_{1}$, that is, $z = w/t_{2}, w/t_{1}$, where $Q_{01}(z,w) = w(t_{1}z - w)(t_{2}z - w)$ vanishes,
and {the pairs with $(\bx', \bx) \in I_{j,i} \setminus I^{\circ}_{j,i}$ are those} with $\bx = \bx'$, $z = w$, where $P_{01}(z,w) = z(z-w)(t_{1}t_{2}z-w)$ vanishes.
For $(i,j) = (1,0)$, {$(\bx, \bx') \in I_{i,j}$ means} $\bx' \in {\Add(Y \setminus S)} \setminus S$ and $\bx \in S \sqcup \lbrace \bx' \rbrace$,
and {$(\bx', \bx) \in I_{j,i}$ means} $\bx \in S$ and $\bx' \in {\Add((Y \setminus S) \sqcup \lbrace \bx \rbrace)} \setminus (S \setminus \lbrace \bx \rbrace)$;
{$I_{i,j} \setminus I^{\circ}_{i,j}$} consists of the pairs with $\bx = \bx'$, where $Q_{10}(z,w) = w(z-w)(z-t_{1}t_{2}w)$ vanishes,
and {the pairs with $(\bx', \bx) \in I_{j,i} \setminus I^{\circ}_{j,i}$ are those} with $\bx'$ the right or lower neighbour of $\bx$, $z = t_{2}w, t_{1}w$,
where $P_{10}(z,w) = z(z-t_{1}w)(z-t_{2}w)$ vanishes.
In each case the factor in front of the missing term vanishes, and \eqref{eecleared} holds. This proves \eqref{gl11-1}.

For \eqref{gl11-2} we consider the paths ${y'' \xleftarrow{f_{i},\, \bx} y_{1} \xleftarrow{f_{j},\, \bx'} y}$ and
${y'' \xleftarrow{f_{j},\, \bx'} y_{2} \xleftarrow{f_{i},\, \bx} y}$, {with $I_{i,j}$, $I^{\circ}_{i,j}$ now standing for $I_{f_{i},f_{j}}(y, y'')$, $I^{\circ}_{f_{i},f_{j}}(y, y'')$,} and the condition to prove is
$P_{ij}\wedge_{-1}(-T_{A}^{\vee}) = -Q_{ij}\wedge_{-1}(-T_{B}^{\vee})$ at $z = \chi_{\bx}$, $w = \chi_{\bx'}$.
By \eqref{sourcetable} and \eqref{Vchange} the difference $T_{A} - T_{B}$ is the negative of \eqref{TAB}
(the moves $f_{j}$ subtract from $V_{a}$ what the moves $e_{j}$ add), so
$\wedge_{-1}(-T_{A}^{\vee})/\wedge_{-1}(-T_{B}^{\vee}) = -\Theta_{ij}(z,w)^{-1} = -Q_{ij}/P_{ij}$ on {$I^{\circ}_{i,j}$}.
For the index sets, {$I_{i,j} = I^{\circ}_{i,j}$ and $I_{j,i} = I^{\circ}_{j,i}$} for $(i,j) = (0,0)$ (distinct boxes of $S$) and $(1,1)$ (distinct boxes of ${\Rem(Y)} \setminus S$);
for $(0,1)$, {$I_{i,j} \setminus I^{\circ}_{i,j}$} consists of $\bx = \bx'$ ($z = w$, a zero of $P_{01}$) and
{the pairs with $(\bx', \bx) \in I_{j,i} \setminus I^{\circ}_{j,i}$ are those} with $\bx'$ the left or upper neighbour of $\bx$, which becomes removable after $\bx$ is removed
($w = t_{2}z, t_{1}z$, zeros of $Q_{01}$);
for $(1,0)$, {$I_{i,j} \setminus I^{\circ}_{i,j}$} consists of the pairs with $\bx$ the left or upper neighbour of $\bx'$ ($z = t_{2}w, t_{1}w$, zeros of $P_{10}$)
and {the pairs with $(\bx', \bx) \in I_{j,i} \setminus I^{\circ}_{j,i}$ are those with} $\bx = \bx'$ ($z = w$, a zero of $Q_{10}$).
This proves \eqref{gl11-2}.

\paragraph{Step 3: $[e_{i}(z), f_{j}(w)]$ is diagonal for $i = j$ and zero for $i \ne j$.}
Fix $y$ and $y'' \ne y$. The entry $(y'', y)$ of $[e_{i}(z), f_{j}(w)] = e_{i}(z)f_{j}(w) - f_{j}(w)e_{i}(z)$ is
\[
\sum_{(\bx, \bx') \in I_{i,j}} \wedge_{-1}(-T_{A}^{\vee})\, \delta(\chi_{\bx}/z)\delta(\chi_{\bx'}/w)
- \sum_{{(\bx', \bx) \in I_{f_{j},e_{i}}(y, y'')}} \wedge_{-1}(-T_{B}^{\vee})\, \delta(\chi_{\bx}/z)\delta(\chi_{\bx'}/w),
\]
where {$I_{i,j} = I_{e_{i},f_{j}}(y, y'')$}, $T_{A}$ are for the paths ${y'' \xleftarrow{e_{i},\, \bx} y_{1} \xleftarrow{f_{j},\, \bx'} y}$ and
$T_{B}$ for ${y'' \xleftarrow{f_{j},\, \bx'} y_{2} \xleftarrow{e_{i},\, \bx} y}$.
Since $y'' \ne y$, the two boxes are distinct. We claim {that the two sums run over the same pairs $(\bx, \bx')$, that is, both paths exist for every pair in either sum,} and $T_{A} = T_{B}$, so that the entry vanishes.
By the definitions of $T_{A}$ and $T_{B}$,
\[
T_{A} - T_{B}
= \big( T_{e_{i}}(y_{1}; \bx) - T_{e_{i}}(y; \bx) \big)
- \big( T_{f_{j}}(y_{2}; \bx') - T_{f_{j}}(y; \bx') \big).
\]
By \eqref{sourcetable} and \eqref{Vchange}, the two differences on the right hand side are the same character:
\begin{align*}
T_{e_{i}}(y_{1}; \bx) - T_{e_{i}}(y; \bx)
&= T_{f_{j}}(y_{2}; \bx') - T_{f_{j}}(y; \bx')
\\
&=
\begin{cases}
\chi_{\bx}/\chi_{\bx'} & (i,j) = (0,0), (1,1),
\\
-(t_{1} + t_{2} - t_{1}t_{2})\,\chi_{\bx}/\chi_{\bx'} & (i,j) = (0,1),
\\
-\chi_{\bx}/\chi_{\bx'} & (i,j) = (1,0).
\end{cases}
\end{align*}
For instance, for $(i,j) = (0,1)$ the move $f_{1}$ by $\bx'$ subtracts $\chi_{\bx'}$ from $V_{1}$, hence
$(t_{1} + t_{2} - t_{1}t_{2})\chi_{\bx}/\chi_{\bx'}$ from $T_{e_{0}}(\,\cdot\,; \bx)$,
and the move $e_{0}$ by $\bx$ adds $\chi_{\bx}$ to $V_{0}$, hence subtracts the same character from $T_{f_{1}}(\,\cdot\,; \bx')$.
Hence $T_{A} = T_{B}$.
For the index sets, by \eqref{moves} and Lemma \ref{lem:ARshift}, {the pairs with $(\bx, \bx') \in I_{i,j}$ and those with $(\bx', \bx) \in I_{f_{j},e_{i}}(y, y'')$ are both} the pairs of distinct boxes with
$\bx' \in S$, $\bx \in {\Add(Y \setminus S)} \setminus S$ for $(i,j) = (0,0)$
($f_{0}$ does not change $Y \setminus S$, and $e_{0}$ adds $\bx$ to $S$);
$\bx' \in {\Rem(Y)} \setminus S$, $\bx \in S$ for $(1,1)$;
$\bx' \in {\Rem(Y)} \setminus S$, $\bx \in {\Add(Y \setminus S)} \setminus S$ and $\bx'$ not the left or upper neighbour of $\bx$ for $(0,1)$
({for the first path} we have $\bx \in {\Add((Y \setminus S) \setminus \lbrace \bx' \rbrace)}$, that is, $\bx$ is not the right or lower neighbour of $\bx'$;
{for the second path} we have $\bx' \in {\Rem(Y \sqcup \lbrace \bx \rbrace)}$, that is, $\bx'$ is not the left or upper neighbour of $\bx$);
$\bx', \bx \in S$ for $(1,0)$.
Hence {the two sums run over the same pairs} and the claim follows. For $i \ne j$ this is \eqref{gl11-3}.

\paragraph{Step 4: the diagonal entries of $[e_{i}(z), f_{i}(w)]$.}
We use the following elementary fact. Let $\Phi(z)$ be a rational function of $z$ with at most simple poles in $\C^{\times}$
(and arbitrary orders at $0$ and $\infty$), and $[\Phi]^{\pm}$ its expansions in $z^{\mp 1}$. Then
\begin{align}
\label{deltaexp}
[\Phi]^{+} - [\Phi]^{-} = \sum_{p \in \C^{\times}} c_{p}\, \delta(p/z),
\qquad
c_{p} = \lim_{z \to p}(1 - p/z)\Phi(z).
\end{align}
Indeed, $\Phi$ is the sum of a Laurent polynomial and $\sum_{p} c_{p}/(1 - p/z)$, the Laurent polynomial has the same expansions in $z^{\mp 1}$,
and $[1/(1 - p/z)]^{+} = \sum_{n \ge 0}(p/z)^{n}$, $[1/(1 - p/z)]^{-} = -\sum_{n \ge 1}(z/p)^{n}$, whose difference is $\delta(p/z)$.

Let $i = 0$. By \eqref{curdelta} and \eqref{sourcepath}, the entry $(y, y)$ of $[e_{0}(z), f_{0}(w)]$ is
\begin{align}
\label{diag1}
\sum_{\bx \in S} \wedge_{-1}(-T_{A}(\bx)^{\vee})\, \delta(z/w)\delta(\chi_{\bx}/z)
- \sum_{\bx \in {\Add(Y \setminus S)} \setminus S} \wedge_{-1}(-T_{B}(\bx)^{\vee})\, \delta(z/w)\delta(\chi_{\bx}/z),
\end{align}
where $T_{A}(\bx) = T_{f_{0}}(y; \bx) + T_{e_{0}}(y_{1}; \bx)$ is for the path ${y \xleftarrow{e_{0},\, \bx} y_{1} \xleftarrow{f_{0},\, \bx} y}$,
$T_{B}(\bx) = T_{e_{0}}(y; \bx) + T_{f_{0}}(y_{2}; \bx)$ for ${y \xleftarrow{f_{0},\, \bx} y_{2} \xleftarrow{e_{0},\, \bx} y}$,
and we used $\delta(\chi_{\bx}/z)\delta(\chi_{\bx}/w) = \delta(z/w)\delta(\chi_{\bx}/z)$.
On the other hand, by \eqref{psi0eigen}, $\Psi_{0}(z)|_{y}$ has at most simple poles in $\C^{\times}$,
at $z = \chi_{\bx}$ for $\bx \in {\Add(Y \setminus S)} \setminus S$ (from the factors $1 - \chi_{\bx}/z$) and for $\bx \in S$
(from the factors $1 - z/\chi_{\bx}$); here $S \subset {\Add(Y \setminus S)}$, and the $\chi_{\square}$ are distinct for distinct boxes.
{The coefficients $c_{\chi_{\bx}}$ for $\bx \in {\Add(Y \setminus S)} \setminus S$ are}
\begin{align*}
c_{\chi_{\bx}}
&= \lim_{z \to \chi_{\bx}}\Big( 1 - \frac{\chi_{\bx}}{z} \Big)\Psi_{0}(z)|_{y}
\\
&= \frac{\prod_{\square \in {\Rem(Y \setminus S)}}(1 - \chi_{\square}/t_{1}t_{2}\chi_{\bx})}
{\prod_{\square \in {\Add(Y \setminus S)} \setminus (S \sqcup \lbrace \bx \rbrace)}(1 - \chi_{\square}/\chi_{\bx}) \prod_{\square \in S}(1 - \chi_{\bx}/\chi_{\square})}
\\
&= {\wedge_{-1}(-T_{B}(\bx)^{\vee})}
\end{align*}
{by \eqref{deltaexp},} where the third line follows by Proposition \ref{conj} (1)
applied to the move ${y_{2} \leftarrow y}$ with $(Y, S)$, $S' = S \sqcup \lbrace \bx \rbrace$.
{The coefficients $c_{\chi_{\bx}}$ for $\bx \in S$ are}
\begin{align*}
c_{\chi_{\bx}}
&= -\lim_{z \to \chi_{\bx}}(1 - z/\chi_{\bx})\Psi_{0}(z)|_{y}
\\
&= -\frac{\prod_{\square \in {\Rem(Y \setminus S)}}(1 - \chi_{\square}/t_{1}t_{2}\chi_{\bx})}
{\prod_{\square \in {\Add(Y \setminus S)} \setminus S}(1 - \chi_{\square}/\chi_{\bx}) \prod_{\square \in S \setminus \lbrace \bx \rbrace}(1 - \chi_{\bx}/\chi_{\square})}
\\
&= {-\wedge_{-1}(-T_{A}(\bx)^{\vee})}
\end{align*}
{by \eqref{deltaexp} and $1 - \chi_{\bx}/z = -(\chi_{\bx}/z)(1 - z/\chi_{\bx})$, where} the third line follows by Proposition \ref{conj} (1)
applied to the move ${y \leftarrow y_{1}}$ with $(Y \setminus \lbrace \bx \rbrace, S \setminus \lbrace \bx \rbrace)$, $S' = S$.
Hence
\[
\big( \psi_{0}^{+}(z) - \psi_{0}^{-}(z) \big)\big|_{y}
= \sum_{\bx \in {\Add(Y \setminus S)} \setminus S} \wedge_{-1}(-T_{B}(\bx)^{\vee})\, \delta(\chi_{\bx}/z)
- \sum_{\bx \in S} \wedge_{-1}(-T_{A}(\bx)^{\vee})\, \delta(\chi_{\bx}/z),
\]
and \eqref{diag1} is $\delta(z/w)(\psi_{0}^{-}(z) - \psi_{0}^{+}(z))|_{y}$. Together with Step 3 this proves \eqref{gl11-3} for $i = j = 0$.

Let $i = 1$. The entry $(y, y)$ of $[e_{1}(z), f_{1}(w)]$ is
\[
\sum_{\bx \in {\Rem(Y)} \setminus S} \wedge_{-1}(-T_{A}(\bx)^{\vee})\, \delta(z/w)\delta(\chi_{\bx}/z)
- \sum_{\bx \in S} \wedge_{-1}(-T_{B}(\bx)^{\vee})\, \delta(z/w)\delta(\chi_{\bx}/z),
\]
with $T_{A}(\bx)$ for ${y \xleftarrow{e_{1},\, \bx} y_{1} \xleftarrow{f_{1},\, \bx} y}$ and $T_{B}(\bx)$ for ${y \xleftarrow{f_{1},\, \bx} y_{2} \xleftarrow{e_{1},\, \bx} y}$.
By \eqref{psi1eigen}, $\Psi_{1}(z)|_{y}$ has at most simple poles in $\C^{\times}$, at $z = \chi_{\bx}$ for $\bx \in S$ (from $1 - \chi_{\bx}/z$)
and for $\bx \in {\Rem(Y)} \setminus S$ (from $1 - z/\chi_{\bx}$), with
\begin{align*}
c_{\chi_{\bx}}
&= \frac{\prod_{\square \in {\Add(Y)}}(1 - \chi_{\bx}/t_{1}t_{2}\chi_{\square})}
{\prod_{\square \in {\Rem(Y)} \setminus S}(1 - \chi_{\bx}/\chi_{\square}) \prod_{\square \in S \setminus \lbrace \bx \rbrace}(1 - \chi_{\square}/\chi_{\bx})}
\\
&= {\wedge_{-1}(-T_{B}(\bx)^{\vee})}
\end{align*}
for $\bx \in S$, and
\begin{align*}
c_{\chi_{\bx}}
&= -\frac{\prod_{\square \in {\Add(Y)}}(1 - \chi_{\bx}/t_{1}t_{2}\chi_{\square})}
{\prod_{\square \in {\Rem(Y)} \setminus (S \sqcup \lbrace \bx \rbrace)}(1 - \chi_{\bx}/\chi_{\square}) \prod_{\square \in S}(1 - \chi_{\square}/\chi_{\bx})}
\\
&= {-\wedge_{-1}(-T_{A}(\bx)^{\vee})}
\end{align*}
for $\bx \in {\Rem(Y)} \setminus S$, by Proposition \ref{conj} (2) applied to the move ${y_{2} \leftarrow y}$ with $(Y, S)$, $S' = S \setminus \lbrace \bx \rbrace$,
and to the move ${y \leftarrow y_{1}}$ with $(Y, S \sqcup \lbrace \bx \rbrace)$, $S' = S$.
Hence $(\psi_{1}^{+} - \psi_{1}^{-})|_{y} = \sum_{\bx \in S}\wedge_{-1}(-T_{B}(\bx)^{\vee})\delta(\chi_{\bx}/z) - \sum_{\bx \in {\Rem(Y)} \setminus S}\wedge_{-1}(-T_{A}(\bx)^{\vee})\delta(\chi_{\bx}/z)$,
and the entry is $\delta(z/w)(\psi_{1}^{-}(z) - \psi_{1}^{+}(z))|_{y}$. This proves \eqref{gl11-3} for $i = j = 1$.

\paragraph{Step 5.}
The operators $\psi_{i}^{\pm}(z)$ are diagonal in the fixed point basis, hence commute with each other.
This completes the proof of Theorem \ref{thm:raw}. \qed

{\subsection{Character of the tangent space of $\mk Z_{i}$ in terms of the arm and leg lengths}
\label{subsec:armleg}

In this subsection we write the character of the tangent space $T_{z}\mk Z_{i}$ at a fixed point in terms of the arm and leg lengths {defined in \eqref{armlegdef}} (cf.\ \S \ref{subsec:tangentchar}).}

Recall that we take 
fixed points {$y = (Y,S) \in M^0(v)^{\mb T}$ and $y' = (Y',S') \in M^0(v^{+i})^{\mb T}$,} and set 
$z=(y, y') \in \mk Z_{i}^{\mb T}$ for $i=0,1$.
We set $(Y', S')=(Y \sqcup \lbrace \rule{2.2mm}{2.2mm}
\rbrace, S \sqcup  \lbrace \rule{2.2mm}{2.2mm}
\rbrace)$ for $i=0$, and 
$(Y', S')=(Y, S \setminus 
\lbrace \rule{2.2mm}{2.2mm}
\rbrace)$ for $i=1$.
Let $B(Y,S)$ denote the set of relevant boxes 
with respect to $(Y, S)$.
By \cite[Proposition 5.2]{NY2}, we have
\begin{align}
\label{tm0v}
T_{y} M^0(v)
&=
\sum_{{\color{lightgray} \rule{2.2mm}{2.2mm}} \in B(Y,S) }
\left(
t_1^{-l_{Y}({\color{lightgray} \rule{2.2mm}{2.2mm}})} 
t_2^{a_{Y\setminus S}({\color{lightgray} \rule{2.2mm}{2.2mm}})+1}
+t_1^{l_{Y\setminus S}({\color{lightgray} \rule{2.2mm}{2.2mm}})+1} 
t_2^{-a_{Y}({\color{lightgray} \rule{2.2mm}{2.2mm}})}
\right),
\\
\label{tm0v0}
T_{y'} M^0(v^{+0})
&=
\sum_{{\color{lightgray} \rule{2.2mm}{2.2mm}} \in B(Y',S')}
\left(
t_1^{-l_{Y'}({\color{lightgray} \rule{2.2mm}{2.2mm}})} 
t_2^{a_{Y\setminus S}({\color{lightgray} \rule{2.2mm}{2.2mm}})+1}
+t_1^{l_{Y\setminus S}({\color{lightgray} \rule{2.2mm}{2.2mm}})+1} 
t_2^{-a_{Y'}({\color{lightgray} \rule{2.2mm}{2.2mm}})}
\right),
\\
\label{tm0v1}
T_{y'} M^0(v^{+1})
&=
\sum_{{\color{lightgray} \rule{2.2mm}{2.2mm}} \in B(Y',S')}
\left(
t_1^{-l_{Y}({\color{lightgray} \rule{2.2mm}{2.2mm}})} 
t_2^{a_{Y\setminus S'}({\color{lightgray} \rule{2.2mm}{2.2mm}})+1}
+t_1^{l_{Y\setminus S'}({\color{lightgray} \rule{2.2mm}{2.2mm}})+1} 
t_2^{-a_{Y}({\color{lightgray} \rule{2.2mm}{2.2mm}})}
\right).
\end{align}

\begin{figure}[ht]
\begin{center}
\includegraphics[trim=0.00 0.00 0.27 0.43]{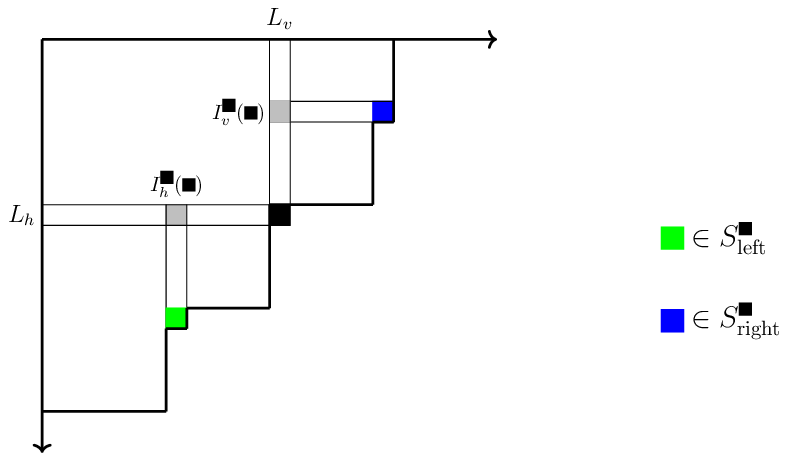}
\end{center}
\caption{The row $L_{h}$ and the column $L_{v}$ through the black box $(i,j)$. The gray boxes are $I^{\rule{2.2mm}{2.2mm}}_{h}(\rule{2.2mm}{2.2mm}) \in L_{h}$ and $I^{\rule{2.2mm}{2.2mm}}_{v}(\rule{2.2mm}{2.2mm}) \in L_{v}$, assigned to the marked boxes $\rule{2.2mm}{2.2mm}$ in $S^{\rule{2.2mm}{2.2mm}}_\text{left}$ (green) and in $S^{\rule{2.2mm}{2.2mm}}_\text{right}$ (blue), respectively.}\label{fig:IhIv}
\end{figure}

For a set $S$ of $k$ marked boxes, we take
the elements $(i_1,j_1), \ldots, (i_k,j_k)$
of $S$ with $i_1 < \cdots <i_k$.
Then we have $j_1 > \cdots >j_k$.
We take $\rule{2.8mm}{2.8mm}=(i,j)$ with 
$i_s < i < i_{s+1}$ and $j_s>j>j_{s+1}$.
Let us denote by $L_h$ and $L_v$ the sets of boxes in $Y$ which lie in the same row and the column with
the box $\rule{2.8mm}{2.8mm}$
respectively.
We set
$S^{\rule{2.2mm}{2.2mm}}_\text{left}=
\lbrace (i_{s+1}, j_{s+1}), \ldots, (i_k,j_k) \rbrace$ 
and 
$S^{\rule{2.2mm}{2.2mm}}_\text{right}=
\lbrace (i_1, j_1), \ldots, (i_s,j_s) \rbrace$. 
For ${\rule{2.2mm}{2.2mm}}=
(i_l,j_l) \in 
S^{\rule{2.2mm}{2.2mm}}_\text{left}$, we set 
$I^{\rule{2.2mm}{2.2mm}}_h({\rule{2.2mm}{2.2mm}})=(i,j_l)
\in L_h$
and take the set $I^{\rule{2.2mm}{2.2mm}}_h(S)=
\lbrace I^{\rule{2.2mm}{2.2mm}}_h(
{\rule{2.2mm}{2.2mm}}) \mid
{\rule{2.2mm}{2.2mm}} \in 
S^{\rule{2.2mm}{2.2mm}}_\text{left} \rbrace$
of boxes lying above ${\rule{2.2mm}{2.2mm}}=
(i_l,j_l)$ and to the left of $\rule{2.2mm}{2.2mm}=(i,j)$.
For ${\rule{2.2mm}{2.2mm}}=
(i_l,j_l) \in 
S^{\rule{2.2mm}{2.2mm}}_\text{right}$, we set 
$I^{\rule{2.2mm}{2.2mm}}_v({\rule{2.2mm}{2.2mm}})=(i_l,j)
\in L_v$ and take the set
$I^{\rule{2.2mm}{2.2mm}}_v(S)=
\lbrace I^{\rule{2.2mm}{2.2mm}}_v({\rule{2.2mm}{2.2mm}}) \mid
{\rule{2.2mm}{2.2mm}} \in 
S^{\rule{2.2mm}{2.2mm}}_\text{right} \rbrace$
of boxes lying 
above $\rule{2.8mm}{2.8mm}=(i,j)$ and to the left of 
${\rule{2.2mm}{2.2mm}}=
(i_l,j_l)$ (see Figure \ref{fig:IhIv}).
When $(Y',S')=(Y \sqcup \lbrace 
\rule{2.2mm}{2.2mm} \rbrace, 
S \sqcup \lbrace 
\rule{2.2mm}{2.2mm} \rbrace)$, we have 
$B(Y,S)= B(Y',S') \sqcup
I^{\rule{2.2mm}{2.2mm}}_h(S) \sqcup 
I^{\rule{2.2mm}{2.2mm}}_v(S)$. 
When $(Y',S')=(Y, 
S \setminus \lbrace 
\rule{2.8mm}{2.8mm} \rbrace)$, we have
$ B(Y',S')= B(Y,S) \sqcup
I^{\rule{2.2mm}{2.2mm}}_h(S') \sqcup 
I^{\rule{2.2mm}{2.2mm}}_v(S')$.

\begin{prop}
\label{prop:blupcorresp}
(a)
When $(Y',S')=(Y \sqcup \lbrace 
\rule{2.8mm}{2.8mm} \rbrace, 
S \sqcup \lbrace 
\rule{2.8mm}{2.8mm} \rbrace)$, we have
\begin{align}
\label{goal1}
T_{z} \mk Z_0=
\sum_{{\color{lightgray} \rule{2.2mm}{2.2mm}} \in B(Y',S') \sqcup
I^{\rule{2.2mm}{2.2mm}}_h(S)} 
t_{1}^{-l_{Y'}({\color{lightgray} \rule{2.2mm}{2.2mm}})}
t_{2}^{a_{Y \setminus S}({\color{lightgray} \rule{2.2mm}{2.2mm}})+1}
+
\sum_{{\color{lightgray} \rule{2.2mm}{2.2mm}} \in B(Y',S') \sqcup 
I^{\rule{2.2mm}{2.2mm}}_v(S) }
t_{1}^{l_{Y \setminus S}({\color{lightgray} \rule{2.2mm}{2.2mm}})+1}
t_{2}^{-a_{Y'}({\color{lightgray} \rule{2.2mm}{2.2mm}})}.
\end{align}
(b)
When $(Y',S')=(Y, 
S \setminus \lbrace 
\rule{2.8mm}{2.8mm} \rbrace)$, we have
\begin{align}
\label{goal2}
T_{z} \mk Z_1=
\sum_{{\color{lightgray} \rule{2.2mm}{2.2mm}} \in B(Y,S) \sqcup
I^{\rule{2.2mm}{2.2mm}}_v(S')} 
t_{1}^{-l_{Y'}({\color{lightgray} \rule{2.2mm}{2.2mm}})}
t_{2}^{a_{Y \setminus S}({\color{lightgray} \rule{2.2mm}{2.2mm}})+1}
+
\sum_{{\color{lightgray} \rule{2.2mm}{2.2mm}} \in B(Y,S) \sqcup 
I^{\rule{2.2mm}{2.2mm}}_h(S') }
t_{1}^{l_{Y \setminus S}({\color{lightgray} \rule{2.2mm}{2.2mm}})+1}
t_{2}^{-a_{Y'}({\color{lightgray} \rule{2.2mm}{2.2mm}})}.
\end{align}
\end{prop}
\proof
(a) follows from \eqref{weight0+} in {Corollary} \ref{lem:adarem} and \eqref{tm0v0}.
In fact, if we set ${\color{lightgray} \rule{2.2mm}{2.2mm}}
=I^{\rule{2.2mm}{2.2mm}}_h
({ \rule{2.2mm}{2.2mm}})$ for ${ \rule{2.2mm}{2.2mm}}
\in S^{\rule{2.2mm}{2.2mm}}_\text{left}$, 
then we have 
$t_1^{-l_{Y'}({\color{lightgray} \rule{2.2mm}{2.2mm}})}
t_2^{a_{Y \setminus S}({\color{lightgray} \rule{2.2mm}{2.2mm}})+1}=
\chi_{ \rule{2.2mm}{2.2mm}}/
\chi_{\rule{2.2mm}{2.2mm}}$.
If we set ${\color{lightgray} \rule{2.2mm}{2.2mm}}
=I^{\rule{2.2mm}{2.2mm}}_v
({ \rule{2.2mm}{2.2mm}})$ for ${ \rule{2.2mm}{2.2mm}}
\in S^{\rule{2.2mm}{2.2mm}}_\text{right}$, then
we have $t_1^{l_{Y \setminus S}({\color{lightgray} \rule{2.2mm}{2.2mm}})+1}
t_2^{-a_{Y'}({\color{lightgray} \rule{2.2mm}{2.2mm}})}=
\chi_{ \rule{2.2mm}{2.2mm}}/
\chi_{\rule{2.2mm}{2.2mm}}$.

(b) follows from \eqref{weight1} in {Corollary} \ref{lem:adarem} and \eqref{tm0v1} by a 
similar argument applied to $S'=S \setminus 
\lbrace \rule{2.2mm}{2.2mm}\rbrace$.
In this case we also notice that $Y=Y'$ contains 
$\rule{2.2mm}{2.2mm}$. 
Hence if we set ${\color{lightgray} \rule{2.2mm}{2.2mm}}
=I^{\rule{2.2mm}{2.2mm}}_v
({ \rule{2.2mm}{2.2mm}})$ for ${ \rule{2.2mm}{2.2mm}}
\in S^{\rule{2.2mm}{2.2mm}}_\text{right}$, then
we have $t_1^{-l_{Y'}({\color{lightgray} \rule{2.2mm}{2.2mm}})}
t_2^{a_{Y \setminus S}({\color{lightgray} \rule{2.2mm}{2.2mm}})+1}=
\chi_{\rule{2.2mm}{2.2mm}}/
\chi_{ \rule{2.2mm}{2.2mm}}$.
If we set ${\color{lightgray} \rule{2.2mm}{2.2mm}}
=I^{\rule{2.2mm}{2.2mm}}_h
({ \rule{2.2mm}{2.2mm}})$ for ${ \rule{2.2mm}{2.2mm}}
\in S^{\rule{2.2mm}{2.2mm}}_\text{left}$, 
then we have 
$t_1^{l_{Y \setminus S}({\color{lightgray} \rule{2.2mm}{2.2mm}})+1}
t_2^{-a_{Y'}({\color{lightgray} \rule{2.2mm}{2.2mm}})}=
\chi_{\rule{2.2mm}{2.2mm}}/
\chi_{ \rule{2.2mm}{2.2mm}}$.
\endproof

\section{Composites on the Hilbert schemes}
\label{subsec:composite}

We consider the part $k = v_{0} - v_{1} = 0$.
For $v = (n,n)$ the map $d \colon V_{0} \to V_{1}$ is an isomorphism at every stable point, and $M^{0}(n,n)$ is isomorphic to
the Hilbert scheme $(\C^{2})^{[n]}$ of $n$ points on $\C^{2}$ by the ADHM description; the fixed points are the monomial ideals $I_{Y}$ corresponding to
$(Y, \emptyset)$, and $\mc V_{0} \cong \mc V_{1}$ is the tautological bundle $\mc V$ whose fiber at an ideal $I$ is $\C[x_{1}, x_{2}]/I$.
For $v = (n+1,n)$ we have \cite{NY1}
\[
M^{0}(n+1,n) \cong \Fl(1,n) = \lbrace (I_{0} \subset I_{1}) \mid I_{1} \in (\C^{2})^{[n]},\ I_{0} \in (\C^{2})^{[n+1]},\ (x_{1}, x_{2}) I_{1} \subset I_{0} \rbrace,
\]
the fiber over the origin of the morphism from the nested Hilbert scheme $(\C^{2})^{[n,n+1]} = \lbrace (I_{0} \subset I_{1}) \rbrace$ to $\C^{2}$
which sends $(I_{0} \subset I_{1})$ to the support of $I_{1}/I_{0}$.
We write $p \colon \Fl(1,n) \to (\C^{2})^{[n]}$ and $q \colon \Fl(1,n) \to (\C^{2})^{[n+1]}$ for the projections, which are proper,
and $L$ for the line bundle on $\Fl(1,n)$ whose fiber is $I_{1}/I_{0}$.

\begin{lem}
\label{lem:ZFl}
We have $\mk Z_{0}(n,n) \cong \Fl(1,n) \cong \mk Z_{1}(n+1,n)$.
Under these isomorphisms the morphism $p \colon \mk Z_{0}(n,n) \to M^{0}(n,n)$ is $p \colon \Fl(1,n) \to (\C^{2})^{[n]}$, the morphism
$q \colon \mk Z_{1}(n+1,n) \to M^{0}(n+1,n+1)$ is $q \colon \Fl(1,n) \to (\C^{2})^{[n+1]}$, and the line bundles $L_{0}$, $L_{1}$ are $L$.
The other two morphisms $q \colon \mk Z_{0}(n,n) \to M^{0}(n+1,n)$ and $p \colon \mk Z_{1}(n+1,n) \to M^{0}(n+1,n)$ are isomorphisms.
\end{lem}
\proof
By Remark \ref{rem:Zproj}, $q \colon \mk Z_{0}(n,n) \to M^{0}(n+1,n)$ is a $\PP^{0}$-bundle and $p \colon \mk Z_{1}(n+1,n) \to M^{0}(n+1,n)$ is a $\PP^{0}$-bundle,
hence both are isomorphisms.
A point of $\mk Z_{0}(n,n)$ is a correspondence diagram \eqref{correspdgm0} with $\mc I_{0} = \mc I_{1}$, which is determined by $(\mc I_{0}' \subset \mc I_{1})$ in $M^{0}(n+1,n)$,
and $p$ sends it to $\mc I_{1}$.
A point of $\mk Z_{1}(n+1,n)$ is a diagram with $\mc I_{1}' = \mc I_{0}' = \mc I_{0}$, which is determined by $(\mc I_{0} \subset \mc I_{1})$ in $M^{0}(n+1,n)$,
and $q$ sends it to $\mc I_{0}$.
The fibers of $L_{0}$ and $L_{1}$ are $\mc I_{1}/\mc I_{0}'$ and $\mc I_{1}/\mc I_{0}$ respectively, which are the fibers of $L$.
\endproof

For $r \in \Z$ we put
\begin{align}
\label{efJ}
\begin{aligned}
e^{J}_{r} &= q_{\ast}\big( p^{\ast}(-) \otimes L^{\otimes r} \big) \colon K((\C^{2})^{[n]}) \to K((\C^{2})^{[n+1]}),
\\
f^{J}_{r} &= p_{\ast}\big( q^{\ast}(-) \otimes L^{\otimes r-1} \big) \colon K((\C^{2})^{[n+1]}) \to K((\C^{2})^{[n]}),
\end{aligned}
\end{align}
and $e^{J}(z) = \sum_{r \in \Z} e^{J}_{r}z^{-r}$, $f^{J}(z) = \sum_{r \in \Z} f^{J}_{r}z^{-r}$.
With $a(z) = \wedge_{-1/z}\mc V$ we put
\begin{align}
\label{psiJ}
\Psi^{J}(z) =
- \frac{1 - t_{1}t_{2}z^{-1}}{1 - z^{-1}}
\cdot
\frac{a(z/t_{1})\, a(z/t_{2})\, a(t_{1}t_{2}z)}
{a(t_{1}z)\, a(t_{2}z)\, a(z/t_{1}t_{2})},
\end{align}
and write $\psi^{J,+}(z)$ (resp.\ $\psi^{J,-}(z)$) for its expansion in $z^{-1}$ (resp.\ in $z$).
The superscript $J$ stands for the Jordan quiver.
At the fixed point $I_{Y}$, by \eqref{shell} for $\mu = Y$ with $z$ and with $z/t_{1}t_{2}$, we have
\begin{align}
\label{psiJfixed}
\Psi^{J}(z)\big|_{Y}
= - \frac{\prod_{\square \in {\Add(Y)}}(1 - t_{1}t_{2}\chi_{\square}/z)\, \prod_{\square \in {\Rem(Y)}}(1 - \chi_{\square}/t_{1}t_{2}z)}
{\prod_{\square \in {\Add(Y)}}(1 - \chi_{\square}/z)\, \prod_{\square \in {\Rem(Y)}}(1 - \chi_{\square}/z)}.
\end{align}

\begin{thm}[\cite{FT}]
\label{thm:FT}
The currents $e^{J}(z), f^{J}(z), \psi^{J,\pm}(z)$ on $\bigoplus_{n} K_{\mathrm{loc}}((\C^{2})^{[n]})$ satisfy
\begin{align*}
e^{J}(z)e^{J}(w)\, N(z,w) &= - e^{J}(w)e^{J}(z)\, N(w,z),
\\
f^{J}(z)f^{J}(w)\, N(w,z) &= - f^{J}(w)f^{J}(z)\, N(z,w),
\\
\psi^{J,\pm}(z)e^{J}(w)\, N(z,w) &= - e^{J}(w)\psi^{J,\pm}(z)\, N(w,z),
\\
\psi^{J,\pm}(z)f^{J}(w)\, N(w,z) &= - f^{J}(w)\psi^{J,\pm}(z)\, N(z,w),
\end{align*}
where $N(z,w) = (z - t_{1}^{-1}w)(z - t_{2}^{-1}w)(z - t_{1}t_{2}w)$, and
\begin{align}
\label{efJrel}
[e^{J}(z), f^{J}(w)] = \delta(z/w)\, \frac{(1 - t_{1}^{-1})(1 - t_{2}^{-1})}{1 - t_{1}t_{2}}\, \big( \psi^{J,+}(w) - \psi^{J,-}(z) \big).
\end{align}
\end{thm}
\noindent
In \cite{FT} the operators are defined by the nested Hilbert scheme $(\C^{2})^{[n,n+1]}$ itself, whose projection to $(\C^{2})^{[n]}$ is not proper.
Since the class of $\mo_{\Fl(1,n)}$ in $K((\C^{2})^{[n,n+1]})$ is $\varkappa = (1 - t_{1}^{-1})(1 - t_{2}^{-1})$ by the Koszul resolution of the origin of $\C^{2}$,
the operators $e^{J}_{r}, f^{J}_{r}$ are $\varkappa$ times those of \cite{FT}.
The relations (1)--(5) of \cite{FT} are homogeneous of degree $1, 1, 2$ in $e, f, \psi^{\pm}$, hence they hold for $e^{J}(z), f^{J}(z)$ and $\varkappa^{2}\psi^{J,\pm}(z)$,
which is Theorem \ref{thm:FT}: we have $\varkappa^{2}/(1 - t_{1}^{-1})(1 - t_{2}^{-1})(1 - t_{1}t_{2}) = \varkappa/(1 - t_{1}t_{2})$.
The operators $e^{J}_{r}, f^{J}_{r}$ are defined on the $K$-groups without the localization.

\begin{thm}
\label{thm:composite}
On $\bigoplus_{n} K_{\mathrm{loc}}(M^{0}(n,n)) = \bigoplus_{n} K_{\mathrm{loc}}((\C^{2})^{[n]})$ we have
\[
e_{1}(w)e_{0}(z) = \delta(z/w)\, e^{J}(z),
\qquad
f_{0}(w)f_{1}(z) = \delta(z/w)\, z\, f^{J}(z),
\qquad
\Psi_{1}(z)\Psi_{0}(z) = \frac{z}{t_{1}t_{2}}\, \Psi^{J}(z).
\]
\end{thm}
\proof
By \eqref{moves}, $e_{0}(z)$ sends $\lvert Y, \emptyset \rangle$ to $\lvert Y \sqcup \lbrace \bx \rbrace, \lbrace \bx \rbrace \rangle$ for
$\bx \in {\Add(Y)}$ with the factor $\delta(\chi_{\bx}/z)$, and then $e_{1}(w)$ has to remove the mark of the unique marked box $\bx$,
with the factor $\delta(\chi_{\bx}/w)$. Similarly $f_{1}(z)$ marks a box $\bx \in {\Rem(Y)}$ and $f_{0}(w)$ has to remove it.
Since $\delta(\chi_{\bx}/z)\delta(\chi_{\bx}/w) = \delta(z/w)\delta(\chi_{\bx}/z)$, we have
\[
e_{1}(w)e_{0}(z) = \delta(z/w) \sum_{r \in \Z} e_{1,0}\, e_{0,r}\, z^{-r},
\qquad
f_{0}(w)f_{1}(z) = \delta(z/w) \sum_{r \in \Z} f_{0,0}\, f_{1,r}\, z^{-r}
\]
on $\bigoplus_{n} K_{\mathrm{loc}}(M^{0}(n,n))$.
By Lemma \ref{lem:ZFl} the composite of the correspondences $\mk Z_{0}(n,n)$ and $\mk Z_{1}(n+1,n)$ through $M^{0}(n+1,n)$ is $\Fl(1,n)$ with $L_{0} = L_{1} = L$,
so that $e_{1,0}\, e_{0,r} = e^{J}_{r}$ and $f_{0,0}\, f_{1,r} = f^{J}_{r+1}$ by \eqref{efJ}.
This proves the first two equalities.

For the third one, at {$y = (Y, \emptyset)$}, by Lemma \ref{lem:psieigen} we have
\[
\Psi_{0}(z)\big|_{y} = \frac{\prod_{\square \in {\Rem(Y)}}(1 - \chi_{\square}/t_{1}t_{2}z)}{\prod_{\square \in {\Add(Y)}}(1 - \chi_{\square}/z)},
\qquad
\Psi_{1}(z)\big|_{y} = \frac{\prod_{\square \in {\Add(Y)}}(1 - z/t_{1}t_{2}\chi_{\square})}{\prod_{\square \in {\Rem(Y)}}(1 - z/\chi_{\square})}.
\]
Using $1 - u = -u(1 - u^{-1})$ for $u = z/t_{1}t_{2}\chi_{\square}$ and $u = z/\chi_{\square}$, we get
\[
\Psi_{1}(z)\big|_{y}
= \frac{(-z)^{\lvert {\Add(Y)} \rvert - \lvert {\Rem(Y)} \rvert}}{(t_{1}t_{2})^{\lvert {\Add(Y)} \rvert}}
\cdot \frac{\prod_{\square \in {\Rem(Y)}}\chi_{\square}}{\prod_{\square \in {\Add(Y)}}\chi_{\square}}
\cdot \frac{\prod_{\square \in {\Add(Y)}}(1 - t_{1}t_{2}\chi_{\square}/z)}{\prod_{\square \in {\Rem(Y)}}(1 - \chi_{\square}/z)}.
\]
Here $\lvert {\Add(Y)} \rvert = \lvert {\Rem(Y)} \rvert + 1$ and $\prod_{\square \in {\Rem(Y)}}\chi_{\square} = (t_{1}t_{2})^{\lvert {\Rem(Y)} \rvert}\prod_{\square \in {\Add(Y)}}\chi_{\square}$:
in \eqref{shellrow} for $\nu = Y$ the cancelling terms are equal monomials, and
$\prod_{i=1}^{L+1}\chi_{a_{i}} = \prod_{i=1}^{L}t_{1}^{-1}t_{2}^{-1}\chi_{r_{i}}$.
Hence the prefactor is $-z/t_{1}t_{2}$, and the assertion follows from \eqref{psiJfixed}.
\endproof

The map $(e, f, \psi^{\pm}) \mapsto (e, zf, z\psi^{\pm})$ preserves the relations in Theorem \ref{thm:FT}, since they are homogeneous in $f$ and in $\psi^{\pm}$ and
$w\, \delta(z/w)\psi^{+}(w) = \delta(z/w)\, z\psi^{+}(z)$.
Hence Theorem \ref{thm:raw} for the composites on the part $k = 0$ is consistent with Theorem \ref{thm:FT}.
For $k \neq 0$ the product $e_{1}(w)e_{0}(z)$ is not supported on $z = w$, since the mark removed by $e_{1}$ need not be the box added by $e_{0}$.


\section{Invariance of the Nekrasov factor under the twist}
\label{App:Nekrasov}

When the rank is $r>1$, a fixed point is labeled by an $r$-tuple $\vec{E} = \{ E_\alpha \}_{\alpha=1}^r$.
Then the equivariant character of the tangent space at the fixed point $\vec{E}$ is
\begin{equation}
\operatorname{ch} T_{\vec{E}} \widehat{M}^m(c) = \sum_{\alpha, \beta=1}^r e^{a_\beta - a_\alpha} \cdot \ch \Ext^1(E_\alpha, E_\beta(-\ell_\infty)),
\end{equation}
where
\begin{align}
& \ch \Ext^1(E_\alpha, E_\beta(-\ell_\infty)) \CR
&= \ch V_0(E_\beta) + t_1t_2 \ch V_1^\vee(E_\alpha)
-  \ch V_0^\vee(E_\alpha) \ch V_0(E_\beta) - \ch V_1^\vee(E_\alpha) \ch V_1(E_\beta) \CR
& \qquad +(t_1+t_2 - t_1 t_2) \ch V_1^\vee(E_\alpha) \ch V_0 (E_\beta) + \ch V_0^\vee (E_\alpha) \ch V_1(E_\beta).
\end{align}
The equivariant character $\ch \Ext^1(E_\alpha, E_\beta(-\ell_\infty))$ is what we need in defining the Nekrasov factor 
for the computation of the partition function.  We can check $\ch \Ext^1(E_\alpha, E_\beta(-\ell_\infty))$ is invariant under the simultaneous twist 
$(E_\alpha, E_\beta) \mapsto (E'_\alpha, E'_\beta):= (E_\alpha(-C), E_\beta(-C))$ by using the transformation law (Proposition \ref{twist-ch}).

\begin{align}
& \ch \Ext^1(E'_\alpha, E'_\beta(-\ell_\infty)) \CR
&= (t_1+ t_2 - t_1t_2) \ch V_0^\vee (X_\alpha) - (t_1^{-1}+ t_2^{-1}-1) \ch V_0^\vee(X_\alpha) \cdot \ch V_1(X_\beta) \CR
& \qquad \qquad + \ch V_0(X_\beta) - t_1t_2 \ch V_1^\vee(X_\alpha) \cdot \ch V_0(X_\beta) \CR
& \qquad + (t_1^{-1} + t_2^{-1}) \ch V_0(X_\beta) - (t_1t_2)^{-1} \ch V_1(X_\beta) + t_1t_2 \ch V_0^\vee (X_\alpha)\CR
& \qquad -(t_1+t_2) \ch V_0^\vee(X_\alpha) - (t_1^{-1} + t_2^{-1}) \ch V_0(X_\beta) \CR
& \qquad + \ch V_1^\vee(X_\alpha) \cdot \Big((t_1+ t_2) \ch V_0(X_\beta) + t_1t_2  \Big) \CR
& \qquad + \Big((t_1^{-1}+ t_2^{-1}) \ch V_0^\vee(X_\alpha) + (t_1t_2)^{-1} \Big) \cdot \ch V_1(X_\beta)\CR
& \qquad \qquad - \ch V_0^\vee(X_\alpha) \cdot \ch V_0(X_\beta) - \ch V_1^\vee(X_\alpha) \cdot \ch V_1(X_\beta) \CR
&= - (t_1^{-1}+ t_2^{-1}-1) \ch V_0^\vee(X_\alpha) \cdot \ch V_1(X_\beta) 
 + \ch V_0(X_\beta) - t_1t_2 \ch V_1^\vee(X_\alpha) \cdot \ch V_0(X_\beta) \CR
 & \qquad -(t_1t_2)^{-1} \ch V_1(X_\beta) + \ch V_1^\vee(X_\alpha) \cdot \Big((t_1+ t_2) \ch V_0(X_\beta) + t_1t_2 \Big) \CR
& \qquad + \Big((t_1^{-1}+ t_2^{-1}) \ch V_0^\vee(X_\alpha) + (t_1t_2)^{-1}  \Big) \cdot \ch V_1(X_\beta)\CR
& \qquad \qquad - \ch V_0^\vee(X_\alpha) \cdot \ch V_0(X_\beta) - \ch V_1^\vee(X_\alpha) \cdot \ch V_1(X_\beta) \CR
&= \ch V_0^\vee(X_\alpha) \cdot \ch V_1(X_\beta) 
 + \ch V_0(X_\beta) - t_1t_2 \ch V_1^\vee(X_\alpha) \cdot \ch V_0(X_\beta) \CR
 & \qquad + \ch V_1^\vee(X_\alpha) \cdot \Big((t_1+ t_2) \ch V_0(X_\beta) + t_1t_2 \Big) \CR
& \qquad \qquad - \ch V_0^\vee(X_\alpha) \cdot \ch V_0(X_\beta) - \ch V_1^\vee(X_\alpha) \cdot \ch V_1(X_\beta) \CR
&= \ch \Ext^1(E_\alpha, E_\beta(-\ell_\infty)).
\end{align}
Here $X_\alpha$ and $X_\beta$ denote representations of the KNY quiver corresponding to the perverse coherent sheaves $E_\alpha$ and $E_\beta$. 


\section{$\Ext^1(C_m, X)$ and $\Ext^1(X,C_m)$}
\label{app:Ext}

The computation of $\Ext^1(C_0, X)$ and $\Ext^1(X,C_0)$ in subsection 5.2 is generalized to the case of $C_m$,
which is relevant to the wall crossing of $\mathcal{W}_m$. 

\begin{prop}\label{Ext-W_m}
Let $X=(B_1,B_2, d,I,J)$ be a KNY quiver data. Set $A_\alpha := B_\alpha d$ and $\widetilde{A}_\alpha := d B_\alpha$.
We denote the columns of $\tilde{B}_\alpha : V_1^{C_m}=\mathbb{C}^{m+1} \longrightarrow V_0$ by $b_\alpha^{(k)} \in V_0$,
the columns of $\tilde{d} : V_0^{C_m} = \mathbb{C}^m \longrightarrow V_1$ by $w^{(\ell)} \in V_0$ 
{and} the columns of $\tilde{J} : \mathbb{C}^{m+1} \longrightarrow W$ by $\kappa^{(k)} \in W$.\footnote{These are identified with 
the off-diagonal components in a splitting of the extension.}
With these notations we have
$$
\Ext^1(C_m, X) \simeq \frac{\Big\lbrace (b_1^{(k)}, b_2^{(k)}, w^{(\ell)}, \kappa^{(k)}) \mid 
A_1 b_2^{(k)} - A_2 b_1^{(k)} + B_1 w^{(k-1)} -B_2 w^{(k)} + I \kappa^{(k)} =0~(0 \leq k \leq m) \Big\rbrace}
{\Big\lbrace (y^{(k)} - B_1 x^{(k)}, y^{(k-1)} - B_2 x^{(k)}, -d y^{(\ell)}, -J x^{(k)}) \mid x^{(k)} \in V_1, y^{(\ell)} \in V_0 \Big\rbrace},
$$
where it is understood that $w^{(-1)}=w^{(m)} =0, y^{(-1)}=y^{(m)} =0$.
Similarly, if we denote the rows of $\hat{B}_\alpha : V_1 \longrightarrow \mathbb{C}^m$ by $\beta_\alpha^{(\ell)} \in V_1^\vee$,
the rows of $\hat{d} : V_0 \longrightarrow \mathbb{C}^{m+1}$ by $\delta^{(k)} \in V_0^\vee$,
and the rows of $\hat{I} : W \longrightarrow \mathbb{C}^m$ by $\iota^{(\ell)} \in W^\vee$, we have
$$
\Ext^1(X, C_m) \simeq \frac{\Big\lbrace (\beta_1^{(\ell)}, \beta_2^{(\ell)}, \delta^{(k)}, \iota^{(\ell)}) \mid
 \delta^{(\ell)} B_1 - \delta^{(\ell+1)} B_2 + \beta_1^{(\ell)} \widetilde{A}_2 - \beta_2^{(\ell)} \widetilde{A}_1 + \iota^{(\ell)} J =0
 ~(0 \leq \ell \leq m-1) \Big\rbrace}
{\Big\lbrace (\eta^{(\ell)} B_1 - \chi^{(\ell)}, \eta^{(\ell)} B_2 - \chi^{(\ell+1)},\chi^{(k)}d, \eta^{(\ell)} I) 
\mid \eta^{(\ell)} \in V_0^\vee, \chi^{(k)} \in V_1^\vee \Big\rbrace}
$$
\end{prop}

In terms of the off-diagonal components given by Proposition \ref{Ext-W_m}, 
the KNY quiver data of the extension are represented as follows;
\begin{enumerate}
\item Quiver data $X$ of the extension $0 \to X' \to X \to U^\vee \otimes C_m \to 0$
for $U' \subset \Ext^1 (C_m, X'), \dim U'=i$
\begin{equation}
B_\alpha= 
\left[
\begin{array}{cc}
B_\alpha' & b_\alpha \\
0 & B_\alpha^{C_m} \otimes 1_i 
\end{array}
\right], \quad
d =
\left[
\begin{array}{cc}
d' & w\\
0 & 0
\end{array}
\right], 
\quad
I=
\left[
\begin{array}{c}
I'\\
0 
\end{array}
\right], 
\quad
J= 
\left[
\begin{array}{cc}
J' & \kappa
\end{array}
\right], 
\end{equation} 
where $X'=(B'_\alpha, d', I', J')$.
\item Quiver data $X$ of the extension $0 \to V \otimes C_m \to X \to X' \to 0$
for $V^\vee \subset \Ext^1 (X',C_m), \dim V=i$
\begin{equation}
B_\alpha= 
\left[
\begin{array}{cc}
B_\alpha^{C_m} \otimes 1_i   & \beta_\alpha \\
0 & B'_\alpha
\end{array}
\right], \quad
d =
\left[
\begin{array}{cc}
0 & \delta \\
0 & d'
\end{array}
\right], 
\quad
I=
\left[
\begin{array}{c}
\iota \\ I'
\end{array}
\right], 
\quad
J= 
\left[
\begin{array}{cc}
0 & J' \\
\end{array}
\right], 
\end{equation} 
where $X'=(B'_\alpha, d', I', J')$.
\end{enumerate}


\section{Wall crossing formula for the Poincar\'e polynomial}
\label{PP-wallcrossing}

In \cite{NY1} the generating function of the Poincar\'e polynomial $P_{t}(\widehat{M}^m(c_n))$ 
of the $k=0$ sector in the $m$-chamber was derived. Let $\mathfrak{q}$ be an indeterminate 
for counting the second Chern class (instanton number) $n$.
\begin{prop}[\cite{NY1}]
Let $c_n := c(1,0,n) \in H_{*}(\widehat{\mathbb{P}}^2)$ be a topological class of the blow-up. 
We fix $m \in \mathbb{Z}_{\geq 0}$.
The generating function of the Poincar\'e polynomials $P_{t}(\widehat{M}^m(c_n))$ is given by 
\begin{align}\label{NY-formula}
\sum_{n=0}^\infty P_{t}(\widehat{M}^m(c_n)) \mathfrak{q}^n
&= \left(\sum_{n=0}^\infty P_t(\mathrm{Hilb}^{[n]}(\mathbb{C}^2)) \mathfrak{q}^n \right)
\left(\prod_{d=1}^m \frac{1}{1-t^{2d} \mathfrak{q}^d} \right) \CR
&= \left(\prod_{d=1}^\infty \frac{1}{1-t^{2d-2} \mathfrak{q}^d} \right)
\left(\prod_{d=1}^m \frac{1}{1-t^{2d} \mathfrak{q}^d} \right).
\end{align}
\end{prop}

The generating function of the total dimension of the cohomology group $H^{*}(\widehat{M}^m(c_n))$ is 
obtained by setting $t=1$. By the localization principle, it also gives the generating function of 
the fixed points in the $m$-chamber with $k=0$. The formula explains the stabilization of the number of 
the fixed points. Namely since $(1-\mathfrak{q}^m)^{-1} = 1+ \mathfrak{q}^m + \mathfrak{q}^{2m}+ \cdots$,
the multiplication of it does not change the coefficients of $\mathfrak{q}^n$ for $n \leq m-1$. 
Hence the number of the fixed points with instanton number $n$ saturates at the $n$-chamber.

By making the twist $\mathsf{T}: E \mapsto E \otimes \mathcal{O}(-C)$ $m$ times,
the fixed points in the $m$-chamber are mapped to those in the $0$-chamber, which are given by super partitions. 
Since $k=0$, the initial fixed point is in the $(v_0,v_1)=(n,n)$ sector.
Under the twist the dimension vector transforms as follows; 
\begin{equation}\label{twist(n,n)}
\mathsf{T}^m : (n,n) \longrightarrow \left(n+ \frac{1}{2}m(m+1), n+ \frac{1}{2}m(m-1) \right),
\end{equation}
since by $\mathsf{T}^m$ the empty partition in the $(0,0)$ sector is mapped to the fermion vacuum with fermion number $m$ 
and the instanton number is invariant under the twist.

The wall crossing formula \eqref{NY-formula} implies 
that in the $m$-chamber the generating function of the numbers of
the fixed points in the $(n,n)$ sector is 
\begin{equation}
 \left(\prod_{d=1}^\infty \frac{1}{1-\mathfrak{q}^d} \right)
\left(\prod_{d=1}^m \frac{1}{1-\mathfrak{q}^d} \right).
\end{equation}
By making the twist $m$ times the fixed points in the $(n,n)$ sector are mapped to those in the $0$-chamber bijectively
as \eqref{twist(n,n)}.
On the other hand the generating function of the number of 
the super partitions is given by \cite{KOS};
\begin{equation}
\sum_{\Lambda} x^n y^m = \prod_{k=1}^\infty \frac{1+y x^{k-1}}{1-x^{k}},
\end{equation}
where $n$ is the number of full boxes and $m$ is the number of upper half-triangles.
The generating function of the number of the super partitions with the fermion number $m$ is 
obtained by taking the coefficient of $y^m$. By taking the shift $n \to n+ \frac{1}{2}m(m-1)$ into account
 (see \eqref{twist(n,n)}),
we obtain
\begin{equation}\label{Boson-Fermion}
1+ \sum_{m=1}^\infty \mathfrak{q}^{\frac{1}{2}m(m-1)} y^m \prod_{d=1}^m \frac{1}{1-\mathfrak{q}^d}
= \prod_{k=0}^\infty (1+ y \mathfrak{q}^k),
\end{equation}
where we have used the factorization formula of the $q$-exponential function \cite{GR};
\begin{equation}
E_q(z) := \sum_{n=0}^\infty \frac{q^{\frac{1}{2}n(n-1)}z^n}{(q;q)_n} = (-z;q)_\infty, \quad |z| <1, \quad |q| <1.
\end{equation}
The equality \eqref{Boson-Fermion} implies that if we consider the set of the fixed points in the $k=0$ sector 
for all the chambers, we have a one to one correspondence with the set of all the super partitions.
If a fixed point is in the $m$-chamber the correspondence is given by the twist $\mathsf{T}^m$. 
In view of the fact that the fixed point set gives a basis 
of the localized $K$-groups $K_{\mathrm{loc}}(M^m(v_{k,n}))$,
the one to one correspondence implies the isomorphism
\begin{equation}
\bigoplus_{m=0}^\infty \bigoplus_{n=0}^\infty K_{\mathrm{loc}}(M^m(v_{0,n}))
\simeq \bigoplus_{k=0}^\infty \bigoplus_{n=0}^\infty K_{\mathrm{loc}}(M^0(v_{k,n})),
\end{equation}
where the fixed point basis of the right hand side is given by the set of super partitions.
It is a challenging problem to construct a representation of 
the quantum toroidal $\mathfrak{gl}_{1|1}$ algebra on $\bigoplus_{m=0}^\infty 
\bigoplus_{n=0}^\infty K_{\mathrm{loc}}(M^m(v_{0,n}))$. 
Note that in the desired representation a fixed point in the $m$-chamber 
is mapped to a fixed point in the $(m \pm 1)$-chamber
by the action of $e_i$ and $f_i$.
In fact in \cite[Theorem 6.2]{Zhao:2024myn}
the action of the infinite dimensional Clifford algebra on
\begin{equation}
\bigoplus_{m=0}^\infty \bigoplus_{n=0}^\infty \mathbb{H}^{*}(\widehat{M}^m(c_n), \mathbb{Q})
\simeq \bigoplus_{n=0}^{\infty} \mathbb{H}(\mathbb{P}^{[n]}) \otimes_{\mathbb{Q}} F
\end{equation}
was constructed by geometric correspondence, where $\mathbb{H}$ denotes the cohomology group 
and $F$ is the Fermionic Fock space. 
%

%


\begin{thebibliography}{KOS}
%
\bibitem{Alarie-Vezina:2019ohz}
L.~Alarie-V\'ezina, O.~Blondeau-Fournier, P.~Desrosiers, L.~Lapointe and P.~Mathieu,
``Symmetric functions in superspace: a compendium of results and open problems (including a SageMath worksheet),''
[arXiv:1903.07777 [math-ph]].

\bibitem{AFS}
H.~Awata, B.~Feigin and J.~Shiraishi,
``Quantum Algebraic Approach to Refined Topological Vertex,''
JHEP \textbf{1203} (2012) 041,
[arXiv:1112.6074 [hep-th]].	

\bibitem{Blondeau-Fournier:2011sft}
O.~Blondeau-Fournier, P.~Desrosiers, L.~Lapointe and P.~Mathieu,
``Macdonald polynomials in superspace: conjectural definition and positivity conjectures,''
Lett. Math. Phys. \textbf{101} (2012), 27--47
[arXiv:1112.5188 [math-ph]].


\bibitem{Blondeau-Fournier:2012exj}
O.~Blondeau-Fournier, P.~Desrosiers, L.~Lapointe and P.~Mathieu,
``Macdonald polynomials in superspace as eigenfunctions of commuting operators,''
J. Comb. \textbf{3} (2012), 495--561
[arXiv:1202.3922 [math-ph]].



\bibitem{Bridge}
T. Bridgeland,
``Flops and derived categories,''
Invent. Math., \textbf{147} (2002) no.3, 613--632,
[arXiv:math/0009053 [math.AG]].


\bibitem{DH} I.~V.~Dolgachev and Y.~Hu,
``Variation of geometric invariant theory quotients,''
Publ.\ Math.\ IH\'ES \textbf{87} (1998), 5--56.

\bibitem{FT}
B.~Feigin and A.~I.~Tsymbaliuk,
``Equivariant K-theory of Hilbert schemes via shuffle algebra,''
Kyoto J. Math. {\bf 51} (2011), 831--854,
[arXiv:0904.1679 [math.RT]].


\bibitem{FHK}
B.~Filoche, S.~Hohenegger and T.~Kimura,
``Wall-crossing of instantons on the blow-up,''
JHEP \textbf{10} (2026), 164
[arXiv:2604.20674 [hep-th]].

%
%

\bibitem{Galakhov:2021xum}
D.~Galakhov, W.~Li and M.~Yamazaki,
``Shifted quiver Yangians and representations from BPS crystals,''
JHEP \textbf{08} (2021), 146
[arXiv:2106.01230 [hep-th]].


\bibitem{Galakhov:2021vbo}
D.~Galakhov, W.~Li and M.~Yamazaki,
``Toroidal and elliptic quiver BPS algebras and beyond,''
JHEP \textbf{02} (2022), 024
[arXiv:2108.10286 [hep-th]].


\bibitem{Galakhov:2024cry}
D.~Galakhov, A.~Morozov and N.~Tselousov,
``Macdonald polynomials for super-partitions,''
Phys. Lett. B \textbf{856} (2024), 138911
[arXiv:2407.03301 [hep-th]].

\bibitem{Galakhov:2024zqn}
D.~Galakhov, A.~Morozov and N.~Tselousov,
``Supersymmetric polynomials and algebro-combinatorial duality,''
SciPost Phys. \textbf{17} (2024), 119
[arXiv:2407.04810 [hep-th]].

\bibitem{GR}
G.~Gasper and M.~Rahman,
``Basic hypergeometric series, 2nd ed.,''
Encyclopedia of Mathematics and its Applications, vol 96, 
Cambridge University Press, (2004). 

\bibitem{KLT} 
N.~Kuhn, O.~Leigh, and Y.~Tanaka,
\emph{The Blowup Formula for the Instanton Part of Vafa-Witten Invariants on Projective Surfaces},
arXiv:2311.15697

\bibitem{KOS} 
H.~Kanno, R.~Ohkawa and J.~Shiraishi,
``Super Macdonald polynomials and BPS state counting on the blow-up,''
Lett. Math. Phys. \textbf{115} (2025) no.6, 138
[arXiv:2506.01415 [hep-th]].


\bibitem{KOS2}
H.~Kanno, R.~Ohkawa and J.~Shiraishi,
``Shifted quantum toroidal algebra of type $\mathfrak{gl}_{1|1}$ and the Pieri rule of the super Macdonald polynomials,''
[arXiv:2605.16773 [math.QA]].


\bibitem{King}
A.~King,
``Instantons and holomorphic bundles on the blown up plane,''
Ph.D. thesis, Oxford (1989),
https://people.bath.ac.uk/masadk/papers/thesis.pdf.


\bibitem{Miki} K. Miki, 
``A $(q, \gamma)$ analog of the $W_{1+\infty}$ algebra,''
J.\ Math.\ Phys.\ {\bf 48} (2007), 123520.


\bibitem{MS}
E.N.~Miller and B.~Sturmfels, 
\emph{Combinatorial Commutative Algebra}, 
volume 227 of Grad. Texts in Math. Springer, 2005.


\bibitem{Nagao-Nakajima}
K.~Nagao and H.~Nakajima, 
``Counting invariant of perverse coherent sheaves and its wall-crossing,''
Int. Math. Res. Not. \textbf{17} (2011), 3885--3938
[arXiv:0809.2992 [math.AG]].


\bibitem{N0} H.~Nakajima, 
\emph{Quiver varieties and Kac-Moody 
algebras}, Duke Math. J. \textbf{91} (1998), no. 3, 515--560.


\bibitem{N0.5} H.~Nakajima, 
\emph{Lectures on Hilbert schemes of points on surfaces}, 
Univ. Lect. Ser.  18, Amer. Math. Soc., Providence, RI (1999)


\bibitem{N1} H.~Nakajima, 
\emph{Handsaw quiver varieties and finite 
$W$-algebras}, arXiv:1107.5073


\bibitem{N2} H.~Nakajima, 
\emph{More lectures on Hilbert schemes of points on surfaces}, arXiv:1401.6782


\bibitem{Ne} A.~Negut, 
\emph{Toward AGT for parabolic sheaves}, 
Int. Math. Res. Not. IMRN {\bf 2022}, no.~9, 6512--6539.

\bibitem{Ni}
H.~A.~Nielsen, {\it Diagonalizably linearized coherent sheaves}, Bull. S. M. F., 102, 85--97 (1974)


\bibitem{NTbow}
H.~Nakajima and Y.~Takayama,
``Cherkis bow varieties and Coulomb branches of quiver gauge theories of affine type $A$,''
Selecta Mathematica 23.4 (2017): 2553--2633 
[arXiv:1606.02002 [math.RT]].


\bibitem{NYinst1} H.~Nakajima and K.~Yoshioka,
``Instanton counting on blowup. I. 4-dimensional pure gauge theory,''
Invent. Math. \textbf{162} (2005), 313--355
[arXiv:math/0306198 [math.AG]].

\bibitem{NYinst2} H.~Nakajima and K.~Yoshioka,
``Instanton counting on blowup. II. K-theoretic partition function,''
Transformation Groups \textbf{10} no. 3\&4 (2005), 489--519
[arXiv:math/0505553 [math.AG]].


\bibitem{NY1}
H.~Nakajima and K.~Yoshioka,
``Perverse coherent sheaves on blow-up, I; A Quiver description,''
In: Advanced Studies in Pure Mathematics {\bf 61} (2011)
[arXiv:0802.3120 [math.AG]].

\bibitem{NY2}
H.~Nakajima and K.~Yoshioka,
``Perverse coherent sheaves on blow-up, II; Wall-crossing and Betti numbers formula,''
J. Alg. Geom. \textbf{20} (2011), 47--100
[arXiv:0806.0463 [math.AG]].

\bibitem{NY3}
H.~Nakajima and K.~Yoshioka,
``Perverse coherent sheaves on blowup, III: Blow-up formula from wall-crossing,''
Kyoto J. Math. \textbf{51} (2011) no.2, 263--335
[arXiv:0911.1773 [math.AG]].


\bibitem{Noshita:2021dgj}
G.~Noshita and A.~Watanabe,
``Shifted quiver quantum toroidal algebra and subcrystal representations,''
JHEP \textbf{05} (2022), 122
[arXiv:2109.02045 [hep-th]].


\bibitem{Th} M.~Thaddeus,
``Geometric invariant theory and flips,''
J.\ Amer.\ Math.\ Soc.\ \textbf{9} (1996), 691--723.

\bibitem{Thom} R.~W.~Thomason,
``Une formule de Lefschetz en $K$-th\'eorie \'equivariante alg\'ebrique,''
Duke Math.\ J.\ \textbf{68} (1992), 447--462.


\bibitem{Zhao:2024myn}
Y.~Zhao,
``Hilbert schemes on blowing ups and the free Boson,''
[arXiv:2408.06860 [math.AG]].

\end{thebibliography}
\end{document}